%% file: paper4.tex
\documentclass{article}
\usepackage[utf8]{inputenc}
\usepackage{amsmath, amscd}
\usepackage{amssymb, bm} 
\usepackage{amsthm}
\usepackage{color}
\usepackage[dvipsnames, monochrome]{xcolor}
\usepackage{cancel}
\usepackage{ulem}
\usepackage{geometry}
\usepackage[all]{xy}
\usepackage{mathrsfs}
\usepackage{mathtools}
\usepackage{tikz}
\usetikzlibrary{calc}

\usepackage{multicol}
\usepackage{soul}
\usepackage{graphicx, psfrag, tikz, tikz-cd}
\usepackage{mathabx}
\usepackage{lmodern}

\usepackage{xr}
\makeatletter

\usepackage{caption}
\usepackage{subcaption}

\usepackage{paralist}

\numberwithin{equation}{section}
\newcommand{\Si}{\Sigma}

\newtheorem{theorem}{Theorem}[section]
\newtheorem{lemma}[theorem]{Lemma} 
\newtheorem{proposition}[theorem]{Proposition}
\newtheorem{corollary}[theorem]{Corollary}
\theoremstyle{definition} 
\newtheorem{definition}[theorem]{Definition}

\newtheorem{remark}[theorem]{Remark}
\newtheorem{example}[theorem]{Example}
\newtheorem{property}[theorem]{Property}

\DeclareMathOperator{\Pic}{Pic}

\DeclareMathOperator{\Imag}{Im}	
\DeclareMathOperator{\Sp}{Sp}	

\DeclareMathOperator{\Ext}{Ext}
\DeclareMathOperator{\Hom}{Hom}

\DeclareMathOperator{\End}{End}

\DeclareMathOperator{\ind}{ind}

\DeclareMathOperator{\Coh}{Coh}
\DeclareMathOperator{\Fuk}{Fuk}
\DeclareMathOperator{\FS}{FS}

\newcommand{\bC}{\mathbb C}
\newcommand{\bD}{\mathbb D}
\newcommand{\bP}{\mathbb P}
\newcommand{\bR}{\mathbb R}
\newcommand{\bT}{\mathbb T}
\newcommand{\bZ}{\mathbb Z}
\newcommand{\bbL}{\mathbb L}

\newcommand{\bj}{\mathsf{j}}
\newcommand{\bk}{\mathsf{k}}
\newcommand{\bL}{\mathbf{L}}
\newcommand{\bK}{\mathbf{K}}

\newcommand{\bB}{\mathbf{B}}
\newcommand{\bx}{x}
\newcommand{\bi}{\mathsf{i}}

\newcommand{\cA}{\mathcal A}
\newcommand{\cB}{\mathcal B}

\newcommand{\cE}{\mathcal E}
\newcommand{\cF}{\mathcal F}

\newcommand{\cH}{\mathcal H}

\newcommand{\cL}{\mathcal L}
\newcommand{\cM}{\mathcal M}
\newcommand{\cO}{\mathcal{O}}
\newcommand{\cP}{\mathcal P}

\newcommand{\sk}{\mathsf{k}}

\newcommand{\Spec}{\mathrm{Spec}}

\newcommand{\Diff}{\mathrm{Diff}} 
\newcommand{\Sym}{\mathrm{Sym}} 
\newcommand{\Ham}{\mathrm{Ham}}
 
\newcommand{\Hol}{\mathrm{Hol}}

\newcommand{\NS}{\mathrm{NS}}
\newcommand{\coker}{\mathrm{coker}}

\newcommand{\aff}{\mathrm{aff}}
\newcommand{\Mir}{\mathrm{Mir}}
\newcommand{\Star}{\mathrm{Star}}

\newcommand{\tc}{\widetilde c}
\newcommand{\td}{\widetilde d}

\newcommand{\tG}{\widetilde{G}}
\newcommand{\tF}{\widetilde{F}}
\newcommand{\tY}{\widetilde{Y}}

\newcommand{\tv}{\widetilde{v}} 
\newcommand{\ty}{\widetilde{y}}

\newcommand{\la}{\lambda} 
\newcommand{\dd}{\partial}

\newcommand{\lra}{\longrightarrow}

\usepackage[colorlinks=true, linkcolor=blue, filecolor=blue,citecolor=blue]{hyperref}
\definecolor{Cgreen}{RGB}{77,175,74}
\definecolor{Cblue}{RGB}{0, 150, 255}
\definecolor{Corange}{RGB}{255,127,0}
\definecolor{InkGreen}{RGB}{0,128,0}

\title{Homological mirror symmetry for theta divisors}
\author{Haniya Azam, Catherine Cannizzo, Heather Lee, Chiu-Chu Melissa Liu}
\date{\today}

\begin{document}

\maketitle

\noindent

\begin{abstract}

We prove a homological mirror symmetry result with the complex side being a theta divisor $\Theta_\tau$ in a principally polarized abelian variety $V_\tau$ of complex dimension $g$. The symplectic side is a locally toric noncompact Calabi-Yau manifold of complex dimension $g+1$, together with a complex valued function on it that is a symplectic fibration away from a singular fiber.  Our result is for any dimension $g\geq 2$ and any generic  $\tau$ in the Siegel upper half space. 

\noindent

\end{abstract}

\tableofcontents
\section{Introduction}\label{sec: introduction}

\subsection{Background and context}

In this paper, we study homological mirror symmetry (HMS) with the complex side being  theta divisors in principally polarized abelian varieties.  A principally polarized abelian variety (ppav) $V_\tau$ of complex dimension $g$ can be defined by
\begin{equation}\label{eq: V_tau}
V_\tau:=(\bC^*)^g/\tau \bZ^g,
\end{equation}
where $\tau \bZ^g$ acts multiplicatively on $(\bC^*)^g$.  The parameter $\tau$ is an element of the genus-$g$ Siegel upper half space
\begin{equation}\label{eq: siegel space}
    \mathcal{H}_g:=\{\tau = B+\bi \Omega \text{ a $g\times g$ complex valued matrix $\mid \tau$ symmetric, $\Omega:=$Im$(\tau)$ positive definite} \}.
\end{equation}
 More explicitly, for $n\in \bZ^g$, the action of an element 
 \begin{equation}\label{eq:cx_coords_gp_act}
 \tau n   = ( \sum_{k=1}^g  \tau_{1k} n_k,\ldots, \sum_{k=1}^g  \tau_{gk }n_k)\in \tau \bZ^g
 \end{equation} on $x\in (\bC^*)^g$ is given by 
\begin{equation}\label{eq:multiplicative action}
  (\tau n)\cdot (x_1,\ldots, x_g) = (e^{2\pi i \sum_{k=1}^g \tau_{1k} n_k} x_1, \ldots,
  e^{2\pi i \sum_{k=1}^g \tau_{gk} n_k}  x_g).
\end{equation} 
Equivalently, we can define an abelian variety 
 \begin{equation}\label{eq:V+}
 V_\tau^+:=\bC^g/(\bZ^g+\tau \bZ^g),
 \end{equation}
 where $(\bZ^g+\tau \bZ^g)$ acts additively on $\bC^g$.  The isomorphism 
 \begin{equation}\label{eq:V iso V+}
     V^+_\tau=\bC^g/(\bZ^g+\tau \bZ^g) \stackrel{\cong}{\longrightarrow} V_\tau=(\bC^*)/\tau\bZ^g
\end{equation} 
comes from the surjective homomorphism from the the additive group $\bC^g$ to the multiplicative group $(\bC^*)^g$ given by
\begin{equation}\label{eq: exponential map}
\bC^g\to (\bC^*)^g,\quad (z_1,\ldots, z_g)\mapsto (e^{2\pi i z_1},\ldots, e^{2\pi i z_g})=(x_1,\ldots,x_g).
 \end{equation}
The \emph{theta divisor} $\Theta_\tau \subset V_\tau$ can be described as the image of the infinite-type hypersurface
\begin{equation}\label{eq: widetilde Theta}
    \widetilde \Theta_\tau = \left\{\vartheta(\tau, x) =\sum \limits_{m\in \bZ^g }  x_1^{m_1}\cdots x_g^{m_g} e^{\pi \bi m^T\tau m}=0\right\} \subset(\bC^*)^g,
\end{equation}
under the covering map $(\bC^*)^g \to  V_\tau=(\bC^*)^g/\tau\bZ^g$, where $\vartheta:\mathcal{H}_g \times (\bC^*)^g \to \bC$ is the Riemann theta function. When $g=2$, for a generic $\tau$, the theta divisor $\Theta_\tau$ is a smooth genus two curve and $V_\tau$ its Jacobian variety.

In \cite{AAK},   Abouzaid-Auroux-Katzarkov studied mirror symmetry for a hypersurfaces $X$ in a (possibly non-compact) toric variety $V$ in the generalized Strominger-Yau-Zaslow (SYZ)\cite{SYZ} mirror symmetry framework. In particular, \cite{AAK} showed that the generalized SYZ mirror of hypersurfaces
in $(\bC^*)^g$ are of the form $(Y, v_0)$, where $Y$ is a toric Calabi-Yau manifold of
complex dimension $g+1$ and $v_0: Y\to \bC$ is a superpotential that is a symplectic fibration with a singular fiber over $0\in \bC$.  This kind of mirror construction is based on the proposal of Hori-Vafa \cite{HV00} and the construction of special Lagrangian fibrations by Gross \cite{Gr01};
the Hori-Vafa mirror \cite{HV00} was proposed by Givental in his 1994 ICM talk \cite{givental94ICM}.  Recently, Abouzaid-Auroux \cite{AAhypersurf} proved a HMS result
for maximally degenerate families of hypersurfaces in $(\bC^*)^g$ (B-model) and their mirror toric Landau-Ginzburg A-models.

As outlined in \cite[Section 10.2]{AAK} (based on a suggestion by P. Seidel),   mirror symmetry for theta divisors in ppav's can be studied in a similar way,  since a ppav $V_\tau=(\bC^*)^g/\tau \bZ^g$ is a quotient of the complex alglebraic torus $(\bC^*)^g$.  So one can hope to first construct a mirror LG model $(\tY_\tau, \tv_0)$ to the hypersurface $\widetilde \Theta_\tau \subset (\bC^*)^g$ described in Equation \eqref{eq: widetilde Theta}, and from that obtain the mirror $(Y_\tau, v_0)$  to $\Theta_\tau$ in $V_\tau=(\bC^*)^g/\tau\bZ^g$.  The manifold  $Y_\tau$ is locally toric; it is a quotient of a neighborhood $\tY_\tau^\epsilon$ of the singular fiber $\tv_0^{-1}(0)$ in $\tY_\tau$, by a $\bZ^g$ action.  

 Cannizzo \cite{Ca} proved a HMS result, at the cohomology level, with a genus two curve $\Theta_\tau \subset V_\tau$ (i.e. dimension $g=2$)
on the complex side, described by its derived category of coherent sheaves, and with the candidate SYZ mirror $(Y_\tau, v_0)$ proposed in \cite{AAK} on the symplectic
side, described by its derived Fukaya-Seidel category.  In \cite{Ca},  $\tau$ belongs to the following 1-parameter family
\begin{equation}\label{eq:1param}
    \tau = \frac{\bi}{2\pi} \log t \left(\begin{matrix} 2 & 1 \\ 1 & 2 \end{matrix}\right), \qquad t>0 \text{ large}.
\end{equation}
The LG model $(Y_\tau, v_0)$ has a rich geometry.  Already in this case, $Y_\tau$ is a symplectic manifold of real dimension 6 that is non-exact and non-monotone, and $v_0$ is a symplectic fibration away from the singular fiber $v_0^{-1}(0)$ with compact fibers.  The critical locus in the singular fiber is a ``banana" configuration of three 2-spheres, which is more complicated than the more familiar Lefschetz fibrations where the critical locus consists of points.   The work by \cite{Ca} was one of the first constructions and computations of a Fukaya-Seidel category for a LG model with these features (the work by \cite{AAhypersurf} has some of the similar features, but the fibers there are not compact).   A version of closed string mirror symmetry with the symplectic side being this kind of ``banana manifolds'' is studied in \cite{Bryan_Banana}, which computed closed string invariants that are the generating functions of higher genus Gromov-Witten invariants.  Mirror symmetry for genus two curves was also previously studied in  \cite{GKR17} as a relationship between Hodge numbers, and in \cite{genus2} in the context of HMS but with the genus two curve on the symplectic side. A common theme of mirrors to the genus 2 curve is that their critical loci are curves given by the same trivalent graph.  In \cite{AEK24} they equip trivalent graphs with a Fukaya category.

In this paper, we generalize the HMS result in \cite{Ca} to  any dimension $g \geq 2$ and any generic $\tau \in \mathcal{H}_g$ (a generic $\tau$ is one for which $\Theta_\tau$ is smooth, excluding the
degenerated cases such as when a genus-2 curve becomes two elliptic curves joint at a node when $\tau$ is
diagonal). The precise statement of our result is provided in Section \ref{sec: main result}.  Note that in the case studied in \cite{Ca}, i.e. when $g=2$ and $\tau$ satisfies Equation \eqref{eq:1param}, the three spheres in the critical locus all have the same symplectic area; this is the one symplectic parameter mirror to the one parameter family of complex structures determined by $\tau$ on the genus-2 curve.  This 1-parameter family is inside the 6 dimensional complex moduli of genus-2 curves.  Below, we briefly describe our contributions in this paper and the motivations in this generalization. 

A sophisticated construction of a symplectic form on $Y_\tau$ was given in \cite{Ca}, though its method is specific to $\tau$ satisfying Equation \eqref{eq:1param}.  In Section \ref{sec: LG construction} of this paper, we define a $\bT=U(1)^{g+1}$-invariant K\"ahler form on $Y_\tau$, following the work of Guillemin \cite{G94} and Kanazawa-Lau \cite{KL}, that naturally generalizes to all $g$ and $\tau$ .  Only the imaginary part $\Omega$ of $\tau$ contributes to the construction of $Y_\tau$ and its K\"ahler form $\omega_\tau$. The real part $B$ of $\tau$ contributes to the B-field, which is a closed real 2-form on $Y_\tau$, that together with $\omega_\tau$ form the complexified K\"ahler form on $Y_\tau$ (B-field is not present in \cite{Ca} as Equation \eqref{eq:1param} is purely imaginary). Studying HMS for all moduli parameters $\tau$ allows us to see how moduli spaces on the two sides of mirror symmetry are identified.  The space of all K\"ahler classes on mirrors $Y$ to the theta divisors, called the K\"ahler space $K(Y)$, is identified with the space of $\Omega$'s known as the pure tropical Siegel space
\begin{equation}
    \mathcal{H}_g^{\text{trop,p}}:=\{ \Omega \in S_g(\bR) = \text{ symmetric real $g \times g$ matrices $\mid \Omega$  positive definite}\},
\end{equation}
which is the moduli space of tropical ppav's with Torelli structure studied in \cite{CMV13, Chan}. Together with the B-fields (which contribute modulo $\bZ$ in each component), our result shows that under homological mirror symmetry, we have an identification between the complexified K\"ahler space $K_\bC(Y)$ with $\mathcal{H}_g/S_g(\bZ) \cong (S^1)^{g(g+1)/2} \times \mathcal{H}_g^{\text{trop,p}}$, as $\mathcal{H}_g = S_g(\bR) \times \mathcal{H}_g^{\text{trop,p}}\cong \bR^{g(g+1)/2} \times  \mathcal{H}_g^{\text{trop,p}}$.

To prove the HMS result in this paper, we follow the general strategy of \cite{Ca} and develop many of its methods for studying
the Floer theory of $(Y_\tau , v_0)$ to be more systematic so they can be generalized to all $g$ and $\tau$. A key
ingredient is the computation of the monodromy, i.e. the symplectic parallel transport of a fiber
around a circle in the base enclosing the critical point, carried out in the general case with respect to our K\"ahler structure. The monodromy computation is needed in describing the differentials
on the Floer complexes.  In computing the product maps, we also developed some tools that can be applied more generally than the setting in this paper, so we wrote about them in two separate papers.  In \cite{ACLLa}, for the Fukaya category of any symplectic manifold, we studied the changes to the $A_\infty$
structure maps (which includes contributions from the B-field) under Lagrangian isotopies.  In \cite{ACLLe}, for a symplectic LG model, we described the fiber and base decompositions in the disc areas and grading structures on fibered Lagrangians and their morphisms.

\color{black}

\subsection{Statement of the main result}\label{sec: main result}
Given a principally polarized abelian variety (ppav) $V_\tau$, with $\tau \in \cH_g$, we can define a holomorphic line bundle $\cL_\tau$ on $V_\tau$  with $c_1(\cL_\tau)=[\omega_{V_\tau}]$, where $[\omega_{V_\tau}]\in H^2(V_\tau;\bZ)$ is the polarization (details see Section \ref{sec: theta divisor}).  For a generic $\tau$, the Picard number of $V_\tau$ is $1$, then any holomorphic line bundle on $V_\tau$ is of the form $\cL_{\sk,[z]}$ for $\sk\in \bZ$ and $[z]\in V_\tau^+$, which is the $\sk$th power of $\cL_\tau$ translated by $[\frac{z}{\sk}]$ (see Section \ref{sec: line bundle in V} for more details).
\begin{definition}\label{def: category B'}
Let $\cB_\tau'$ be the full subcategory of the bounded derived category of coherent sheaves $D^b\Coh(V_\tau)$ whose objects are of the form $\cL_{\sk, [z]}[j]$, for $\sk\in \bZ$, $[z]\in V^+_\tau$, and $j\in \bZ$ being the shift in grading.
\end{definition}
\color{red}
\begin{lemma}[Due to {\cite[Theorem 4]{Orlov_generation}}] \label{lem: orlov generation} The subcategory $\cB_\tau'$ is a generator for $D^b\Coh(V_\tau)$ in the sense that   $D^b\Coh(V)$ itself is the smallest triangulated subcategory containing $\cB_\tau'$ and is closed under direct summand.    
\end{lemma}
\color{black}
By restricting to the theta divisor $\Theta_\tau$, we get line bundles of the form $(\cL_{\sk, [z]}|_{\Theta_\tau})[j]$ on $\Theta_\tau$.  See Section \ref{sec:Bside_mors} for a more detailed description of these line bundles and the morphisms between them in $D^b\Coh(\Theta_\tau)$.
\begin{definition}\label{def: category B}
Let $\cB_\tau$ be the full subcategory of the bounded derived category of coherent sheaves $D^b\Coh(\Theta_\tau)$ whose objects are of the form 
$(\cL_{\sk, [z]}|_{\Theta_\tau})[j]$, for $\sk\in \bZ$, $[z]\in V^+_\tau$, and $j\in \bZ$ being the shift in grading.  In other words, the objects of $\cB_\tau$ are objects of $\cB_\tau'$ restricted to $\Theta_\tau$.  
\color{red} Similar to Lemma \ref{lem: orlov generation}, $B_\tau$ is a generator of $D^b\Coh(\Theta_\tau)$. \color{black}
\end{definition}

We will describe a full subcategory $\cA_\tau$ of the Fukaya-Seidel category of the symplectic mirror Landau-Ginzburg model $(Y_\tau, v_0)$ that is equivalent to $B_\tau$, and that there is a fully faithful embedding of $\cA_\tau$ into $D^b\Coh(\Theta_\tau)$.  The LG model $(Y_\tau, v_0)$ will be carefully constructed in Section \ref{sec: LG construction}.  The mirror manifold $Y_\tau$ will be a locally toric Calabi-Yau $(g+1)$-fold and $v_0:Y_\tau\to \bD_\epsilon :=\{ z\in \bC : |z|<\epsilon\} $ is a symplectic fibration away from the singular fiber over $0\in \bD_\epsilon$.  Moreover, $Y_\tau$ is equipped with a K\"ahler form $\omega_\Omega$ and a B-field $\omega_B$ that are invariant under the compact torus $\bT=U(1)^{g+1}$ action.  Together, $\omega_\tau=\omega_B+\bi\omega_\Omega$ is known as the complexified K\"ahler form on $Y_\tau$.  The construction of $Y_\tau$, $v_0$, and $\omega_\Omega$ only depends on $\Omega$ and the construction of $\omega_B$ depends on $B$.  Any generic fiber, i.e. a fiber $v^{-1}_0(q)$ where $q\in\bD_\epsilon\backslash \{0\}$, in $Y_\tau$ is diffeomorphic to the torus $T^{2g}$ equipped with the restricted complexified K\"ahler form $\omega_\tau'=\omega_B'+\bi\omega_\Omega'$, again with $\omega_\Omega'$ being a real K\"ahler form on $T^{2g}$ and $\omega_B'$ being a B-field.

The objects in the Fukaya-Seidel category of a LG-model like $(Y_\tau, v_0)$ are \emph{admissible} Lagrangians $\bL\subset Y_\tau$ with respect to $v_0$, meaning that outside of a compact set, the image $v_0(\bL)$ under $v_0$ is contained in radial rays avoiding the negative real axis; see Definition \ref{def: admissible}.  Furthermore, in this paper, $\bL$ is a \emph{fibered Lagrangian} (see the precise Definition \ref{def: fibered Lagrangian}), meaning that they are obtained from symplectic parallel transport of a Lagrangian $\ell \subset T^{2g}$ in a fiber, along a \emph{U-shaped arc} in the base (see Definition \ref{def: ushaped arc} and Figure \ref{fig: ushape}).  The following two definitions further describes the objects in the kind of Fukaya categories of the fiber $T^{2g}$ that we consider.

\begin{definition}\label{def: Fuk T aff}
Let $\Fuk_{\aff}(T^{2g},\omega_\tau')$ be the category consisting objects of the form $\hat \ell[j]=(\ell, \varepsilon)[j]$, were $\ell$ is an affine Lagrangians in $(T^{2g},\omega_\tau')$ (i.e. those defined by affine equations in the univeral cover $\bR^{2g}$ of $T^{2g}=\bR^{2g}/\bZ^{2g}$), $\varepsilon:=\ell\times \bC$ is the trivial line bundle on $\ell$ equipped with flat $U(1)$-connection $\nabla^\varepsilon$, and $j\in\bZ$ is a shift in grading. Between two objects, their morphism  
$\Hom(\hat{\ell}[j], \hat{\ell}'[j']) = HF^*(\hat{\ell}, \hat{\ell}')[j'-j]$ is given by the Lagrangian  Floer cohomology group with $\bC$ coefficients. 
\end{definition}
Within $\Fuk_\aff(T^{2g},\omega_\tau')$, there is a set of  objects of the form $\hat{\ell}_{\bk,[z]}[j]=(\ell_{\sk, b}, \varepsilon_{\sk,a})[j]$, given $\bk, j\in \bZ$ and $[z=a+\tau b]\in V_\tau^+$ with $a,b\in \bR^g$.  The Lagrangian $\ell_{\sk,b}\subset T^{2g}=\bR^{2g}/\bZ^{2g}$ is  a plane in the universal cover $\bR^{2g}$ of slope $-\sk$ and intercept  $b$ as defined in Equation \eqref{eq:ell_kb_definition}, and the flat $U(1)$-connection $\nabla_{\sk,a}$ on the trivial complex line bundle $\varepsilon_{\sk, a}$ is given in Equation \eqref{eq: flat U(1) connection}.

\begin{definition}
Let $\cA_\tau'$ be the full subcategory of $\Fuk_{\aff}(T^{2g},\omega_\tau')$ whose objects
are  $\hat{\ell}_{\bk,[z]}[j]=(\ell_{\sk, b}, \varepsilon_{\sk,a})[j]$ for all $\bk, j\in \bZ$ and $[z=a+\tau b]\in V_\tau^+$ with $a,b\in \bR^g$.
\end{definition}
Homological mirror symmetry between $V_\tau$ and $(T^{2g}, \omega'_\tau)$ can be stated as an equivalence of categories via a mirror functor $\Mir_\tau':\cA_\tau'\to \cB'_\tau$, sending $\hat\ell_{\sk,[z]}[j]$ to $\cL_{\sk, [z]}[j]$, and it extends to a fully faithful embedding $\Mir'_\tau:\cA\hookrightarrow D^b\Coh(V_\tau)$ of cohomological categories; see Theorem \ref{thm: HMS V} for more detail. 

In the Fukaya-Seidel category of $(Y_\tau, v_0)$, each object $\hat \bL=(\bL, \cE)$ consists of an admissible and fibered Lagrangian  $\bL\subset Y_\tau$ with respect to $v_0$, equipped with a connection $\nabla^\cE$ on its trivial complex line bundle $\cE:=\bL\times \bC$.  The Lagrangian $\bL$ is obtained via parallel transport from $\ell\subset T^{2g}$, along a U-shaped arc.   The connection $\nabla^{\cE}$ satisfies Property \ref{conn properties}, i.e.  the curvature of $\nabla^\cE$ is equal to $-2\pi \bi \omega_B|_\bL$, and its restriction to the fiber containing $\ell$ is equal to the flat $U(1)$-connection $\nabla^\varepsilon$.  In the following definition, only considering Lagrangians in $Y_\tau$ obtained from affine Lagrangians $\ell$ in $\Fuk(T^{2g},\omega_\tau')$, we will be able to have a category whose morphism complex can be defined with $\bC$ coefficients.
\begin{definition}  Let $\FS_\aff(Y_\tau, v_0)$ be the category whose objects are of the form $\hat \bL=(\bL,\cE)$, where $\bL$ is an admissible and fibered Lagrangians $Y_\tau$, with respect to $v_0$, that are obtained via parallel transport of an affine Lagrangian object in $\Fuk_\aff(T^{2g},\omega_\tau')$ of a fiber, along a U-shaped arc in the base.  Each Lagrangian $\bL$ is equipped with a connection on its trivial complex line bundle $\cE$ satisfying Property \ref{conn properties}.   
\end{definition}

We will define the morphisms $\Hom(\hat\bL, \hat\bL')=HF^*(\hat \bL,\hat \bL')$ between any two objects and product structures on the morphism complexes in the Fukaya-Seidel category in Section \ref{sec:Fuk_Y}. Within $\FS_\aff(Y_\tau, v_0)$, there is a set of objects of the form $\hat\bL_{\sk, [z]}[j]$, given $\sk,j\in \bZ$ and $[z=a+\tau b]\in V_\tau^+$ with $a,b\in \bR^g$. These are objects obtained from $\hat\ell_{\sk, [z]}[j]\in \Fuk_\aff(T^{2g},\omega_\tau)$ of a fiber.
\begin{definition}\label{def: category A} Let $\cA_\tau$ be the full subcategory of $\FS_{\aff}(Y_\tau,v_0)$ whose objects
are $\hat{\bL}_{\bk,[z]}[j]=(\bL_{\sk,b}, \cE_{\sk,a})$ for $\bk, j\in \bZ$ and $[z=a+\tau b]\in V_\tau^+$ with $a,b \in \bR^g$. 
\end{definition}

Below is the statement of our main result, which is a cohomological level homological mirror symmetry theorem.
\begin{theorem}\label{thm: ACLL} For a generic $\tau \in \cH_g$, there is an equivalence between the category $\cB_\tau$ on the theta divior $\Theta_\tau$  in the principally polarized abelian variety $V_\tau$ and the category $\cA_\tau$ on its symplectic  Landu-Ginzburg mirror $(Y_\tau, v_0)$ equipped with a complexified K\"ahler form $\omega_\tau=\omega_B+i\omega_\Omega$, via the mirror functor 
\begin{equation}
\Mir_\tau:\cA_\tau\to \cB_\tau, \quad \hat\bL_{\sk,[z]}[j]\mapsto (\cL_{\sk,[z]}[j]|_{\Theta_\tau},
\end{equation}
which extends to a fully-faithfull embedding $\cA_\tau\to D^b\Coh(\Theta_\tau)$ of cohomological level categories.  In particular, $\Mir_\tau$ at the first order is an isomorphism of the morphism spaces
\begin{equation}
HF^*(\hat\bL_{\sk_1,[z_1]}, \hat\bL_{\sk_2,[z_2]})\cong 
\Ext^*(\cL_{\sk_1,[z_1]}|_{\Theta_\tau}, 
\cL_{\sk_2,[z_2]}|_{\Theta_\tau});
\end{equation}
furthermore, the product structures match under $\Mir_\tau$, i.e.
\begin{equation}
\Mir_\tau\circ \mu^2_{\cA_\tau}=\mu^2_{D^b\Coh(\Theta_\tau)}\circ \Mir_\tau.
\end{equation}
In addition, the following diagram
\[
\begin{tikzcd}
\cA_\tau' \arrow[r, "\cup"] \arrow[d, hook, "\Mir'_\tau"'] 
& \cA_\tau \arrow[d, hook, "\Mir_\tau"] \\
D^b\Coh(V_\tau) \arrow[r, "\iota^*"] 
& D^b\Coh(\Theta_\tau).
\end{tikzcd}
\]
commutes, i.e. the mirror functors are compatible with the functor
 $\iota^*$, which denotes the restriction functor induced by $\iota: \Theta_\tau \hookrightarrow V_\tau$, and  $\cup$, which  denotes the functor that parallel transports Lagrangians in the fiber $\mathbb{T}^{2g}$ along U-shapes  arcs in the base of $v_0$.
\end{theorem}

See Remark \ref{rem:chambers_simple} for more detail on the notion of generic $\tau$.

In Section \ref{sec: B-side} we discuss the B-side category of the theta divisor. In Section \ref{sec: LG construction} we discuss the construction of the symplectic LG model. In Section \ref{sec:fuk of Y} we discuss the A-side category of the LG model. Finally in Section \ref{sec:diffl} we prove the main theorem, Theorem \ref{thm: ACLL}.

\subsection*{Acknowledgement} We wish to thank Mohammed Abouzaid, Konstantin Aleshkin, Denis Auroux, Kenji Fukaya, and Sheel Ganatra for helpful communications.   We are also grateful to the 2019 Research Collaboration Conference for Women in Symplectic and Contact Geometry and Topology (WiSCon), during which this project was initiated, and the Institute for
Computational and Experimental Research in Mathematics (ICERM) at Brown University for hosting
this conference. C. Cannizzo was partially supported by NSF DMS-2316538. C.-C. M. Liu was partially supported by NSF DMS-1564497.

\section{Category of coherent sheaves on the theta divisors}\label{sec: B-side}

\subsection{Theta divisors in principally polarized abelian varieties}\label{sec: theta divisor}
Given $\tau \in \cH_g$, which is the Siegel upper half space defined in Equation \eqref{eq: siegel space}, recall that we can define an abelian varieties $V_\tau=(\bC^*)^g/\tau\bZ^g$ as in Equations \eqref{eq: V_tau} and \eqref{eq:multiplicative action}, or equivalently we can define an abelian variety $V_\tau^+=\bC^g/(\bZ^g+\tau \bZ^g)$ as in Equation \eqref{eq:V+}. The isomorphism between $V_\tau$ and $V_\tau^+$ are given by the exponential map as in Equations \eqref{eq:V iso V+} and \eqref{eq: exponential map}.
 For the complex coordinates $z=(z_1,\ldots, z_g)$ on $\bC^g$, let us adopt the  notation:
 \begin{equation}\label{eq: notation z, xi, phi, r}
     z_j=\phi_j-\bi\xi_j \text{ where } \xi_j, \phi_j\in \bR, \quad \text{and } r=\Omega^{-1}\xi \text{ with } r_k=\sum_{j=1}^g\Omega^{jk}\xi_j, \quad \text{so }     
     \xi=\Omega r\text{ with }\xi_k=\sum_{j=1}^g\Omega_{jk}r_j,
     \end{equation}
where $\Omega:=\Omega(\tau):=\Imag(\tau)$.
Then, $\tau$ also determines a principal polarization
\begin{equation}\label{eq: omega_V}
\omega_{V_\tau}=\frac{\bi}{2} \sum_{j,k=1}^g\Omega^{jk}dz_j\wedge d\bar{z}_k=\sum_{j,k=1}^g\Omega^{jk}d\xi_{j}\wedge d\phi_k=\sum_{k=1}^gdr_k\wedge d\phi_k,
\end{equation}
which is a positive real $(1,1)$-form on $V_\tau$.  In fact, $\omega_{V_\tau}$ represents an integral cohomology class
\begin{equation}[\omega_{V_\tau}]\in H^2(V_\tau;\bZ)\subset H^2(V_\tau;\bR);
\end{equation}
see  \cite[Section 2.1]{ACLLc} for more explanation on this. Hence, $\tau\in \cH_g$ determines a \emph{principally polarized abelian variety} (ppav) that is the pair $(V_\tau, \omega_{V_\tau})$. In addition, $\tau$ also determines a \emph{Torelli structure}, which is a choice of an integral symplectic basis  of $(H_1(V_\tau,\bZ),[\omega_{V_\tau}])\cong (\bZ^{2g}, J_g)$, where $J_g=\big(\begin{smallmatrix}
  0 & I_g\\
  -I_g & 0
\end{smallmatrix}\big)$; also see \cite[Section 2.1]{ACLLc} for more explanation on this.  So, the Siegel upper half space $\cH_g$ is the moduli space of ppav's with Torelli structure.

Consider the holomorphic line bundle $\cL_\tau$ over $V_\tau$ given by \begin{equation}\label{eq: line bundle}
    \cL_\tau=((\bC^*)^g\times \bC)/\tau\bZ^g  \longrightarrow V_\tau=(\bC^*)^g/\tau\bZ^g,
\end{equation} where the action of $\tau m\in \tau\bZ^g$ on $(\bC^*)^g\times \bC$ is given by
 \begin{equation}\label{eqn: mc{L}}
    (\tau m) \cdot (x_1,\ldots,x_g , v ) = \left(e^{2\pi \bi \sum_{k=1}^g \tau_{1k}m_k}x_1,\ldots, e^{2\pi \bi \sum_{k=1}^g \tau_{gk} m_k }x_g,  e^{-\pi \bi(m^T \tau m)} 
\prod_{j=1}^g x_j ^{-m_j}v\right).
\end{equation}
This line bundle $\cL_\tau$ is ample because $c_1(\cL_\tau)=[\omega_{V_\tau}]$, where $\omega_{V_\tau}$ is the positive real (1,1)-form introduced in Equation \eqref{eq: omega_V}.  This line bundle has a 1-dimensional space of holomorphic sections, generated by the section $s_\tau: V_\tau\to \cL_\tau$ defined by the Riemann theta function.  More precisely, for any fixed $\tau$, the Riemann theta function $\vartheta(\tau, \cdot)$, as introduced in Equation \eqref{eq: widetilde Theta}, is defined on $(\bC^*)^g$. Because the Riemann theta function $\vartheta(\tau, \cdot)$ quasi-periodic with respect to the $\tau \bZ^g$ action on $(\bC^*)^g$, or equivalently the $\bZ^g+\tau\bZ^g$ action on $\bC^g$,  in the sense that  for $a, b \in \bZ^g$, 
\begin{equation}\label{eq: quasiperiodicity}
\vartheta(\tau, xe^{2\pi \bi(a+\tau b)})=\vartheta(\tau, e^{2\pi \bi(z+ a+\tau b)})=e^{-\bi \pi b^T\tau b-2\pi \bi b^T z} 
    \vartheta(\tau, e^{2\pi \bi z})=e^{-\bi\pi b^T\tau b}x^{-b} 
    \vartheta(\tau, x),
\end{equation}
it descends to a section $s_\tau: V_\tau \to \cL_\tau$.  In fact, any such quasi-periodic holomorphic function on $(\bC^*)^g$ is a constant multiple of the Riemann theta function.

The hypersurface $\Theta_\tau =\{ s_\tau(x)=0\} \subset V_\tau$ is known as the \emph{theta divisor} in $V_\tau$; it is smooth for generic $\tau$.  
If $\tau =\mathrm{diag}(\tau_{11},\ldots,\tau_{gg})$ is diagonal, then $V_\tau$ is the product of $g$ elliptic curves
$$
V_\tau = E_{\tau_{11}}\times \cdots \times E_{\tau_{gg}},
$$
where $E_{\tau_{jj}} = \bC/(\bZ+\bZ\tau_{jj})$, and $\vartheta(\tau,x) = \prod_{j=1}^g \vartheta(\tau_{jj},x_j)$, so 
$\Theta_\tau$ is a union of $g$ irreducible components, each of which is a product of $(g-1)$ elliptic curves.
\subsection{Line bundles on the abelian variety}\label{sec: line bundle in V}
For a generic $\tau$, the Picard number of $V_\tau$ is 1, with the N\'{e}ron-Severi group $\mathrm{NS}(V_\tau):=H^2(V_\tau, \bZ)\cap H^{1,1}(V_\tau)=\bZ[\omega_{V_\tau}]$; therefore, all other line bundles on $V_\tau$ are  are powers of the line bundle $\cL_\tau$ defined in Equation \eqref{eq: line bundle} and translations of them.   
We provide a brief summary of them in this subsection; see \cite[Section 3]{ACLLc} for a more in depth account of these line bundles and their sections.  The sections are given by shifted theta functions; see  \cite{MumfordTheta} for a good reference on theta functions. 

We  have a short exact sequence 
\begin{equation}
    1\to \Pic^0(V_\tau)\to \Pic(V_\tau)\xrightarrow[]{c_1} \NS(V_\tau)\to 0,
\end{equation}
where $\Pic(V_\tau)$ is the Picard group that parametrizes the isomorphism classes of line bundles on $V_\tau$, and $c_1$ is the first Chern class map given by $L\mapsto c_1(L)$. The degree zero Picard group $\Pic^0(V_\tau)$, which parametrizes the degree 0 line bundles, is isomorphic to the dual abelian variety of $V_\tau$.  We have the following isomorphism of abelian varieties given by  the principal polarization $\cL_\tau$ (recall $c_1(L_\tau)=[\omega_{V_\tau}]$):
\begin{equation}
    \phi_{\cL_\tau}: V_\tau \to \Pic^0(V_\tau), \quad [z]\mapsto \bbL_{[z]}:=\top^*_{[z]}\cL_\tau\otimes \cL^{-1}_\tau,
\end{equation}
where $z\in \bC^g$, and $[z]\in V^+$ denotes its equivalence class in the additive abelian variety, which identifies with a point in $V_\tau$ via the exponential map given in Equation \eqref{eq: exponential map}.  The isomorphism
\begin{equation}\label{eq: shift}
\top_{[z]}: V^+_\tau\lra V^+_\tau, \quad [u]\mapsto [u+z] = [u]+[z]
\end{equation}
is   the translation by $[z]$.  By composing with the exponential map, we can view $\top_{[z]}$ as a map on $V_\tau$.   In particular, $\phi_{\cL_\tau}$ satisfies the property that  
\begin{equation}
\bbL_{ [z]+[z'] } = \bbL_{[z]}\otimes \bbL_{[z']}. 
\end{equation}

For any $z\in \bC^g$ and $\sk \in \bZ$, 
\begin{equation}\label{semi-homogeneous}
\top_{[z]}^*(\cL_\tau^{\otimes \sk}) = (\top_{[z]}^* \cL_\tau)^{\otimes \sk} =  \left(\cL_\tau\otimes\bbL_{[z]}\right)^{\otimes \sk} =  \cL_\tau^{\otimes \sk}\otimes \bbL_{[\sk z]}. 
\end{equation}
\textcolor{Cgreen}{For \textcolor{red}{generic} $\tau\in \cH_g$, any} holomorphic 
line bundle on $V_\tau$ is a translation of a power of $\cL_\tau$ and can therefore be described in this way.  
For each integer $\sk\in \bZ$ and each point $[z] \in V_\tau^+$, denote by
\begin{equation}\label{eq: line bundle mirror to slope k lag}
\cL_{ \sk,[z]}:=\cL_\tau^{\otimes \sk} \otimes \bbL_{[z]} = \top^*_{[\frac{z}{\sk}]}\left(\cL^{\otimes \sk}_\tau \right).
\end{equation}
The category $\cB'_\tau$ as in Definition \ref{def: category B'} consists of objects of this form (along with their shifts in the grading), and as pointed out in Lemma \ref{lem: orlov generation}, $\cB'_\tau$ generates $D^b\Coh(V_\tau)$.

Below we describe the sections of these line bundles.  For $\tc,\td\in \bR^g$, define shifted theta functions $\vartheta[\tc, \td]:\cH_g\times (\bC^*)^g\to \bC$
by 
\begin{equation}
\begin{aligned}
 \vartheta[\tc, \td](\tau,x=e^{2\pi \bi v}) & :=e^{\bi\pi \tc^T \tau \tc+2\pi \bi \tc^T (v+\td)}\vartheta(\tau, e^{2\pi \bi(v+\tau \tc+\td)})\\
 & \ = \sum_{m\in \bZ^g} e^{\pi \bi  (m+\tc)^T \tau (m+\tc)}e^{2\pi \bi (m+\tc)^T(v+\td)}\\
 & \ =\sum_{m\in \bZ^g} e^{\pi \bi (m+\tc)^T \tau (m+\tc)}e^{2\pi \bi(m+\tc)^T\td} x^{m+\tc}.\\
\end{aligned}
 \end{equation}
 In particular, $\vartheta[0,0](\tau,x)=\vartheta(\tau, x)$ is the usual unshifted theta function defined in Equation \eqref{eq: widetilde Theta}.  Also note that an integral change to the shifts, i.e. 
\begin{equation}\label{eq: integral shift}
\vartheta[\tc+c', \td+d'](\tau, x)=e^{2\pi \bi \tc^T d'}\vartheta[\tc,\td](\tau, x), \quad \text{ for } \tc, \td\in \bR^g, \ c', d'\in \bZ^g.
\end{equation}
preserves the theta function when $\tc^Td'$is an integer.  We will use the following multiplication formula for the shifted theta functions in Section \ref{subsec:differential_calculation}.
\begin{lemma}[{\cite[Proposition 3.7]{ACLLc}}] \label{multiplication} 
Let $\sk',\sk''$ be positive integers, and let  $c',d', c'',d''\in \bR^g$. 
Then
\begin{equation}  \label{eqn:multiply-i} 
\begin{aligned}
& \vartheta\left[\frac{c'}{\sk'},d'\right](\sk' \tau, x') \vartheta\left[\frac{c''}{\sk''}, d'' \right](\sk''\tau, x'')  \\
=& \sum_{w\in \{1, \ldots, \sk'+\sk''\}^g}  \vartheta\left[\frac{ \sk'\sk'' w + \sk''c'-\sk' c''}{\sk'\sk''(\sk'+\sk'')}, \sk'' d' -\sk'd''\right] \left( \sk'\sk''(\sk'+\sk'')\tau, (x')^{\sk''} (x'')^{-\sk'} \right) \\
& \hspace{1.5cm} \cdot \vartheta\left[\frac{ \sk' w +c'+c''}{\sk'+\sk''}, d'+d'' \right]((\sk'+\sk'')\tau, x' x'') .
\end{aligned}
\end{equation} 
\end{lemma}

When $\bk$ is a positive integer and $c, d\in \bR^g$, and $\lambda=\{1,\ldots, \bk\}^g$, the function
\begin{equation}
f_{\tau, \bk, d+\tau c, \lambda}:(\bC^*)^g\to \bC,\quad  
f_{\tau, \bk, d+\tau c, \lambda}(x)=\vartheta\left[\frac{c+\lambda}{\bk},d\right](\bk\tau, x^\bk)
\end{equation}
satisfies the following quasi-periodicity property:
\begin{equation}\label{eq:quasi-periodicity weight k}
f_{\tau,\sk, d+ \tau c,\lambda}(x e^{2\pi i(a+\tau b)})=e^{2\pi i \left(c^T a- d^T b\right)}e^{- \pi i b^T \sk \tau b} x^{-\sk b} f_{\tau,\sk, d+ \tau c,\lambda}(x),
\end{equation}
which is the defining property for a complex valued function on $(\bC^*)^g$ to descend to a section of the line bundle $\cL^{\otimes \sk}_\tau \otimes \bbL_{[ d+ \tau c ]}$  on $V_\tau$.   Note that Equation \eqref{eq: quasiperiodicity} is the quasi-periodicity of $f_{\tau, 1,0, 0}$. Denote by $s_{\tau, \bk, d+\tau c, \lambda}$ the section of $\cL_\tau^{\otimes \bk}\otimes \bbL_{[d+\tau c]}$ descended from $f_{\tau, \bk, d+\tau c, \lambda}$.  For each fixed $\bk$ and $d+\tau c\in \bC^g$, there are $\bk^g$ sections of this form, one for each choice of $\lambda=(\lambda_1, \ldots, \lambda_g)$ where each $\lambda_j\in \{0,\ldots, \bk-1\}$, and they in fact generate the space of holomorphic section of  $\cL^{\otimes \sk}_\tau \otimes \bbL_{[ d+ \tau c ]}$, as formally stated in the following lemma.

 \begin{lemma}\label{lem:line_bdle_sections} Given any $\tau\in \cH_g$, positive integer $\bk$, and $c,d\in \bR^g$, the collection of theta functions $\vartheta[\frac{c+\lambda}{{\sk}},d ]({\sk}\tau,x^{\sk})$, one for each choice of $\lambda\in \{ 0,\ldots, \bk-1\}^g$, descends to a basis of holomorphic sections 
\[
s_{\tau,{\sk},d+\tau c,\lambda} \in H^0\left(V_\tau, \cL_{\sk,[d+ \tau c]}\right)\cong \bC^{\bk^g}, \quad \lambda \in \{0,\ldots, \bk-1\}^g
\]    
of the line bundle $\cL_{\sk, [d+\tau c]}=\cL_\tau^{\otimes \sk}\otimes \bbL_{[d+\tau c]}$ over $V_\tau$.
\end{lemma}

For line bundles of negative powers of $\cL_\tau$, i.e. when $\bk$ is a negative integer, a similar set of basis can be obtained for $H^g(V_\tau,\cL_{\bk,[d+\tau c]})\cong \bC^{(-\bk)^g}$ via Serre duality.  See \cite[Section 3.3]{ACLLc} for more detail on this. 
For any  $\sk_1,\sk_2\in \bZ$ and   $[z_1],[z_2]\in V_\tau^+$,  the morphism in $D^b\Coh(V_\tau)$ between two line bundles is
\begin{equation}\label{eq: mor in B'}
\begin{aligned}
& \Ext^w(\cL_{\sk_1,[z_1]}, \cL_{\sk_2, [z_2]} ) = H^w(V_\tau,\cL_{\sk_2-\sk_1, [z_2-z_1]})  \\
& = \begin{cases}
\bC^{|\sk_2-\sk_1|^g} & \textup{if $\sk_2 > \sk_1 $ and $w=0$, or if $\sk_2 < \sk_1$ and $w=g$};\\
\bC^{\binom{g}{w}} & \textup{if $\sk_1= \sk_2 $ and $[z_1]=[z_2]$} ; \\
0 & \textup{otherwise}.
\end{cases}
\end{aligned}
\end{equation}
For the rest of the paper, we will most often use the  shorten  notation $\cL_\tau^\sk$ instead of $\cL_\tau^{\otimes \sk}$. 
\subsection{Line bundles on the theta divisor}\label{sec:Bside_mors}

Let $\iota:\Theta_\tau\to V_\tau$ be the inclusion of the theta divisor in the abelian variety.  As the divisor $\Theta_\tau$ is defined by the holomorphic section $s_\tau$ of the line bundle $\cL_\tau$, we have $\cO(\Theta_\tau)=\cL_\tau$ and a short exact sequence 
\begin{equation}\label{eq: theta divisor sequence}
0\longrightarrow \cL_\tau^{-1}\xrightarrow{\ \otimes s_\tau\ } \cO_{V_\tau}\longrightarrow \iota_*\cO_{\Theta_\tau}\longrightarrow 0
\end{equation}
of sheaves of $\cO_{V_\tau}$-modules on the abelian variety $V_\tau$. By the projection formula, if $\cF$ is a sheaf of $\cO_{\Theta_\tau}$-modules and $\cE$ is a locally free sheaf of  $\cO_{V_\tau}$-modules of finite rank, then 
$$
\iota_* \cF \otimes_{\cO_{V_\tau}} \cE  = \iota_*(\cF \otimes_{\cO_{\Theta_\tau}} \iota^*\cE). 
$$
In particular, when $\cF =\cO_{\Theta_\tau}$ is the trivial holomorphic line bundle on the divisor $\Theta_\tau$ and $\cF=\cL_{\bk,[z]}$ 
is a line bundle on the abelian variety $V_\tau$ introduced in Equation \eqref{eq: line bundle mirror to slope k lag}, we have
\begin{equation}\label{eq:pushforward of a line bundle on theta}
    \iota_*\cO_{\Theta_\tau} \otimes_{\cO_{V_\tau}} \cL_{\sk, [z]}=
    \iota_*(\cO_{\Theta_\tau}\otimes_{\cO_{\Theta_\tau}} \iota^*\cL_{ \sk,[z]}) = 
    \iota_*(\iota^*\cL_{\sk,[z]})= \iota_*(\cL_{\sk,[z]}\vert_{\Theta_\tau}). 
\end{equation}  
Tensoring $\cL_{\sk,[z]}$ with the short exact sequence in Equation \eqref{eq: theta divisor sequence} gives us 
the following short exact sequence of coherent sheaves of $\cO_{V_\tau}$-modules on the abelian variety $V_\tau$:  
\begin{equation}\label{eq: ses Lk}
0\longrightarrow \cL_{\sk-1, [z]} \xrightarrow[]{\otimes s_\tau} \cL_{\sk, [z]} \longrightarrow  \iota_*(\cL_{\sk, [z]}\vert_{\Theta_\tau})\longrightarrow 0.
\end{equation}

As in Definition \ref{def: category B}, line bundles $\cL_{\sk,[z]}\vert_{\Theta_\tau}$ along with their shifts in the grading, comprise the objects 
in the category $\cB_\tau$. Given two objects $\cL_{\sk_1,[z_1]}\vert_{\Theta_\tau}$ and $\cL_{\sk_2,[z_2]}\vert_{\Theta_\tau}$ in the full subcategory $\cB_\tau$
of $D^b\Coh(\Theta_\tau)$, the morphism between them is the Ext groups
\[
\Ext^*_{\Theta_\tau} \left(\cL_{\sk_1,[z_1]}\vert_{\Theta_\tau}, \cL_{\sk_2,[z_2]}\vert_{\Theta_\tau}\right) 
\]
which is equal to 
\[
H^* \left(\Theta_\tau, (\cL_{\sk_1,[z_1]}\vert_{\Theta_\tau})^{-1}\otimes_{\cO_{\Theta_\tau}}
\cL_{\sk_2,[z_2]}\vert_{\Theta_\tau} \right) \\
= H^*\left(\Theta_\tau, \cL_{\sk_2-\sk_1, [z_2-z_1]}\vert_{\Theta_\tau}\right)\\
= H^*\left(V_\tau, \iota_*(\cL_{\sk_2-\sk_1, [z_2-z_2]}\vert_{\Theta_\tau}) \right).
\]
To compute the cohomology group
$H^j\left(\Theta_\tau, \cL_{\sk_2-\sk_1, [z_2-z_1]}\vert_{\Theta_\tau}\right)
= H^j\left(V_\tau, \iota_*(\cL_{\sk_2-\sk_1, [z_2-z_1]}|_{\Theta_\tau})\right)$, we consider the following long exact sequence on the cohomology groups induced by the short exact sequence in Equation \eqref{eq: ses Lk} with $\sk=\sk_2-\sk_1$ and $z=z_2-z_1$.
\begin{equation}\label{eq:les}
    \begin{aligned}
    0 &\to H^0(V_\tau, \cL_{\bk_2-\bk_1-1, [z_2-z_1]}) \to H^0(V_\tau, \cL_{\bk_2-\bk_1, [z_2-z_1]}) \to H^0(\Theta_\tau,  \cL_{\bk_2-\bk_1, [z_2-z_1]}\vert_{\Theta_\tau})\\
    &\to H^1(V_\tau, \cL_{\bk_2-\bk_1-1, [z_2-z_1]}) \to H^1(V_\tau, \cL_{\bk_2-\bk_1, [z_2-z_1]}) \to H^1(\Theta_\tau, \cL_{\bk_2-\bk_1, [z_2-z_1]}\vert_{\Theta_\tau})\\
    &\ \  \vdots \\
    &\to H^{g-1}(V_\tau, \cL_{\bk_2-\bk_1-1, [z_2-z_1]}) \to H^{g-1}(V_\tau, \cL_{\bk_2-\bk_1, [z_2-z_1]}) \to H^{g-1}(\Theta_\tau, \cL_{\bk_2-\bk_1, [z_2-z_1]}\vert_{\Theta_\tau})\\
    & \to H^g(V_\tau, \cL_{\bk_2-\bk_1-1, [z_2-z_1]}) \to H^g(V_\tau, \cL_{\bk_2-\bk_1, [z_2-z_1]}) \to 0. 
    \end{aligned}
\end{equation} 

By Equation \eqref{eq: mor in B'}
\begin{equation}\label{eq:cohomology-on-V}
H^j(V_\tau,\cL_{\sk, [z]}) 
= \begin{cases}
\bC^{|\sk|^g} & \textup{if $\sk > 0 $ and $j=0$, or if $\sk< 0$ and $j=g$};\\
\bC^{\binom{g}{j}} & \textup{if $\sk=0 $ and $[z]=[0]$} ; \\
0 & \textup{otherwise}.
\end{cases}
\end{equation}

\paragraph{Case 1: $\sk_2>\sk_1+1$.} 
By Equation \eqref{eq:cohomology-on-V}, if $j>0$ then 
\[
H^j(V_\tau, \cL_{\sk_2-\sk_1-1, [z_2-z_1]})=0 =
H^j(V_\tau, \cL_{\sk_2-\sk_1, [z_2-z_1]}),
\]
So $H^j(\Theta_\tau, \cL_{\sk_2-\sk_1, [z_2-z_1]}\vert_{\Theta_\tau})=0$
if $j>0$, and for $j=0$ we have the following short exact sequence
\[
0 \to H^0(V_\tau,\cL_{\bk_2-\bk_1-1, [z_2-z_1]}) 
\stackrel{\otimes s_\tau}{\lra} H^0(V_\tau,\cL_{\bk_2-\bk_1, [z_2-z_1]}) 
\stackrel{\iota^*}{\lra} H^0(\Theta_\tau, \cL_{\bk_2-\bk_1, [z_2-z_1]}\vert_{\Theta_\tau})\to 0. 
\]

\paragraph{Case 2: $\sk_2=\sk_1+1$ and $[z_1]\neq [z_2]$.}
By Equation \eqref{eq:cohomology-on-V}, 
$H^j(V_\tau, \cL_{\sk_2-\sk_1-1, [z_2-z_1]})=0$ for all $j$,
and 
\[
H^j(V_\tau, \cL_{\sk_2-\sk_1, [z_2-z_1]}) = 
\begin{cases}
\bC, & j=0;\\
0, & j>0.
\end{cases}
\]
So $H^j(\Theta_\tau, \cL_{\sk_2-\sk_1, [z_2-z_1]}\vert_{\Theta_\tau})=0$
for $j>0$, and for $j=0$, the map
\[ 
\iota^*: H^0(V_\tau,\cL_{\bk_2-\bk_1, [z_2-z_1]}) =\bC
\lra H^0(\Theta_\tau, \cL_{\bk_2-\bk_1, [z_2-z_1]}\vert_{\Theta_\tau})
\]
is a linear isomorphism. 

\paragraph{Case 3: $\sk_2=\sk_1+1$ and $[z_1]=[z_2]$.}
By Equation \eqref{eq:cohomology-on-V}, 
$$
H^j(V_\tau, \cL_{\sk_2-\sk_1-1, [z_2-z_1]}) = H^j(V_\tau, \cO_{V_\tau})=  
\bC^{\binom{g}{j}}, 
$$
and
\[
H^j(V_\tau, \cL_{\sk_2-\sk_1, [z_2-z_1]}) = H^j(V_\tau, \cL)= 
\begin{cases}
\bC, & j=0;\\
0, & j>0.
\end{cases}
\]
So the injective map
\[
H^0(V_\tau, \cL_{\sk_2-\sk_1-1, [z_2-z_1]})=\bC \stackrel{\otimes s_\tau}{\lra} 
H^0(V_\tau, \cL_{\sk_2-\sk_1, [z_2-z_1]})=\bC
\]
is a linear isomorphism, and for $0\leq j\leq g-1$, the map
\[
H^j(\Theta_\tau, \cL_{\sk_2-\sk_1, [z_2-z_1]}\vert_{\Theta_\tau})
\lra H^{j+1}(V_\tau,\cO_{V_\tau}) = \bC^{\binom{g}{j+1}}.
\]
is a linear isomorphism.

\paragraph{\bf Case 4: $\sk_2=\sk_1$ and $[z_1]\neq [z_2]$.}
By Equation \eqref{eq:cohomology-on-V}, $H^j(V_\tau, \cL_{\sk_2-\sk_1, [z_2-z_1]})=0$ for all $j$, and 
\[
H^j(V_\tau, \cL_{\sk_2-\sk_1-1, [z_2-z_1]}) =
\begin{cases}
0, & j<g;\\
\bC, & j=g.
\end{cases}
\]
So $H^j(\Theta_\tau, \cL_{\sk_2-\sk_1,[z_2-z_1]})=0$ for $0\leq j \leq  g-2$, and for $j=g-1$, the map
$$
H^{g-1}(\Theta_\tau, \cL_{\sk_2-\sk_1, [z_2-z_1]}) \lra H^g(V_\tau, \cL_{\sk_2-\sk_1-1, [z_2-z_1]})
=\bC
$$
is a linear isomorphism. 

\paragraph{Case 5: $\sk_2=\sk_1$ and $[z_1]=[z_2]$.}  By Equation \eqref{eq:cohomology-on-V},
\[
H^j(V_\tau, \cL_{\sk_2-\sk_1, [z_2-z_1]}) = H^j(V_\tau,\cO_{V_\tau}) = \bC^{\binom{g}{j}}, 
\]
and
\[
H^j(V_\tau, \cL_{\sk_2-\sk_1-1, [z_2-z_1]}) =
\begin{cases}
0, & j<g;\\
\bC, & j=g.
\end{cases}
\]
So the surjective map
\[
H^g(V_\tau, \cL_{\sk_2-\sk_1-1, [z_2-z_1]})=\bC \lra
H^g(V_\tau, \cL_{\sk_2-\sk_1, [z_2-z_1]})=\bC
\]
is a linear isomorphism, and for $0\leq j\leq g-1$, the map
\[
H^j(V_\tau, \cO_{V_\tau}) = \bC^{\binom{g}{j}}
\lra H^j(\Theta_\tau, \cO_{\Theta_\tau})= 
H^j(\Theta_\tau, \cL_{\sk_2-\sk_1,[z_2-z_1]}\vert_{\Theta_\tau})
\]
is a linear isomorphism.

{\bf Case 6: $\sk_2<\sk_1$.}
By Equation \eqref{eq:cohomology-on-V}, if $j<g$ then 
\[
H^j(V_\tau, \cL_{\sk_2-\sk_1-1, [z_2-z_1]})=0 =
H^j(V_\tau, \cL_{\sk_2-\sk_1, [z_2-z_1]}),
\]
So $H^j(\Theta_\tau, \cL_{\sk_2-\sk_1, [z_2-z_1]}\vert_{\Theta_\tau})=0$
if $0\leq j\leq g-2$, and for $j=g-1$ we have the following short exact sequence
\[
0 \to H^{g-1}(\Theta_\tau, \cL_{\sk_2-\sk_1, [z_2-z_1]}\vert_{\Theta_\tau})
\to H^g(V_\tau,\cL_{\bk_2-\bk_1-1, [z_2-z_1]}) 
\stackrel{\otimes s_\tau}{\lra} H^g(V_\tau,\cL_{\bk_2-\bk_1, [z_2-z_1]})\to 0.
\]

\section{Geometry of the mirror Landau-Ginzburg model}\label{sec: LG construction}

In the generalized SYZ mirror symmetry studied by \cite{AAK}, the theta divisor $\Theta_\tau$ in the abelian variety $V_\tau$ is replaced by a Landau-Ginzburg (LG) model
\begin{equation}\label{eq: B side LG}
\left(X_\tau:=\text{Bl}_{\Theta_\tau \times \{0\}}V_\tau \times\bC, \ y\right),
\end{equation}
where $X_\tau$ is a K\"ahler manifold that is the blowup of $V_\tau\times \bC$ along $\Theta_\tau\times \{0\}$, and $y:X_\tau\to \bC$ is a symplectic fibration
and a holomorphic function given by the composition of the blow-down map $X_\tau\to V_\tau \times \bC$ and the projection  $V_\tau\times \bC\to \bC$ to the last component.
 As a symplectic manifold,  $X_\tau$ admits the structure of a Lagrangian torus fibration; as a complex manifold, 
$X_\tau$ contains $\Theta_\tau$ as a complex submanifold which is the critical locus of the holomorphic function $y: X_\tau\to \bC$, the superpotential. The SYZ mirror $(Y_\tau, v_0)$ to the LG model $(X_\tau, y)$ is the generalized SYZ mirror to $\Theta_\tau$.

In this section, we describe the mirror symplectic LG model $(Y_\tau, v_0)$ to the theta divisor $\Theta_\tau$ in the $V_\tau$ of complex dimension $g$, for any $g\geq 2$ and any generic $\tau \in \cH_g$.  The mirror manifold $Y_\tau$ will be a locally toric Calabi-Yau $(g+1)$-fold, and $v_0: Y_\tau \to \bC$ is a symplectic fibration away from the singular fiber over $0\in\bC$.  As mentioned in Section \ref{sec: introduction}, the construction of $(Y_\tau, v_0)$ is mainly a two-step process outlined below.  

\paragraph{Step 1.} In this step, we  construct a symplectic LG model mirror $(\tY_\tau, \tv_0)$ to the preimage $\widetilde \Theta_\tau$ of  $\Theta_\tau$ under the covering map $(\bC^*)^g\to V_\tau=(\bC^*)^g/\tau \bZ^g$.  The explicit definition of this preimage $\widetilde \Theta_\tau$ is given in Equation \eqref{eq: widetilde Theta}.  It is a hypersurface in $(\bC^*)^{g}$ defined by the Riemann theta function $\vartheta(\tau, x)$, and it is a Riemann surface of infinite type.  The tropicalization  of the theta function $\vartheta(\tau,x)$ is a piecewise linear function 
\begin{equation}
\varphi(\Omega,\bullet)  : \bR^g\to \bR,\quad  \xi=(\xi_1,\ldots, \xi_g)\mapsto  \varphi(\Omega,\xi),
\end{equation}
which will be defined more precisely in Section \ref{sec: polyhedron} and it depends only on the imaginary part $\Omega =\mathrm{Im}(\tau)$ of $\tau$; this is the tropical theta function  introduced in \cite{MZ08}.  Using this tropicalization $\varphi$ of the defining function $\vartheta$ of $\widetilde \Theta_\tau$, we define a convex polyhedron $\Delta_\Omega =\{(\xi,\eta)\mid \eta\geq \varphi(\Omega, \xi)\} \subset \bR^{g+1}$ and its normal fan $\Sigma_\Omega$.  When the polyhedron $\Delta_\Omega$ is Delzant, we describe in Section \ref{sec: tilde Y} that the fan $\Sigma_\Omega$ determines the complex structure of an infinite type toric manifold $\tY_\tau$ of complex dimension $g+1$, together with a holomorphic function $\tv_0:\tY_\tau\to \bC$. The complex manifold $\tY_\tau$ satisfies the Calabi-Yau condition, i.e.~its canonical bundle is trivial.  Some notations and facts about toric Calabi-Yau $(g+1)$-folds are introduced in Section \ref{sec: toric Calabi-Yau}.  

In Section \ref{sec: kahler tilde Y}, again from the geometry of the polyhedron $\Delta_\Omega$, we define a $\bT=U(1)^{g+1}$-invariant K\"ahler form $\widetilde \omega_\Omega$, compatible with the complex structure, on a $\bT$-invariant open neighborhood $\tY^{\epsilon}_\tau=\{\tv_0^{-1}(z)\colon |z|<\epsilon\}$ in $\tY_\tau$ of the singular fiber $\tv_0^{-1}(0)$, for a sufficiently small $\epsilon>0$.  

Then $\tY_\tau^\epsilon$ is a Calabi-Yau $(g+1)$-fold with a $\bT$-action which is Hamiltonian
with respect to the symplectic structure $\widetilde \omega_\Omega$, but $\tY_\tau^\epsilon$ is not a toric manifold since the $\bT_\bC= (\bC^*)^{g+1}$-action on 
$\tY_\tau$ does not preserve the subset $\tY_\tau^\epsilon \subset \tY_\tau$. 
The image of the moment map $\widetilde \mu: \widetilde Y_\tau^\epsilon \to \bR^{g+1}$ of this Hamiltonian $\bT$-action 
is an open neighborhood $\Delta^\epsilon_\Omega$ of $\partial\Delta_\Omega =\{ (\xi, \eta): \eta=\varphi(\Omega,\xi)\}$ in $\Delta_\Omega$. 
With this symplectic structure, the map $\tv_0:\tY_\tau^\epsilon\to \bD_\epsilon$ is a symplectic fibration away from the singular fiber $\tv_0^{-1}(0)$, and its smooth fibers are  $(\bC^*)^g$.

In Section \ref{sec:Bfield}, we discuss that the real part $B =\mathrm{Re}(\tau)$ determines  a class $[\widetilde \omega_B]\in H^2(\tY^\epsilon_\tau;\bR)$. The B-field $\widetilde \omega_B$ is a closed real 2-form on $\tY^\epsilon_\tau$, and $\widetilde \omega_\tau=\widetilde \omega_B + \bi \widetilde \omega_\Omega \in \Omega^2(\tY^\epsilon_\tau;\bC)$ is a complexified K\"{a}hler form on $\tY^\epsilon_\tau$. We choose  the symplectic form $\omega_\Omega$ and the B-field $\omega_B$ such that they are closed real (1,1)-forms on $\tY^\epsilon_\tau$ invariant under the action of the compact torus $\bT$ on $\tY^\epsilon_\tau$.  In particular, $\widetilde \omega_B$ is a presymplectic form on $\tY^\epsilon_\tau$ in the sense of \cite{KT93}.  

The pair $(\tY_\tau^\epsilon, \tv_{0})$, where $\tY_\tau^\epsilon$ is equipped with the above K\"ahler structure (i.e. complex and symplectic structures which are compatible with each other) determined by $\Omega=\Imag(\tau)$ and the B-field determined by $B=\mathrm{Re}(\tau)$, is a LG model mirror of the hypersurface $\widetilde \Theta_\tau$ in $(\bC^*)^g$. By construction, various structures on this LG mirror admit the following symmetries:
(1) the complex structure on $\tY_\tau$ is invariant under the action of $\bT_\bC = (\bC^*)^{g+1}$; (2) the closed 2-forms $\widetilde \omega_\Omega$ and $\widetilde \omega_B$ on $\tY^\epsilon_\tau$ are invariant under the action of the compact torus $\bT=U(1)^{g+1}$; (3) the superpotential $\tv_0$ is invariant under a subtorus $\bT'_\bC \cong (\bC^*)^g$ of $\bT_\bC$, where $\bT'_\bC$ is  known as the Calabi-Yau subtorus of $\bT_\bC$.  

\paragraph{Step 2.} There is a $\bZ^g$ action on  $\tY_\tau$ (to be introduced in \ref{sec:cx_str_Y}) which preserves the complex structure and the superpotential $\tv_0$.
Moreover, $\bZ^g$ acts freely on the preimage $\tY^1_\tau= \tv_0^{-1}(\bD)$ of the open unit disc $\bD=\{ z\in \bC \colon |z|<1\}$.  Therefore, the complex structure descends to the quotient $Y_\tau^1:= \tY^1_\tau/\bZ^g$ and $\tv_0|_{\tY^1_\tau}: \tY^1_\tau\to \bC$ descends to a holomorphic function  $v_0: Y_\tau^1\to \bC$. 

 The $\bZ^g$-action on $\tY^\epsilon_\tau$ does not commute with the action 
of $\bT$, but it commutes with the action of the compact Calabi-Yau subtorus $\bT':= \bT'_\bC\cap \bT \cong U(1)^g$. So $\bT'$ acts on $Y_\tau^\epsilon$.  

The symplectic form $\widetilde \omega_\Omega$ and the B-field $\widetilde \omega_B$ previously defined on $\tY^\epsilon_\tau$, for a sufficiently small $0<\epsilon<1$, are also preserved by this $\bZ^g$ action.  Therefore,
$\tilde \omega_\Omega$ (resp. $\widetilde \omega_B$) descends to a $\bT'$-invariant symplectic form $\omega_\Omega$ (resp. closed 2-form $\omega_B$) on  $Y_\tau:=Y^\epsilon_\tau=\tY^\epsilon_{\tau}/\bZ^g$, and  $v_0: Y_\tau\to \bD_\epsilon$ is a symplectic fibration.  The pair $(Y_\tau, v_0)$, where the $Y_\tau$ is equipped with this K\"ahler structure and the $B$-field $\omega_B$, is a LG model mirror of the $\Theta_\tau=\widetilde \Theta_\tau/\tau\bZ^g$ in the abelian variety $V_\tau=(\bC^*)^g/\tau\bZ^g$.

\subsection{Toric Calabi-Yau \texorpdfstring{$(g+1)$}{(g+1)}-folds}\label{sec: toric Calabi-Yau}
Let $\bT_\bC=(\bC^*)^{g+1}$ be the 
$(g+1)$-dimensional complex algebraic torus. Let $M=\Hom(\bT_\bC,\bC^*)\cong \bZ^{g+1}$ and
$N=\Hom(\bC^*,\bT_\bC)$ be the character and cocharacter lattices of $\bT_\bC$, respectively. 
Then $M$ is the dual lattice of $N$. Let $\bT \cong U(1)^{g+1}$ be the maximal compact subgroup of $\bT_\bC$. 

Let $X_\Sigma$ be a toric Calabi-Yau $(g+1)$-fold defined by a fan $\Sigma \subset N_\bR := N\otimes_{\bZ}\bR \cong \bR^{g+1}$.
Then 
\begin{equation}
\Sigma =\bigcup_{d=0}^{g+1} \Sigma(d),
\end{equation}
where $\Sigma(d)$ is the set of $d$-dimensional cones in $\Sigma$.
Given any 1-dimensional cone $\rho  \in \Si(1)$, let $v_\rho$ be the unique primitive vector in $N$ such that
$\rho = \bR_{\geq 0}v_\rho$. The Calabi-Yau condition implies that there exists $e_{g+1}^*\in M$ such that
$\langle e_{g+1}^*, v_\rho\rangle =1$ for all $\rho\in \Si(1)$, where $\langle\ , \ \rangle: M\times N\to \bZ$
is the natural pairing between dual lattices.  We choose $e^*_1,\ldots, e^*_g$ such that $(e_1^*,\ldots, e_g^*,e_{g+1}^*)$
is a $\bZ$-basis of $M$, and let $e_1,\ldots, e_g,e_{g+1}$ be the dual basis of $N$. Then each $v^\rho$ is of the form
\begin{equation}
v^\rho = \sum_{j=1}^g v^\rho_j e_j  + e_g.
\end{equation}

Let 
\begin{equation}
N'=\bigoplus_{j=1}^g \bZ e_j \quad \text{and} \quad M'= \bigoplus_{j=1}^g \bZ e_j^*.
\end{equation}
Let $P\subset N'_\bR=N'\otimes_{\bZ}\bR\cong \bR^g$ be the convex hull of
$\{  \sum_{j=1}^g v^\rho_j e_j: \rho\in \Si(1)\}$. If $\Sigma$ is finite, then $P$ is a lattice polytope in
$N'_\bR$. We assume that $|\Sigma| \subset N_\bR =  N_\bR'\times \bR e_{g+1}$ is the cone over
$P\times e_{g+1}$. When $\Sigma$ is finite, this implies that $X_\Sigma$ is a semi-projective toric variety of dimension $(g+1)$.

We define
\begin{equation}
\bT'_\bC := N'\otimes_\bZ \bC^* \cong (\bC^*)^g,
\end{equation} which is a subtorus of
of $\bT_\bC$.  Its dual torus is 
\begin{equation} \check{\bT}'_\bC = M'\otimes_\bZ \bC^*\cong (\bC^*)^g.
\end{equation}

 Then the abelian variety $V_\tau$ can be thought of as the quotient
\begin{equation}
V_\tau=\check{\bT}'_\bC/\tau \bZ^g\cong (\bC^*)^g/\tau\bZ^g.
\end{equation}

\subsection{The convex polyhedron and the normal fan}\label{sec: polyhedron}
In this subsection, we describe a convex polyhedron complex $\Delta_\Omega$ constructed from the Riemann theta function, via tropicalization.  The construction in this subsection depends only on the imaginary part
$\Omega$ of $\tau$ but not on the real part $B$ of $\tau$.  When $\Delta_\Omega$ satisfies the Delzant properties, we define its normal fan $\Sigma_\Omega$.  Then in the next subsection, we will construct the complex manifold $\tY_\tau$ as the toric variety defined by this fan.

We view $\Omega$ as a positive definite symmetric bilinear form on $N_\bR'= \oplus_{j=1}^g  \bR e_j$, i.e.
\begin{equation}\label{eq:bilin_form_Omega}
\Omega = \sum_{j,k=1}^g \Omega_{jk} e_j^*\otimes e_k^* \in \Sym^2(M'_\bR).
\end{equation}
Then $\Omega: N_\bR'\times N_\bR'\to \bR$ defines
a linear isomorphism
$$
\Omega: N_\bR' \longrightarrow M'_\bR, \quad n= \sum_{j=1}^g n_j e_j \mapsto  \Omega n = \sum_{j,k=1}^g \Omega_{jk} n_j e_k^*. 
$$
For any $n= \sum_{j=1}^g n_je_j \in N'$,
\begin{equation}
\Omega(n,n) = \sum_{j,k=1}^g \Omega_{jk} n_j n_k. 
\end{equation}

Let
$$
\varphi:M'_\bR=  \bigoplus_{j=1}^g \bR e_j^* \longrightarrow \bR
$$ 
be the piecewise linear function (obtained by tropicalizing $s_\tau$) given by
\begin{equation}\label{eq: tropical function}
\varphi(\xi)=\max\{\langle \xi, n \rangle+\kappa(n)\mid n \in N'= \bigoplus_{j=1}^g \bZ e_j \cong \bZ^g\},
\end{equation}
where
\begin{equation}
\xi=  \sum_{j=1}^g \xi_j e_j^ *  \quad n = \sum_{j=1}^g n_j e_j, \quad (\xi_1, \ldots, \xi_g) = \frac{1}{2\pi}(\log|x_1|, \ldots,  \log|x_g|),
\end{equation}
and  
\begin{equation}\label{eq:kappa_defn}
\kappa(n):= -\frac{1}{2}\Omega(n,n) = - \frac{1}{2} \sum_{j,k=1}^g \Omega_{jk} n_j n_k .
\end{equation}
Note that $-\kappa$ is the restriction to $N'\cong \bZ^g$ of a convex function on $N'_\bR\cong \bR^g$  because $\Omega$ is a positive definite symmetric matrix, and $\varphi$  is the Legendre transform of $-\kappa$.

Let $\cP_g \subset \Sym^2(M'_\bR)$ denote the set of positive definite symmetric bilinear forms on $N_\bR'$. Then
$\cP_g$ is an open convex subset of $\Sym^2(M'_\bR)\cong \bR^{g(g+1)/2}$. Given $\Omega\in \cP_g$, we define
\begin{equation}\label{eq: polyhedron}
\Delta_\Omega := \{(\xi,\eta)\in M'_\bR \times \bR \mid \eta \geq \varphi(\xi)\},
\end{equation}
which is a convex polyhedron in $M_\bR = M'_\bR\times \bR  \cong \bR^{g+1}$.  Substituting in the formula for $\varphi$ from Equation \eqref{eq: tropical function}, we can equivalently describe $\Delta_\Omega$ as the following intersection of half spaces,
\begin{equation} \label{eq: polytope half space}
\Delta_\Omega:=\bigcap_{n \in N'} \left\{(\xi, \eta)\in M_\bR'\times \bR \mid  L_n(\xi,\eta):=-\langle \xi, n \rangle+\eta-\kappa(n)\geq 0\right\}.
\end{equation}
This polyhedron has infinitely many facets, one for each $n\in N'$.  Indeed, for any $n\in N'$, there is a facet $\cF_n(\Omega)$ contained in the hyperplane defined by $L_n(\xi,\eta)=0$, i.e. 
\begin{equation}\label{eqn:Fm}
\cF_n(\Omega):=\{ (\xi,\eta)\in \Delta_\Omega \mid  \eta=  \langle\xi ,n\rangle +\kappa(n) \}.
\end{equation}
Then the boundary $\partial \Delta_\Omega$ of the polyhedron $\Delta_\Omega$ is the union of the facets 
$\cF_n(\Omega)$, $n\in N'$, i.e. 
\begin{equation} \label{eqn:F} 
\partial \Delta_\Omega =\bigcup_{n \in N'} \cF_n(\Omega).
\end{equation} 
The inward pointing, primitive normal vector to each facet $\cF_n(\Omega)$ is
\begin{equation} \label{eq: normal}
  \nu_n = -n + e_{g+1} = - \sum_{j=1}^g n_j e_j   +e_{g+1}  \in N.
\end{equation}
The projection $p:M_\bR'\times \bR\to M_\bR'$  to the first factor
maps the interior of the facet $\cF_n(\Omega)$ diffeomorphically to an open subset $U_n(\Omega)\subset M'_\bR$
on which $\varphi$ is smooth and is equal to the linear function
$\xi\mapsto \langle \xi,n\rangle + \kappa(n)$; the interior of $\cF_n(\Omega)$ is the graph of this linear function over $U_n(\Omega)$.

Note that  $\Omega \bZ^g$ acts on $M_\bR= M'_\bR\times  \bR$ smoothly, freely, and properly discontinuously,  by 
\begin{equation}\label{eqn:Omega_action}
(\Omega n)\cdot (\xi, \eta) = \left(\xi +\Omega n, \eta -\kappa(n) +\langle \xi, n\rangle \right)
\end{equation}
where $n\in N'$, $\xi \in M'_\bR$ $\eta\in \bR$. The projection
$p:M_\bR'\times \bR\to M_\bR'$ is $\Omega \bZ^g$-equivariant, where $\Omega \bZ^g$ acts on 
$M'_\bR$ by translation: $(\Omega n')\cdot \xi = \xi +\Omega n'$.  We have the following two lemmas about the periodicity of the $L_n$ and $\cF_n$'s with respect to this action.
\begin{lemma}\label{translate-L}
For any $n', n\in N'$,
\begin{equation}
L_{n'}(\xi,\eta)=L_{n'+n}\left((\Omega n)\cdot (\xi,\eta)\right).
\end{equation}
\end{lemma}
\begin{proof} We calculate 
\begin{eqnarray*}
& &L_{n'+n}\left((\Omega n)\cdot (\xi,\eta)\right)\\
&=& L_{n'+n}\left(\xi +\Omega n, \eta -\kappa(n) +\langle
\xi, n\rangle\right)\\
&=& -\langle \xi +\Omega n, n'+n\rangle + \eta -\kappa(n) +\langle
\xi, n\rangle - \kappa(n'+n)\\
&=& \left(-\langle \xi, n'\rangle - \langle \xi, n\rangle  -\langle \Omega n, n'\rangle - \langle \Omega n, n\rangle \right)+\eta - \kappa(n)+ \langle\xi, n \rangle -\left(\kappa(n')+\kappa(n)-\langle \Omega n, n'\rangle\right)\\
&= & -\langle \xi, n'\rangle +\eta-\kappa(n')=L_{n'}(\xi,\eta).
\end{eqnarray*}
\end{proof}
\begin{lemma} \label{translate-facet}
 For any $n', n\in N'$, 
\begin{equation}
(\Omega n)\cdot \cF_{n'}(\Omega)  = \cF_{n'+n}(\Omega).
\end{equation}
\end{lemma}
\begin{proof} 

Suppose that $(\xi',\eta')\in \cF_{n'}(\Omega)$. Then
$\xi' \in U_{n'}(\Omega)$ and
$$ 
\eta' =\varphi_{n'}(\xi) = \langle \xi, n'\rangle +\kappa(n') 
$$
Let $(\xi,\eta) = \Omega n\cdot (\xi',\eta')$. Then $\xi = \xi' +\Omega n$ and
$$
\eta = \eta' -\kappa(n) + \langle \xi',n\rangle 
= \langle \xi',n' +n\rangle  + \kappa(n')  -\kappa(n) 
= \langle \xi' +\Omega n, n'+n\rangle + \kappa(n'+n) = \varphi_{n'+n}(\xi). 
$$
So $(\xi,\eta) \in \cF_{n'+n}(\Omega)$.
\end{proof}

Below we discuss the Delzant property of the convex polyhedron $\Delta_\Omega$.  In the later subsections, when $\Delta_\Omega$ is Delzant, we will be able to construct a K\"ahler manifold whose moment polytope is  $\Delta_\Omega$ (more precisely a neighborhood of the facets of $\Delta_\Omega$).

\begin{definition} \label{Delzant}
We say the convex polyhedron $\Delta_\Omega$ is {\em Delzant} if
\begin{enumerate}
\item[(1)] $\Delta_\Omega$ is simple, i.e.,  there are $(g+1)$ edges meeting in each vertex of $\Delta_\Omega$;
\item[(2)] the vectors normal to each facets are generated by a vector in $\bZ^{g+1}$;
\item[(3)] each vertex is the intersection of $(g+1)$ facets $\cF_{n^1}(\Omega),\ldots \cF_{n^{g+1}}(\Omega)$, where
  $n^j= \sum_{k=1}^g n^j_k e_k  \in N'$, and that the $g+1$ integral normal vectors, one for each of the $g+1$ facets adjacent to a vertex, form
a $\bZ$-basis of $N\cong \bZ^{g+1}$.
  \end{enumerate}
\end{definition}
Immediately, we see that $\Delta_\Omega$ always satisfies criterion (2) in Definition \ref{Delzant}, with  the normal vectors $\nu_n$, $n\in N'$, provided in Equation \eqref{eq: normal}.  Criteria (1) and (3)  are properties about $\Omega$. 

\color{red}
\begin{remark}\label{rem:chambers_simple}
    Let $\cP'_g =\{\Omega \in \cP_g:\Delta_\Omega \textup{ is \textcolor{Cgreen}{simple}}\}$, then $\cP'_g$ is an open subset of $\cP_g$. The complement $\cP_g\setminus \cP'_g$ is a union of hyperplanes, known as walls, and the connected components of $\cP'_g$ are called chambers.  If $\Omega_1$ and $\Omega_2$ are in the same chamber, then the fans (cf. Definition \ref{def: fan} below) associated with their corresponding polyhedra are equal, i.e.  $\Sigma_{\Omega_1} =\Sigma_{\Omega_2}$, so they define the same toric Calabi-Yau $(g+1)$-fold. In \cite{ACLLa}, we will describe the structure of walls and chambers when $g=2$.  
\end{remark}

\color{black}

\begin{definition}[Normal fan $\Sigma_\Omega$ of the polyhedron $\Delta_\Omega$] \label{def: fan}

If $\Delta_\Omega$ is simple, we define an infinite fan $\Sigma_\Omega$ in $N_\bR$ as follows.
Given a subset $I \subset N'$ of cardinality $d\leq g+1$, let $\sigma_I$ be the $d$-dimensional cone spanned by $\{\nu_n: n\in I\}$, i.e.
$$
\sigma_I = \{ \sum_{n\in I} x_n \nu_n: x_n \in \bR_{\geq 0} \}.
$$
We define $\Sigma_\Omega(0) =  \{ \sigma_{\emptyset}=\{0\} \}$. For $1\leq d\leq g+1$, we define
\begin{equation}\label{eq:fans}
\Sigma_\Omega(d) = \{ \sigma_{n^1,n^2,\ldots, n^d}: \cF_{n^1}(\Omega)\cap \cdots \cap \cF_{n^d}(\Omega) \textup{ is a $(g+1-d)$-facet of }\Delta_\Omega\}.
\end{equation}
\end{definition}

\subsection{The complex structure on \texorpdfstring{$\tY_\tau$}{tilde Y tau} and the superpotential \texorpdfstring{$\tv_0$}{v0}}\label{sec: tilde Y}

In this subsection, we describe the complex manifold $\tY_\tau$ as the smooth toric variety determined by the fan $\Sigma_\Omega$ given in Definition \ref{def: fan};
it is a toric Calabi-Yau $(g+1)$-fold of infinite type.  We also construct the superpotential $\tv_0: \tY_\tau\to \bC$ that is a holomorphic function.  Like Section \ref{sec: polyhedron}, the construction in this subsection also depends only on the imaginary part
$\Omega$ of $\tau$ but not on the real part $B$ of $\tau$.

If $\sigma$ is a $d$-dimensional cone in $\Sigma_\Omega$ then
\begin{equation}
U_\sigma =\Spec \bC[\sigma^\vee\cap M] \cong \bC^d\times (\bC^*)^{g+1-d}
\end{equation}
is a dense open affine toric subvariety of $\tY_\tau$.
If $\sigma, \sigma'\in \Sigma_\Omega$ and $\sigma\subset\sigma'$  then there is an injective ring homomorphism
$$
\bC[(\sigma')^\vee \cap M] \longrightarrow \bC[\sigma^\vee\cap M]
$$
which defines the an open embedding $U_\sigma \hookrightarrow U_{\sigma'}$ of toric varieties. 
In particular,
\begin{equation}
U_{\sigma_\emptyset} = \Spec\bC[M] = \Spec \bC[t_1^{\pm 1}, \ldots, t_{g+1}^{\pm 1}] =\bT_{\bC}
\end{equation}
is contained in  $U_\sigma$ for all $\sigma\in \Sigma_\Omega$. 

If $\sigma= \sigma_{n^1, \ldots, n^{g+1}}$ is a $(g+1)$-dimensional cone in $\Sigma_\Omega$ then
\begin{equation}
U_\sigma =\Spec \bC[\sigma^\vee\cap M] =\Spec \bC[y_1^\sigma, \ldots, y_{g+1}^\sigma] \cong \bC^{g+1}
\end{equation}
where $y_k^\sigma =\prod_{j=1}^{g+1}  t_j^{a^j_k}$ and $a^j_k\in \bZ$ are determined by 
\begin{equation}
t_j  = \prod_{k=1}^{g+1} (y^\sigma_k)^{-n^k_j},\quad 1\leq j\leq g, 
\end{equation} 
and
\begin{equation}
t_{g+1} = \prod_{j=1}^{g+1} y_j^\sigma.
\end{equation}

For any $n\in N'$, $\sigma_n =\bR_{\geq 0} \nu_n$ is a 1-dimensional cone in $\Sigma_\Omega$. Let
$D_n \subset \tY_\tau$ be the toric divisor such that if $\sigma=\sigma_{n^1,\ldots, n^{g+1}}$ is a $(g+1)$-dimensional cone in $\Sigma_\Omega$ then 
\begin{equation}
D_n \cap U_\sigma =
\begin{cases}
  \emptyset, &  n \notin \{n^1,\ldots,n^{g+1}\};\\
  \{y_j^\sigma =0\} \subset U_\sigma =\Spec\bC[y_1^\sigma, \ldots, y_{g+1}^\sigma] \cong\bC^{g+1}, & n=n^j \in \{n^1,\ldots,n^{g+1} \}.
  \end{cases}
\end{equation}
Then $D_n$ is a $g$-dimensional projective toric manifold. 
When $g=1$, $D_n\cong\bP^1$, for any $n\in N'\cong \bZ$; 
when $g=2$, $D_n$ is isomorphic 
to the blowup of $\bP^2$  at the three torus fixed point, for all $n\in N' \cong \bZ^2$.

The holomorphic function $t_{g+1}$ on $\bT_\bC\cong (\bC^*)^{g+1}$ extends to a holomorphic function $\tv_0: \tY_\tau \to \bC$,
which we call the {\em superpotential}, such that the the restriction of  $\tv_0$ to any $\bC^{g+1}$-chart $U_\sigma$, where $\sigma\in \Sigma_\Omega(g+1)$,
is $y_1^\sigma \cdots y_{g+1}^\sigma$. 
We now describe the fibers of the superpotential $\tv_0:\tY_\tau\to \bC$. 
  \begin{itemize}
  \item If $t\neq 0$ then $\tv_0^{-1}(t) = \{ t_{g+1} =t\} \subset {U_{\sigma_\emptyset}} \cong (\bC^*)^{g+1}$. In particular, $\tv_0^{-1}(t) \cong (\bC^*)^g$ is smooth.
  \item The zero fiber $\tv_0^{-1}(0)$ is the union of the toric divisors:
\begin{equation}\label{eq:toric_div}
    \tv_0^{-1}(0) =\bigcup_{n \in N' } D_n
\end{equation}
The superpotential $\tv_0$ vanishes to order 1 on each toric divisor $D_n$, where $n\in N'\cong \bZ^g$. 
\end{itemize}

 \subsection{The complex structure on \texorpdfstring{$Y_\tau$}{Y tau} and the superpotential \texorpdfstring{$v_0$}{v0}}\label{sec:cx_str_Y}
For each $n\in \bZ^g$ we obtain an automorphism  of the fan $\Sigma_\Omega$ given by 
\begin{equation}\label{eq: auto on fans}
\sigma_\emptyset \mapsto \sigma_\emptyset \quad \text{and} \quad
\sigma_{n'} \mapsto \sigma_{n'+n},
\end{equation}
for any $n'\in N'$.  Comparing this with Equation \eqref{translate-facet}, we see that this corresponds to how the facets are translated by the $\Omega \bZ^g$-action on $\Delta_\Omega$ given by Equation \eqref{eqn:Omega_action}.
The above automorphism on the fan defines a toric automorphism $f_n: \tY_\tau\to \tY_\tau$ whose restriction to $U_{\sigma_{\emptyset}}=\bT_{\bC}$ is given by 
\begin{equation}\label{eq: Zg action}
(t_1, \ldots, t_g, t_{g+1}) \mapsto (t_1 t_{g+1}^{-n_1},\ldots, t_g t_{g+1}^{-n_g}, t_{g+1}).  
\end{equation} 
 Note that for $n, \widetilde n\in \bZ^g$, $f_{n+\widetilde n} = f_n \circ f_{\widetilde n}$. This action is holomorphic and extends to $\tY_\tau =\bT_\bC \cup \tv_0^{-1}(0)$. This can be easily seen when the action is written in terms of the $y_k^\sigma$ coordinates.  Recall that the superpotential $\tv_0$ restricts to $t_{g+1}$ on $\bT_\bC$.  So this $\bZ^g$ action preserves the complex structure on $\tY_\tau$ and the superpotential $\tv_0$.

 This $\bZ^g$ action is free when restricted to 
\begin{equation}\label{eq:def_Y1}
\tY^1_\tau:=\{ \ty\in \tY_\tau: |\tv_0(\ty)|<1\}. 
\end{equation}
The quotient $Y_\tau^1:= \tY_\tau^1/\bZ^g$ is a smooth Calabi-Yau $(g+1)$-fold (in the sense that it is a complex manifold satisfying the Calabi-Yau condition, though it might not have a well-defined K\"ahler form until we restrict to a smaller neighorhood around the singular fiber of $\tv_0$, to be explained in Section \ref{sec: kahler tilde Y}). The holomorphic function $\tv_0: \tY^1_\tau\to \bC$ descends to a holomorphic function $v_0: Y
_\tau^1\to \bC$.  For any $q$ in the punctured
unit disc $ \{ z\in \bC  \mid  0<|z|<1\}$, the fiber $v_0^{-1}(q)$ is a $g$-dimensional compact complex manifold biholomorphic to the self-product
of elliptic curves, i.e. 
\begin{equation}\label{eq: generic fiber product elliptic curve}
v_0^{-1}(q) \cong (E_q)^g,
\end{equation}
where $E_q=\bC^*/\bZ$, where $\bZ$ acts on $\bC^*$ by $n\cdot z = q^n z$.  

\begin{remark}
    When $g=2$, Fan-Kanazawa-Yau \cite{FKY} showed that the stringy K\"{a}hler moduli space of  the self product $E_q\times E_q$ of an elliptic curve $E_q$, defined  in terms of Bridgeland stability conditions \cite{bridgeland}, can be identified with $[\Sp(4,\bZ)\backslash \cH_2]$, which is the the complex moduli of a principally polarized abelian surface $(V_\tau,\cL_\tau)$.
\end{remark}

Let
\begin{equation}\label{eq: t and u}
t_k = e^{2\pi u_k} = e^{2\pi(\rho_k + i\theta_k)}, \quad \text{for } k=1,\ldots, g+1. 
\end{equation}
Then $u=(u_1,\ldots, u_{g+1})$ are complex coordinates on the Lie algebra $\bC^{g+1}$ of 
$\bT_\bC =(\bC^*)^{g+1}$. Define
\begin{equation}\label{eqn:Log}
\mathrm{Log}:  \bT_\bC \to \bR^{g+1},\quad
(t_1,\ldots  t_{g+1})\mapsto  \frac{1}{2\pi}(\log|t_1|, \ldots, \log|t_{g+1}|)=(\rho_1,\ldots, \rho_{g+1}).
\end{equation}
Let $\bZ^g$ act on $\bR^{g+1}$ by 
\begin{equation}\label{eq: Zg action on Log}
n\cdot (\rho_1, \ldots \rho_g, \rho_{g+1}) = (\rho_1- n_1\rho_{g+1},\ldots, \rho_g- n_g\rho_{g+1}, \rho_{g+1}) 
\end{equation}
where $n \in \bZ^g$ and $\rho \in \bR^{g+1}$. Comparing Equations \eqref{eq: Zg action} and \eqref{eq: Zg action on Log}, we see that the map $\mathrm{Log}$ in Equation \eqref{eqn:Log} is $\bZ^g$-equivariant. 

Note that the $\bZ^g$ action in Equation \eqref{eq: Zg action on Log} is free on the plane $\rho_{g+1} = r$ if $r\neq 0$, and it acts trivially on the plane $\rho_{g+1}=0$.
\color{Cgreen}
When $\rho_{g+1}<0$ (or equivalently $|t_{g+1}|<1$), define 
$$
r_j = \rho_j/\rho_g, \quad 1\leq j\leq g.
$$
Then $\bZ^g$ acts on coordinates $(r_1,\ldots, r_g, \rho_{g+1})$ by 
$$
n\cdot (r_1,\ldots, r_g, \rho_{g+1}) = (r_1 + n_1,\ldots, r_g+ n_g, \rho_{g+1})
$$
We define $\tilde{\omega}_\Omega$ and $\tilde{\omega}_B$ on $\tY^{1/2}$ such that 
on $\tY^{1/2}-\tY^{1/3}$
\begin{eqnarray*}
\tilde{\omega}_\Omega &=& \sum_{j,k=1}^g \Omega_{jk} dr_j \wedge d\theta_k +  (4\pi e^{4\pi \rho_{g+1}} d\rho_{g+1} + ...)\wedge d\theta_{g+1}.  \\
\tilde{\omega}_B &=& \sum_{j,k=1}^g B_{jk}dr_j \wedge d\theta_k 
\end{eqnarray*}

\color{black}

On $\bT_\bC$, the superpotential $\tv_0=t_{g+1}$, so $|\tv_0|=e^{2\pi \rho_{g+1}}$ and $\rho_{g+1}=0$ corresponds to when $|\tv_0|=1$.  For any $\epsilon \in (0,1)$, let 
\begin{equation}
\tY^\epsilon_\tau:=\{ \ty\in \tY_\tau:  |\tv_0(\ty)| < \epsilon\}  \quad \text{and} \quad
Y^\epsilon_\tau := \{ y\in Y^1_\tau: |v_0(y)|<\epsilon\} = \tY_\tau^\epsilon/\bZ^g. 
\end{equation}
Then $\tY^\epsilon_\tau$ is a $\bT=U(1)^{g+1}$-invariant and $\bZ^g$-invariant open neighborhood of $\tv_0^{-1}(0)$ in $\tY^1_\tau$, and 
$Y^\epsilon_\tau$ is a $\bT'$-invariant open neighborhood of $v_0^{-1}(0)$ in $Y^1_\tau$.  The fiber $\tv_0^{-1}(0)$ is the limit when $\rho_{g+1}\to -\infty$.  The image of  $\bT_\bC^\epsilon := \bT_\bC\cap \tY^\epsilon_\tau$ under $\mathrm{Log}$ is $\bR^g\times (-\infty, \frac{\log \epsilon}{2\pi})$, on which the $\bZ^g$ action is free.  The fundamental domain of the $\bZ^g$-action on $\bR^g \times 
(-\infty, \log \epsilon)$ is 
\begin{equation}
\left\{ (\rho_1,\ldots , \rho_{g+1}) \in \bR^{g+1} \mid   \rho_{g+1} < \frac{\log \epsilon}{2\pi},  \; \rho_{g+1}< \rho_j \leq 0 \text{ for } j=1,\ldots, g\right\},
\end{equation}
where $\log \epsilon <0$ since $\epsilon \in (0,1)$.  

In Sections \ref{sec: kahler tilde Y},  we will provide a $\bT=U(1)^{g+1}$-invariant and $\bZ^g$-invariant K\"{a}hler forms $\widetilde \omega_\Omega$ on  
$\tY^\epsilon_\tau$ for sufficiently small $\epsilon \in (0,1)$, following \cite{KL}. In Section \ref{sec:Bfield}, we will construct a $\bT$-invariant and $\bZ^g$-invariant closed 2-form $\widetilde \omega_B$ on 
$\tY^\epsilon_\tau$ for sufficiently small $\epsilon \in (0,1)$.
This defines a symplectic form $\omega_\Omega$ and a closed 2-form $\omega_B$ (the B-field) on $Y^\epsilon_\tau$ for sufficiently small $\epsilon \in (0,1)$.

 \subsection{K\"ahler form on \texorpdfstring{$Y_\tau$}{Y tau}}\label{sec: kahler tilde Y}

   Fix $\Omega$ and let $\cF_n=\cF_n(\Omega)$.  
   \color{red}Consider the following open neighborhood 
   \begin{equation}\label{eq:eps_polyt}
   \Delta_\Omega^{\epsilon}:=\{(\xi,\eta)\in \Delta_\Omega\subset M'_\bR\times \bR \mid \rho_{g+1}<\log \epsilon/2\pi\}, \quad 0<\epsilon<1
   \end{equation}
   of the facets of $\Delta_\Omega$. Recall that as $\rho_{g+1}\to -\infty$, we have $|\tv_0|\to 0$, so $\Delta^\epsilon_\Omega$ is indeed a neighborhood of the facets of $\Delta_\Omega$.   Later on in this subsection, we will describe the explicit relationship between the coordinates $(\xi,\eta)$ and $\rho$. 
   \color{black}
In this subsection, following the work of Guillemin \cite{G94} and Kanazawa-Lau \cite{KL}, for a sufficiently small $\epsilon\in (0,1)$, we will define a $\bT=U(1)^{g+1}$-invariant and $\bZ^g$-invariant K\"ahler form $\widetilde \omega_\Omega$ on $\widetilde Y_\tau^\epsilon$ that is compatible with its complex structure. Equipped with this K\"ahler form, 
    $\tY_\tau^\epsilon$ is a symplectic manifold with a Hamiltonian $\bT$-action; the image of the moment map of this Hamiltonian $\bT$-action is 
$\Delta^\epsilon_\Omega$. We will show this descends to a K\"ahler form $\omega_\Omega$ on $Y_\tau:=Y^\epsilon_\tau=\tY^\epsilon_\tau/\bZ^g$ that is $\bT=U(1)^{g+1}$-invariant and compatible with its complex structure.     As suggested by the notation, $\omega_\Omega$ also only depends on the imaginary part $\Omega$ of $\tau$. First we introduce some notation.

\begin{definition}
Given any $n\in N'$, let 
\begin{equation}
F_n(\Omega):= p(\cF_n(\Omega)) \subset M'_\bR
\end{equation}
be the image of $\cF_n(\Omega)\subset M_\bR'\times\bR$ under the projection $p: M_\bR'\times \bR\to M_\bR'$. Then 
\begin{equation}
\cF_n(\Omega)= \{ \left(\xi, \langle\xi,n\rangle + \kappa(n)\right)\mid \xi\in F_n(\Omega)\}.
\end{equation}
We define \begin{equation}
  \Star(\cF_n(\Omega)) :=   \bigcup_{\substack{n'\in N'\\ \cF_{n'}(\Omega)\cap \cF_n(\Omega) \neq \emptyset}} \cF_{n'}(\Omega).
\end{equation}
In other words, $\Star(\cF_n(\Omega))\subset M'_\bR\times \bR$ is the union of $\cF_n(\Omega)$ and all facets adjacent to $\cF_n(\Omega)$. Let 
\begin{equation}
\Star(F_n(\Omega)):= p(\Star(\cF_n(\Omega))\subset M'_\bR.
\end{equation}
\end{definition}
By Lemma \ref{translate-facet},
\begin{equation}
\cF_n(\Omega)= \Omega n\cdot \cF_0(\Omega), \quad \Star(\cF_n(\Omega)) = \Omega n\cdot \Star(\cF_0(\Omega)).
\end{equation}
We also have
\begin{equation}\label{eq: starF}
F_n(\Omega)= F_0(\Omega) + \Omega n, \quad \Star(F_n(\Omega)) = \Star(F_0(\Omega)) + \Omega n. 
\end{equation}

\begin{definition}
    The distance between two subsets $A$ and $B$ of $\mathbb{R}^n$ is
    \begin{equation}
        \delta_{\bR^n}(A, B):=\text{inf}_{\substack{x \in A \\ y \in B}} \{ |x-y|\}.
    \end{equation}
\end{definition}
\begin{lemma}\label{lem:delta_dist_props}
\begin{enumerate}
    \item  $\delta_{\bR^{g+1}}(\partial \Star(\cF_n(\Omega)),\cF_n(\Omega)) \geq \delta_{\bR^g} (\partial \Star(F_n(\Omega)), F_n(\Omega))$.
    \item $\delta_{\bR^g}(\partial \Star(F_n(\Omega)), F_n(\Omega))$ is independent of $n$. 
\end{enumerate}
\end{lemma}

\begin{proof} For 1. note that  
    $$
    |x-y|^2_{\bR^{g+1}} = \sum_{j=1}^{g+1} (x_j-y_j)^2 \geq \sum_{j=1}^g (x_j-y_j)^2 = |p(x)-p(y)|^2_{\bR^g}
    $$ so
    $$
   \delta_{\bR^{g+1}}(\partial \Star(\cF_n(\Omega)),\cF_n(\Omega))= \inf_{\substack{x \in \partial \Star(\cF_n(\Omega))\\ y \in \cF_n(\Omega)}} |x-y| \geq \inf_{\substack{p(x) \in \partial \Star(F_n(\Omega)) \\ p(y) \in F_n(\Omega)}} |p(x)-p(y)|=\delta_{\bR^g} (\partial \Star(F_n(\Omega)), F_n(\Omega)) .
    $$
    For 2. we use Equation \eqref{eq: starF} and obtain the following,
    \begin{equation}
        \begin{aligned}
            \delta_{\bR^g} (\partial \Star(F_n(\Omega)), F_n(\Omega)) & = \delta_{\bR^g} (\partial \Star(F_0(\Omega)) + \Omega n, F_0(\Omega)+\Omega n)\\
            &= \inf_{\substack{x \in \partial \Star(F_0(\Omega)) \\ y \in F_0(\Omega)}} |(x+\Omega n)-(y+\Omega n)|\\
            &  =\inf_{\substack{x \in \partial \Star(F_0(\Omega)) \\ y \in F_0(\Omega)}} |x-y|\\
        &=\delta_{\bR^g} (\partial \Star(F_0(\Omega)), F_0(\Omega))
         \end{aligned}
    \end{equation}
    which does not depend on $n$.
    \end{proof}
\begin{definition}
Define    $\delta(\Omega):=\delta (\partial \Star(F_n(\Omega)), F_n(\Omega))$.
\end{definition}
\begin{lemma}
For any $\lambda>0$ and any $\Omega\in \cP'_g$, 
\begin{equation}
\delta(\lambda \Omega) = \lambda \delta(\Omega). 
\end{equation}
\end{lemma}

\begin{proof}
Replacing $\Omega$ with $\lambda \Omega$ and $\xi$ with $\lambda \xi$ in Equation \eqref{eq: tropical function} (temporarily using a subscript on $\varphi$ to indicate the corresponding $\Omega$ in Equation \eqref{eq:bilin_form_Omega}), we find 
    \begin{equation}
    \begin{aligned}
    \varphi_{\lambda\Omega}(\lambda\xi)&=\max\{\langle \lambda\xi, n \rangle+\lambda\kappa(n)\mid n \in N'\}\\ 
    &=\lambda \max\{\langle \xi, n \rangle+\kappa(n)\mid n \in N'\}\\
    &=\lambda \varphi_{\Omega}(\xi)\\
     \implies   \Delta_{\lambda\Omega} &= \{(\xi,\eta)\in M'_\bR \times \bR \mid \eta \geq \varphi_{\lambda\Omega}(\xi)\}\\
     &=\left\{(\xi,\eta)\in M'_\bR \times \bR \mid \frac{\eta}{\lambda} \geq \varphi_{\Omega}\left(\frac{\xi}{\lambda}\right)\right\}\\
     & = \lambda \{(\xi,\eta)\in M'_\bR \times \bR \mid \eta \geq \varphi_{\Omega}(\xi)\}\\
     & = \lambda \Delta_\Omega.
    \end{aligned}
    \end{equation}
Therefore recalling $L_n(\xi,\eta)=-\langle \xi, n \rangle+\eta-\kappa(n)$ in Equation \eqref{eq: polytope half space},
    \begin{equation}
    \begin{aligned}
   \cF_n(\lambda\Omega)&=\{ (\xi,\eta)\in \Delta_{\lambda\Omega} \mid  L_n(\xi,\eta)=0 \}\\
        &=\{ (\xi,\eta)\in \lambda\Delta_{\Omega} \mid  L_n(\xi,\eta)=0 \}\\
        &=\lambda \{ (\xi,\eta)\in \Delta_{\Omega} \mid  L_n(\xi,\eta)=0 \}\\
        &=\lambda \cF_n(\Omega).
    \end{aligned}
    \end{equation}
 Hence,   
    \begin{equation}
        \begin{aligned}
\delta(\lambda\Omega)&=\delta (\partial \Star(F_0(\lambda\Omega)), F_0(\lambda\Omega))\\
&= \inf_{\substack{x \in \partial \Star(F_0(\lambda\Omega)) \\ y \in F_0(\lambda\Omega)}}  |x-y|\\
&= \inf_{\substack{x \in \partial \Star(F_0(\Omega)) \\ y \in F_0(\Omega)}}  |\lambda x- \lambda y|\\
&=\lambda \inf_{\substack{x \in \partial \Star(F_0(\Omega)) \\ y \in F_0(\Omega)}}  | x-  y|\\
&= \lambda \delta(\Omega)
        \end{aligned}
    \end{equation}
\end{proof}
\begin{lemma}
    $\Sigma_{\Omega_1}=\Sigma_{\Omega_2}$ if $\Omega_1$ and $\Omega_2$
are in the same chamber of $\cP'_g$. 
\end{lemma}

\begin{proof}
  $\Sigma_\Omega$ is the union of cones generated by inward normals to facets. Within a chamber, these inward normals are constant, only the shape of the corresponding facets change.
\end{proof}

\begin{corollary}
$\Sigma_{\lambda \Omega} =\Sigma_\Omega$ for any $\Omega\in \cP'_g$ and any $\lambda>0$. 
\end{corollary}
If we construct $\omega_\Omega$ on $Y_{\tau}^\epsilon$ for some $\epsilon>0$,  then we may define $\omega_{\lambda\Omega}:= \lambda \omega_\Omega$ on 
$Y^\epsilon_{\lambda\Omega + \bi B} = Y^\epsilon_{\tau}$ for any $\lambda>0$ and any $B\in S_g(\bR)$. Therefore, it suffices to construct $\omega_\Omega$ under the assumption that $\delta(\Omega)>0$ is sufficiently large for Proposition \ref{prop:chi_convex} to hold.

From now on, we fix $\Omega \in \cP'_g$ and let
$\cF_n=\cF_n(\Omega)$, $F_n=F_n(\Omega)$. 

\begin{definition}\label{def:U0V0} Let $U_0$ be maximal and $V_0$ sufficiently small with the follow properties. Both are open convex subsets of $M_\bR'\times \bR$ such that
\begin{itemize}
\item $\Star(\cF_0) \subset V_0$, 
\item the closure of $V_0$ is contained in $U_0$,
\item the closure of $U_0$ is compact, and 
\item $\cF_n\cap U_0$ is empty if $\cF_n\cap \Star(\cF_0)$ is empty.
\end{itemize}
\end{definition}

\begin{remark}\label{rem:size_space}
Informally, $V_0$ just barely contains the star of the 0-facet, while $U_0$ additionally contains almost all of each facet touching this star (but does not touch facets further away).
\end{remark}
\begin{definition} 
We choose a $C^\infty$ function $\chi_0:M'_\bR\times \bR \cong \bR^{g+1}\to [0,1]$ such that it is supported on $U_0$ and equals 1 on $V_0$, and it satisfies
 \begin{equation}\label{eq: chi-zero -xi}
        \chi_0(\xi, \eta)= \chi_0(-\xi,\eta).
    \end{equation}
Moreover, when $\delta(\Omega)>0$ is sufficiently large then we may choose $\chi_0$ such that
its $C^2$ norm is bounded by 1. 
\end{definition}

\begin{definition}
For any $n\in N'$, define 
$$
U_n := (\Omega n)\cdot U_0, \quad V_n:= (\Omega n)\cdot V_0
$$
and define $\chi_n: M'_\bR\times \bR \to [0,1]$ by 
$$
\chi_n(\xi,\eta):= \chi_0( -\Omega n\cdot (\xi,\eta)) = \chi_0(\xi-\Omega n, \eta -\kappa(-n) -\langle \xi, n\rangle) 
$$
\end{definition}
\begin{corollary}
    Then 
\begin{itemize}
\item $\Star(\cF_n) \subset V_n$, 
\item the closure of $V_n$ is contained in $U_n$,
\item the closure of $U_n$ is compact,  
\item $\cF_{n'}\cap U_n$ is empty if $\cF_{n'}\cap \Star(\cF_n)$ is empty, 
\item $\chi_n$ is supported on $U_n$ and equals $1$ on $V_n$. 
\end{itemize}
\end{corollary}

\begin{lemma}
For any $n, n'\in N'\cong \bZ^g$,
    \begin{equation}\label{eq: chi translation}
    \chi_n(\xi,\eta)=\chi_{n+n'}\left(\Omega n' \cdot (\xi,\eta)\right),
    \end{equation}
    where the action $\Omega n'\cdot (\xi, \eta)$ is  given by Equation \eqref{eqn:Omega_action}.
    \end{lemma}
\begin{proof}
$$
\chi_{n+n'}(\Omega n' \cdot (\xi,\eta)) =
\chi_0(-\Omega (n+n')\cdot \Omega n'\cdot (\xi,\eta))
=\chi_0(-\Omega n \cdot (\xi,\eta)) = \chi_n(\xi, \eta)
$$
\end{proof}

The following lemma will be used in the proof of Lemma \ref{lem: hamiltonian}.
    \begin{lemma}
    \begin{equation}\label{eq: chi -xi property}
    \chi_n(-\xi,\eta)=\chi_{-n}(\xi, \eta).
    \end{equation}
    \end{lemma}
\begin{proof} Recall that 
$\chi_0(-\xi,\eta)=\chi_0(\xi,\eta)$ and $\kappa(-n)=\kappa(n)$, so 
\[
\chi_n(-\xi,\eta)
=\chi_0(-\xi-\Omega n, \eta-\kappa(-n) +\langle \xi,n\rangle)
=\chi_0(\xi+\Omega n, \eta - \kappa(n) +\langle \xi, n\rangle) = \chi_{-n}(\xi,\eta).
\]
\end{proof}

We define $\tG: \mathring{\Delta}_\Omega \to \bR$ by 
$$
\tG(\xi,\eta) =\sum_{n\in N'} \chi_n(\xi,\eta) L_n(\xi,\eta)
\log L_n(\xi,\eta).
$$
Note that for each $(\xi,\eta) \in \mathring{\Delta}_\Omega$, only finitely many terms on the right hand side are nonzero.

\begin{lemma}
The function $\tG$ is $\bZ^g$-invariant, i.e.
$\tG((\Omega n')\cdot (\xi,\eta)) =\tG(\xi,\eta)$
for any $n'\in N'$.
\end{lemma}
\begin{proof}
\begin{eqnarray*}
\tG((\Omega n')\cdot (\xi,\eta)) 
&=& \sum_{n\in N'} \chi_n(\Omega n' \cdot (\xi,\eta)) 
L_n(\Omega n'\cdot (\xi, \eta)) \log L_n(\Omega  n'\cdot (\xi,\eta)) \\
&=&\sum_{n\in N' } \chi_{n-n'}(\xi,\eta) L_{n-n'}(\xi, \eta) \log
L_{n-n'}(\xi,\eta) = \tG(\xi,\eta). 
\end{eqnarray*}
\end{proof}

Let 
$$
\Psi^{jk} = \frac{\partial^2 \tG}{\partial \xi_j \partial \xi_k}
$$
where $j,k\in \{1,\ldots, g+1\}$. \textcolor{magenta}{The reason we chose $V_n$ above to contain the star of $\cF_n$, and not just $\cF_n$, is so that the bump functions $\chi_n$ are supported on a large enough neighborhood to ensure positive-definiteness of the symplectic form. That is, at a given point $\xi$, enough $\chi_n$ are identically 1 for $\Psi^{jk}(\xi)$ to have a sufficiently positive term relative to other terms, as follows.}

We set up the space where $\chi_n$ vary in order to bound their derivatives. We also show $L_n$ is bounded above and below. This will then sufficiently bound all terms that are potentially not positive definite, and allow us to conclude the symplectic form is  positive definite. That is, coefficients $\Psi^{jk}(\xi,\eta)$ in the symplectic form defined in Equation \eqref{eq:symp_form_total} can be expressed as a sum of two terms for $(\xi,\eta)$ in a convex neighborhood of $\cF_0$
\begin{equation}
    \Psi^{jk}(\xi,\eta) = \sum_{n \in N_0'} \frac{\partial^2 }{\partial \xi_j \partial \xi_k}\left(L_n(\xi,\eta)
\log L_n(\xi,\eta)\right) + \sum_{n \in N_1'} \frac{\partial^2 }{\partial \xi_j \partial \xi_k}\left(\chi_n(\xi,\eta) L_n(\xi,\eta)
\log L_n(\xi,\eta)\right)
\end{equation}
where the first term, over all $n$ such that $\chi_n(\xi,\eta) \equiv 1$, is positive definite by the usual calculation for Guillemin's potential. The second term, with the remaining nonzero $\chi_n$, can be bounded sufficiently small. This will rely on the following lemmas and is proven in Proposition \ref{prop:chi_convex}.

\begin{lemma} 
$\mathcal{I}=\{n \in N' \mid \cF_n \cap \cF_0 \neq \varnothing\}\subset N' \cong \bZ^{g+1}$ is a finite set.
\end{lemma}

\begin{proof}
Let $D(\Omega)$ be the fundamental domain of $\Omega \cdot \bZ^g$, the parallelotope 
$$
D(\Omega)=\{\sum_{j=1}^g t_j v_j : 0\leq t_j \leq 1, v_j = (\Omega_{1j}, \ldots, \Omega_{gj})^T\}.
$$ 
Let 
$$
D_{max} = \sup_{\xi \in D(\Omega)} ||\xi||.
$$
Let 
$$
\Omega_{min} = \inf_{v \in S^g} v^T \Omega v > 0.
$$
Then for $n \neq 0$
$$
\cF_n \cap \cF_0 = \{(\xi,\eta) \mid \eta = \left<n,\xi \right> + \kappa(n) \} \cap \{(\xi,\eta)\mid \eta = 0\} = \{\xi \mid \left<n,\xi \right> = \frac{1}{2}n^T \Omega n\}.
$$
In particular, the distance of the hyperplane to 0 is bounded below, that is
$$
\min_{n \neq 0 \in \bZ^g} \min_{\xi:\left<n,\xi \right> = \frac{1}{2}n^T \Omega n} ||\xi|| = \min_{n\neq 0 \in \bZ^g} \frac{1}{2}\frac{n^T}{|n|}\Omega n \geq \frac{1}{2} |n| \Omega_{min} \geq \frac{1}{2} \Omega_{min}.
$$
Let $N_{max} > 2\frac{D_{max}}{\Omega_{min}}$ so that for $|n|>N_{max}$ we have $\cF_n \cap \cF_0 \ni \xi$ has norm greater than $D_{max}$ and therefore cannot be contained in the fundamental domain. Thus only finitely many faces of the form $\cF_n \cap \cF_0$ are contained in the fundamental domain, and finitely many fundamental domains cover $\cF_0$, and so $|\mathcal{I}|$ must be finite. 
\end{proof}

\begin{lemma} There exist $0<K_1< K_2$ such that
\begin{equation}\label{eq:enough space to bound}
    K_1 \delta(\Omega)<\delta(\partial V_0,\partial U_0) < K_2 \delta(\Omega).
\end{equation}
\end{lemma}

\begin{proof}
    By Definition \ref{def:U0V0}, 
      $$
    \Star(\cF_0) \subset V_0
    $$
    and
  $$
    \cF_{n'}\cap \Star(\cF_0) = \varnothing \implies \cF_{n'}\cap U_0 = \varnothing.
    $$ 
Therefore,
$$
\delta(\partial V_0,\partial U_0) \leq \delta(\partial \Star(\cF_0), \partial \left(\bigcup_{n': \cF_{n'} \cap \Star(\cF_0) = \varnothing} \cF_{n'}\right)).
$$
We can make the LHS arbitrarily close to the RHS by taking the neighborhood $V_0$ to be an arbitrarily small neighborhood of $\Star(\cF_0)$ and $U_0 = \text{int}\left(\bigcup_{n': \cF_{n'} \cap \Star(\cF_0) \neq \varnothing} \cF_{n'}\right)$ which therefore then has the same boundary as the complement. The set $U_0 \backslash V_0$ can therefore be made arbitrarily close to the larger set
$$
U_0 \backslash V_0 \subset \left(\bigcup_{n': \cF_{n'} \in \Star(\cF_0) } \Star(\cF_{n'})\right) \backslash \Star(\cF_0) = \left(\bigcup_{n': \cF_{n'} \in \Star(\cF_0) } \Star(\cF_{n'})\right) \backslash  \left(\bigcup_{n': \cF_{n'} \in \Star(\cF_0) } \cF_{n'}\right)
$$
because these are all the facets touching facets that touch $\cF_0$ (which is $\overline{U_0}$), but that do not touch $\cF_0$ (as those are contained in $V_0$). Thus as $V_0$ shrinks to $\Star(\cF_0)$
$$
\delta(\partial V_0,\partial U_0) \to \min_{\substack{n': \cF_{n'} \cap \Star(\cF_0) \neq \varnothing\\ \cF_{n'} \cap \cF_0 = \varnothing}} \delta(\partial \Star(\cF_{n'}),\cF_{n'})
$$
which we know by Lemma \ref{lem:delta_dist_props},
    $$
  \delta (\Omega) \leq \delta(\partial \Star(\cF_{n'}),\cF_{n'}).
    $$
    So taking for example $K_1=2$, we have $\delta(\partial V_0,\partial U_0) \geq K_1\delta(\Omega)$. 
    
   For the upper bound, a facet has size $\delta$ in the first $g$ coordinates, so size $K_2\delta$ in $(g+1)$-coordinates for a suitable $K_2$.
\end{proof}

\begin{figure}
    \centering
    \includegraphics[width=0.4\linewidth]{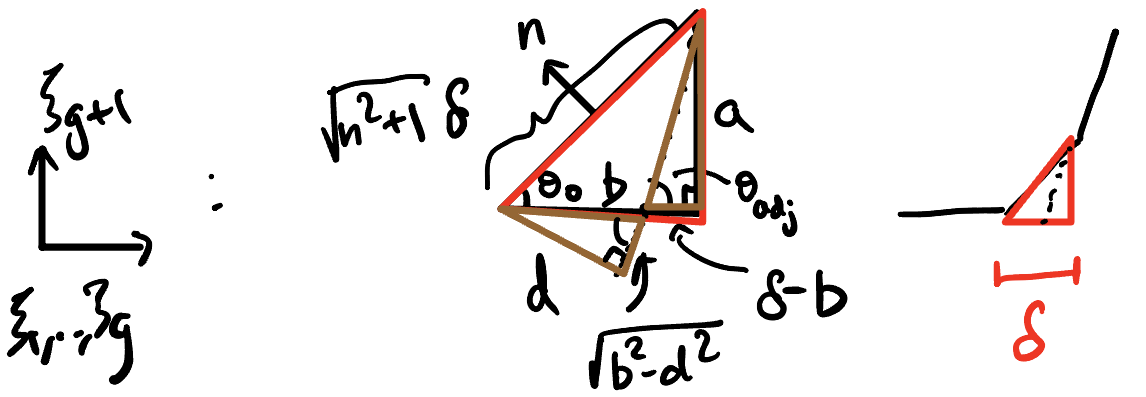}
    \caption{\textcolor{magenta}{Visual}}
    \label{fig:placeholder}
\end{figure}

\begin{lemma}
    $L_n$ is bounded above.
\end{lemma}

\begin{proof}
It is bounded above because only finitely many $n$ are under consideration, those that touch the star of $\mathcal{F}_0$ but are not in the star:
\begin{equation}\label{eq:Ln_upperbound}
    L_n(\xi) \leq \max_{n \in N'} \sup_{\xi \in U_0'} L_n(\xi) =: b_2.
\end{equation}
    
\end{proof}

We next show that $L_n$ is bounded below for $\xi \in U_0'$ and $n \in N'_1$, by showing that   $\text{dist}(U_0',\{\xi: L_n=0\})$ is bounded below. We have 
\begin{equation}
\cF_0 \cap \cF_n = \varnothing \implies L_n(\xi)|_{\cF_0} > 0.    
\end{equation}
As $\cF_0$ is compact, there is a positive minimum achieved. Let
\begin{equation}\label{def:d_space_input}
    d=\min_{\xi \in \cF_0, n \in N'_1} L_n(\xi).
\end{equation}
\begin{lemma}\label{lem:d_lin_in_delta}
    $d$ is linear in $\delta$.
\end{lemma}

\begin{proof}
  Consider the projection 
    $$
    \pi_{\bR^2}: U_0 \backslash V_0 \ni (\xi_1,\ldots,\xi_g,\xi_{g+1}) \mapsto \left(\sqrt{\xi_1^2 + \ldots + \xi_g^2},\xi_{g+1}\right)
    $$
where $K_1 \delta \leq ||\Delta (\xi_1,\ldots,\xi_{g+1})||_{\bR^{g+1}} \leq K_2 \delta$. $\pi_{\bR^2}(\cF_0 \cap \cF_n \cap...)$ is depicted in Figure 1.
    \begin{enumerate}
        \item $a=\Delta \xi_{g+1}$
        \item $d=\text{dist}( \cF_0,\{L_n=0\}) $
        \item $\theta_0 = $ acute angle between $\pi_{\mathbb{R}^2}(\cF_0)$ and $\pi_{\mathbb{R}^2}(\cF_n)$ for $n$ indexing facets in the star of $\mathcal{F}_0$
        \item $\theta_{adj}$ is with a facet adjacent to the star of $\cF_0$
        \item $b=\frac{d}{\sin \theta_{adj}}$
    \end{enumerate}
By right-triangle geometry and similar triangles,
    \begin{equation}
    \begin{aligned}
        \sin \theta_0 & = \frac{a}{\sqrt{n^2+1}\delta}\\
        \qquad \tan \theta_{adj} &= \frac{a}{\delta-b}=\frac{d}{\sqrt{b^2-d^2}}\\
        \implies \delta \sqrt{n^2+1} \sin \theta_0 \cdot \sqrt{\left( \frac{d}{\sin \theta_{adj}}\right)^2-d^2} & = d\left(\delta - \frac{d}{\sin \theta_{adj}}\right)\\
        \implies d&=0, \qquad  \delta \sin \theta_{adj}\left(1 \pm \sin \theta_0 \cot \theta_{adj} \sqrt{n^2+1}\right)
    \end{aligned}
    \end{equation}

    $d \neq 0$ because no two facets have the same inward normal, and it is a distance so can't be negative. Thus
    \begin{equation}
    d= \delta \sin \theta_{adj}\left(1 + \sin \theta_0 \cot \theta_{adj} \sqrt{n^2+1}\right)
    \end{equation}
    and $d$ is linear in $\delta$.
\end{proof}

\begin{lemma}
    $L_n$ is bounded below.
\end{lemma}

\begin{proof} 
By the definition of the $\delta'$-tubular neighborhood before Equation \eqref{eq:tub_nbhd}
\begin{equation}
\text{dist}( \cF_0,\{L_n=0\}) = d \implies \text{dist}(U_0',\{L_n=0\}) \geq d-\delta'   
\end{equation} 
by the triangle inequality and choosing $\delta'<d$. In summary, 
\begin{equation}
 \xi \in U_0', n \in N'_1 \implies   L_n(\xi) > \text{dist}(U_0',\{L_n=0\})\geq d-\delta'.
\end{equation}

As $d$ is a linear function in $\delta$ by Lemma \ref{lem:d_lin_in_delta} we can take $\delta$ sufficiently large that 
\begin{equation}\label{eq:suff_large_delta}
    d -\delta' > n_{\text{max}}\cdot \frac{3 |N'(\xi)|}{C}.
\end{equation}
(The three we chose because if we bound terms with $\chi_n$ by $C/3$ and terms with derivatives of $\chi_n$ by $C/3$, we will be left with $C/3$ which will still be positive definite.) Thus
\begin{equation}\label{eq:Ln_below}
L_n(\xi_1,\ldots,\xi_{g+1}) \geq \frac{n_{max}}{C/(3|N'(\xi)|)}=:b_1.
\end{equation}
\end{proof}

\color{orange}
\begin{proposition}\label{prop:chi_convex}
There exists a convex open neighborhood 
$U'_0$ of $\cF_0$ such that the real symmetric matrix 
$(\Psi^{jk}(\xi,\eta))$ is positive definite 
for $(\xi,\eta)\in U'_0$, that is $\sum_{j,k=1}^{g+1} \Psi^{j,k}(\xi,\eta) v^j v^k>0$ for all $v \neq 0$. 
\end{proposition}
 
 \color{magenta} 
 
\begin{proof}
   Set $\xi_{g+1} = \eta$ and for ease of notation in this proof, let $\xi:=(\xi_1,\ldots,\xi_{g+1})$. Note that if $\cF_n \in \text{Star}(\cF_0)$ is a facet in the star of the zeroth facet, then since $\cF_0 \cap \cF_n  \neq\emptyset$,
   \begin{equation}
       \text{Star}(\cF_n) = \{\cF_{n'} \mid \cF_{n'} \cap \cF_n \neq \emptyset\} \supset \cF_0.
   \end{equation}
   So $\cF_0$ is also contained in the stars of all facets intersecting it. Thus
   \begin{equation}
       \cF_0 \subset \text{Star}(\cF_n) \subset V_n \quad \forall n \text{ s.t. } \cF_0 \cap \cF_n \neq \emptyset.
   \end{equation}
   Let $N'_0$ denote this set of $n \in N'$,
   \begin{equation}
       N'_0 := \{n \in N' \mid \cF_n \cap \cF_0 \neq \emptyset\}.
   \end{equation}
    Let $\delta>\delta' > 0$ define the convex $ \mathcal{N}(\cF_0) = \delta'-\text{tubular neighborhood of $\cF_0$}=\{\xi' \mid \exists \xi \in \cF_0 \text{ s.t.~} |\xi-\xi'| < \delta'\} $ so that        \begin{equation}\label{eq:tub_nbhd}
       U'_0:= \mathcal{N}(\cF_0) \cap \Delta_\Omega \subset \bigcap_{n \in N'_0} V_n
   \end{equation}
   is convex as an intersection of two convex subsets. We show that $\Psi^{jk}(\xi)>0$ at any given point $\xi \in U_0'$.

   We group the nonzero terms in the sum for $\Psi^{jk}(\xi)$ into a positive-definite term and a possibly negative term that can be made sufficiently small so as not to affect the positive-definite term. The positive term, summing over $n \in N'_0$, collects terms that define a positive-definite Guillemin potential on the unbounded polyhedron with finitely many facets \cite{ACL}
   \begin{equation}\label{eq:star_polyt}
       \Delta_{\text{Guill}} :=\bigcap_{n \in N'_0} \{\xi: L_n(\xi) \geq 0\}.
   \end{equation}
   This is because $\chi_n|_{\mathcal{N}(\cF_0)} =1$ which follows from $\mathcal{N}(\cF_0)\subset V_n$ by Equation \eqref{eq:tub_nbhd}. Thus the Legendre transform of
   \begin{equation}\label{eq:star_pot}
       \tG_{\text{Guill}}(\xi) = \sum_{n\in N'_0} L_n(\xi,\eta)
\log L_n(\xi,\eta)
   \end{equation}
   is the standard Guillemin K\"ahler potential for the polytope of Equation \eqref{eq:star_polyt}.  Therefore, the Hessian of Equation \eqref{eq:star_pot} will be positive definite, that is, there exists a fixed constant $C$ such that 
\begin{equation}\label{eq:Guill_Hess}
\sum_{j,k=1}^{g+1} \frac{\dd^2 \tG_{\text{Guill}}}{\dd \xi_j \dd \xi_k}v^j v^k \geq C \qquad   \forall v \in S^g.
\end{equation}   
   
   Next, let
   \begin{equation}\label{eq:N2}
       N'_1:= \{n \in N' \mid \exists \xi \in U_0' \text{ s.t. } \chi_n(\xi) \neq 0,\; n \notin N'_0\}
   \end{equation}
   index the remaining nonzero terms in $\tG(\xi)$ near $\xi$. 
   
   \begin{lemma}
       $N_1'$ is finite.
   \end{lemma}
   
   \begin{proof} there are finitely many $n \in N'$ for which $\cF_0$ intersects the boundary of the star of $\cF_n$ but not $\cF_n$. That is, $\cF_n \cap \cF_m \neq \varnothing$ for some $\cF_m \cap \cF_0 \neq \varnothing$ where $\cF_n \cap \cF_0 = \varnothing$. Therefore, given that $\cF_0 \cap \Star(\cF_n) = \varnothing \implies \cF_0 \cap U_n = \varnothing$, which implies, possibly shrinking $U_0'$ that $U_0' \cap U_n = \varnothing$, there can only be finitely many $n$ such that $U_0' \cap U_n \neq \varnothing$. This is because this implies $\cF_0 \cap \Star(\cF_n) \neq \varnothing$ of which there are finitely many such $n$. 
   
   \end{proof}
   
   Derivatives of these terms can be made sufficiently small so as not to affect the positive-definiteness in Equation \eqref{eq:Guill_Hess}. Let $n \in N_1'$. Recall $L_n= \left<[\xi_1,\ldots,\xi_{g+1}]^T,\nu_n\right> +\kappa(n)$ for $\nu_n$ the inward normal to $\cF_n$. Using that $\dd L_0 / \dd \xi_k = (\nu_n)_k$, the $k$-th coordinate of the inward normal, we find that the $n$th term in $\Psi^{jk}(\xi)$ is  
\begin{equation}\label{eq:chi_Hess}
\begin{aligned}
    \frac{\dd^2}{\dd \xi_j \dd \xi_k}(\chi_n L_n \log L_n)  &= \frac{\dd}{\dd \xi_j}\left(\frac{\dd \chi_n}{\dd \xi_k}L_n \log L_n + \chi_n(\nu_n)_k\log L_n + \chi_n (\nu_n)_k \right)\\
    &=\frac{\dd^2\chi_n}{\dd \xi_j \dd \xi_k} L_n \log L_n + \left(\frac{\dd \chi_n}{\dd \xi_k}(\nu_n)_j + \frac{\dd \chi_n}{\dd \xi_j}(\nu_n)_k \right) \log L_n \\
    &+ \left(\frac{\partial \chi_n}{\partial \xi_k}(\nu_n)_j+ \frac{\partial \chi_n}{\partial \xi_j}(\nu_n)_k\right)+\chi_n\frac{(\nu_n)_k(\nu_n)_j}{L_n}.
\end{aligned}    
\end{equation}

Also define
\begin{equation}\label{eq:max_numer}
n_{\text{max}}:=\text{max}_{n \in N'_1} \{|(\nu_n)_k(\nu_n)_j|\}.
\end{equation}

\begin{enumerate}

\item Given Equation \eqref{eq:enough space to bound}, there is enough space to make the $C^2$-norm of $\chi_n$ sufficiently small.

\item $L_n \leq b_2$ is bounded above by Equation \eqref{eq:Ln_upperbound}. 

\item  $L_n \geq b_1(\delta)$ lower bound can be made sufficiently large by making $\delta$ sufficiently large by Equation \eqref{eq:Ln_below}.

\end{enumerate}

Putting these three together we take choices sufficiently small so that

$$|\frac{\dd^2\chi_n}{\dd \xi_j \dd \xi_k} L_n \log L_n| \leq \epsilon \cdot b_2 \log b_2 < \overline \epsilon := \frac{C/3}{5|N'|}$$

$$|\frac{\dd \chi_n}{\dd \xi_k}(\nu_n)_j| \leq \epsilon \cdot   n_{max} < \overline \epsilon $$

 $$|\frac{\dd \chi_n}{\dd \xi_j}(\nu_n)_k \log L_n| \leq \epsilon \cdot n_{max}  \log b_2 < \overline \epsilon$$
 
 \begin{equation}
\bigg|\sum_{n \in N'(\xi)} \chi_n\frac{(\nu_n)_k(\nu_n)_j}{L_n}\bigg| \leq \sum_{n \in N'(\xi)} \bigg|\chi_n\frac{(\nu_n)_k(\nu_n)_j}{L_n}\bigg| \leq \sum_{n \in N'(\xi)}  \frac{n_{\text{max}}}{d-\delta'} <\sum_{n \in N'(\xi)} \frac{n_{\text{max}}}{n_{\text{max}}\cdot3 |N'(\xi)|/C}=\frac{C}{3}
\end{equation}

by Equation \eqref{eq:suff_large_delta}. Therefore, for $v \in S^g$,
\begin{equation}
\begin{aligned}
\left|\sum_{j,k=1}^{g+1} \Psi^{jk}(\xi)v^jv^k \right| &=\Bigg|\sum_{j,k=1}^{g+1}\left(\Psi^{jk}_{\text{Guill}}(\xi)v^jv^k + \sum_{n \in N'(\xi)}  \frac{\dd^2}{\dd \xi_j \dd \xi_k}(\chi_n L_n \log L_n)v^jv^k\right)\Bigg| \\
& \geq  C -\frac{C}{3}- 5\sum_{N'(\xi)}\frac{C/3}{5|N'|}=\frac{C}{3}>0 
\end{aligned}
\end{equation}
is still positive for $\xi \in U_0'$.

By Equation \eqref{eq: chi translation}, a similar statement can be made for $\chi_n$ and therefore $(\Psi^{jk}(\xi))$ is positive definite for $\xi \in U_0'$.
\end{proof}

Let $U_n' = n \cdot U_0'$.

\color{Cgreen}
Let
$$
\Delta'_\Omega := \bigcup_{n\in N'} U'_n.
$$
Then $\Delta'_\Omega$ is an open neighborhood of 
$\partial \Delta_\Omega = \bigcup_{n\in N'}\cF_n$ in $\Delta_\Omega$ and
$(\Psi^{jk})$ is positive definite on 
$$
\mathring{\Delta}'_\Omega := \mathring{\Delta}_\Omega \cap \Delta'_\Omega.
$$

\color{black}
   
The K\"ahler form $\omega_\Omega$ that we will construct depends on an open cover of $\Delta_\Omega^\epsilon$ that we choose.  For a sufficiently small $\epsilon\in(0,1)$, there exists an open covering $\{ U_n \}_{n\in N'}$ of $\Delta_\Omega^{\epsilon}$
such that each point $p\in \Delta_\Omega^{\epsilon}$ is contained in only finitely many $U_n$'s.  In fact, we can choose the cover that meets the following two criteria.   
\begin{enumerate}
\item Each $U_n$ is a convex open subset of $\Delta_\Omega^{\epsilon}$ that contains exactly one facet $\cF_n$.  If $n'\neq n$ then $ \cF_{n'}\cap U_n$ is nonempty if and only if  
$$
n' \in  \text{adj}(n):= \{n'\in N': \cF_{n'}\text{ is adjacent to }\cF_n \} = \{ n' \in N'\setminus\{ n' \}:  \cF_{n'}\cap \cF_n\neq \emptyset \}.
$$
\item In the interior of each  facet $\cF_n$, there is a nonempty open set that is in the intersection of the sets in
$\{  U_{n'} \}_{ n' \in \mathrm{adj}(n) }$. 
\end{enumerate}
Given an opening covering $\{U_n\}_{n\in N'}$ as described above, fix a refinement that is another opening covering $\{V_n\}_{n\in N'}$ which also satisfies the two criteria listed above.  In addition, each open set $V_n$ is a strict subset of $U_n$ in a way that the complement of $V_n$ in $U_n$ is a compact collar of the boundary $\partial U_n$.

For each $n\in N'$, we choose a non-negative smooth function $\chi_n:\bR^{g+1} \to [0,1]$ such that it is supported on $U_n$ and equals to $1$ on $V_n$.  
\begin{property}\label{property chi} 
We choose $\chi_n$ to satisfy the following four properties.
\begin{enumerate}
    \item The $C^2$ norm of each $\chi_n$ is bounded. 
    \item The functions $\chi_n$ are chosen so that $\widetilde G$ below is convex.
    \item The functions $\chi_n$ are periodic with respect to the $\Omega\bZ^n$ action on $\Delta_\Omega$ in the sense that for any $n, n'\in N'\cong \bZ^g$,
    \begin{equation}\label{eq: chi translation}
    \chi_n(\xi,\eta)=\chi_{n+n'}\left(\Omega n' \cdot (\xi,\eta)\right),
    \end{equation}
    where the action $\Omega n'\cdot (\xi, \eta)$ is given by  given by Equation \eqref{eqn:Omega_action}.
    \item For each $j=1,\ldots, g$, 
    \begin{equation}\label{eq: chi -xi_j property}
        \chi_{(n_1,\ldots, n_g)}(\xi_1,\ldots, \xi_{j-1},-\xi_j, \xi_{j+1},\ldots, \xi_g, \eta)= \chi_{(n_1,\ldots, n_{j-1}, -n_j, n_{j+1}, \ldots, n_g)}(\xi_1,\ldots, \xi_g, \eta).
    \end{equation}
    In particular, 
    \begin{equation}\label{eq: chi -xi property}
    \chi_n(-\xi,\eta)=\chi_{-n}(\xi, \eta).
    \end{equation}
    We will use this property later on in the proof of Lemma \ref{lem: hamiltonian}.
\end{enumerate}
\end{property}

\color{black}

 Then below is a dual K\"{a}hler potential for $\tY_\tau$   
\begin{equation}\label{eqn: KL dual Kahler}
 \widetilde G: \mathring{\Delta}_\Omega^\epsilon \to \bR, \quad \widetilde G(\xi, \eta)= \sum_{n\in N'} \chi_n(\xi, \eta)L_{n}(\xi,\eta)\log L_{n}(\xi,\eta), 
 \end{equation}
defined on the interior $\mathring{\Delta}_\Omega^\epsilon$ of the polyhedron.  As defined, $\tG$ is a finite sum for each fixed $(\xi,\eta)\in \mathring{\Delta}_\Omega^\epsilon$, and that $\widetilde G$ is invariant under the action of $\bT=U(1)^{g+1}$ because the moment polyhedron is fixed under the $\bT$-action.    Here, for  $n\in N'$, we choose $\chi_n$ equivariant and such that $\tG$ is a convex function. Note that here we define the K\"ahler potential via the dual potential in action angle coordinates, versus in \cite{Ca} where the definition is in the complex toric coordinates.  This convexity property is needed in order to obtain the K\"ahler potential $\tF$ below from $\tG$ via Legendre transform.

The Legendre transform of $\widetilde G$ with respect to the moment polyhedron coordinate $(\xi,\eta)$ gives the K\"ahler potential $F(\rho)$. 
 We can do so locally on convex subsets, e.g. over each $U_n$.    More precisely, \textcolor{red}{because our symplectic form is constructed from $\partial \overline{\partial}$ of a $\mathbb{T}$-invariant K\"ahler potential, taking the Legendre transform of $\xi_j = \frac{\partial \tilde F}{\dd \rho_j}$ we find the $\rho_j$ defined above, from the norm of the complex coordinate on which $\mathbb{T}$ acts, can also be interpreted as} 
\begin{equation}
\begin{aligned}
&\begin{dcases} \rho_j = \frac{\partial \tG}{\partial \xi_j},  &  j=1,\ldots, g, \\  \rho_{g+1}=\frac{\partial \tG}{\partial \eta}, & \end{dcases} \\ 
&\Rightarrow \rho =
  \frac{1}{2} \sum_{n\in N'} \chi_n(\xi, \eta) \big(\nu_n \log L_n(\xi, \eta)+\nu_n \big) + \nabla \chi_n(\xi,\eta) L_n(\xi,\eta)\log L_n(\xi, \eta).
  \end{aligned}
 \end{equation}
Then the K\"ahler potential is 
\begin{equation}
\begin{aligned}
\widetilde F(\rho)&= \langle \rho, (\xi,\eta)\rangle -\tG \\
&= -\frac{1}{2} \displaystyle \sum \limits_{n \in N'} \chi_n(\xi, \eta) \bigg(\kappa(n) \log L_n(\xi, \eta)- L_n(\xi, \eta)-\kappa(n) \bigg)+\bigl \langle  \nabla \chi_n(\xi,\eta), (\xi,\eta)  \bigr\rangle  L_n(\xi,\eta)\log L_n(\xi,\eta).
\end{aligned}
\end{equation}
Note that $\tF$ is a function of $\rho$, even though we have explicitly expressed it as a function of $(\xi,\eta)$, which are in turn functions of $\rho$ even though it is not always possible to find a way to explicitly express $(\xi, \eta)$ in terms of $\rho$. The two functions $\tF$ and $\tG$ are dual to each other in the sense that the inverse map of the diffeomorphism 
 \begin{equation}\label{eq:partialF_momentmap}
\bR^{g+1} \longrightarrow \mathring{\Delta}_\Omega, \quad \rho \mapsto  (\xi,\eta)=\left( \frac{\partial \tF}{\partial \rho_1} (\rho), \ldots, \frac{\partial \tF}{\partial \rho_g}(\rho),
\frac{\partial \tF}{\partial \rho_{g+1}}(\rho) \right)
\end{equation}
is
\begin{equation}\label{eq: xi to rho}
\mathring{\Delta}_\Omega \longrightarrow \bR^{g+1},\quad (\xi,\eta) \mapsto  \rho=\left( \frac{\partial \tG}{\partial\xi_1} (\xi,\eta), \cdots  \frac{\partial \tG}{\partial\xi_g}(\xi,\eta)  , \frac{\partial \tG}{\partial \eta}(\xi, \eta) \right).
\end{equation} 
Let 
\begin{equation}
\Psi_{jk}=\frac{\partial \xi_j}{\partial \rho_k}= \frac{\partial^2 \tF}{\partial \rho_j \partial \rho_k}
\end{equation}

and 
\begin{equation}\label{eq:Psi_upper}
 \Psi^{jk}=\frac{\partial \rho_j}{\partial \xi_k}=  \frac{\partial^2 \tG}{\partial \xi_j \partial \xi_k},
 \end{equation}

where $j,k\in \{1,\ldots,g+1\}$, then $\Psi_{jk}$ and $\Psi^{jk}$ are inverse matrices.  In the above formula, for convenience we are using the notation $\xi_{g+1}:=\eta$.  Later on we will also often use the notation $\Psi^{\eta k}:=\Psi^{g+1,k}$, $\Psi^{j\eta}:=\Psi^{j, g+1}$, and $\Psi^{\eta\eta}=\Psi^{g+1,g+1}$, and similarly for $\Psi_{\eta k}$, $\Psi_{j\eta},$ and $\Psi_{\eta\eta}$.  The above diffeomorphism $(\xi,\eta)\mapsto \rho$ is equivariant with respect to the $\bZ^g$ action on $\rho$ given by Equation \eqref{eq: Zg action on Log} and that on $(\xi,\eta)$ given by Equation \eqref{eqn:Omega_action}.

 The coordinates $u=(u_1,\ldots,u_{g+1})$, where $u_k=\rho_k+i\theta_k$ for $k=1,\ldots,g+1$, are the complex coordinates on the Lie algebra of the torus $\bT_\bC=(\bC^*)^{g+1}$ acting on $\tY_\tau$.   We denote by $t=(t_1=e^{2\pi u_1}, \ldots, t_{g+1}=e^{2\pi u_{g+1}})$ the complex toric coordinates on 
 $\bT_\bC$, same as in Equation \eqref{eq: t and u}.  The $\bT$-invariant K\"ahler form on $\tY_\tau$ is 
 \begin{equation}\label{eq:symp_form_total}
\omega_\Omega = \sum_{j,k=1}^{g+1} \Psi_{jk} d\rho_j\wedge d\theta_k 
= \frac{i}{2} \sum_{j,k=1}^{g+1}\Psi_{jk} du_j\wedge d\bar{u}_k  
=\sum_{j=1}^{g+1} d\xi_j \wedge d\theta_j.
\end{equation}
The Riemannian metric defined by $\omega_\tau$ and the complex structure is
 \begin{equation}
g_\Omega = \sum_{j,k=1}^{g+1} \Psi_{jk}  (d\rho_j d\rho_k + d\theta_j d\theta_k)= 
 \sum_{j,k=1}^{g+1} \Psi^{jk} d\xi_j d\xi_k 
 + \sum_{j,k=1}^{g+1}\Psi_{jk} d\theta_j d\theta_k.
\end{equation}

Recall that $\Omega \bZ^g$ acts on $M'_\bR\times \bR$ according to Equation \eqref{eqn:Omega_action}. By Lemma \ref{translate-facet}, the $\Omega \bZ^g$-action on $M_\bR$ preserves $\Delta_\Omega$. We have $\Delta_\Omega/\Omega \bZ^g\cong T_\Omega \times [0,\infty)$, where $T_\Omega = M'_\bR/\Omega\bZ^g$. Furthermore, because the $L_n$'s and the $\chi_n$'s satisfy the periodicity property as stated in Equations \eqref{translate-L} and \eqref{eq: chi translation}, the dual K\"ahler potential $\widetilde G$ defined in Equation \eqref{eqn: KL dual Kahler} is invariant under this $\Omega \bZ^g$-action.  Hence $\widetilde G$ descends to the quotient $\Delta_\Omega^\epsilon/\Omega\bZ^g$ as a $\bT$-invariant K\"ahler potential on $Y_\tau:=Y^\epsilon_\tau=\tY^\epsilon_\tau/\bZ^g$.  Consequently, the K\"ahler form $\omega_\Omega$ and the Riemannian metric $g_\Omega$ also descend to $Y_\tau$, and we keep the same notation.  \textcolor{red}{Note that $\eta$ is only defined locally because the $\bT$-action isn't globally defined on $Y_\tau$.}

Recall that on the open torus $\bT_\bC$, the superpotential is  $v_0(t)=t_{g+1}$ in the complex toric coordinate $t$.  In the action-angle coordinates $(\xi,\eta, \theta,\theta_\eta)$, the superpotential is
\begin{equation}\label{eq: v}
v_0: Y_\tau\to \bC, \quad v_0(\xi_1,\ldots,\xi_g, \eta, \theta_1, \ldots,\theta_g, \theta_\eta)=t_{g+1}=e^{2\pi(\rho_\eta+i\theta_\eta)}=\exp\left(2\pi \frac{\partial \tG}{\partial \eta}(\xi, \eta) \right)e^{2\pi i\theta_\eta}.
\end{equation}
Let $(r_w, \theta_w)$ be the polar coordinate on the base $\bC$.  For any fixed $(r_w,\theta_w) \in \bC\backslash\{0\}$ in the base, the fiber above it is smooth and  given by
\begin{equation}\label{eq: fiber}
F_{(r_w, \theta_w)}=v_0^{-1}(r_w,\theta_w)=\left\{\left(\xi_1,\ldots,  \xi_g,\eta, \theta_1, \ldots, \theta_g,\theta_\eta\right) \mid  \exp\left(2\pi \frac{\partial \tG}{\partial \eta}(\xi, \eta) \right)=r_w, \theta_\eta=\theta_w\right\}.
\end{equation}
So in this fiber, $\eta$ can be expressed in terms of  $\xi$ and $\theta_\eta$ is a constant.  So we can use the $(\xi_1, \ldots, \xi_g, \theta_1, \ldots \theta_g)$ as coordinates on this  fiber.  The symplectic form $\omega_\Omega$ on $Y_\tau$ restricted to a generic fiber is then
 \begin{equation}\label{eq: fiber symplectic form}
 (\iota_F)^*\omega_\Omega=\sum_{k=1}^g d\xi_k\wedge d\theta_k=\sum_{j,k=1}^g\Omega_{jk}dr_j\wedge d\theta_k,
 \end{equation}
 where  $r$ is a  coordinate given by $\xi=\Omega r$ as introduced in Equation \eqref{eq: notation z, xi, phi, r} and $\iota_F: F_{(r_w,\theta_w)}\hookrightarrow Y_\tau$ is the inclusion of a generic fiber in $Y_\tau$.  That is, each generic fiber is a $T^{2g}$, equipped with the symplectic form in Equation \eqref{eq: fiber symplectic form}.

\subsection{The B-field}\label{sec:Bfield} 
 There are $g(g+1)/2$ complex K\"ahler parameters from the choice of $\tau \in \cH_g$, however with the K\"ahler form $\omega_\Omega$ only the choice of $\Omega$ is used in Equation \eqref{eqn: KL dual Kahler} and subsequent calculations. There are $g(g+1)/2$ real parameters for $\Omega$, so we need to complexify $\omega_\Omega$ to match the number of parameters on the B-side. We do this with a B-field. Although mathematically the B-field can be thought of as complexifying the symplectic form so that the number of real symplectic parameters is $g(g+1)$, matching with the $g(g+1)$ parameters on the B-side, geometrically it is not related to the moment polytope. Only the imaginary part $\Omega$ of $\tau$ contributes to the construction of $Y_\tau$ as a complex manifold and the K\"ahler form $\omega_\Omega$ on $Y_\tau$. The real part $B$ of $\tau$ contributes to the B-field $\omega_B$, which is a closed real 2-form on $Y_\tau$, that together with $\omega_\Omega$ form the complexified K\"ahler form $\omega_\tau$ on $Y_\tau$. A B-field is not present in \cite{Ca} as Equation \eqref{eq:1param} is purely imaginary.

 Let $\Omega^1, \ldots, \Omega^{g(g+1)/2}$ be real symmetric positive definite $g\times g$ matrices such that
$\{ \Omega^1,\ldots, \Omega^{g(g+1)/2} \}$ is a basis 
of the real vector space $S_g(\bR)\cong \bR^{g(g+1)/2}$. 
For each $k\in \{1,\ldots, g(g+1)/2\}$, the construction in Section \ref{sec: kahler tilde Y} produces a K\"{a}hler form $\tilde{\omega}_{\Omega^k}$ on  $\tY^{\epsilon_k}$ and $\omega_{\Omega^k}$ on $Y^{\epsilon_k} = \tY^{\epsilon_k}/\bZ^g$ for some $\epsilon_k>0$. Let $\epsilon := \min\{\epsilon_1,\ldots,\epsilon_{g(g+1)/2}\}>0$. Any $B\in S_g(\bR)$ can be uniquely written as
$$
B =\sum_{k=1}^{g(g+1)/2}c_k \Omega^k
$$
where $c_k\in \bR$. We define a 2-form $\tilde{\omega}_B$ on $\tY^\epsilon$ by 
$$
\tilde{\omega}_B := \sum_{k=1}^{g(g+1)/2} c_k \tilde{\omega}_{\Omega^k}.
$$
Then $\tilde{\omega}_B$ is a $\bT$-invariant and $\bZ^g$-invariant closed 2-form
on $\tY^\epsilon$ because each $\tilde{\omega}_{\Omega^k}$ is, and it descends
to a $\bT'$-invariant closed 2-form 
$$
\omega_B := \sum_{k=1}^{g(g+1)/2} c_k \omega_{\Omega^k}
$$
on $Y^\epsilon$.

In particular, by Equation \eqref{eq: fiber symplectic form},
\begin{equation}\label{eq: fiber B-field}
    (\iota_F)^*\omega_B = \sum_{k=1}^{g(g+1)/2} c_k (\iota_F)^*\omega_{\Omega^k}= \sum_{k=1}^{g(g+1)/2} c_k \sum_{j,l=1}^g \Omega^k_{jl} dr_j \wedge d\theta_l =\sum_{j,l=1}^g B_{jl} dr_j \wedge d \theta_l.
\end{equation}

\begin{lemma}\label{lem:Bfield_mom_map}
Given a $\bT=U(1)^g$-invariant B-field $\omega_B$ on $Y_\tau$, we can define a ``complexified" moment map  on $\widetilde Y_\tau$ as
\begin{equation}
\begin{aligned}
    \xi^\bC & := \xi^{\mathbf{B}} + i\xi\\
    \eta^\bC & := \eta^{\mathbf{B}} + i\eta
\end{aligned}
\end{equation}
where $(\xi^{\mathbf{B}}, \eta^{\mathbf{B}})$ is a moment map on  $\widetilde Y_\tau$ with respect to $\omega_B$.
\end{lemma}
\begin{proof}      Recall that $(\xi_1,\ldots,\xi_g,\eta)$ are the moment map coordinates on $\widetilde Y_\tau$ for the $\bT$-action which leaves $\omega_\Omega$ invariant.   Similarly, we would have moment map coordinates $(\xi_1^{\mathbf{B}},\ldots \xi_g^{\mathbf B}, \eta^{\mathbf B})$ with respect to $\omega_B$ for the $\bT$-action. The superscript $\bC$ notation is motivated by thinking of these as complexifying the moment map because they are like the imaginary part. Recall that for the basis $\frac{\partial}{\partial \theta_j} \in \text{Lie}(\bT)$, $j=1,\ldots, g+1$, we have the induced infinitesimal action $X_{\dd/ \dd \theta_j}$, and since $\omega_B$ is $\bT$-equivariant and closed, we can take the Lie derivative and use Cartan's formula to see that
\begin{equation}
    \mathcal{L}_{X_{\dd/ \dd \theta_j}} \omega_B = 0= d \iota_{X_{\dd/ \dd \theta_j}} \omega_B + \iota_{X_{\dd/ \dd \theta_j}} \cancel{d\omega_B};
\end{equation}
therefore, $\iota_{X_{\dd/ \dd \theta_j}} \omega_B$ is closed, so it is also exact  on the simply-connected universal cover $\widetilde{Y}_\tau$. In other words, by the theory of equivariant cohomology, there exist functions $\xi_j^{\bB}$, $\eta^{\mathbf{B}}$ on $\widetilde{Y}_\tau$ satisfying:
\begin{equation}
    \iota_{\dd/\dd \theta_j} \omega_B =: d \xi_j^{\bB} \text{ for } j=1,\ldots, g, \text{ and } \iota_{\dd / \dd \theta_\eta} \omega_B =: d \eta^{\mathbf{B}}.
\end{equation}
\end{proof}

\color{black}
Recall \cite{Delzant} that a toric manifold, an effective half-dimensional torus action, and a torus-invariant symplectic form are uniquely determined by a Delzant polytope up to equivariant symplectomorphism. In \cite{KT93} they extend this to an analogous result for degenerate 2-forms, which involves a ``presymplectic form" and a ``twisted polytope." Thus we can use the B-field
\begin{equation}
    \omega_B = d \xi_1^{\mathbf{B}}\wedge d \theta_1 +\ldots + d \xi_g^{\mathbf{B}}\wedge d\theta_g + d \eta^{\mathbf{B}} \wedge d \theta_\eta
\end{equation}
and choose an equivariant lifting so that the twisted moment polytope with the B-field has $(n_1,\ldots,n_g)$ facet described by
\begin{equation}\label{eq:Bfield_polyt}
    \mathcal{F}_{n_1,\ldots,n_g}^{B} =\left( \begin{matrix} \xi_1^{\mathbf{B}}\\ \ldots \\ \xi_g^{\mathbf{B}} \\ \eta^{\mathbf{B}}\end{matrix}\right) \cdot \nu_n + \frac{1}{2}\sum_{j,k=1}^g n_j B_{jk} n_k = 0
\end{equation}
and is an intersection of half spaces 
 \begin{equation} \label{eq: B polytope half space}
\Delta^{B}_{\widetilde Y_\tau}:=\bigcap_{n \in \bZ^g} \left\{(\xi^{\mathbf{B}}, \eta^{\mathbf{B}})\in \bR^{g+1} \mid  L_n^{B}(\xi^{\mathbf{B}},\eta^{\mathbf{B}}):=\langle (\xi^{\mathbf{B}}, \eta^{\mathbf{B}}), \nu_n\rangle+\frac{1}{2}n^T Bn\geq 0\right\}.
\end{equation}
Adding $i\omega_B$ to $\omega_\Omega$ is, equivalently, complexifying the K\"ahler parameters $q_j$, so they now have a nonzero phase. The B-field is needed to mirror the full parameter space of theta divisors (those with parameter $\tau = B+i\Omega$).

\section{Fukaya category of \texorpdfstring{$(Y_\tau,v_0)$}{(Y, v\_0)}}  \label{sec:fuk of Y}

In this section we set up a subcategory of the Donaldson-Fukaya-Seidel (DFS) category for the mirror Landau-Ginzburg model $(Y_\tau,v_0)$.  In Section \ref{sec: fiber hms}, we give a brief review of the Fukaya category of a generic fiber of the fibration $v_0: Y_\tau\to \bC$.  A generic fiber is diffeomorphic to $T^{2g}$ equipped with a symplectic form and a B-field inherited from those on  $Y_\tau$, and we will also review homological mirror symmetry between that and its complex mirror, which is $V_\tau$.   The Fukaya category and HMS of the fiber $T^{2g}$ will be used extensively for our study of the Fukaya category of $(Y_\tau, v_0)$ and its HMS because the symplectic parallel transport of Lagrangians in the fiber gives Lagrangian submanifolds in the total space $Y_\tau$.  We discuss    the symplectic parallel transport for the symplectic fibration $v_0:Y\to \bC$ in Section \ref{sec: pt and monodromy}.  In that subsection, we will also discuss the monodromy around the singular fiber, which is parallel transport around a loop in the base enclosing the critical point $0\in \bC$.  Understanding the monodromy will be useful later on when computing the differential on the Floer complexes.  In Sections \ref{sec: objects in Y} and \ref{sec:Fuk_Y}, we define the objects, morphisms, and compositions in the  Donaldson-Fukaya-Seidel category of $(Y_\tau,v_0)$. 

\subsection{Fukaya category of the fiber \texorpdfstring{$T^{2g}$}{T2g} and HMS for abelian varieties}\label{sec: fiber hms}
As we pointed out in Equation \eqref{eq: generic fiber product elliptic curve},  any generic fiber, i.e. a fiber $v^{-1}_0(q)$ where $q\in \bC\backslash \{0\}$, is diffeomorphic to the torus $T^{2g}$ equipped with the following complexified symplectic form
\begin{equation}\label{eq: fiber kahler}
\omega_\tau'=\omega_B'+i\omega_\Omega', \quad \omega_\Omega'=\sum_{j,k=1}^g\Omega_{jk}dr_j\wedge d\theta_k, \quad \omega_B'= \sum_{j,k=1}^gB_{jk}dr_j\wedge d\theta_k, \quad \tau=B+i\Omega \in \cH_g,
\end{equation}
where the real symplectic form \textcolor{Cgreen}{$\omega_\Omega':=\iota_F^*\omega_\Omega$} was provided in Equation \eqref{eq: fiber symplectic form} and the B-field \textcolor{Cgreen}{$\omega_B':=\iota_F^*\omega_B$} was introduced in Equation \eqref{eq: fiber B-field}.   Homological mirror symmetry with the symplectic side being $(T^{2g}, \omega_\tau')$ and the complex side being the abelian variety $V_\tau$ is studied in \cite{Fuk02} and \cite{ACLLc}.  In this subsection, we give a summary of the relevant facts and notations that will be used later on in this paper  (we will mostly follow  \cite{ACLLc}).

Given any $\sk\in \bZ$ and $[z=a+\tau b]\in V_\tau^+$ with $a,b\in \bR^g$, define the object
\begin{equation}
    \hat \ell_{\sk, [z]}:=(\ell_{\sk, b}, \varepsilon_{\sk, a}),
\end{equation}
where 
\begin{equation}\label{eq:ell_kb_definition}
  \ell_{\bk, b}:=\left\{ (r, \theta)\in \bR^{2g}/\bZ^{2g}\mid \theta \equiv b -\sk r \right\}, \text{ and denote by }\ell_\sk:=\ell_{\sk,0},
\end{equation}
 is the affine Lagrangian $\ell_{\bk, b}$ with slope $-\bk$ and shift $b$  in  $(T^{2g}, \omega'_\Omega)$.  The notation $\equiv$ means modulo $\bZ^g$.   The trivial line bundle 
$\varepsilon_{\sk,a}:=\ell_{\sk,b}\times \bC$  on $\ell_{\sk, b}$ is equipped with a flat  $U(1)$-connection 
\begin{equation}\label{eq: flat U(1) connection}
\nabla_{\sk,a} = d+2\pi i adr,
\end{equation} 
with 
\begin{equation}\label{eq: c_k,a}
c_{\sk,a}=2\pi i adr
\end{equation}
denoting the connection 1-form on $\ell_{\sk,b}$.
In addition, define the object
\begin{equation}
    \hat \ell_{\infty, [z]}:=(\ell_{\infty, b}, \varepsilon_{\infty,a}),
\end{equation}
where 
\begin{equation}\label{eq:ell_inftyb}
    \ell_{\infty,b}=\{(r,\theta)\in \bR^{2g}/\bZ^{2g} \mid r\equiv b\}
\end{equation}
is an affine Lagrangian in $(T^{2g}, \omega_\Omega')$ and 
$\varepsilon_{\infty, a}:=\ell_{\infty,b}\times \bC$
is the trivial line bundle on $\ell_{\infty, b}$ equipped with a flat $U(1)$-connection 
\begin{equation}\label{eq: flat U(1) connection vertical}
\nabla_{\infty, a} = d+2\pi i ad\theta,
\end{equation} 
with 
\begin{equation}\label{eq: c_infty,a}
c_{\infty,a}=2\pi i ad\theta
\end{equation}
denoting the connection 1-form on $\ell_{\infty,b}$.

Note that
the Lagrangians $\ell_{\sk,b}$ and $\ell_{\infty, b}$ depend only on the class $[b]=b+\bZ^g \in \bR^g/\bZ^g=(\bR/\bZ)^g$.  Also note that we have defined $(r,\theta)$ as coordinates on $\bR^{2g}$, though here we use the same notation to denote their equivalence classes in $\bR^{2g}/\bZ^{2g}$.  The gauge equivalence class of $\nabla_{\sk,a}$ and $\nabla_{\infty,a}$ depend only on the class $[a]\in a+\bZ^g\in \bR^g/\bZ^g=(\bR/\bZ)^g$.

\begin{definition}\label{def: Fuk T aff}
Let $\Fuk_{\aff}(T^{2g},\omega_\tau')$ be the category consisting objects of the form $\hat \ell[j]=(\ell, \varepsilon)[j]$, were $\ell$ is an affine Lagrangians in $(T^{2g},\omega_\tau')$, $\varepsilon:=\ell\times \bC$ is the trivial line bundle on $\ell$ equipped with flat $U(1)$-connection, and $j\in\bZ$ is a shift in grading. Between two objects, their morphism  
$\Hom(\hat{\ell}[j], \hat{\ell}'[j']) = HF^*(\hat{\ell}, \hat{\ell}')[j'-j]$ is given by the Lagrangian  Floer cohomology group with $\bC$ coefficients. 
\end{definition}
\begin{definition}
Let $\cA_\tau'$ be the full subcategory of $\Fuk_{\aff}(T^{2g},\omega_\tau')$ whose objects
are  $\hat{\ell}_{\bk,[z]}[j]$ for all $\bk, j\in \bZ$ and $[z]\in V_\tau^+$.
\end{definition}

Homological mirror symmetry between the complex manifold $V_\tau$ and the symplectic manifold $(T^{2g},\omega_\tau')$ can then be stated in the theorem below in terms of the equivalence of the categories $\cA_\tau'$ and $\cB_\tau'$ (introduced in Definition \ref{def: category B'}).
\begin{theorem}[HMS at the cohomological level]\label{thm: HMS V} For every $\tau\in \cH$, we have an equivalence of categories given by the mirror functor 
$$
\Mir'_\tau: \cA_\tau' \lra \cB'_\tau.
$$
On objects, $\Mir'_\tau$ sends $\hat{\ell}_{\sk, [z]}[j]$ to $\cL_{\sk, [z]}[j]$, for $\sk, j\in \bZ$ and $[z]\in V_\tau^+$. At the first order, $\Mir'_\tau$ is an isomorphism 
\begin{equation}\label{eq: morphisms in A' and B'}
{\Mir'_\tau}^{(1)}: HF^*(\hat\ell_{\sk_1, [z_1]}, \hat \ell_{\sk_2,[z_2]})\xrightarrow{\ \cong\ } \Ext^*(\cL_{\sk_1,[z_1]}, \cL_{\sk_2, [z_2]})=H^*(V_\tau, \cL_{\sk_2-\sk_1, [z_2-z_1]}),
\end{equation}
for any $\sk_1,\sk_2\in \bZ$ and $[z_1], [z_2]\in V_\tau^+$.
Furthermore, the product structures match under $\Mir_\tau$, i.e.  
\begin{equation} \label{eq: Mir' product}
\Mir'_\tau \circ \mu^2_{\cA_\tau'} = \mu^2_{\cB_\tau'} \circ \Mir'_\tau.
\end{equation}
\end{theorem}
The following commutative diagram is an equivalent way of writing Equation \eqref{eq: Mir' product}
\begin{equation}\label{eq: Mir' commutative diagram}
\begin{tikzcd}
 CF^{j_2}(\hat \ell_{\sk_2,[z_2]},\hat \ell_{\sk_3,[z_3]}) \otimes CF^{j_1}(\hat \ell_{\sk_1,[z_1]},\hat \ell_{\sk_2,[z_2]}) \arrow[r, "\mu_2"]\arrow[d, "{\Mir'_\tau}^{(1)}\otimes {\Mir'_\tau}^{(1)}"'] & CF^{j_1+j_2}(\hat \ell_{\sk_1,[z_1]},\hat \ell_{\sk_3,[z_3]})\arrow[d,"{\Mir'_\tau}^{(1)}"] \\
 \Ext^{j_2}(\cL_{\sk_2,[z_2]},\cL_{\sk_3,[z_3]}) \otimes \Ext^{j_1}(\cL_{\sk_1,[z_1]},\cL_{\sk_2,[z_2]}) \arrow[r, "\otimes"]& \Ext^{j_1+j_2}(\cL_{\sk_1,[z_1]},\cL_{\sk_3,[z_3]})
 \end{tikzcd}
 \end{equation}
 between any triples of objects.

 The morphism groups in Equation \eqref{eq: morphisms in A' and B'} on both sides are equal to the formula given in Equation \eqref{eq: mor in B'}.  In Section \ref{sec: line bundle in V}, we described the generators of $\Ext^*(\cL_{\sk_1,[z_1]}, \cL_{\sk_2, [z_2]})$.  Now we describe the generators of $HF^*(\hat\ell_{\sk_1, [z_1]}, \hat \ell_{\sk_2,[z_2]})$ when $\sk_1\neq \sk_2$.  In this case, suppose $[z_1=a_1+\tau b_1]$ and $[z_2=a_2+\tau b_2]$, the Lagrangians $\ell_{\sk_1,b_1}$ and $\ell_{\sk_2,b_2}$ intersect transversely at $|\sk_2-\sk_1|^g$ points given by
\begin{equation}
\ell_{\sk_1,b_1} \cap \ell_{\sk_2,b_2} = \left\{ p_{\sk_1,b_1, \sk_2, b_2}(\lambda_{\sk_1, \sk_2}): \lambda_{\sk_1,\sk_2}\in\{1,\ldots, |\sk_2-\sk_1|\}^g  \right\}, 
\end{equation}
where 
\begin{equation}\label{eq:T4_Lag_intersec}
p_{\sk_1, b_1 \sk_2,b_2}(\lambda_{\sk_1,\sk_2}) =\left(r\equiv \frac{\lambda_{\sk_1,\sk_2} + b_2-b_1}{\sk_2-\sk_1},\quad \theta\equiv \frac{-\sk_1\lambda_{\sk_1,\sk_2}  + \sk_2 b_1 -\sk_1 b_2}{\sk_2-\sk_1}\right)\in \bR^{2g}/\bZ^{2g}.
\end{equation}
These intersection points are the generators of the Floer cohomology complexes, which is equal to the Floer cohomology groups, because the differential on the Floer complexes are zero as the two Lagrangians don't bound any holomorphic bigon. A  $\bZ$-grading can be defined on $CF^*(\hat{\ell}_{\sk_1,[z_1]}, \hat{\ell}_{\sk_2,[z_2]})$, and the degree of a generator is computed in \cite[Example 4.6]{ACLLb} to be 0 if $\sk_1 <\sk_2$, and $g$  if $\sk_1>\sk_2$.  More precisely, the Floer cohomology groups and complexes are vector spaces
\begin{equation}
\begin{aligned}
HF^w(\hat{\ell}_{\sk_1,[z_1]}, \hat{\ell}_{\sk_2,[z_2]})&=CF^w(\hat{\ell}_{\sk_1,[z_1]}, \hat{\ell}_{\sk_2,[z_2]}) \\
&=\bigoplus_{\substack{p\in \ell_{\sk_1,b_1} \cap \ell_{\sk_2,b_2}\\ \deg(p)=w}}  \Hom( (\varepsilon_{\sk_1,a_1})_p, (\varepsilon_{\sk_2,a_2})_p)\\
&=\bC^{|\sk_2-\sk_1|^g} \textup{if $\sk_2 > \sk_1 $ and $w=0$, or if $\sk_2 < \sk_1$ and $w=g$},
\end{aligned}
\end{equation}
where $\Hom((\varepsilon_{a_1})_p, (\varepsilon_{a_2})_p) \cong\bC$ is the space of complex  linear maps from  $(\varepsilon_{a_1})_p$ to $(\varepsilon_{a_2})_p$.

 \subsection{Symplectic parallel transport for the fibration \texorpdfstring{$v_0:Y_\tau\to\bC$}{v\_0: Y--> C} and monodromy} \label{sec: pt and monodromy}

 To construct Lagrangians in $Y_\tau$, we will take Lagrangians in a fiber of the symplectic fibration $v_0:Y_\tau \to \bC$, and parallel transport it along a curve in the base to swipe out a Lagrangian in the total space $Y_\tau$. 
Let us first understand parallel transport better. 
\subsubsection{Symplectic parallel transport}

We will work with the angle-action coordinates $((\xi,\eta), \theta)$ on $Y_\tau$, where  $\xi=(\xi_1,\ldots,\xi_g)$ and $\theta=(\theta_1,\ldots, \theta_g, \theta_\eta)$.  For any symplectic fibration $v_0: Y_\tau\to \bC$, the symplectic horizontal distribution $H_{((\xi,\eta), \theta)}\subset T_{((\xi,\eta),\theta)}Y_\tau$ of $v_0$ at each $((\xi,\eta),\theta)\in F_p=v_0^{-1}(p)$ is the symplectic orthogonal to $T_{((\xi,\eta),\theta)}F_p$, i.e.   $\omega(H_{((\xi,\eta),\theta)}, T_{((\xi,\eta),\theta)}F_p)=0$.  The horizontal lift of a vector $u\in T_p\bC$ is the unique vector $u^\sharp\in H_{((\xi,\eta),\theta)}$ such that $dv_0(u^\sharp)=u$. Given two points $p_0, p_1\in \bC$ in the base and a path $\gamma:[t_0,t_1]\to \bC$ between them, i.e. $\gamma(t_0)=p_0$ and $\gamma(t_1)=p_1$, we get the symplectic  parallel transport map  
\begin{equation}\label{MonoPhi}
\Phi_\gamma:F_{p_0}\to F_{p_1}
\end{equation} 
by following the horizontal lifts of the tangent vectors along $\gamma$.  We denote the intermediate maps along the way  by $\Phi_\gamma^t: F_{p_0}\to F_{\gamma(t)}$ for $t\in [t_0,t_1]$. 

It is well known that $\Phi_\gamma$ is a symplectomorphism for any symplectic fibration.  (For a very brief proof sketch of this fact, for each fixed point on the path, denote by $\gamma'$ the tangent vector along $\gamma$, and $\widetilde \gamma'$ its horizontal lift.  Then the Lie derivative of $\omega$ along $\widetilde \gamma'$ is $\mathcal L_{\widetilde\gamma'}\omega=d\iota_{\widetilde\gamma'}\omega+\iota_{\widetilde\gamma'}d\omega=d(\iota_{\widetilde \gamma'}\omega)$. Since the 1-form $\iota_{\widetilde \gamma'}\omega$ vanishes on vectors in the fiber, we get that $\mathcal L_{\widetilde\gamma'}\omega=0$ on each fiber.)
Consequently, if $\ell$ is any Lagrangian submanifold in $F_{p_0}$, then $\Phi_\gamma(\ell)$ is a Lagrangian submanifold in $F_{p_1}$.

Now we try to give a more explicit description of $\Phi_\gamma$ for our particular fibration $v_0:Y_\tau\to \bC$ given by Equation \eqref{eq: v} in the action-angle coordinates $(\xi,\eta)$ on $Y_\tau$.  
Let $(r_w, \theta_w)$ be the polar coordinate on the base $\bC$.  Away from $0\in \bC$, which is the singular point of $v_0$, let $s_w=\frac{\log r_w}{2\pi}$, so $r_we^{2\pi i\theta_w}=e^{2\pi(s_w+i\theta_w)}$, $\frac{dr_w}{r_w}=2\pi ds_w$, and $r_w\frac{\partial}{\partial r_w}=2\pi \frac{\partial}{\partial s_w}$. The differential $dv_0$ maps the basis in the following way
\begin{equation}\label{eq: dv}
 dv_0: TY_\tau\to T\bC, \quad    \frac{\partial}{\partial \xi_j} \mapsto \Psi^{\eta j}(\xi,\eta)\frac{\partial}{\partial s_w},\quad  \frac{\partial}{\partial \eta} \mapsto \Psi^{\eta \eta}(\xi,\eta)\frac{\partial}{\partial s_w},\quad \frac{\partial}{\partial \theta_j} \mapsto 0, \quad \frac{\partial}{\partial \theta_\eta} \mapsto \frac{\partial}{\partial \theta_w}.
\end{equation}
Each fiber $T_{((\xi,\eta),\theta)}F_{(s_w,\theta_w)}$ is given by the kernel of $dv_0$, which is
\begin{equation}
\ker dv_0= \mathrm{Span}\left\{\frac{\partial}{\partial \theta_j}, \left( \frac{\partial}{\partial \xi_j}-\frac{\Psi^{\eta j}}{\Psi^{\eta\eta}}\frac{\partial}{\partial \eta} \right)\right\}_{j=1,\ldots,g}.
\end{equation}

Recall that the symplectic form on $Y_\tau$ is $\omega=d\xi_1\wedge d\theta_1+\ldots + d\xi_g\wedge d\theta_g+d \eta\wedge d\theta_\eta.$  At a point $((\xi,\eta),\theta)\in Y_\tau$, an arbitrary vector in $T_{((\xi,\eta),\theta)}Y_\tau$ takes the following form \begin{equation}
X=\sum_{j=1}^ga_j\frac{\partial}{\partial \xi_j}+ a_\eta\frac{\partial}{\partial \eta} +\sum_{j=1}^gb_j\frac{\partial}{\partial \theta_j}+b_\eta\frac{\partial}{\partial \theta_\eta}\in T_{((\xi,\eta),\theta)}Y_\tau,
\end{equation}
 where $a_j, a_\eta, b_j, b_\eta$ are constants, and we have
\begin{equation}
    \iota_X\omega=\sum_{j=1}^ga_jd\theta_j+a_\eta d\theta_\eta-\sum_{j=1}^gb_jd\xi_j-b_\eta d\eta.
\end{equation}
The horizontal part $X^{hor}$, i.e. the component of $X$ in the horizontal distribution $ H_{((\xi,\eta),\theta)}\subset T_{((\xi,\eta),\theta)}Y_\tau$ satisfies, for $j=1,\ldots, g$,
\begin{eqnarray}
         & \omega\left(X^{hor}, \frac{\partial}{\partial \theta_j}\right)=0\quad &\Longrightarrow \quad a_j=0, \\
         & \omega\left(X^{hor}, \left( \frac{\partial}{\partial \xi_j}-\frac{\Psi^{\eta j}}{\Psi^{\eta\eta}}\frac{\partial}{\partial \eta} \right)\right)=0\quad &\Longrightarrow \quad b_j=\frac{\Psi^{\eta j}}{\Psi^{\eta\eta}}b_\eta.
\end{eqnarray}
So the horizontal part is of the form 
\begin{equation}\label{eq: Xh}
X^{hor}=a_\eta\frac{\partial}{\partial \eta} +b_\eta\left(\frac{\partial}{\partial \theta_\eta}+\sum_{j=1}^g\frac{\Psi^{\eta j}}{\Psi^{\eta\eta}}\frac{\partial}{\partial \theta_j}\right).
\end{equation}
Given a vector $u\in T_p\bC$, to find its horizontal lift $u^\sharp$, we can simply use Equation \eqref{eq: dv} and Equation \eqref{eq: Xh} to find the unique vector $u^\sharp$ satisfying $u^\sharp\in H_{((\xi,\eta),\theta)}$ and $dv_0(u^\sharp)=u$.  In Lemma \ref{lem: horizontal lifts} below, we list two examples of horizontal lifts of vector fields.  
\begin{lemma}\label{lem: horizontal lifts}
The horizontal lifts of $\frac{\partial}{\partial \theta_w}$ and $\frac{\partial}{\partial s_w}$ are
\begin{equation}
    \left(\frac{\partial}{\partial \theta_w}\right)^\sharp=\frac{\partial}{\partial \theta_\eta}+\sum_{j=1}^g\frac{\Psi^{\eta j}}{\Psi^{\eta\eta}}(\xi,\eta)\frac{\partial}{\partial \theta_j}\quad \text{and}\quad  \left(\frac{r_w}{2\pi}\frac{\partial}{\partial r_w}\right)^\sharp=\left(\frac{\partial}{\partial s_w}\right)^\sharp=\frac{1}{\Psi^{\eta \eta}(\xi,\eta)}\frac{\partial}{\partial \eta}.
\end{equation}
So the parallel transport along a circle $\gamma_0:[-\frac{1}{2}, \frac{1}{2}]\to \bC$, $\gamma_0(t)=r_0e^{2\pi it}$, is 
\begin{equation}\label{eq: angular pt}
    \Phi_{\gamma_0}^t(\xi_1,\ldots,\xi_g,\eta, \theta_1,\ldots,\theta_g,\theta_\eta)=\left(\xi_1,\ldots,\xi_g,\eta, \theta_1+\frac{\Psi^{\eta \textcolor{Cgreen}{1}}}{\Psi^{\eta\eta}}(\xi,\eta)t,\ldots, \theta_g+\frac{\Psi^{\eta \textcolor{Cgreen}{g}}}{\Psi^{\eta\eta}}(\xi,\eta)t, \theta_\eta +t\right).
    \end{equation}  
The parallel transport along a radial line $\overline{\gamma}:[t_0, t_1]\to \bC$, $0<t_0<t_1$, $\overline{\gamma}(t)=e^{t+i\theta_0}$ is
\begin{equation}\label{eq: radial pt}
    \Phi_{\overline{\gamma}}^t(\xi_1,\ldots, \xi_g,\eta,\theta_1,\ldots,\theta_g,\theta_\eta)=\left(\xi_1,\ldots,\xi_g,\eta+\frac{1}{\Psi^{\eta \eta}(\xi,\eta)}t, \theta_1, \ldots,\theta_g, \theta_\eta\right).
\end{equation} 
\end{lemma}

Note that we can use the $(\xi_1,\ldots, \xi_g, \theta_1, \ldots, \theta_g)$ as coordinates on every fiber. Since the angular and radial vector fields form a basis for vector fields on $\bC$, the following Lemma \ref{lem: parallel transport} is an immediate consequence of Lemma \ref{lem: horizontal lifts}.

\begin{lemma}\label{lem: parallel transport}
For any path $\gamma:[t_0, t_1]\to \bC$ in the base of $v_0:Y_\tau\to \bC$, the parallel transport $\Phi_\gamma:F_{\gamma(t_0)}\to F_{\gamma(t_1)}$ is of the form \begin{equation}(\xi_1,\ldots,\xi_g,\theta_1,\ldots,\theta_g)\mapsto (\xi_1,\ldots,\xi_g,\theta_1+f_1(\xi),\ldots,\theta_g+f_g(\xi))
\end{equation}
for some functions $f_1$, \ldots, $f_g$ which only depend on $\xi=(\xi_1,\ldots,\xi_g)$. 
\end{lemma}
\begin{proof} It follows immediately from our Lemma \ref{lem: horizontal lifts}, which we obtained via explicit computations for our particular $v_0$. Below we summarize a different proof of Lemma \ref{lem: parallel transport} given in  \cite[Claim 4.4, Corollary 4.5]{Ca}, which points out that it is a consequence of the more general characteristics of $v_0$.  

First of all, the fact that $\Phi_\gamma$ fixes $\xi_j$, $j=1,\ldots, g$, is a consequence of  $\frac{\partial}{\partial \theta_j}$ being a vector in the tangent space of the fibers, so $\omega(\frac{\partial}{\partial \theta_j}, X^{\textcolor{Cgreen}{hor}})=0$ for any horizontal vector $X^{hor}$.  Indeed, since $\xi_j$ is the moment map of the Hamiltonian action generated by the vector field $\frac{\partial}{\partial \theta_j}$, the directional  derivative of $\xi_j$ along any horizontal vector $X^{\textcolor{Cgreen}{hor}}$ is $d\xi_j(X^{hor})=\omega(\frac{\partial}{\partial \theta_j}, X^{hor})=0$.  Hence, $\xi$ stays constant.  

Secondly,  $f_j$ being functions of $\xi$, i.e. independent of $\theta_1, \ldots,\theta_g$, is a consequence of the fact that the symplectomorphism  $\alpha:Y_\tau\to Y_\tau$ given by adding $(\alpha_1,\ldots,\alpha_g)$ to the angle coordinates $\theta=(\theta_1,\ldots, \theta_g)$ preserves the fibers. Because $\alpha$ is a symplectomorphism and it preserves the fibers, we can see (from $0=\omega(H,TF)=\alpha^* \omega(H, TF)=\omega(\alpha_*H, \alpha_*TF)=\omega(\alpha_*H, TF)$) that it must also preserve the horizontal distribution, i.e. $\alpha_*H=H$.  Again because $\alpha$ preserves the fibers of $v_0$, we have $v_0\circ \alpha=v_0$, so for any vector field $X$ on $Y_\tau$, we have $dv_0(\alpha_*X)=d(v_0\circ \alpha)(X)=dv_0(X)$.  If $X=X^{hor}\in H$ is a horizontal vector field, then $\alpha_*X^{hor}\in H$, and adding the fact that $\alpha_*X^{hor}$ projects to the same vector field as $X^{hor}$ by $dv_0$, we get  $\alpha_*X^{hor}\circ \alpha^{-1}=X$.  So $\alpha$ commutes with the flow generated by $X^{hor}$.  So the parallel transport commutes with $\alpha$, i.e. for $j=1,\ldots, g$, we have  $\theta_j+\alpha_j+tf_j(\xi,\theta+(\alpha_1,\ldots,\alpha_g))= \theta_j+tf_j(\xi,\theta)+\alpha_j$.  So we have $f_j(\xi,\theta+(\alpha_1,\ldots,\alpha_g))=f_j(\xi,\theta)$, and this is true for all $\alpha$. Hence $f_1$, \ldots, $f_g$ are independent of $\theta_1,\ldots, \theta_g$.
\end{proof}

\subsubsection{Monodromy}

Now we discuss parallel transport around the singular fiber.  Our main goal in this section is to reach the description of the monodromy given in  Corollary \ref{thm: phi} below. This will be used later on in Sections \ref{sec:Fuk_Y} and \ref{subsec:differential_calculation} for computing the differentials on the Floer complexes. 
\begin{definition}\label{def: monodromy}
A \emph{monodromy} is a parallel transport map $\Phi_\gamma:F_{p_0}\to F_{p_0}$ all the way around a loop $\gamma$ that goes once around the critical point, $0\in \bC$, in the base.  We use the notation $\Phi$ for the monodromy when we make statements that are path independent.  We denote by $\Phi^1_{\gamma_0}:F_{-r_0}\to F_{-r_0}$ the monodromy around a circle, where $\gamma_0:[-\frac{1}{2},\frac{1}{2}]\to \bC$, $\gamma_0(t)=r_0e^{2\pi i t}$, $r_0>0$.  
\end{definition}
From Equation \eqref{eq: angular pt}, we can immediately see the following lemma. 
\begin{lemma}\label{lem: monodromy circle} The monodromy $\Phi^1_{\gamma_0}: F_{-r_0}\to F_{-r_0}$ is symplectic parallel transport around a circle and is given by
\begin{equation}
    \Phi^1_{\gamma_0}\left(\xi_1,\ldots, \xi_g, \eta(\xi), \theta_1, \ldots, \theta_g, -\frac{1}{2} \right)= \left(\xi_1,\ldots, \xi_g, \eta(\xi), \theta_1,\ldots, \theta_g, -\frac{1}{2} \right) + \left(0, \ldots, 0, f_1(\xi), \ldots,f_g(\xi), 1 \right),
\end{equation}
where $\eta =\eta(\xi)$ is a function of $\xi=(\xi_1,\ldots,\xi_g)$ since $r_0$ is fixed, and for $j=1,\ldots,g$,
\begin{equation}\label{eq: f_j}
f_j(\xi) = \frac{\Psi^{\eta j}}{\Psi^{\eta\eta}} (\xi, \eta(\xi)).
\end{equation}
\end{lemma}

\begin{remark} For example when $g=1$, the mirror to a point as a hypersurface in an elliptic curve is the Tate curve, in which monodromy is the Dehn twist. For higher $g$, monodromy approximates Dehn twists in multiple coordinates. More specifically, as the radius of the circle decreases, the fibers above it limit to the toric divisors in $\tv_0^{-1}(0)$ from Equation \eqref{eq:toric_div}. In that case, the monodromy $(f_1,\ldots,f_g)$ approaches $(n_1,\ldots,n_g)$ corresponding to the toric divisor $L_n(\xi,\eta)=0$ defined in Equation \eqref{eq: polytope half space}. For example in a shrinking loop around the origin and for points $(\xi,\theta)$ approaching the $(0,\ldots,0)$-facet, the monodromy limits to $(0,\ldots,0)$. Around adjacent facets, the monodromy limits to $(1,0, \ldots, 0)$, $(0,1,0, \ldots, 0)$ and so on. We can identify those points $(\xi,\theta)$ approaching the $(n_1,\ldots,n_g)$-facet in the following set $R_n(b)$. Fix a positive constant $b>0$ and $n\in \Si(1)$. Define
$$
R_n(b):= \{(\xi,\eta) \in \mathring{\Delta}_\Omega \mid L_{n'}(\xi, \eta)\geq b \textup{ if } n'\in \Si(1)\setminus\{n\}\}
$$
and let $(\xi,\eta)$ approach $L_n(\xi,\eta) = 0$ in $R_n(b)$. Then
$$ 
\frac{\Psi^{\eta j}}{\Psi^{\eta\eta}} (\xi,\eta)  \to  n_j,\quad 1\leq j\leq g. 
$$
\end{remark}

\begin{lemma}[Equivariance of monodromy]\label{lem:equivariance}
The functions $f_j(\xi)$, $j=1, \ldots, g$ in Lemma \ref{lem: monodromy circle} satisfies 
$$
(f_1,\ldots, f_g)\left(\xi + \Omega n \right)= (f_1,\ldots, f_g)(\xi)-(n_1,\ldots, n_g).
$$
\end{lemma}

\begin{proof}
Recall from the paragraph before Equation \eqref{eq:symp_form_total} that we can write the affine coordinates $(t_1,\ldots,t_{g+1})$ as
\begin{equation}
    (t_1,\ldots, t_g,t_{g+1}) = \left(e^{2\pi(\rho_1+i \theta_1)}, \ldots,e^{2\pi(\rho_g+i \theta_g)}, e^{2\pi(\rho_{g+1}+i \theta_\eta)}\right).
\end{equation}
By Equation \eqref{eq: Zg action on Log}, the action of $n\in \bZ^g$ on $(\rho_1,\ldots,\rho_g)$ is  \begin{equation}
(n_1, \ldots,n_g)\cdot (\rho_1,\ldots, \rho_g)=(\rho_1-n_1\rho_{g+1},\ldots,  \rho_g-n_g\rho_{g+1}).
\end{equation}
The action of $n\in \bZ^g$ on $(\xi, \eta)$ is $n\cdot (\xi, \eta)=(\xi+\Omega n, \eta(\xi+\Omega n))$.  The map $\xi\mapsto \rho_j(\xi,\eta)$ is $\bZ^g$-equivariant, so for $j=1,\ldots, g$
\begin{equation}
    \rho_j(\xi+\Omega n, \eta(\xi+\Omega n))=\rho_j(\xi,\eta)-n_j \rho_{g+1}(\xi, \eta).
\end{equation}
Differentiating the above equation, we see that for $j=1,\ldots, g$
\begin{equation}
\label{eq: monodromy_periodicity}
    \begin{aligned}
    \frac{\dd \rho_j }{\dd \eta}(\xi + \Omega n, \eta(\xi+\Omega n)) &= \left(\frac{\rho_j}{\dd \eta} - n_j\frac{\dd \rho_{g+1}}{\dd \eta}\right) (\xi, \eta)\\
    \overset{\eqref{eq:Psi_upper}}{\iff} \Psi^{j\eta}(\xi + \Omega n, \eta(\xi+\Omega n))& = \left(\Psi^{j \eta} - n_j \Psi^{\eta \eta}\right) (\xi , \eta)\\
\overset{\div \Psi^{\eta \eta}}{\iff} \frac{\Psi^{j \eta}}{\Psi^{\eta \eta}}(\xi + \Omega n, \eta(\xi+\Omega n)) &= \frac{\Psi^{j \eta}}{\Psi^{\eta \eta}}(\xi, \eta) -n_j\\
        \overset{\eqref{eq: f_j}}{\iff} f_j(\xi + \Omega n) & = f_j(\xi) - n_j.
    \end{aligned}
\end{equation}
\end{proof}

For any $\sk\in \bZ$ and $b\in \bR^g$, consider the affine Lagrangian submanifold $\ell_{\sk,b}$ in a generic $(T^{2g}, \omega_\Omega')$ fiber  defined in Equation \eqref{eq:ell_kb_definition}.  We show in Corollary \ref{thm: phi} below that the monodromy of $\ell_{\bk,b}$ along a loop in the base that winds once around the critical point $0\in \bC$ is  Hamiltonian isotopic to $\ell_{\bk+1,b}$. To do so, we construct an explicit Hamiltonian vector field in the following and and show in Theorem \ref{thm: Phi circle on lk} that its flow sends  $\ell_{\bk+1,b}$ to $\Phi^1_{\gamma_0}(\ell_{\bk,b})$. 
\begin{lemma} \label{lem: hamiltonian} Let $X$ be the vector field on the fiber $v_0^{-1}(-r_0) \cong T^{2g}$ given by
\begin{equation}
X :=\sum_{j=1}^g \left(f_j(\xi) + \sum_{\ell =1}^g \Omega^{j\ell}\xi_\ell \right) \frac{\partial}{\partial \theta_j},
\end{equation}
where $f_j(\xi)$ for $j=1,\ldots,g$ are those in Equation \eqref{eq: f_j}.   Then, $X$ is a Hamiltonian vector field.
\end{lemma}

\begin{proof} 
By Lemma \ref{lem:equivariance}, this passes to the $\Omega$-quotient, indeed, $X_{\xi+\Omega n}=X_\xi$ because $f(\xi+\Omega n)+\Omega^{-1}(\xi+\Omega n)=f(\xi)-n+\Omega^{-1}\xi+n=f(\xi)+\Omega^{-1}\xi$.  As in Equation \eqref{eq: fiber symplectic form}, on $T^{2g}$
$$
\omega = \sum_{j=1}^g d\xi_j \wedge d\theta_j,
$$
so 
$$
\iota_X \omega = \sum_{j=1}^g f_j(\xi)  d\xi_j + \sum_{j,\ell=1}^g \Omega^{j\ell}\xi_\ell d\xi_j. 
$$
We need to show that $\iota_X\omega$ is an exact 1-form on $T^{2g}$. Let
$\alpha_k(t)$ be the loop in $T^{2g}$ given by $\xi_k=0$ and $\theta_j = \delta_{jk}t$, 
$-\frac{1}{2}\leq t\leq \frac{1}{2}$ for $j=1,\ldots,g$. 
Let $\beta_k(t)$ be the loop in $T^{2g}$ given by $\theta_j=0$  and 
$\xi_j = \Omega_{jk} t$, $-\frac{1}{2}\leq t \leq \frac{1}{2}$ for $j=1,\ldots,g$.  Then
$$
H_1(T^{2g};\bZ) = \bigoplus_{k=1}^g  \bZ[\alpha_k]\oplus \bZ[\beta_k]. 
$$
We have
$$
\alpha_k^* (\iota_X \omega) =0
$$
since $\alpha_k^* d\xi_j=0$ for $j,k =1,\ldots, g$. And,
\begin{equation}
\begin{aligned}
\int_{t=-\frac{1}{2}}^{t=\frac{1}{2}} \beta_k^* (\iota_X \omega) &=   \int_{t=-\frac{1}{2}}^{t=\frac{1}{2} } \left( \sum_{j=1}^g f_j(\Omega_{1k}t,\ldots, \Omega_{gk}t) \Omega_{jk}
+\Omega_{kk} t \right)dt\\
&= \sum_{j=1}^g \Omega_{jk} \int_{t=-\frac{1}{2}}^{t=\frac{1}{2}} f_j(\Omega_{1k}t,\ldots, \Omega_{gk}t) dt = 0,
\end{aligned}
\end{equation}
where the last line in the equation above depends on the fact that $f_j(-\xi) = -f_j(\xi)$, which is indeed true for the reason below. First note that 
\begin{equation}
L_{n}(-\xi, \eta)=- \sum_{j=1}^g n_j (-\xi_j) +\eta-\kappa(n)=- \sum_{j=1}^g (-n_j) \xi_j +\eta-\kappa(-n)=L_{-n}(\xi, \eta),
\end{equation}
because $\kappa(n)$ is quadratic in $n$. 
 We also choose $\chi_n(\xi, \eta)$ to satisfy this property as noted in Equation \eqref{eq: chi -xi property}. Then $\widetilde G(\xi,\eta)$ is an even function with respect to $\xi$, and so is $\frac{\partial \widetilde G}{\partial \eta}(\xi,\eta)$ and the superpotential $v_0=\exp\left(2\pi \frac{\partial \widetilde G}{\partial \eta}(\xi,\eta)\right)e^{2\pi i \theta_\eta}$.  Therefore, $(\xi,\eta) \mapsto (-\xi, \eta)$ preserves $v_0$-fibers. 

Furthermore, 
\begin{equation} 
L_{(n_1,\ldots, n_g)}(\xi_1,\ldots, \xi_{j-1},-\xi_j, \xi_{j+1},\ldots, \xi_g, \eta)= L_{(n_1,\ldots, n_{j-1}, -n_j, n_{j+1}, \ldots, n_g)}(\xi_1,\ldots, \xi_g, \eta), \quad j=1,\ldots, g.
\end{equation}
We also choose $\chi_n(\xi,\eta)$ to satisfy the same property as noted in Equation \eqref{eq: chi -xi_j property}.  So then $\widetilde G$ is even with respect to $\xi_1$,\ldots, $\xi_g$ individually, i.e. 
\begin{equation}\widetilde G(\xi_1,\ldots, \xi_g, \eta)=\widetilde G(\xi_1,\ldots, \xi_{j-1}, -\xi_j, \xi_{j+1},\ldots \xi_g, \eta), \quad j=1,\ldots, g.
\end{equation} Differentiating $\widetilde G$  with respect to $\xi_j$ changes its parity with respect to $\xi_j$. On a fixed fiber, i.e. when $v_0$ is constant, since $v_0$ is an even function of $\xi$, we get that $\eta$ is also (implicitly) an even function of $\xi$.  Recall
$$
f_j(\xi) = \frac{\Psi^{\eta j}}{\Psi^{\eta\eta}} (\xi, \eta(\xi)) = \frac{ {\partial^2 \tG}/{\partial \eta \partial \xi_j}}{ {\partial^2 \tG}/{\partial \eta \partial \eta}}
$$
so its parity is changed once from $\tG$ and it is odd in each $\xi_j$. That is 
$$
f_1(-\xi_1,-\xi_2,\ldots, -\xi_g, \eta)=-f_1(\xi_1,-\xi_2,\ldots, -\xi_g, \eta)=-f_1(\xi_1,\xi_2,\ldots, \xi_g, \eta)
$$ 
is odd in $\xi_1$ and even in the rest so $f_1(-\xi,\eta) = -f_1(\xi,\eta)$ and similarly  $f_k(-\xi,\eta)=-f_k(\xi,\eta)$ for each $k=1,\ldots g$.  
\end{proof}

\begin{theorem} \label{thm: Phi circle on lk}
$\Phi^1_{\gamma_0}(\ell_{\bk, b})$ is Hamiltonian isotopic to $\ell_{\bk+1,b}$.
\end{theorem}
\begin{proof}
The flow of the Hamiltonian vector field $X$ is
\begin{equation}
h_{t}(\xi_1,\ldots,\xi_g, \theta_1,\ldots, \theta_g)= \left(\xi_1,\ldots,\xi_g, \theta_1+ t  \left(f_1(\xi)  + \sum_{l=1}^g\Omega^{1l}\xi_l\right), \ldots,
\theta_g + t \left( f_g(\xi)+ \sum_{l =1}^g \Omega^{gl}\xi_l\right)  \right).
\end{equation}
At the start when $t=0$, $h_0$ is the identity map.  It is then straightforward to check that
\begin{equation}\label{eq: h1 on ell}
h_{1} (\ell_{\bk+1, b}) = \Phi^1_{\gamma_0}(\ell_{\bk,b}),
\end{equation}
indeed
\begin{eqnarray*}
h_1(\ell_{\bk+1,b})&=&\left\{(\xi,\theta)\mid \theta_j=b-(\bk+1)\sum_{l=1}^g \Omega^{jl}\xi_l+f_j(\xi)+ \sum_{l=1}^g\Omega^{jl}\xi_l\right\}\\
&=&\left\{(\xi,\theta)\mid \theta_j=b-\bk\sum_{l=1}^g \Omega^{jl}\xi_l+ f_j(\xi)\right\}= \Phi^1_{\gamma_0}(\ell_{\bk,b})
\end{eqnarray*}
Therefore, $\Phi^1_{\gamma_0}(\ell_{\bk,b})$ is Hamiltonian isotopic to $\ell_{\bk+1,b}$. 
\end{proof}

\color{black}

\begin{corollary}\label{thm: phi}
 $\Phi(\ell_{\bk,b})$  is Hamiltonian isotopic to $\ell_{\bk+1,b}.$
\end{corollary}
\begin{proof}
 Recall the notation introduced in Definition \ref{def: monodromy}, i.e. here we want to show that the monodromy of $\ell_{\bk,b}$ around any loop that winds once around the critical value $0\in \bC$ is Hamiltonian isotopic to $\ell_{\bk+1,b}$.  If $\gamma$ is any such loop, then $\gamma$ is a concatenation of $\gamma_0$ with a contractible loop $\gamma_c$. Then by  \cite[Theorem 6.21(ii)]{symp_intro}, the parallel transport $\Phi_{\gamma_c}$ along this contractible loop can be connected to the identity by a Hamiltonian isotopy.  Hence $\Phi_\gamma(\ell_{\bk,b})$  is Hamiltonian isotopic to $\Phi_{\gamma_0}^1(\ell_{\bk,b})$, which by Theorem \ref{thm: Phi circle on lk} is Hamiltonian isotopic to $\ell_{\bk+1,b}$.
\end{proof}

\subsection{Lagrangian objects in \texorpdfstring{$(Y_\tau,v_0)$}{(Ytau, v0)}}\label{sec: objects in Y}

In the Fukaya-Seidel category of the Landau-Ginzburg model $(Y_\tau,v_0)$, objects are admissible Lagrangians as defined below.
\begin{definition}[Admissible Lagrangians]\label{def: admissible}
    For a symplectic LG model $(Y_\tau, v_0)$, a Lagrangian submanifold $\bL$ in $Y_\tau$ is admissible with respect to $v_0$ if the image $v_0(\bL)$ of each object $\bL\subset Y_\tau$ is contained in the union of a compact set and some radial rays in the complement of $\theta_w= \pi$.
\end{definition}
\noindent The admissibility condition provides control over the behavior of the holomorphic discs, which is needed to have a well-defined Floer theory.   These are also referred to as ``thimble-like" Lagrangians in the terminology of \cite[\textsection 8.6]{GPS22}.  In Section \ref{sec: admissible Lagrangian}, we will define admissible Lagrangians that are fibered over a U-shaped curve in the base; these are the Lagrangians that we consider in this paper. In addition, for mirror symmmetry purposes, each  Lagrangian $\bL$ we consider is equipped with a connection  $\nabla^\cE$  on the trivial complex line bundle $\cE$ of $\bL$ whose curvature is $ -2\pi i \omega_B|_\bL$, where $\omega_B$ is the B-field introduced in Section \ref{sec:Bfield}.

The mirror symmetry result in this paper will be stated for category $\cA_\tau$ (see Definition \ref{def: category A}), which is the full subcategory of Donaldson-Fukaya-Seidel category consisting of objects that are of the form  $\hat{\bL}_{\sk,[z]}[j]=(\bL_{\sk,b}, \cE_a)[j]$ for $\sk\in \bZ$, $[z=a+\tau b]\in V_\tau^+$, with $a,b\in \bR^g$, and the shift $j\in \bZ$ in grading. The Lagrangian submanifold $\bL_{\sk,b}$ in $Y_\tau$ is obtained from  the Lagrangian $\ell_{\sk,b}$ in a fiber, through parallel transport along a U-shaped curve in the base, and $\cE_a$ is a trivial line bundle on $\bL_{\sk,b}$ equipped with a connection 1-form.  The object $\hat{\bL}_{\sk,[z]}$ will be introduced in detail in Section \ref{sec: tot slope Lagrangian}, and under mirror symmetry, it corresponds to the line bundle $\cL_{\sk,[z]}|_{\Theta_\tau}$ on $\Theta_\tau$.    The data of the shift $b$ and the connection 1-form, which depends on $a$,  combine into a complex number which defines the holomorphic structure on the line bundles mirror to the Lagrangians.

We will be introducing two additional types of Lagrangian submanifolds that are not in the subcategory $\cA_\tau$,  but  in Section \ref{sec:diffl} they will be useful for computing the differentials on the Floer complexes between objects in $\cA_\tau$.    In Section \ref{sec:Txy_tot}, we introduce a Lagrangian $\widecheck{T}_F\times S_y^1$ where 
\begin{equation}\label{eq:T_F_definition}
  \widecheck{T}_F =\ell_{\infty, b(x)}:=\left\{ (r, \theta)\in \bR^{2g}/\bZ^{2g}: r \equiv b(x)  \right\}. 
\end{equation}
This Lagrangian brane is shown to be mirror to the skyscraper sheaf $\cO_{(x,y)}$. 

There is another Lagrangian $\bL_{\infty,b(x)} \cong \ell_{\infty,b(x)} \times \bR$ obtained by parallel transport of $ \ell_{\infty,b(x)}$ over a U-shape. This Lagrangian, along with Seidel's TQFT machinery, allows us to compute the differential using a well-established Gromov-Witten invariant in Chapter \ref{sec:diffl}. This is achieved by deforming the U-shape to bubble off a disc around the origin bounded by $\widecheck{T}_F\times S_y^1$. Moreover, using the Leibniz rule allows us to deduce the differential in the Fukaya category involving arbitrary slope Lagrangians from that with $ \bL_{\infty,b(x)}$. The former differential is hard to compute directly because it encloses a very singular fiber, whereas counting discs bounded by $\widecheck{T}_F\times S_y^1$, as done in the latter differential, is well-understood. 

To elaborate a bit more on the Leibniz rule (as justification for using $\bL_{\infty,b(x)}$ in \textsection \ref{sec: tot slope Lagrangian} below), we can turn to the B-side for intuition. There, instead of finding a derivative in general, we could evaluate a derivative at each point. In other words, we could compose with $\Hom(\cL,\cO_p)$, morphisms to a skyscraper sheaf, which restricts the line bundle to $p$. So on the mirror, instead of computing the differential on the A-side directly, we could multiply with Floer groups involving $ \bL_{\infty,b(x)}$. Because of the Leibniz rule in the $A_\infty$-relations, which holds here from our understanding of the geometry of our set-up (see Lemma \ref{lem: Leibniz}), these multiplications allow us to deduce that the defining property of the differential mirrors the B-side. This is our HMS result of Theorem \ref{thm: ACLL}. 

The Lagrangian  $\widecheck{T}_F\times S_y^1$  is not included in our category $\cA_\tau$. A future direction is to fully define the Fukaya category with these weakly unobstructed Lagrangians $\widecheck{T}_F\times S_y^1$ which bound discs. One step in this direction is our calculation of discs bounded by $\widecheck{T}_F\times S_y^1$ in Lemma \ref{lem: global_disc_count}.

\textcolor{red}{
\begin{remark}\label{rem:spin}
    Lagrangians will be equipped with spin structures in the Fukaya category. This is because structure maps count moduli spaces of discs, and the spin structures on Lagrangians will orient these moduli spaces. To define a spin structure, first recall that $L$ is orientable if and only if $w_1(TL)=0\in H^1(L;\bZ_2)$. In this case, all the possible orientations on $L$ form a {\em torsor} (i.e. principal homogeneous space) for $H^0(L;\bZ_2)$. If $L$ is orientable then it is \emph{spin} if and only if $w_2(TL)=0 \in H^2(L;\bZ_2)$; in this case all the possible spin structures form a torsor for $H^1(L;\bZ_2)$. All our Lagrangians are orientable and have trivializable tangent bundles, so have zero $w_2$ and admit spin structures.
\end{remark}
}

\subsubsection{Admissible Lagrangians equipped with connection 1-forms on the trivial line bundles}\label{sec: admissible Lagrangian}
In this paper, our noncompact Lagrangians in $Y_\tau$ are admissible with respect to $v_0$ as in Definition \ref{def: admissible}.  In fact, they are fibered Lagrangians over  U-shaped arcs in the base as defined below.  
\begin{definition}[Fibered Lagrangians]\label{def: fibered Lagrangian} A fibered Lagrangian $\bL \subset Y_\tau$, with respect to the symplectic fibration $v_0$, is obtained by symplectic parallel transport
of a Lagrangian $\ell\in F_{-\epsilon}=v_0^{-1}(-\epsilon)$ in a fiber over a smooth embedded curve $\gamma_\bL: \bR \to \bC$ in the base, with $\gamma_{\bL}(0)=-\epsilon$.  That is, 
\begin{equation}\label{eq: total space Lagrangian}
    \bL=\bigcup_{t\in \bR} \bL_{\gamma_{\bL}(t)},
\end{equation} where 
\begin{equation}\label{eq: L_t}
\bL_{\gamma_{\bL}(t)}:=\bL\cap F_{\gamma_{\bL}(t)} = \Phi_{-\epsilon \to \gamma_{\bL}(t)}(\ell)
\end{equation}
and $\Phi_{-\epsilon \to \gamma_{\bL}(t)}$ is the symplectic parallel transport map from $\gamma_{\bL}(0)=-\epsilon$ to $\gamma_{\bL}(t)$, introduced in Section \ref{sec: pt and monodromy}.
\end{definition}
So we see that for a fibered Lagrangian $\bL$, its image $v_0(\bL)$ is the image of the curve $\gamma_\bL$.  In this paper, we require $\gamma_{\bL}$ to be U-shaped as defined below and depicted in Figure \ref{fig: ushape}. This ensures that  $\bL$  satisfies the admissibility condition. 
\begin{definition}[U-shaped arc $\gamma_\bL$ in the base] \label{def: ushaped arc} Let $\gamma_\bL: \bR\to \bC$ be a smooth U-shaped curve like in Figure \ref{fig: ushape} such that 
\begin{itemize}
    \itemsep 0em
    \item $\gamma_\bL(0)=-\epsilon$,
    \item outside of a compact set, the image of $\gamma_\bL$ consists of two radial rays, whose angles are in the interval $ (-\pi, \pi)$, i.e. not $\pi$, and
    \item $\gamma_\bL$ does not fully wind around the origin in the compact set.
\end{itemize}
\end{definition}
\begin{remark}
There are several models commonly used in the literature for admissible Lagrangians in Fukaya-Seidel categories.  The projection to the base of the admissible Lagrangians we are using in this paper have radial ends outside a compact set (also referred to as ``angular Lagrangians"). Another commonly used model has Lagrangian projections to the base with ends parallel to $\mathbb{R}_+$ (also referred to as ``horizontal Lagrangians" \cite[Appendix]{ushape}). These two models are believed to be equivalent. The idea is that one can perturb a ``horizontal Lagrangian" to an ``angular Lagrangian" by an exact isotopy, which is not necessarily Hamiltonian, that gives an identification between the angles of ``radial" ends and heights of the ``horizontal" ends in the radial and horizontal framework, respectively.  

\end{remark}
For mirror symmetry purposes, each object in our category is a Lagrangian $\bL$ equipped with a connection $\nabla^\cE$ on its trivial line bundle $\cE:=\bL\times \bC$. In this paper, the Lagrangian $\ell=\bL_{-\epsilon}\subset F_{-\epsilon}=v_0^{-1}(-\epsilon)$ in the fiber from which $\bL$ is obtained is equipped with a flat $U(1)$-connection $\nabla^{\varepsilon}$ on its trivial line bundle $\varepsilon:=\ell\times \bC$.  The connection $\nabla^\cE$ needs to satisfy the following two properties about its the curvature and its value at a fiber.
\begin{property}[Properties of the connection $\nabla^\cE$]\label{conn properties}\  
\begin{enumerate}  
\item The curvature $F_{\nabla^\cE}:=d\nabla^\cE =- 2\pi i \omega_B|_{\bL}$, and
\item $\nabla^\cE|_{\bL_{-\epsilon}}=\nabla^\varepsilon$.
\end{enumerate}
\end{property}
\noindent These two properties are sufficient to determine the connection $\nabla^\cE$, by the following lemma.

\begin{lemma}\label{lem: connxn 1 form total} Let $\bL$ be a fibered Lagrangian $\bL$ in $Y_\tau$ over a noncompact smooth embedded curve $\gamma_\bL:\bR\to \bC$ in the base with $\gamma_\bL(0)=-\epsilon$, obtained from parallel transport, with respect to $v_0:Y_\tau\to \bC$, of a Lagrangian $\ell\subset F_{-\epsilon}$ in a fiber, as in Definition \ref{def: fibered Lagrangian}. Suppose $\ell$ is equipped with a flat connection $\nabla^{\varepsilon}$ on its trivial line bundle $\varepsilon$.  Then, a
 choice of connection 1-form on $\bL$ that satisfies the above Property \ref{conn properties} exists and can be determined. 
\end{lemma}

\begin{proof}
 Note that  $\bL \cong \ell \times \bR \cong \ell$ by a null homotopy on $\bR$.     Recall the notation $\bL_{\gamma_{\bL}(t)}\subset \bL$ in Equation \eqref{eq: L_t}. Consider the  map
    $$
    \phi: \ell \times \bR \to \bL, \qquad \phi_0=id: \ell \to \ell = \bL_{-\epsilon}, \qquad \phi_t: \ell \to \bL_{\gamma_{\bL}(t)},
    $$
    where $\phi_t:=\Phi_{-\epsilon\to \gamma_{\bL}(t)}|_{\ell}$  is the parallel transport map from $F_{-\epsilon}$ to $F_{\gamma_{\bL}(t)}$, restricted to $\ell\subset F_{-\epsilon}$.  
    Consider projection and inclusion maps
    $$
    \pi: \ell \times \bR \to \ell, \qquad \iota_0: \ell \to \ell \times \bR, \qquad \iota_0(x)=(x,0)
    $$
    Because the assumption that the connection $\nabla^{\varepsilon}$ on  on the trivial line bundle of $\ell$ is flat, $\omega_B|_\ell=0$, then
    $$
   [\phi^*(\omega_B|_\bL)|_{\ell \times \{0\}}]= [(\phi \circ \iota_0)^* (\omega_B|_\bL)]=[\omega_B|_\ell]=0 \in H^2_{dR}(\ell) \xleftarrow[\cong]{ i_0^*} H^2_{dR}(\ell \times \bR) \quad \implies \quad [\phi^*(\omega_B|_\bL)]=0.
   $$
   Therefore there exists a 1-form  $\widetilde C \in \Omega^1(\ell \times \bR)$ such that $\phi^*(\omega_B|_\bL) = d \widetilde C.$  Define 
    $$
    C:=(\phi^{-1})^* \widetilde C \in \Omega^1(\bL)
    $$
    where $\phi^{-1}:\bL \to \ell \times \bR$ is the inverse of parallel transport. 
    Then $-2\pi i C$ is a connection 1-form on  $\bL$ that satisfies the above properties.  Indeed,
    $$
    dC = (\phi^{-1})^* d \widetilde C = (\phi^{-1})^* \phi^* (\omega_B|_\bL) = \omega_B|_\bL.
    $$
    And $C$ is uniquely determined by its values on $C|_{\bL_{-\epsilon}}$ given by $\nabla^{\varepsilon}$.
\end{proof}

\subsubsection{Objects \texorpdfstring{$\hat{\bL}_{\sk,[z]}$}{L hat k, z} and \texorpdfstring{$\hat{\bL}_{\infty,[z]}$}{L hat infty, z}} \label{sec: tot slope Lagrangian}
In Definitions \ref{def: object L_k,z} and \ref{def: object L_infty,z} below we will respectively defined two kinds of objects $\hat{\bL}_{\sk,[z]}$ and $\hat{\bL}_{\infty,[z]}$, for $\sk\in \bZ$ and $[z]\in V_\tau^+$.  Here in this paragraph, we'll describe the common features shared by both of them, then in the definition below, we will write more briefly.  Both are of the form $\hat \bL=(\bL, \cE)$, where $\bL$ is a fibered Lagrangian in $Y_\tau$ with respect to $v_0$ (as in Definition \ref{def: fibered Lagrangian}) over a U-shaped curve $\gamma_\bL$ in the base (as in Definition \ref{def: ushaped arc}).
In addition, the Lagrangian $\ell\subset F_{-\epsilon}=v_0^{-1}(-\epsilon)$, from which $\bL$ is obtained via parallel transport, is equipped with a flat $U(1)$-connection $\nabla^\varepsilon$ on its trivial line bundle $\varepsilon$. The trivial line bundle $\cE:=\bL\times \bC$ on $\bL$ can then be equipped with a connection $\nabla^\cE$ satisfying the Property \ref{conn properties}.   Under homology mirror symmetry  between $(Y_\tau, v_0)$ and  the theta divisor $\Theta_\tau$, the object $\hat{\bL}_{\sk,[z]}$ corresponds to the line bundle $\cL_{\sk, [z]}|_{\Theta_\tau}$ on $\Theta_\tau$, and the object $\hat{\bL}_{\infty,[z]}$ correspond to the skyscraper sheaf $\cO_{[z]}|_{\Theta_\tau}$.

\begin{definition}[Object $\hat{\bL}_{\sk,[z]}$]\label{def: object L_k,z} For any $\sk\in \bZ$ and $[z=a+\tau b]\in V_\tau^+$ with $a, b\in \bR^g$, we define the object
\begin{equation}
    \hat\bL_{\sk,[z]}=\left(\bL_{\sk,b}, \cE_{\sk,a}\right),
\end{equation}
where $\bL_{\sk,b}$ is the fibered Lagrangian in $(Y_\tau, v_0)$ over a U-shaped curve $\gamma_{\bL}$, obtained  via parallel transport from the Lagrangian $\ell_{\sk,b}\subset v_0^{-1}(-\epsilon)$ in the fiber defined in Equation \eqref{eq:ell_kb_definition}.  The Lagrangian $\ell_{\sk,b}$ is equipped with a flat $U(1)$-connection 
$\nabla_{\sk,a}=d+2\pi i adr$
on its trivial line bundle $\varepsilon_{\sk,a}:=\ell_{\sk,b}\times \bC$ as in Equation \eqref{eq: flat U(1) connection}.  The trivial line bundle $\cE_{\sk,a}:=\bL_{\sk,b}\times \bC$ on $\bL_{\sk,b}$ is equipped with a connection satisfying Property \ref{conn properties}. In particular, the connection 1-form $-2\pi iC_{\sk,a}$ on $\bL_{\sk,b}$ satisfies, $dC_{\sk,a}=\omega_B|_{\bL_{\sk,b}}$ and $C_{\sk, a}|_{\bL_{-\epsilon}}=-adr$.
\end{definition}

\begin{definition}[Object $\hat{\bL}_{\infty,[z]}$]\label{def: object L_infty,z} For any $[z=a+\tau b]\in V_\tau^+$ with $a, b\in \bR^g$, we define the object
\begin{equation}
    \hat\bL_{\infty,[z]}=\left(\bL_{\infty,b}, \cE_{\infty, a}\right),
\end{equation}
where $\bL_{\infty,b}$ is the fibered Lagrangian in $(Y_\tau, v_0)$ over a U-shaped curve $\gamma_{\bL}$, obtained  via parallel transport from the Lagrangian $\ell_{\infty,b}\subset v_0^{-1}(-\epsilon)$ in the fiber defined in Equation \eqref{eq:ell_inftyb}.  The Lagrangian $\ell_{\infty,b}$ is equipped with a flat $U(1)$-connection 
$\nabla_{\infty,a}=d+2\pi i ad\theta$
on its trivial line bundle $\varepsilon_{\infty,a}:=\ell_{\infty,b}\times \bC$ as in Equation \eqref{eq: flat U(1) connection vertical}.  The trivial line bundle $\cE_{\infty,a}:=\bL_{\infty,b}\times \bC$ on $\bL_{\infty,b}$ is equipped with a connection satisfying Property \ref{conn properties}.  In particular, the connection 1-form $-2\pi iC_{\infty,a}$ on $\bL_{\infty,b}$ satisfies, $dC_{\infty,a}=\omega_B|_{\bL_{\infty,b}}$ and $C_{\infty,a}|_{\bL_{-\epsilon}}=-ad\theta$.
\end{definition}

\begin{figure}
\centering
\fontsize{15pt}{17pt}\selectfont
\scalebox{0.65}{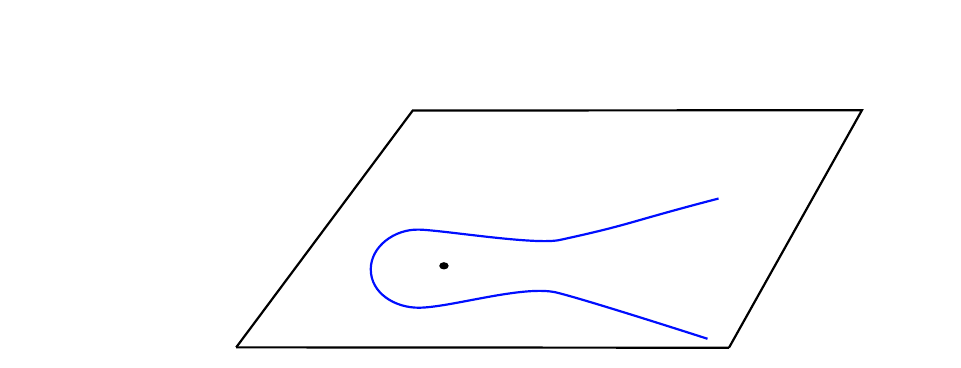}
\caption{Intersections between U-shaped curves in the base correspond to Lagrangian intersections in the total space $Y_\tau$. Outside of a compact set around 0, the Lagrangians project to rays of constant angle.}
\label{fig: ushape}
\end{figure}

\begin{remark}
    The gauge equivalence class of $\nabla_a$ depends only on $[a] = a +\bZ^g \in \bR^g/\bZ^g =(\bR/\bZ)^g$. Similarly, the choice of gauge equivalence class of $C_a$ in Lemma \ref{lem: connxn 1 form total} depends only on $[a] \in  (\bR/\bZ)^g$. 
\end{remark}

For the calculations in Section \ref{sec:diffl}, We will need to compute monodromy of the connection 1-form on the fiber Lagrangians, which is the change in connection $\nabla$ restricted to the fiber $F_{-\epsilon}=v_0^{-1}{(-\epsilon)}$ upon going around the origin once counterclockwise. We denote it by $\Phi(\nabla)$ for monodromy $\Phi$ around a circle $\gamma_0$ defined in Definition \ref{def: monodromy}. \textcolor{red}{We take the definition of monodromy of a connection 1-form as follows. Consider the U-shape total space Lagrangian $\bL_{\sk,b}$ over path $\gamma_{\bL_{\sk,b}}$. Take the blue U-shape in Figure \ref{fig: ushape} and pinch together the points where the two rays start at $\delta_0,\delta_1$, to a configuration in the base given by a ray followed by a loop $\gamma_0$ followed by a ray. Define $C_{\gamma_0, \ell_{\sk,b}}$ to be the connection 1-form from Lemma \ref{lem: connxn 1 form total} on the image of $\ell_{\sk,b}\times [0,1]$ under parallel transport, where $[0,1]/(0 \sim 1) \cong \gamma_0$. Then monodromy is the difference in the fiber Lagrangians' connections over the point where $\delta_0,\delta_1$ get pinched to.}

\color{magenta}
\begin{lemma}[Analogue of Theorem \ref{thm: Phi circle on lk} with connection 1-forms]\label{lem: Ham_equivce_Bfield}

$(\ell_{\bk+1,b},\nabla_{\sk, a})$  is Hamiltonian equivalent to $(\Phi(\ell_{\bk,b}), \Phi(\nabla_{\sk,a}))$. 

\end{lemma}

\begin{proof} 
Our goal is to define a Hamiltonian isotopy between the two objects in the statement of the Lemma.  To achieve that, we use \cite[Definition 6.3]{ACLLb}.  The ingredients we need are: a Hamiltonian isotopy on the Lagrangians in the symplectic manifold, which here is $h: \ell_{\sk+1,b}\times [0,1]\to T^{2g}$ in the symplectic manifold given by the fiber $F_{-\epsilon}$. The other ingredient we need is a connection $\widetilde \nabla$ on $\ell_{\sk+1,b}\times [0,1]$ such that its curvature is equal to $-2\pi i h^*(\omega_B|_{F_{-\epsilon}})$.

We use the Hamiltonian isotopy of Theorem \ref{thm: Phi circle on lk}:
\begin{equation}
\begin{aligned}
\ell_{\sk+1,b} \times [0,1] & \to T^{2g}\\
h_{t}(r_1,\ldots,r_g, \theta_1,\ldots, \theta_g) & = \left(r_1,\ldots, r_g, b_1-(k+1)r_1+ t  \left(f_1(r)  + r_1\right), \ldots,
b_g-(k+1)r_g + t \left( f_g(r)+ r_g\right)  \right)
\end{aligned}
\end{equation}
so $h_1(\ell_{\bk+1,b})=\Phi_{\gamma_0}(\ell_{\bk,b})$. As defined in \cite[\textsection 2.1]{ACLLb}, it remains to construct the connection $\widetilde \nabla$ on the trivial complex line bundle of $\ell_{\sk+1,b} \times [0,1]$ with curvature $-2\pi i h^* (\omega_B|_{F_{-\epsilon}})$ where 
\begin{equation}\label{eq:Bfield_Ham_isotopy}
\begin{aligned}
h^* (\omega_B|_{F_{-\epsilon}})&=\sum_{j,l=1}^g B_{jl} dr_j \wedge d(b_l-(k+1)r_l +t(f_l(r)  + r_l))
\\
&=\sum_{j,l=1}^g B_{jl} (f_l + r_l) dr_j\wedge dt + t \sum_{j,l=1}^g B_{jl} dr_j \wedge df_l
\end{aligned}
\end{equation}
because $\sum_{j,l=1}^g B_{jl} dr_j \wedge dr_l = 0$ by symmetry of $B$. Take the connection on $\ell_{\sk+1,b}\times [0,1]$ to be
$$
d+2\pi i((1-t)a dr + t h_1^*C_{\gamma_0, \ell_{\sk,b}}|_{\Phi(\ell_{\sk,b})})
$$
which linearly interpolates between the fiber connections on $\ell_{\sk+1,b}$ at $t=0$ and $h_1^*\Phi_{\gamma_0}(\ell_{\sk,b})$ at $t=1$.

It also has the correct curvature because taking the derivative with respect to both $r$ and $t$ we have 
\begin{equation}\label{eq:curvature_tot_connxn}
\frac{i}{2\pi} F_{\widetilde \nabla} =\frac{i}{2\pi}d\left(2\pi i((1-t)a dr + t h_1^*C_{\gamma_0, \ell_{\sk,b}}|_{\Phi(\ell_{\sk,b})}) \right) = -th_1^* \omega_B |_{\Phi(\ell_{\sk,b})}- (h_1^*C_{\gamma_0, \ell_{\sk,b}}|_{\Phi(\ell_{\sk,b})} - a dr) \wedge dt
\end{equation}
where $C_{\gamma_0, \ell_{\sk,b}}$ defined above has curvature $-2\pi i \omega_B|_{\bL_{\sk,b}}$. Comparing with $\omega_B$ in Equation \eqref{eq:Bfield_Ham_isotopy}, the terms on $t$ are equal. On the remaining 1-forms wedged with $dt$, their differentials are equal
$$
d(\sum_{j,l=1}^g B_{jl}(f_l+r_l) dr_j)-d(h_1^*C_{\gamma_0, \ell_{\sk,b}}|_{\Phi(\ell_{\sk,b})} - a dr)=0
$$
so the 1-forms are gauge equivalent on the fiber torus. Gauge equivalent forms differ by a term of the form $cdr$ for constant $c$. By Property \ref{conn properties} item 2, we define connections on the total space Lagrangian to match that of the fiber Lagrangian over $-\epsilon$, which is $a dr$. Because of the shift by $- a dr$ in the second term, this means that the 1-forms $\sum_{j,l=1}^g B_{jl}(f_l+r_l) dr_j$ and $h_1^*C_{\gamma_0, \ell_{\sk,b}}|_{\Phi(\ell_{\sk,b})} - a dr$ are not just gauge equivalent but equal. 

We assumed in the proof that we parallel transport around a circle denoted $\gamma_0$, but we would like the result to hold for a general simple closed curve $\gamma_0$ about 0. By Corollary \ref{thm: phi} and that holonomy around a contractible loop in a trivializable fibration is the identity, we arrive at the conclusion of the Lemma.
\end{proof}

\color{black}

\subsubsection{The object \texorpdfstring{$(\widecheck{T}_F \times S^1_y, A_\theta)$}{ell hat infinity, z} mirror to the skyscraper sheaf \texorpdfstring{$\cO_{(x,y)}$}{O\_xy}}\label{sec:Txy_tot}

Here we describe the Lagrangian tori mirror to skyscraper sheaves of points on $X_\tau$. We have $z=-a(x)-\tau b(x)$ and $x=e^{2\pi i z}$, so $x=(x_1, \ldots, x_g)=e^{-2\pi i\left( a(x)+\tau b(x)\right)}\in V_\tau$ for $\left[a(x)+\tau b(x)\right]\in V_\tau^+$ with  $a(x), b(x)\in \bR^g$. From HMS for the abelian variety the A-brane $\hat{\ell}_{\infty,[-a(x)-\tau b(x)]}$ is mirror to the skyscraper sheaf $\cO_{{[z]}}$, where
$$
a(x)=-\frac{1}{2\pi}\arg(x)-Bb(x), \quad b(x) = \frac{1}{2\pi}\log|x|
$$
by equating real and imaginary parts in $x=e^{2\pi i z}$ using that $\tau=B+i\Omega$. 

Now consider the total spaces $(X_\tau,y)$ and $(Y_\tau,v_0)$, where recall $X_\tau = \text{Bl}_{\Theta_\tau \times \{0\}} V_\tau \times \bC$ and $y:X_\tau \to \bC$ projects to the last coordinate as introduced in Equation \eqref{eq: B side LG}. To mirror $\cO_{([z],y)}$ we need to consider the SYZ mirror relation between the last coordinates: $y$ on $X_\tau$ and $(\eta,\theta_\eta)$ on $Y_\tau$. An SYZ mirror is obtained by dualizing the fibers of the Lagrangian torus fibration given by the moment map, and keeping the same base. Under the $\Omega\bZ^g$ action in Equation \eqref{eqn:Omega_action}, the base is $T^g \times \bR$.
\begin{equation}\label{eq:SYZ_dual_def}
    \begin{tikzcd}[column sep=tiny]
 X_\tau=\mathrm{Bl}_{\Theta_\tau \times \{0\}} V_\tau \times \bC \arrow[dr,"{(\frac{1}{2\pi}\log |x|,\mu_X)}"'] &   & Y_\tau   \arrow[dl, "{\mu=(\xi_1,\ldots, \xi_g,\eta)}"]\\
   &  T^g \times \bR &
\end{tikzcd}
\end{equation}
where $\mu_X$ was defined in \cite[Equation (4.1)]{AAK} to be the moment map for rotation of the $y$ coordinate with respect to the symplectic form $\omega_\epsilon$ defined in \cite[Equation (3.7)]{AAK}, as explained in \cite[Equation (4.4)]{AAK}. In other words
$$
\iota_{\dd_{\alpha_y}} \omega_\epsilon = d\mu_X, \qquad S^1 \times X_\tau \to X_\tau, \quad \alpha_y \cdot (x,y) := (x, e^{\alpha_y  i}y) \in X_\tau.
$$
Equating the last coordinates in Equation \eqref{eq:SYZ_dual_def} gives 
$$
\eta = \mu_X(x,y)
$$ 
so $\eta = \eta(x,y)$ is a function of all $g+1$ coordinates on the B-side $X_\tau$. Thus by SYZ duality
$$
(\frac{1}{2\pi}\log |x|,\mu_X)=(\xi_1,\ldots, \xi_g,\eta).
$$
Fixing a moment map fiber fixes $|x|$ and $|y|$. To specify the A-brane mirror to the skycraper sheaf $\cO_{([z],y)}$ we need to specify the fibers of Equation \eqref{eq:SYZ_dual_def}. The prescription of SYZ mirror symmetry is that a dual fiber is parametrized by the space of flat connections on the original fiber, in other words, the holonomy around $\pi_1$ of the original torus fiber. For each fixed $(|x|,|y|) \in X_\tau$, denote that dual Lagrangian $(g+1)$-torus fiber $\widecheck{T}_F \times S^1_y$ in $Y_\tau$ by 
\begin{equation}\label{eq: T_xy}
    \begin{aligned}
       \widecheck{T}_F \times S^1_y&: =\bigcup_{\text{circle radius } |v_0(x,y)|} \ell_{\infty, b(x)} \cong T^{g+1}\\
&=\left\{(\xi_1,\ldots, \xi_g,\eta, \theta_1,\ldots, \theta_g, \theta_\eta)\in Y_\tau \mid  \xi_j = \frac{1}{2\pi}\log |x_j|, \eta = \eta(x,y), 0\leq \theta_j, \theta_\eta < 1, j = 1, \ldots, g\right\}
\end{aligned}
\end{equation}
where we used the fact that $\xi,\eta$ are functions of $(|x|, |y|)\in X_\tau$ and $\log |v_0| =2\pi \frac{\dd G}{\dd \eta}(\xi,\eta)$ so fixing $|x|,|y|$ fixes $\xi,\eta$ which fixes $|v_0|$, the radius of the circle in the base. Since there is a $T^{g+1}$'s worth of points $(x,y)$ with a given fixed $(|x|, |y|)$, the local systems, or flat $U(1)$-connections on $\widecheck{T}_F \times S^1_y$, obtain the dual SYZ fiber. This is realized by a basis of elements in
$$
T_F \times S^1=\Hom(\pi_1(\widecheck{T}_F \times S^1_y), U(1)).
$$
We already know that in the fiber $a(x)=-\frac{1}{2\pi}\arg(x)-Bb(x)$. Let $\xi^\bB = Bb(x)$. Then for example the $S^1$ loop in $\theta_1$, denoted $\theta_1(S^1) \in \pi_1(\widecheck{T}_F \times S^1_y)$, corresponds to the homomorphism 
$$
\theta_1(S^1) \mapsto \exp\left(2\pi i \int_{\theta_1(S^1)} a(x) d \theta\right)=e^{2\pi i a(x)_1}=e^{-2\pi i (\frac{1}{2\pi}\arg(x_1)+\xi_1^\bB)}.
$$
Similarly, consider the flux through the annulus $A$ given by $0 \leq \theta_\eta < 1$, $\eta_0 \leq \eta \leq \eta_1$ for some $\eta_0,\eta_1 \in \bR$. Letting $A_\theta$ denote the connection 1-form on $\widecheck{T}_F \times S^1_y$, then as $\iota_{\dd/\dd \theta_\eta} B = d \eta^\bB$, we have
$$
\int_{\theta_{\eta_1}(S^1)} A_\theta - \int_{\theta_{\eta_0}(S^1)} A_\theta = \int_{\dd A} A_\theta = \int_A dA_\theta = \int_{\substack{0 \leq \theta_\eta < 1 \\ \eta_0 \leq \eta \leq \eta_1}} B = \int_{\eta_0 \leq \eta \leq \eta_1} d \eta^\bB \int_{0 \leq \theta_\eta < 1} d \theta_\eta = \eta^\bB(\eta_1) - \eta^\bB(\eta_0)
$$
so the contribution from the B-field rotates the last angle by $\eta^\bB$. Thus the SYZ fibration is 

\begin{equation}\label{eq:SYZ_total}
    \begin{tikzcd}[column sep=tiny]
-(\frac{1}{2\pi} \arg(x)+\xi^\bB, \frac{1}{2\pi} \arg(y)+\eta^\bB) \in T_F \times S^1 \hookrightarrow    X_\tau=Bl_{\Theta_\tau \times \{0\}} V_\tau \times \bC \arrow[dr,"{(\frac{1}{2\pi}\log |x|,\mu_X)}"'] &   & Y_\tau \hookleftarrow \widecheck{T}_F \times S^1_y \ni  (\theta_1,\ldots, \theta_g,\theta_\eta) \arrow[dl, "{(\xi_1,\ldots, \xi_g,\eta)}"]\\
   &  T^g \times \bR &
\end{tikzcd}.
\end{equation}
In other words, the flat U(1)-connection on $\widecheck{T}_F \times S^1_y$ is 
\begin{equation}\label{eq:Txy_connxn}
A_\theta:=d-2\pi i (\frac{1}{2\pi}\arg(x)+\xi^\bB, \frac{1}{2\pi}\arg(y)+\eta^\bB)\cdot (d\theta_1,\ldots, d \theta_g, d \theta_\eta).
\end{equation}
Because $(\frac{1}{2\pi}\arg(x)+\xi^\bB, \frac{1}{2\pi}\arg(y)+\eta^\bB)$ are constants for a given $\widecheck{T}_F \times S^1_y$, the curvature of this connection is 0 which agrees with 
\[
\omega_B|_{\widecheck{T}_F \times S^1_y} = \sum_{j,k=1}^g B_{jk} dr_j|_{\text{$r$ constant}} \wedge d\theta_k=0
\]
where $r$ is fixed because $\xi = \Omega r$ and $\xi$ is fixed for $x,y$ fixed.

\subsection{Morphisms and product structures in the Fukaya-Seidel category of \texorpdfstring{$(Y_{\tau},v_0)$}{(Y\_tau, v\_0)}}\label{sec:Fuk_Y}

In this section we give an overview of the Fukaya category on the A-side, which we define as a Fukaya-Seidel type category of the Landau-Ginzburg model $(Y_{\tau},v_0)$ and denote by $FS(Y_{\tau},v_0)$. Following \cite{Ca}, we will call it the Donaldson-Fukaya-Seidel type category, since we restrict ourselves to the cohomological category only. The Lagrangian objects generating this category were defined in Section \ref{sec: objects in Y}. We provide a definition of the differential in this category associated to the Landau-Ginzburg model $(Y_{\tau},v_0)$, which will be computed  in  Section \ref{sec:diffl}. Here we highlight aspects which will be used in computation of the differential later on, such as regularity of the almost complex structure, and moduli spaces and their compactness. 

 \textbf{A directed category}: Morphisms in the Donaldson-Fukaya-Seidel type category of the total space $(Y_\tau, v_0)$, are defined 
 via the use of an auxiliary \textit{directed category} $\mathcal{O}_{dir}$. In general, the set of objects in the directed category forms a partially ordered set \textcolor{black}{(see \cite[Section 4.2.2]{math257b})}. The same approach can also be found for instance, in  \cite[Section 3.5]{GPS20} and is also used in \cite{Ca}. In our case, the objects of this directed category will be those Lagrangians $\bL$ in the total space as defined in Equation \eqref{eq: total space Lagrangian} and which are \textit{admissible} in the sense that they project to a smooth U-shaped curve $\gamma_\bL$ under the map $v_0$. The partial order on the set of objects in this category is induced by the ordering on the U-shaped Lagrangians in the base. Namely, if the (radial) rays of $\gamma_\bK$ lie above the rays of $\gamma_\bL$, we write $\bK>\bL$. For instance in Figure \ref{fig: ushape}, the ends of the red curve $\gamma_\bK$ in the base lie above the ends of the blue one $\gamma_\bL$. The homomorphism space for any non-Hamiltonian equivalent pair of objects $\bK,\bL\in \mathcal{O}_{dir}$ is trivial  unless $\bK>\bL$, justifying the word `directed' in the name of this category.

For any objects $\bK,\bL$ in $\mathcal{O}_{dir}$, we define
\begin{equation}\label{eq:mor_dir_cat}
\Hom_{\mathcal{O}_{dir}}(\bK,\bL):=\Bigg\{ \begin{array}{lr}CF(\bK,\bL)& \mbox{if } \bK>\bL
\\
0& \mbox{otherwise}.\end{array}
\end{equation}

Moreover, when $\bK=\bL$ we push the rays of $v_0(\bK)$ so that they lie above that of $v_0(\bL)$. We denote the parallel transport of the fiber Lagrangian $\bL \cap Y_{-\epsilon}$ over the resulting U-shape, by $\bL^{\epsilon}$. For an appropriate almost complex structure, the chain complex $CF(\bL^{\epsilon},\bL)$ is isomorphic to the Morse complex of a function on the Lagrangian object $\bL$ whose gradient flow points outward at infinity, meaning outside a compact set. There exists a canonical generator $e_\bL$ of $HF^0(\bL^{\epsilon},\bL)\cong HF^0(\bL, \bL^{-\epsilon})$ which we call a \textit{quasi-unit}. Note that in our directed category no two distinct objects can be quasi-isomorphic. However, we would like $\bL$ and $\bL^\epsilon$ to be isomorphic. This is done by a procedure known as localisation, which algebraically adds the quasi-isomorphisms between objects that were missing. Then, after passing to cohomology, the objects expected to be isomorphic are indeed isomorphic. Whenever for $\bK,\bL\in\mathcal{O}_{dir}$, if $\bK<\bL$, we can push the ends of the projected Lagrangian $v_0(\bK)$ to lie above those of $v_0(\bL)$, so that $\bK^{\epsilon}>\bL$. The first arrow in $\bK\gets \bK^{\epsilon}\to \bL$ is $e_\bK$ and the second is defined as above. This means that when, $\bK<\bL$ we can define a morphism by factoring through $\bK^{\epsilon}$, since in the categorical localisation $e_\bK$ is invertible.

\textbf{Categorical localisation:} Categorical localisation refers to a quotient construction of $A_{\infty }$-categories, widely attributed to Abouzaid and Seidel.
We define the Donaldson-Fukaya-Seidel type category of the Landau-Ginzburg model $(Y_\tau,v_0)$, via a localisation of the directed category $\mathcal{O}_{dir}$ with respect to the quasi-units. We denote this category by $FS(Y_\tau,v_0)$. With the use  of a directed category we circumvent the need to define morphisms from an object to itself geometrically (related details can also be found in \cite{ab_seid}, \cite{math257b}, \cite{ushape}, and Remark \ref{rem:geom_wrap}). Formally inverting quasi-units we obtain the following definition of the Donaldson-Fukaya-Seidel type category $$FS(Y_\tau,v_0)= \mathcal{O}_{dir}[Z^{-1}]$$ where $Z$ is a class of quasi-units defined as above amongst degree zero morphisms in $\mathcal{O}_{dir}$. The localisation construction admits, by the universal property of localisations, a functor $\mathcal{O}_{dir}\to FS(Y_\tau,v_0)$. Note that when Lagrangians are in correct position, a result of Abouzaid-Seidel states that morphisms in this localised category are isomorphic to the morphisms that one would obtain geometrically by (partially) wrapping the Lagrangians. In matching the morphisms of the wrapped category with those in the localised category, the quasi-units play a role in establishing quasi-isomorphisms between directed objects, along with the fact that the  isotopy between $\bL$ and $\bL^{\epsilon}$ does not create or destroy any intersections with another object $\bK$. In some applications the directed category is also localised with respect to continuation maps, however, unlike quasi-units these do not induce isomorphism at the level of cohomology via the product map. 

\begin{remark}\label{rem:geom_wrap} The wrapped Floer cohomology on the other hand is obtained, geometrically, as a direct limit over `wrapping categories'. Its objects are isotopies of exact Lagrangians, and morphisms are Floer cohomology of a pair of objects with first, second or both Lagrangians wrapped. For any two objects, as in \cite{GPS20}, we define wrapped Floer cohomology as $HW^*(\bL,\bK)=\varinjlim HF^*(\bL^w,\bK)$, where the limit is taken over all wrappings of $\bL$, with $\bL^w$ being the image of $\bL$ under a large positive Hamiltonian flow (the wrapping). The direct limit is taken to avoid choosing a particular Hamiltonian. The wrapped Fukaya category morphisms are then defined by lifting the wrapped Floer cohomology above to the chain level. However, this is an approach we do not adopt, instead, we localise $\mathcal{O}_{dir}$ with respect to a class of quasi-isomorphisms to define $FS(Y_\tau,v_0)$. Furthermore we only require a partial wrapping of Lagrangians and the setup of Abouzaid-Seidel mentioned above applies to this case.  Thus, in our case the Fukaya-Seidel category of the Landau-Ginzburg model $(Y_\tau, v_0)$ is, in fact, the partially wrapped Fukaya category with one stop at infinity, as in \cite[\textsection 8.6]{GPS22}.
\end{remark}

The directed category $\mathcal{O}_{dir}$ is an $A_{\infty}$-precategory. In particular, for any collection  $\bL_0,\bL_1,\ldots,\bL_k$ of objects in $\mathcal{O}_{dir}$, as long as $\bL_0>\bL_1>\ldots>\bL_k$ is satisfied, one can define the structure map $M^k$ by counting $J$-holomorphic discs for a choice of a regular almost complex structure $J$, discussed in more detail in Section \ref{sec:regular_J}. The quasi-units induce a quasi-isomorphism via the product map among the directed objects that is,  for any $\bL,\bK\in Ob(\mathcal{O}_{dir}),$  $$M^2(\cdot, e_\bL):CF^*(\bL,\bK)\to CF^*(\bL^{\epsilon},\bK).$$  This is an isomorphism at the level of cohomology (see \cite[Appendix A.4]{ushape} for details). Similarly a quasi unit $e_\bK\in CF(\bK,\bK^{-\epsilon})$ induces an isomorphism between morphism groups $CF^*(\bL,\bK)\to CF^*(\bL,\bK^{-\epsilon})$ via the product $M^2(e_\bK,\cdot)$. 

\begin{remark}
    By definition, the quasi-unit $e_\bL$ in $HF(\bL^{\epsilon},\bL)$ is the image under the PSS morphism; it serves as a \textit{weak identity morphism} in the sense of \cite{efimov2011proof}.  A weak identity morphism is the cohomology class of a strong identity morphism. A {\it strong identity morphism} is one which induces the identity map between (morphism) chain complexes via the product map. There is also a way to construct the quasi-unit at the chain level: this can be found in \cite[Equation (3.42) of \textsection 3.4]{AAhypersurf}. 
\end{remark}

\textbf{Morphisms in the total space:} The morphisms in the DFS-type category of $(Y_\tau,v_0)$ are given by the cohomology of $(CF(\bL, \bK),\partial: CF(\bL, \bK)\to CF(\bL, \bK))$. The differential $\dd$ counts bigons, with boundary conditions given by these Lagrangians, that are $J$-holomorphic for some regular $J$. For non-transversely intersecting Lagrangians, we must perturb one of them, and this cannot be done with a Hamiltonian perturbation on the total space $Y_\tau$. We must carefully choose a perturbation because the symplectic form is not a product of one on the base and one on the fibre, so Hamiltonian perturbation may not respect the base and the fibre structure. Instead, we isotope the U-shaped curves, that are the projected Lagrangians, to transversely intersect in the base and a Hamiltonian perturbation is only used in the fibre. Fixing a Lagrangian in the $-1$ fiber, all the objects in the Fukaya-Seidel category obtained via parallel transport along U-shaped curves that go to infinity in slightly different directions, upon localisation, become isomorphic. In summary, the definition of the DFS-type category on $(Y_{\tau},v_0)$ is:
\begin{definition}
The Donaldson-Fukaya-Seidel type category has objects that are (thimble-like) admissible Lagrangians in Definition \ref{def: fibered Lagrangian} and morphisms which are obtained by localising at quasi-units and passing to cohomology on the morphism spaces defined in Equation \eqref{eq:mor_dir_cat}.
\end{definition} 
It remains to define the moduli spaces. The \emph{differential} $\partial$ on the total space counts bigons weighted by area.

 This count is obtained from the moduli space of pseudo-holomorphic curves with boundary on two Lagrangians $\bL,\bK$ in the total space and for a regular almost complex structure $J$: 
\begin{equation}\label{eq:general_diffl_M}
    \cM(p, q;\beta,J):=\left\{u: \bR \times [0,1] \to Y_\tau \middle\vert \begin{array}{l}\ \overline\partial_J(u)=0,\ 
 \int_{\bR \times [0,1]} u^*\omega_\tau<\infty,\\ u(\bR,0) \subset \bL, \ u(\bR,1) \subset \bK, \\u(-\infty) = q,\  u(+\infty) = p, [u]=\beta
\end{array}\right\}/(u \sim u_a)
\end{equation}
where $u_a(s,t) = u(s-a,t)$ for each $a \in \bR$ is the translation in the $s$ direction. Note that the strip is biholomorphic to the disc with two boundary points removed. So we can also denote this moduli space by $\mathcal{M}((\mathbb{D},\partial \mathbb{D}),(Y_\tau,\bL \cup \bK); p, q,\beta, J)$. The moduli space of such pseudo-holomorphic strips of Maslov index 1 has dimension 0 and can be counted. A sketch of the existence of a regular almost complex structure appears in Section \ref{subsec: moduli_curves}.

In the notation of this paper, consider two intersecting U-shape curves in the base which define Lagrangians $\bL_{\sk_1,b_1}, \bL_{\sk_2,b_2}$ in the total space for $\sk_1, \sk_2\in\mathbb{Z}$ and $b_1, b_2\in\mathbb{R}^g$. Corresponding to the two intersection points in the base (see Figure \ref{fig: ushape}) $\bL_{\sk_1,b_1} \cap \bL_{\sk_2,b_2}$ lies in two fibers over each of these points in the base. 
\begin{lemma}\label{lemma: exact_seq_hom}
There is an exact sequence
\[
CF(\ell_{\sk_1+1,b_1}, \ell_{\sk_2,b_2})[-1]\xrightarrow{\partial} CF(\ell_{\sk_1,b_1}, \ell_{\sk_2,b_2})\xrightarrow{q} HF(\bL_{\sk_1,b_1}, \bL_{\sk_2,b_2})\to 0
\]
where $q$ is a quotient map that makes the above sequence exact. In order to compute the differential between fibers we use the monodromy result in Corollary \ref{thm: phi}, which implies 
\[CF(\Phi(\ell_{\sk_1,b_1}), \ell_{\sk_2,b_2})=CF(\ell_{\sk_1+1,b_1}, \ell_{\sk_2,b_2}).
\]
\end{lemma}
The differential increases degree by 1 and the choice to grade by $-1$ is done to mirror the gradings on the B-side. Using the Leibniz rule, as motivated in the introduction of Subsection \ref{sec: objects in Y} and detailed in Subsection \ref{subsec:differential_calculation}, we find that computing $\partial$ thus amounts to counting bigons lying over one in the base of $v_0$ which limit to $\ell_{\sk_2,b_2} \cap \ell_{\infty,b(x)}$ in one fiber and $\Phi(\ell_{\sk_2,b_2}) \cap \ell_{\infty,b(x)}$ in the other fiber. Here recall $\ell_{\infty,b(x)}$ is the Lagrangian
$$
\ell_{\infty,b(x)}=\left\{ (r, \theta)\in \bR^{2g}/\bZ^{2g}:  r=b(x) \right\}
$$
and $\Phi$ is the parallel transport map with respect to the horizontal distribution determined by $\omega$ as in Equation \eqref{MonoPhi}.

By the above Lemma \ref{lemma: exact_seq_hom}, the chain-level morphism spaces in our category split as follows:
\begin{equation}\label{eq: CF_tot_space}
CF(\bL_{\sk_1,b_1}, \bL_{\sk_2,b_2})=CF(\ell_{\sk_1+1,b_1}, \ell_{\sk_2,b_2})[-1] 
 \oplus  CF(\ell_{\sk_1,b_1}, \ell_{\sk_2,b_2}).
\end{equation}
This is also depicted in Figure \ref{fig: ushape}. 

The \emph{structure map} $M^2$ for the total space $Y$ is defined as follows, 
\begin{equation}\label{mu_2_Y} M^2: HF(\bL_{\sk_2,b_2}, \bL_{\sk_3,b_3}) \otimes   HF(\bL_{\sk_1,b_1}, \bL_{\sk_2,b_2})  \to HF(\bL_{\sk_1,b_1}, \bL_{\sk_3,b_3}).
\end{equation} This is given by the corresponding product map in the fibres. Another application of Lemma \ref{lemma: exact_seq_hom} gives the following commutative diagram, where $q$ denotes the quotient map. All Floer groups $HF(\bL_{\sk_1,b_1}, \bL_{\sk_2,b_2})$ in the top row are quotients $CF(\ell_{\sk_1,b_1}, \ell_{\sk_2,b_2})/\dd (CF(\ell_{\sk_1+1,b_1}, \ell_{\sk_2,b_2})[-1])$ of Floer cochain groups in the bottom row. Note that the product structure is preserved in the fibre over $-1$, and intersection points only appear in two degrees in $HF(\bL_{\sk_1,b_1}, \bL_{\sk_2,b_2})$ (for instance if $\sk_1 < \sk_2$ then the two degrees are 0 and $-1$). By the Leibniz rule and the fact that the differential increases degree by 1, multiplication passes to a well-defined operation on the quotient, on cohomology of Lagrangians in the total space. This can be visualized in Figure \ref{fig: product}. Given $\bL_{\sk_1,b_1}, \bL_{\sk_2,b_2}$ and $\bL_{\sk_3,b_3}$ Lagrangians in the correct position,
\begin{equation}\label{eq: mu2_quotient}
 \begin{tikzcd}[row sep=huge]
   M^2: & HF(\bL_{\sk_2,b_2}, \bL_{\sk_3,b_3}) \otimes   HF(\bL_{\sk_1,b_1}, \bL_{\sk_2,b_2})  \arrow[r]& HF(\bL_{\sk_1,b_1}, \bL_{\sk_3,b_3}) \\ 
\mu^2: & CF(\ell_{\sk_2,b_2}, \ell_{\sk_3,b_3})\otimes   CF(\ell_{\sk_1,b_1}, \ell_{\sk_2,b_2})\arrow[u,"q"]\arrow[r]& CF(\ell_{\sk_1,b_1}, \ell_{\sk_3,b_3}). \arrow[u,  "q"]
\end{tikzcd}
\end{equation}

\begin{remark}[\textcolor{black}{Contributions of our work}]
Our setting is that of a non-exact fibration because the fibres are compact tori, as opposed to Seidel's in \cite{seidel}. Our fibration is also non-Lefschetz, where the degenerate fibre over $0$ is not a Lefschetz singularity. Moreover the fibres degenerate to something too singular and so Lagrangians project to curves that go around the origin in a U-shape avoiding the origin as in \cite{ab_seid} (Seidel's is also a singular fibration, but in our case Lagrangian thimbles would have a 2-dimensional or higher torus being pinched to a point and that would not result in a smooth submanifold structure for the Lagrangian). Neither the total space nor the Lagrangians in the total space are monotone, that is, areas of the discs are not proportional to Maslov indices of the discs. As in \cite{Ca}, all discs have Maslov index 2 but their areas vary by a formula of Cho-Oh \cite{cho_oh}.
\end{remark}

\subsection{Moduli spaces, regular choices and quasi-invariance}\label{subsec: moduli_curves}
In this section we set up and define the moduli spaces used in the count of pseudo-holomorphic curves. Here we again follow \cite{Ca} and \cite{seidel} using terminology and details therein. We define these moduli spaces by considering a collection of pseudo-holomorphic maps, quotienting by reparameterization followed by compactification.

\subsubsection{Pseudoholomorphic maps}\label{sec:pseudo_maps} We mention here the source curves $S$ used to define the pseudo-holomorphic discs contributing to the differential and product. This $S$ will be one of the following:
\begin{enumerate}[(i)]
\item $M^k$ counts dimension 0 compact moduli spaces of section-like discs with $k+1$ marked boundary points (intersection points), with domain given by boundary-punctured unit disc 
$$
\mathbb{D}\backslash \{z_0,\ldots,z_k\}
$$ 
for $k \geq 1$ where punctures go to intersection points. Here we will be using $M^1$ and $M^2$ throughout the calculations. The above configuration may have a target that passes through the central fiber, and so we may have sphere bubbles. This is excluded for regular $J$ by \cite[Remark 3.18]{AAhypersurf}; moduli spaces counted in $M^k$ are 0-dimensional but \emph{sphere bubbling} is a codimension 2 phenomena which would result in a negative dimensional manifold that would therefore have to be empty. \emph{Multiple covers} and \emph{disc bubbling} are excluded in Lemma \ref{lem:mult_cover}.

\item Possible \emph{strip-breaking}: there is no strip-breaking for bigons considered in $M^1$ by Lemma \ref{lem:no_strip_break}. There is strip-breaking for triangles, which will be part of our calculations, as follows. The boundary of the dimension 1 strata of the compactified moduli space of discs with 3 marked boundary points (intersection points) has configurations with domain given by one disc with 2 marked boundary points attached to one disc with 3 marked boundary points, both identified at 1 of their respective marked boundary point
$$
S=\bD\backslash\{z_1\} \cup_{z_0} \bD\backslash \{z_1',z_2'\}
$$
This is used to give a Leibniz rule in Lemma \ref{lem: Leibniz}.

\item \textcolor{red}{Cobordism/Seidel's parametrized moduli space}: To count a differential with an intermediary Lagrangian, we construct a cobordism between the desired moduli space and a different moduli space, during which we vary both the Lagrangians and the almost complex structure. Sphere bubbling from within this 1-dimensional parametrized moduli space, which compares the starting and ending counts of solutions, is excluded by the third paragraph of \cite[Remark 3.18]{AAhypersurf}.

The configurations in the ending moduli space count of solutions are two discs glued together at a point $z_0$ with one of the discs having two boundary punctures $z_1,z_2$ and the other disc passing through the central fiber so may have sphere bubbles, so 
$$
S=\bD \cup_0 (\cup_I S^2) \cup_{z_0} \bD\backslash \{z_1,z_2\}
$$
We will break this down into three pieces:
\begin{enumerate}[1.]
    \item We will consider discs bounded by one Lagrangian and with one marked boundary point, so the domain is
$$
S = \mathbb{D} 
$$
where the marked boundary point does not go to an intersection point but just to some point on a fixed Lagrangian. This is Lemma \ref{lem: global_disc_count} and proven in the Appendix.

\item Possible sphere bubbling: The above configuration will have a target that passes through the central fiber, and so we may have sphere bubbles. So another configuration is one for which the domain is a disc with one boundary marked point, and identified at 0 to a configuration  of spheres indexed by some set $I$, so 
$$
S=\bD \cup_0 (\cup_I S^2).
$$
This is considered in Theorem \ref{open_mirror} for a non-regular $J$ and is excluded for regular $J$ in Lemma \ref{lem:bubble_exclude}. The reason why we do it for a non-regular $J$ is because the standard $J_0$, which is non-regular, is the only way we can do the count of discs in the lemma referred to in the above item, Lemma \ref{lem: global_disc_count}. But the count of discs union spheres is a well-established Gromov-Witten invariant.

\item $S=\bD  \cup_{z_0} \bD\backslash \{z_1,z_2\}$. One of the marked points here does not go to an intersection point but is merely where two curves are glued. The $\bD$ component is treated above in 1. For the second component, we still treat $\bD\backslash \{z_1,z_2\}$ with its additional marked boundary point as part of a triangle count. It does not pass through the central fiber so we can deform it to a regular fiber, which we use the framework developed in our paper \cite[Corollary 2.6]{ACLLe} and is described in Lemma \ref{lem:top_arrow} and Figure \ref{fig: prism_complex}.

\end{enumerate}

\end{enumerate}
In particular, $Y_\tau$ deformation retracts to the central fibre $v_0^{-1}(0)$, which as a degeneration of $T^{2g}$, can have non-trivial $H_2$ because it is a quotient of toric divisors by $\Gamma_\tau$. For example, when $g=2$ the central fiber $v^{-1}(0)$ is a degeneration of $\mathbb{T}^{4}$ that is isomorphic to $\mathbb{C}\mathbb{P}^2(3)/\Gamma_\tau$, and $H_2(\mathbb{C}\mathbb{P}^2(3)/\Gamma_\tau)\cong \bZ^{4}$ is computed in \cite[Lemma 4.28]{Ca}. Therefore, the third case must be considered. It will follow from Lemma \ref{lem:bubble_exclude} that these are the only three cases we need to consider. The target space of the pseudoholomorphic discs is the total space of our symplectic fibration $(Y_\tau,v_0)$. The homology of $Y_\tau$ equips us to classify the possible choices for $\beta=[u]$ for pseudoholomorphic maps $u:S\to Y_\tau$. Moreoever, we need an almost complex structure which is compatible with the symplectic form $\omega_\tau$ on $Y_\tau$. We define below the space of such almost complex structures which equal the standard $J_0$, induced from complex toric coordinates, near the boundary (that is, outside a region $U$ in $Y_\tau$ that projects to a neighbourhood of the origin under $v_0$). Let
\begin{equation}\label{eq: J-space}
\mathcal{J}_{\omega_\tau}(Y_\tau,U):=\{J\in \Omega^0(Y_\tau,\End(TY_\tau))\mid J^2=-\mathbf{1}, \omega_\tau(\cdot,J\cdot) \mbox{ is a metric, } J|_{Y_\tau\setminus U}\cong J_0\},\end{equation}
where $U $ is an open neighbourhood of the singular fibre $v_0^{-1}(0)$. Generalizing the notation of \cite[\textsection 5]{ACLLb} from $S=\bD$ to the three settings of $S$ above,
\begin{definition}\label{def:Jhol_curve}
Let $J\in \mathcal{J}_{\omega_\tau}(Y_\tau,U)$ and $\bj \in \mathcal{J}(S)$, the space of almost complex structures on $S$.  A \underline{$J-$holomorphic curve} is the image of a $J$-holomorphic map with Lagrangian boundary conditions of the form  $$u: (S,\partial S, \{ z_0,\ldots, z_k\})\to \left(Y_\tau,\bigcup\limits_{\pi_0(\partial S)}\mathbf{L}_{\sk,b}, \{ p_0,\ldots,p_k\} \right), \qquad du \circ \bj = J \circ du.$$
\end{definition}
For the standard almost complex structure $J_0$, by the Riemann mapping theorem, $v_0\circ u$ is a biholomorphism onto its image. The map $v_0$ projects the $J_0$-holomorphic disc $u$ to a polygon in the base. For generic $J$ close to $J_0$, the pseudoholomorphic map $u$ is instead ``section-like" (see \cite[Definition 4.30]{Ca}), meaning it still has intersection number 1 with the fibers of $v_0$.

 The maps we consider are \emph{stable} maps. However our domain is either a disc with one marked point on its boundary, or a disc with a marked point on its boundary attached to a sphere at an interior point in each, which are not stable. So quotienting by reparameterization plays the role of stabilisation. The moduli space of stable curves exhibits Gromov convergence as follows. Sphere bubbling, disc bubbling, and strip breaking can result in a limit of pseudo-holomorphic discs. Only sphere bubbling can occur in a limit of pseudo-holomorphic spheres. In both cases, the compactification of the moduli space of unparameterised curves is a union over possible bubble trees of unparameterised curves that indicate the possible limit configurations. Conversely any such configuration can be viewed as a limit of $J$-holomorphic curves by pregluing the maps, that is, pasting them together.
 
 For $S$ a sphere, the moduli space has a compactification as shown in \cite[Theorem 5.3.1]{mcduff2012j}. For a moduli space of discs in a compact symplectic manifold, the moduli space has a compactification as shown in \cite{Ye94}. For a moduli space of discs in a non-compact symplectic manifold, we have a maximum principle as in \cite[Proposition 3.10]{AAhypersurf} which ensures discs remain within a compact submanifold of $Y_\tau$ and the result for compact manifolds can be applied. Related discussion and how this is adapted to our setting can be found following Definition 4.32 in \cite{Ca}. The topology, Hausdorffness, and that sequential compactness implies compactness is shown in \cite[Lectures 5-7]{math667}.

There is no sphere bubbling for a regular almost complex structure in our setting by Lemma \ref{lem:bubble_exclude}, and so we want to show that a regular $J$ always exists. In this way we are able to exclude sphere bubbling as well. 

\subsubsection{Existence of regular almost complex structures}\label{sec:regular_J}
Recall the space $\mathcal{J}_{\omega_\tau}(Y_\tau,U)$ of almost complex structures in Equation \eqref{eq: J-space}. This set is non-empty because it contains $J_0$ and is contractible for the same reason as for the space of all $\omega$-compatible almost complex structures. We say that an almost complex structure $J\in \End{TY_\tau}$ is \emph{regular} if the linearization of the Cauchy-Riemann operator $\bar{\partial}_{J}$ is surjective, for all $J$-holomorphic maps $u:(S,\bj)\to (Y_\tau,J)$. \emph{Regularization} refers to  perturbation of the operator $\bar{\partial}_J$ to be equivariantly transverse to the zero section of a Banach bundle. The term \emph{geometric regularization} means these perturbations are obtained by perturbing $J$. The set of almost complex structures  $\mathcal{J}_{\omega_\tau}(Y_\tau,U)$ is used to prove geometric regularization in \cite[Section 4.5]{Ca}. 

Recall from Equation \eqref{eq: total space Lagrangian} the definition of Lagrangians in the total space obtained by parallel transporting Lagrangians in the fiber. In the statement of the lemma below
$$\bL|_{\gamma}:=\mathop{\cup}\limits_{\bk\in I\subset \mathbb{Z}}\mathop{\cup}\limits_{\gamma_\bk}\ell_{\bk}$$
for curves $\gamma_\bk$ in the base along which $\ell_{\bk}$ is parallel transported. Note that since all maps to $Y_\tau$ are polygons when projected via $v_0$ to the base, all discs pass through the singular fiber at zero.

\begin{lemma}[Geometric regularization {\cite[Lemma 4.47]{Ca}}]\label{lem: dense_reg_J} There exists a dense set $\mathcal{J}_{reg}\subset \mathcal{J}_{\omega_\tau}(Y_\tau,U)$ such that for all $J\in \mathcal{J}_{reg}$ and $J$-holomorphic maps $u:(\mathbb{D},\partial\mathbb{D},\{z_0,\ldots,z_{|I|}\})\to (Y_\tau,\bL|_{\gamma}, \{p_0,\ldots,p_{|I|}\}) $, the linearized operator $\overline{\partial}_{J}$ is surjective for $\bL|_{\gamma}$ defined above. 
\end{lemma}
We briefly sketch here the existence of a regular $J$, details of which can be found laid out in four steps following Remark 4.48 of \cite{Ca} which adapts the proof of Theorem 3.1.6 in \cite{mcduff2012j} to the setting with Lagrangian boundary conditions. 

For a fixed homology class $\beta\in \pi_2(Y_\tau,\bL|_{\gamma})$, we define the (not yet compactified) space of parameterized $J$-holomorphic curves 
\begin{equation}\label{eq: moduli_sp}
    \widehat{\mathcal{M}}_{\mathcal{J}}:= \{(u,J)\mid J\in \mathcal{J}^l_{\omega_\tau}(Y_\tau,U), u\in \mathcal{B}_{\beta}^{1,p}, \overline{\partial}_J(u)=0\},
\end{equation} 
where $\mathcal{J}^l_{\omega_\tau}$ denotes the space of all $\omega_\tau$-compatible almost complex structures of class $C^l$, $\mathcal{B}^{1,p}_{\beta}$ is the space of $J$-holomorphic discs in the Sobolev space $W^{1,p}((\mathbb{D},\partial\mathbb{D}),(Y_\tau,\bL|_{\gamma}))$ of equivalence classes of $p$-integrable maps $(\mathbb{D},\partial\mathbb{D})\to (Y_\tau,\bL|_{\gamma}) $ whose first derivatives are $p$-integrable too. These maps represent the homology class $\beta$ and with the correct boundary conditions.

There is a Banach manifold structure on each of the spaces $\mathcal{B}^{1,p}_{\beta}$ and $\mathcal{J}^{l}_{\omega_\tau}(Y_\tau,U)$. Let us denote by $\mathcal{E}^p$ the bundle over base $\mathcal{B}^{1,p}_{\beta}\times\mathcal{J}^{l}_{\omega_\tau}(Y_\tau,U)$ with fibre $L^p(\mathbb{D}, \Lambda^{0,1}\otimes_J u^*TY_\tau)$, the space of $J$-antilinear one forms on $\mathbb{D}$ of class $L^p$ with values in the bundle $u^*TY_\tau$. This bundle can be trivialized using the exponential map ($\zeta\mapsto \exp_u{\zeta}$) over a neighborhood of $u$ in the first component and using parallel transport over a neighborhood of $J$ in the second component. This trivializes the bundle over a neighbourhood of the base, and a composition of these maps gives it the structure of a Banach bundle. The section of this Banach bundle defined by  $s(u,J):=\overline{\partial}_J(u)$ is a Fredholm section. That is, it is a section whose linearization is a Fredholm operator. This means that the dimension of the kernel minus the dimension of the cokernel is finite, and the image of the operator is closed. The moduli space we are interested in will be the zero set of this Fredholm section.

The derivative of this section is the sum of an operator $D_u$ and a bounded linear operator $\frac{1}{2}\dot{J}\circ du\circ j$, where $\dot{J}$ denotes a vector in the tangent space of $\mathcal{J}^l_{\omega_\tau}$ (see \cite[Proof of Proposition 3.2.1]{mcduff2012j}, \cite[Equation (4.17)]{Ca}). The operator $D_u$ can be defined as the derivative $d\mathcal{F}_u (0)$ of the following map 
\begin{eqnarray}\label{eq:lin_dbar_def}
\mathcal{F}_u: W ^{1,p}((\mathbb{D},\partial\mathbb{D}),(u^*TY_\tau,u^*T\bL|_{\gamma}))&\to& L^p(\mathbb{D}, \Lambda^{0,1}\otimes_J u^*TY_\tau)\\
\zeta&\mapsto& \bar{\partial}_J (\exp_u \zeta).
\end{eqnarray}
By the Riemann-Roch theorem for linear CR-operators on Riemann surfaces with boundary (\cite[Theorem C.1.10]{mcduff2012j}), the operator $D_u$ is Fredholm.

Any section-like $u$ must be somewhere injective. Thus at any $(u,J)$ such that $s(u,J)=0$ and for any non-zero element $\eta$ in $L^p(\mathbb{D}, \Lambda^{0,1}\otimes_J u^*TY_\tau)$, we can construct a $\dot{J}$ supported in a neighborhood consisting of somewhere injective points around a point where $\eta$ is not zero, so that $\int_\bD \eta(\dot J \circ du \circ j) >0$. Therefore the annihilator of the derivative $ds$ is zero and by the Hahn-Banach theorem, $ds$ has dense image. But also by the Fredholm property, the image is closed, hence $ds$ surjective. Since $ds$ is surjective, this implies it has a right inverse. Thus 0 is a regular value of $s(u,J)=\bar{\partial}_J(u)$ and, by the Implicit Function theorem \cite[Theorem A.3.3]{mcduff2012j}, $s^{-1}(0)=\hat{\mathcal{M}}_{\mathcal{J}}$ is a $C^{l-1}$-Banach submanifold of $\mathcal{B}^{1,p}\times \mathcal{J}^l_{\omega_\tau}(Y_\tau,U)$ and it inherits separability.   

Consider the projection $\Pi:\hat{\mathcal{M}}_{\mathcal{J}}\to \mathcal{J}^l_{\omega_\tau}(Y_\tau,U)$ which sends $(u,J)$ to $J$. The kernel and cokernel of $\Pi$ is the same as the kernel and cokernel of $D_u$. Since $D_u$ is Fredholm, then so is $\Pi$. Furthermore its linearization is surjective. Thus $\Pi$ is regular whenever $J$ is regular. An application of the infinite version of the Sard-Smale theorem (see \cite[Theorem A.5.1]{mcduff2012j}), gives that the set of all such regular $J$ is dense in $\mathcal{J}^l_{\omega_\tau}(Y_\tau,U)$. This concludes our sketch of the existence of regular $J.$

\subsubsection{Moduli space and compactification}
For a regular $J$, the moduli space of parametrerized $J$-holomorphic curves as defined above, in Equation \eqref{eq: moduli_sp}, is denoted by $\widehat{\mathcal{M}}((\mathbb{D},\partial \mathbb{D}),(Y_\tau,\bL|_{\gamma}); \beta, J):= \{u| (u,J) \in  \widehat{\mathcal{M}}_{\mathcal{J}}\}$.
This is a manifold of finite dimension equal to index$(D_u)$ (see \cite[Lemma 4.50]{Ca} and also \cite[Theorem 3.1.6 (i)]{mcduff2012j}). This follows from the tangent space of the moduli space being given by $\ker{D_u}$ and the fact that $\coker{D_u}=0$. So the Fredholm index of $D_u$ is the dimension of the manifold.
Once we quotient with respect to reparameterization we drop the hat in the notation for the resulting moduli space. In Equation \eqref{eq:general_diffl_M}, this is done by quotienting by a translation action. In the remaining cases in this paper, this is done by fixing three or more boundary points to map to either Lagrangian intersection points or isolated points at which two curves are glued, thus fixing a slice of the action of the automorphism group of the domain.

Note that the moduli space of discs with one marked boundary point $pt$ at which another disc is glued, as needed for calculations later on, is zero-dimensional by the point constraint, so we no longer need to quotient by automorphisms of the domain. Thus we can simply denote it with $\mathcal{M}((\mathbb{D},\partial \mathbb{D}),(Y_\tau,\bL|_{\gamma}); \beta, J)$ as in Equation \eqref{eq:general_diffl_M}.  

Now we discuss Gromov compactness by considering possible limit configurations of curves.

\begin{lemma}[Excluding disc bubbling and multiple covers for type (i)]\label{lem:mult_cover}
    For section-like discs with domain of type (i), disc bubbling and multiple covers are excluded.
\end{lemma}

\begin{proof}
    In our setting, for fixed $\beta$ and Lagrangian boundary condition, there are no multiply covered discs for section-like discs because of the 1-1 condition. There is also no disc bubbling under reparameterization. Indeed, in case there is a disc bubble, it will have boundary in a single Lagrangian. Since Lagrangians in the total space project to U-shaped curves which do not bound a region, the bounding Lagrangian must be completely contained in the fibre. However, linear Lagrangians in the torus fibre have zero relative $\pi_2$, so they do not bound discs. Hence there can be no disc bubbling in the fibre or in general. 
\end{proof}

\begin{lemma}[Excluding strip-breaking for type (ii) when $k+1=2$]\label{lem:no_strip_break}
    For section-like discs with domain of type (i) in the differential, where we count bigons and $k+1=2$, strip-breaking can also be excluded.
\end{lemma}

\begin{proof}
    Discs counted in the differential $M^1$ have Maslov index 1, and they are section-like. If a strip was broken in these bigons, we would see two bigons in the base whose indices sum to Maslov index 1. But a bigon on the base $\bC$ has Maslov index 1, so together they would sum to index 2, contradiction. Similarly for index 0 section-like discs counted in composition $M^2$, they cannot break off an index 1 section-like bigon in the base. Lastly, we will also consider discs with one boundary marked point and bounded by one special Lagrangian. The Maslov index of these discs is determined by twice their intersection number with the toric divisor by \cite[Lemma 3.1]{t_duality}. Because the discs cover discs centered at the critical value 0 in the base, they intersect the toric divisors with intersection number 1 and therefore have Maslov index 2. If a strip was broken off at the marked point then again we would have a Maslov index 1 bigon in the base, but the main component would still intersect the toric divisor with intersection number 1. Summing together would give Maslov index 3, a contradiction since the starting disc had Maslov index 2.
\end{proof}

\begin{lemma}[Excluding curves with domain of type (iii.2) for regular $J$ {\cite[Corollary 4.53]{Ca}}]\label{lem:bubble_exclude}
The dimension of moduli space of stable configurations consisting of a disc with one marked boundary point identified at its center to one or more sphere bubbles for regular $J$, is negative hence the moduli space is empty. In particular, the moduli space of any somewhere injective disc passing through an open set $U$ union any configuration of multiply covered discs and simple spheres can be excluded.  
\end{lemma}

In order to prove one can exclude bubbling in this setting one can prove on similar lines to the proof for existence of regular $J$ the following (see \cite[Lemma 4.52]{Ca}). There exists a dense set $\mathcal{J}_{reg}((Y_\tau,\partial Y_\tau), (\mathbb{D}\cup \mathbb{P}^1))$ of regular $J$ for the moduli space of maps with domain a simple sphere attached to a somewhere injective disc at a boundary marked point (the maps are section-like hence somewhere injective). The extra constraint here is the point of attachment in the sphere union disc configuration in the domain of these maps. The proof for a disc is sketched above whereas the proof for a sphere can be found in \cite[Chapter 3]{mcduff2012j}. Thus for regular $J$,  the moduli space of disc union sphere configurations is a manifold of dimension equal to the Fredholm index which is negative (a disc with one boundary point is in a zero-dimensional space and a sphere in codimension 2), so the moduli space is empty. This excludes sphere bubbling as well. 

\begin{proof} For a simple disc $u: (\bD, \dd \bD) \to (Y_\tau, L)$, the rank of $u^*TY_\tau$ is $g+1$. So by \cite[Theorem C.1.10(ii)]{mcduff2012j} and \cite[Lemma 3.1]{t_duality}, the dimension of the moduli space of these section-like discs is $(g+1)\cdot 1 + 2=g+3$ because the Euler characteristic of a disc is 1 and the Maslov index is twice the intersection number of the disc with the central fiber, so 2.

With 1 marked boundary point we have an additional dimension coming from the choice of the domain boundary point. But it is constrained to lie on a fixed point of the $g+1$ real-dimensional Lagrangian $L$ so that cuts down the moduli space dimension by $g+1$. So in total 
$$
(g+3)+1-(g+1)=3.
$$
Now we add the sphere bubble, and quotient by reparametrization of the domain of the disc attached to the sphere at one point. The automorphism group of the sphere with one fixed point is dimension 2, and the automorphism group of the disc has dimension 3. That cuts down the dimension of the moduli space by 5, and $3-5=-2$. A $-2$-dimensional space must be empty. This was for starting with a simple disc. From \cite[Theorem A, Theorem B]{lazz2}, any $J$-holomorphic disc contains a simple $J$-holomorphic disc. Since the configurations with a simple disc are excluded, so are configurations with a possibly non-simple disc, as it contains a simple one.

 A linear Lagrangian cannot bound a disc so there is no disc bubbling in a fiber.  Discs are not multiply covered as follows: a $J_0$-holomorphic section-like disc $u: \bD \to Y_\tau$ must be unique by the Riemann Mapping Theorem. In general, we restrict to the class of $J$ where $J=J_0$ away from the singular fiber \cite[p 236, line 7]{seidel}. Perturbing $J_0$ to generic $J$ preserves $u: \bD \to u(\bD)$ being 1-1 even if it is no longer a section of $v_0$ near the 0-fiber. This 1-1 feature excludes multiply covered discs. 
\end{proof}

If $J_1$ and $J_2$ are two regular almost complex structures, then they define Fukaya $A_{\infty}$-categories that are equivalent at the cohomological level. In other words the Donaldson-Fukaya categories corresponding to both almost complex structures will be equivalent. Since the objects are Lagrangians, they only depend on the symplectic form, so they remain the same upon changing the almost complex structure. Similarly the Floer complexes which are generated by their intersection points also remain unchanged. \textcolor{red}{Only the structure maps change, and they can be related by continuation maps, as described in the proof in the exact setting of \cite[\textsection (8j)]{seidel}, which can be adapted here.}

\section{Proof of the main theorem}\label{sec:diffl}

\subsection{Outline of chapter}

For simplicity of notation, we denote $\cL_\tau$ as $\cL$. Our goal in the main theorem, Theorem \ref{thm: ACLL}, is to show that
\begin{equation}\label{eq:main}
    HF^*(\hat{\bL}_{\sk_1,[z_1]},\hat{\bL}_{\sk_2,[z_2]})\cong \Ext^*(\cL_{\sk_1,[z_1]},\cL_{\sk_2,[z_2]} )
\end{equation}
as algebras. In order to do this, we first prove it in the case when ${\sk_1} +1 <{\sk_2}$. Then as discussed in Section \ref{sec:Bside_mors}, the Ext groups $\Ext^*(\cL_{\sk_1+1,[z_1]},\cL_{\sk_2,[z_2]})$ are in degree  0 and equals to $H^0(\cL_{\sk_2-\sk_1-1, [z_2-z_1]})$.  Recall this has a basis described in Lemma \ref{lem:line_bdle_sections} with $\sk=\sk_2-\sk_1-1$ and $d+\tau c = z_2-z_1$. Now to proceed, both sides of Equation \eqref{eq:main} can be computed by resolutions. On the A-side, this resolution comes from the differential. We have previously defined the differential in Section \ref{sec:Fuk_Y}. So in this chapter, we must compute it. On the B-side, we have the resolution in Equation \eqref{eq: ses Lk}. Comparing the two resolutions:
\begin{equation}\label{proof_diag}
\begin{tikzcd}[row sep=huge, column sep=2em]
 CF^*(\hat{\ell}_{\sk_1+1, [z_1]},\hat{\ell}_{\sk_2, [z_2]})[-1] \arrow[r,   "{\partial }"] \arrow[d, "\cong"',"{ \cdot C(x,y)}"] & [0.8em]
CF^*(\hat{\ell}_{\sk_1, [z_1]}, \hat{\ell}_{\sk_2,[z_2]}) \arrow[r] \arrow[d,"\cong" '] &
HF^*(\hat{\bL}_{\sk_1, [z_1]} ,\hat{\bL}_{\sk_2, [z_2]}) \arrow[r] \arrow[d]  &0 \\
\Ext^*(\cL_{{\sk_1}+1, [z_1]},\cL_{\sk_2, [z_2]} )   \arrow[r, "  \otimes s_{\tau, 1,0,0}  "]   & [0.7em]\Ext^*(\cL_{\sk_1,[z_1]},\cL_{\sk_2, [z_2]}) \arrow[r] & \Ext^*(\cL_{\sk_1,[z_1]} ,\cL_{\sk_2,[z_2]}\otimes \iota_* \cO_{\Theta_\tau})  \arrow[r]  & 0
\end{tikzcd}
\end{equation}
where recall $s_{\tau,{\sk},d+\tau c,\lambda}$ is the theta function $\vartheta[\frac{c+\lambda}{{\sk}},d ]({\sk}\tau,x^{\sk})$ descended to the abelian variety. The scalar function $C(x,y)$ will be defined in the proof later and relies on a Gromov-Witten invariant computed in \cite{KL}. The first two terms of each resolution can be seen to be isomorphic by HMS for abelian varieties. The first vertical isomorphism is
\begin{equation}\label{eq: mirror_mors1}
\begin{array}{rcl}
       CF(\hat{\ell}_{{\sk_1}+1,[z_1]},\hat{\ell}_{{\sk_2},[z_2]})& \longrightarrow & \Ext(\cL_{{\sk_1}+1,[z_1]},\cL_{\sk_2,[z_2]})  = H^0(V_\tau, \cL_{\bk_2-\bk_1-1, [z_2-z_1]} )\\  
     p_{{\sk_1}+1,b_1,{\sk_2},b_2}(\lambda_{\sk_1+1,{\sk_2}}) &\xmapsto{\phantom{\rightarrow}}& C(x,y) s_{\tau,\bk_2-\bk_1-1, [z_2-z_2],\lambda_{{\sk_1+1,{\sk_2}}}}   \end{array}
\end{equation}
and the second vertical arrow isomorphism is
\begin{equation}\label{eq: mirror_mors2}
\begin{array}{rcl}
   CF(\hat{\ell}_{{\sk_1},[z_1]},\hat{\ell}_{{\sk_2},[z_2]}) & \longrightarrow &\Ext(\cL_{{\sk_1,[z_1]}},\cL_{\sk_2,[z_2]})  = H^0(V_\tau, \cL_{\bk_2-\bk_1, [z_2-z_1]})\\  
     p_{{\sk_1}+1,b_1,{\sk_2},b_2}(\lambda_{\sk_1+1,{\sk_2}})&\xmapsto{\phantom{\rightarrow}}&s_{\tau,\bk_2-\bk_1, [z_2-z_2],\lambda_{{\sk_1,{\sk_2}}}} .
    \end{array}
\end{equation}
This will then imply that the third terms of Diagram \eqref{proof_diag} are isomorphic, that is, that Equation \eqref{eq:main} is true. By Serre duality as explained in Subsection \ref{sec:Serre}, the result also holds for $\sk_1 +1 \geq \sk_2$. The fact that the algebra structure is preserved will follow from inheriting that property under the isomorphisms for the first two terms of the diagram in Equation \eqref{proof_diag}, thus passing to the quotient in the third terms. Together, all these imply that there is a fully faithful embedding $\cA_\tau\to D^b\Coh(\Theta_\tau)$, thus proving Theorem \ref{thm: ACLL}.

\begin{remark}[Notation]

Note that in the proof we call the differential $M^1=\partial$, where the capital $M$'s indicate structure maps on the total space and $\mu$'s indicate structure maps in a fiber. The notation $\partial$ is reserved for the differential on the total space because the differential is 0 on a fiber.
    
\end{remark}

\subsection{Tool 1: The Leibniz rule equation}\label{sec:setup_for_main}

To compute the differential, we use a third Lagrangian $\hat{\bL}_{\infty,[z]}=(\bL_{\infty,b(x)}, \cE_{\infty, a(x)})$ (Definition \ref{def: object L_infty,z}) and the Leibniz rule, one of the $A_\infty$-relations on a Fukaya category. Recall $z=-a(x)-\tau b(x)$ where $a(x) = -\frac{1}{2\pi}\arg(x) - Bb(x)$ and $b(x) = \frac{1}{2\pi} \Omega^{-1} \log|x|$, for $x$ the complex coordinate on the B-side. Note that we use the notation $b(x)$ and $a(x)$ because we will be using $\hat \bL_{\infty,[z]}$ in a way that involves varying $x$.  

\begin{lemma}[Leibniz rule]\label{lem: Leibniz} 
 The Leibniz rule, given by the commutative diagram below, holds.

{\begin{equation}\label{eq: leibniz}
\begin{tikzcd}[row sep=huge, column sep=0.5em]
CF_{Y_\tau}(\hat{\bL}_{{\sk_2},[z_2]}, \hat{\bL}_{\infty,[z]})\otimes CF_{Y_\tau}(\hat{\bL}_{{\sk_1},[z_1]}, \hat{\bL}_{{\sk_2},[z_2]})
\arrow[r,   "{M^2}"] \arrow[d, "{M^1 \otimes \bm{1} + \bm{1} \otimes M^1}"'] & [3em]
CF_{Y_\tau}(\hat{\bL}_{{\sk_1},[z_1]}, \hat{\bL}_{\infty,[z]})\arrow[d, "M^1" '] \\
CF_{Y_\tau}(\hat{\bL}_{{\sk_2},[z_2]}, \hat{\bL}_{\infty,[z]})\otimes CF_{Y_\tau}(\hat{\bL}_{{\sk_1},[z_1]}, \hat{\bL}_{{\sk_2},[z_2]})
 \arrow[r, "M^2"]   & [3em] CF_{Y_\tau}(\hat{\bL}_{{\sk_1},[z_1]}, \hat{\bL}_{\infty,[z]})
\end{tikzcd}
\end{equation}}
\end{lemma}

\begin{proof}
In the absence of disc and sphere bubbling, the Leibniz rule is a standard result about the Fukaya category, see e.g.~\cite[Proposition 2.3]{fuk_intro}. This is because the terms in the Leibniz rule correspond to the boundary points of a  1-dimensional moduli space, so their signed count adds up to zero.  This is indeed our setting as well, as we exclude disc and sphere bubbling in Lemma \ref{lem:bubble_exclude}.

More specifically, consider the 1-dimensional strata of the moduli space of section-like triangles counting the curves with $k=2$ in Definition \ref{def:Jhol_curve} which, similar to the notation below Equation \eqref{eq:general_diffl_M} and \cite[Equation (5.3)]{ACLLb}, we denote
\begin{equation}\label{eq:fam_1dim_tri}
{\cM}^1_3 := \bigcup_{\ind([u])=1} {\mathcal{M}}((\mathbb{D},\partial \mathbb{D}),(Y_\tau,\bL_{\sk_1, b_1}\cup \bL_{\sk_2, b_2}\cup \bL_{\infty,b(x)}), \{p_0,p_1,p_2\}; [u], J)
\end{equation}
for a regular $J$, which we know exists by Lemma \ref{lem: dense_reg_J}. Here we take a trivial spin structure (Remark \ref{rem:spin}) on Lagrangians to orient the moduli spaces. Note that the definition of $\cM_3$ already quotients by automorphisms of the domain $\bD$ because three boundary points are fixed and the only automorphism of $\bD$ fixing three distinct points on the boundary is the identity map. Then by \cite[Equation (2.5)]{fuk_intro} where $k=2$ since we have $k+1=3$ specified points on the boundary, 
 $$
 \dim \cM_3^1 = k-2+\text{ind}([u]) = 2-2+1 = 1.
 $$
The boundary of the compactification $\overline{\cM^1_3}$, with respect to Gromov convergence, is then the boundary of a 1-dimensional manifold, which always has signed count equal to 0. The boundary configurations are discussed in more detail in \cite[Definition 5.2.1, Theorem 5.3.1, Remark 9.2.5]{mcduff2012j}. 

In our setting, recall the discussion in Section \ref{subsec: moduli_curves} that for  regular $J$ we can exclude sphere bubbling, disc bubbling in the fiber, and multiply covered discs. Thus the only possibility is strip-breaking into two pieces, one index 0 triangle attached to one index 1 bigon. There are 3 ways to do so from breaking at each of the three intersection points of the triangle, as in \cite[Proposition 2.3]{fuk_intro}. Counting these three limiting configurations in $\dd \overline{\cM^1_3}$, with orientations from spin structures, gives 0. In other words:
\begin{equation}\label{eq:usu_Leib}
    M^1 \circ M^2 (\cdot, \cdot)- M^2(M^1,\cdot) - M^2(\cdot ,M^1)=0.
\end{equation}
 \end{proof}

\begin{figure}
\centering
	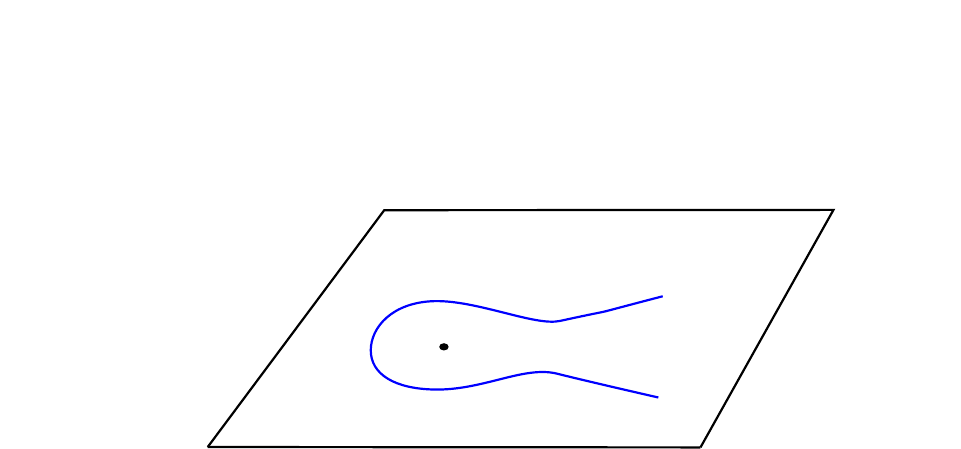
	\caption{The yellow triangle denotes a product in a generic $T^{2g}$ fiber of the fibration $v_0:Y_\tau\to \bC$.   Here in this illustration, the yellow triangle is drawn in one of the $T^2$ components only. The three U-shaped curves drawn in the base are the images under $v_0$ of the Lagrangians $\bL_{\bk_1, b_1}$, $\bL_{\bk_2, b_2}$, and $\bL_{\bk_3, b_3}$ in $Y_\tau$.  Seidel's homotopy, which is Type (iii) in the list at the start of Subsection \ref{sec:pseudo_maps} and depicted in Figure \ref{fig: seidel_htpy}, is carried out on the purple shaded region in base containing the point 0. The black arrows indicate the phase of the projected Lagrangians, used to grade them with the convention in Remark \ref{rem:Lagr_grade}.}
	\label{fig: product}

\end{figure}

 \begin{lemma}[Fiber and base decomposition for the Leibniz rule]\label{lem:leib_simpl}
Assume $\sk_1 + 1 < \sk_2$. By decomposing into Floer groups in the fibers over the base intersection points \verb|left|, \verb|right|${}_1$, \verb|right|${}_2$, and \verb|mid| depicted in Figure \ref{fig: product}, the Leibniz rule of Equation \eqref{eq: leibniz} contains the following commutative diagram

\begin{equation}\label{eq: simplify}
\begin{tikzcd}[row sep=huge, column sep=0.5em]
CF_{\text{\footnotesize{left}}}(\hat{\ell}_{\sk_2, [z_2]}, \hat{\ell}_{\infty, [z]}) \otimes  CF_{\text{\footnotesize right$_1$}}(\hat{\ell}_{{\sk_1}+1,[z_1]},\hat{\ell}_{{\sk_2},[z_2]})[-1] \arrow[r, "{M^2}"] \arrow[d, "\bm{1} \otimes M^1"'] & [1.5em] CF_{\text{\footnotesize mid}}(\hat{\ell}_{\sk_1, [z_1]},\hat{\ell}_{\infty, [z]})[-1]\arrow[d, "M^1"']\\
CF_{\text{\footnotesize left}}(\hat{\ell}_{\sk_2,[z_2]}, \hat{\ell}_{\infty, [z]}) \otimes CF_{\text{\footnotesize left}}(\hat{\ell}_{\sk_1,[z_1]},\hat{\ell}_{\sk_2,[z_2]})   \arrow[r, "M^2=\mu^2_{\text{\footnotesize left}}"] & CF_{\text{\footnotesize left}}(\hat{\ell}_{\sk_1,[z_1]},\hat{\ell}_{\infty, [z]})
\end{tikzcd}
\end{equation}
where $\mu^2_{\text{left}}$ denotes the Floer product in the fiber over the \verb|left| base point. 
 \end{lemma}
The differential $\partial$ in Equation \eqref{proof_diag} that we want is $M^1$ in the left vertical arrow.

\begin{remark}\label{rem:Lagr_grade}
    Until we discuss Serre duality in Subsection \ref{sec:Serre} to cover the remaining cases, we assume $\sk_1 + 1 < \sk_2$, for reasons which will become evident in the proof. fig:M

\end{remark}

  \begin{proof}[Proof of Lemma \ref{lem:leib_simpl}]

{\bf Base and fiber splitting.} This simplification relies on degree considerations from the fact that the grading of a Lagrangian and the degree of an intersection point of two Lagrangians splits into that of sum and fiber as described in \cite[Section 3]{ACLLe}. As depicted in Figure \ref{fig: product}, the projection of two U-shaped Lagrangians intersects in two points in the base. So their morphism complex is a direct sum of two fiber Floer complexes over those points, where one is shifted by degree $-1$, as in Equation \eqref{eq: CF_tot_space}. This comes from a choice of Lagrangian phase, which must be consistent across the Lagrangian.  For the base, we choose the angle according to the choice of arrows in Figure \ref{fig: product}. Since we assumed $\sk_1+1 <\sk_2<\infty$, the intersection points have degree 0 coming from the fiber by \cite[Example 4.6]{ACLLb}. 

{\bf Degree conventions.} On a surface, recall the degree of an intersection point of two curves is obtained by going from the input  Lagrangian to the output, and then closing up the loop counterclockwise; the winding number is the degree at that intersection point. Here, we grade the Lagrangians by grading their projected curves in the base so that the \verb|left| base point is in degree 0. Combined with the fiber, this then matches the degrees in which morphisms appear in the Ext groups on the B-side. Therefore, the bigon in the main differential we want (the combination of the grey and purple regions in the base in Figure \ref{fig: product}) must go from \verb|right| to \verb|left|. For similar reasons, the differential covering the purple region goes from \verb|mid| to \verb|left|. This then reduces computations to the \verb|left| fiber, as explained below. In all bigons, the degrees of the intersection points differ by 1 between the two fibers by \cite[Lemma 3.16]{ACLLe} because in the fiber they have degree 0.  As depicted in Figure \ref{fig: product}, 
\begin{itemize}
    \item $CF(\bL_{{\sk_1},b_1},\bL_{{\sk_2},b_2})$ fibers over \verb|left| (degree 0) and \verb|right|$_1$ (degree $-1$) in the base
    \item $CF(\bL_{{\sk_1},b_1}, \bL_{\infty, b(\bx)})$ fibers over \verb|left| (degree 0) and \verb|mid| (degree $-1$) in the base
    \item $CF(\bL_{{\sk_2},b_2}, \bL_{\infty, b(\bx)})$ fibers over \verb|left| (degree 0) and \verb|right|$_2$ (degree $-1$) in the base
\end{itemize}
Since the differential is of degree 1, the only nonzero contributions can be between intersection points whose degrees differ by 1. Between other intersection points the coefficient in the differential is 0. 

{\bf Simpler but Hamiltonian-equivalent Lagrangians.} For $0\leq s\leq 1$, let  $\Phi^s_{\gamma_0}$ denote parallel transport by an amount $2\pi s$ counterclockwise around the circle radius $r_0$ about the origin, similar to the notation $\Phi^1_{\gamma_0}$ in Definition \ref{def: monodromy}. Then the Floer group over \verb|right|${}_1$ is

\begin{equation}\label{eq:transform_CF}
CF(\Phi_{\gamma_0}^s(\hat{\ell}_{\sk_1,[z_1]}),\Phi_{\gamma_0}^{-(1-s)}(\hat{\ell}_{\sk_2,[z_2]}))  \cong CF(\Phi_{\gamma_0}^1(\hat{\ell}_{\sk_1,[z_1]}),\hat{\ell}_{\sk_2,[z_2]})
\end{equation}
where the isomorphism is induced by the diffeomorphism $\Phi_{\gamma_0}^{1-s}$, applied to both Lagrangians, which preserves the number of intersection points. The reason for using this diffeomorphism is to transform the Floer group into the right side of Equation \eqref{eq:transform_CF} so we can use Lemma \ref{lem: Ham_equivce_Bfield} to replace $\Phi_{\gamma_0}^1(\hat{\ell}_{\sk_1,[z_1]})$ with the simpler Hamiltonian-equivalent Lagrangian $\hat{\ell}_{\sk_1+1,[z_1]}$, because we know how to compute structure maps with these affine Lagrangians in the fiber. Floer cohomology is Hamiltonian invariant so we have
\begin{equation}
HF(\Phi_{\gamma_0}^1(\hat{\ell}_{\sk_1,[z_1]}),\hat{\ell}_{\sk_2,[z_2]}) 
\cong HF(\hat{\ell}_{\sk_1+1,[z_1]},\hat{\ell}_{\sk_2,[z_2]}),
\end{equation}
thus
\begin{equation}\label{ref:plus1_Lagr}
HF(\Phi_{\gamma_0}^s(\hat{\ell}_{\sk_1,[z_1]}),\Phi_{\gamma_0}^{-(1-s)}(\hat{\ell}_{\sk_2,[z_2]}))  
\cong HF(\hat{\ell}_{\sk_1+1,[z_1]},\hat{\ell}_{\sk_2,[z_2]}).
\end{equation}
Similarly over \verb|mid| in the base, we apply the diffeomorphism $\Phi_{\gamma_0}^{-s}$ and then use the fact that $\Phi_{\gamma_0}^{-1}(\hat{\ell}_{\infty,[z]}) = \hat{\ell}_{\infty,[z]}$, since parallel transport only rotates $\theta_1,\theta_2$ according to Lemma \ref{lem: parallel transport}, to obtain the isomorphism
$$
HF(\Phi_{\gamma_0}^{s}(\hat{\ell}_{\sk_1,[z_1]}), \Phi_{\gamma_0}^{-(1-s)}(\hat{\ell}_{\infty,[z]}) )\cong HF(\hat{\ell}_{\sk_1,[z_1]}, \hat{\ell}_{\infty,[z]}).
$$
So we can set the following notations
\begin{equation}
\begin{aligned}
CF_{\text{\footnotesize right$_1$}}^{\sk_1+1,\sk_2} & :=CF((\Phi_{\gamma_0}^s(\hat{\ell}_{\sk_1,[z_1]}),\Phi_{\gamma_0}^{-(1-s)}(\hat{\ell}_{\sk_2,[z_2]}))  \\
CF_{\text{\footnotesize mid}}^{\sk_1,\infty} & :=CF(\Phi_{\gamma_0}^{s}(\hat{\ell}_{k_1,[z_1]}), \Phi_{\gamma_0}^{-(1-s)}(\hat{\ell}_{\infty,[z]}) )\\
CF_{\text{\footnotesize{left}}}^{\sk_1,\infty} & :=CF(\hat{\ell}_{\sk_1, [z_1]}, \hat{\ell}_{\infty, [z]})\\
CF_{\text{\footnotesize{left}}}^{\sk_1,\sk_2}& :=CF(\hat{\ell}_{\sk_1, [z_1]}, \hat{\ell}_{\sk_2, [z_2]}).
\end{aligned}
\end{equation}

{\bf Decompose the Leibniz rule into base and fiber.} 
Writing out the fiber and base decomposition, we can express Equation \eqref{eq: leibniz} as 
\begin{equation}\label{eq: leib_pieces}
\begin{tikzcd}[row sep=huge]
\left(CF_{\text{\footnotesize{right$_2$}}}^{\sk_2,\infty}[-1] \oplus CF_{\text{\footnotesize{left}}}^{\sk_2,\infty}\right)   \otimes  \left(CF_{\text{\footnotesize right$_1$}}^{\sk_1+1,\sk_2}[-1]\oplus CF_{\text{\footnotesize left}}^{\sk_1,\sk_2} \right)\arrow[r, "{M^2}"] \arrow[d, "M^1 \otimes \bm{1} + \bm{1} \otimes M^1"'] & [1.5em] CF_{\text{\footnotesize mid}}^{\sk_1,\infty}[-1] \oplus CF_{\text{\footnotesize left}}^{\sk_1,\infty} \arrow[d, "M^1"']\\
\left(CF_{\text{\footnotesize{right$_2$}}}^{\sk_2,\infty}[-1] \oplus CF_{\text{\footnotesize{left}}}^{\sk_2,\infty} \right)  \otimes \left( CF_{\text{\footnotesize right$_1$}}^{\sk_1+1,\sk_2}[-1]\oplus CF_{\text{\footnotesize left}}^{\sk_1,\sk_2}\right) \arrow[r, "M^2"] & CF_{\text{\footnotesize mid}}^{\sk_1,\infty}[-1] \oplus CF_{\text{\footnotesize left}}^{\sk_1,\infty}.
\end{tikzcd}
\end{equation}
There are four terms in the upper left, 
$$
CF_{\text{\footnotesize{right$_2$}}}^{\sk_2,\infty}[-1]   \otimes  CF_{\text{\footnotesize right$_1$}}^{\sk_1+1,\sk_2}[-1] , \quad CF_{\text{\footnotesize{right$_2$}}}^{\sk_2,\infty}[-1]  \otimes CF_{\text{\footnotesize left}}^{\sk_1,\sk_2} , \quad CF_{\text{\footnotesize{left}}}^{\sk_2,\infty}   \otimes  CF_{\text{\footnotesize right$_1$}}^{\sk_1+1,\sk_2}[-1], \quad CF_{\text{\footnotesize{left}}}^{\sk_2,\infty}   \otimes  CF_{\text{\footnotesize left}}^{\sk_1,\sk_2}. $$ 
The differential we want to compute is  $M^1: CF_{\text{\footnotesize right$_1$}}^{\sk_1+1,\sk_2}[-1] \to CF_{\text{\footnotesize left}}^{\sk_1,\sk_2}$ which can be obtained by restricting to the term 

$$
CF_{\text{\footnotesize{left}}}^{\sk_2,\infty}   \otimes  CF_{\text{\footnotesize right$_1$}}^{\sk_1+1,\sk_2}[-1].
$$
Recall structure maps $M^d$ increase degree by $2-d$ in the Fukaya category. Since $M^1$ increases degree by 1 and there are no points of degree 1, then $M^1 \otimes \bm{1}|_{CF_{\text{\footnotesize{left}}}^{\sk_2,\infty}   \otimes  CF_{\text{\footnotesize right$_1$}}^{\sk_1+1,\sk_2}[-1]}=0$. Furthermore, the top horizontal $M^2$ is degree 0 so it maps $CF_{\text{\footnotesize{left}}}^{\sk_2,\infty}   \otimes  CF_{\text{\footnotesize right$_1$}}^{\sk_1+1,\sk_2}[-1]$ to the degree $-1$ component only. We are left with the diagram which is Equation \eqref{eq: simplify},
\begin{equation}
\begin{tikzcd}[row sep=huge]
CF_{\text{\footnotesize{left}}}^{\sk_2,\infty}\otimes  CF_{\text{\footnotesize right$_1$}}^{\sk_1+1,\sk_2}[-1] \arrow[r, "{M^2}"] \arrow[d, " \bm{1} \otimes M^1"'] & [1.5em] CF_{\text{\footnotesize mid}}^{\sk_1,\infty}[-1] \arrow[d, "M^1"']\\
CF_{\text{\footnotesize left}}^{\sk_2,\infty} \otimes CF_{\text{\footnotesize left}}^{\sk_1,\sk_2} \arrow[r, "M^2"] & CF_{\text{\footnotesize left}}^{\sk_1,\infty}.
\end{tikzcd}
\end{equation}
In particular, the bottom horizontal arrow is $\mu^2_{\text{left}}$, a triangle count among the degree 0 intersection points in the left fiber, which is valid since composition is a degree 0 map in the Fukaya category.
\end{proof}

As previously noted, the differential $\partial$ in Equation \eqref{proof_diag} that we want is $M^1$ in the left vertical arrow of Equation \eqref{eq: simplify}.   By computing and putting together all the maps involved in \eqref{eq: simplify}, we will be able to compute $M_1$ in Section \ref{subsec:differential_calculation}.
The product in the  bottom  horizontal arrow of Equation \eqref{eq: simplify} is given by a  triangle count in the left fiber and is computed in \cite{ACLLc}, and we will recall the explicit formula again in Section \ref{subsec:differential_calculation}. 

The map given by the top horizontal arrow in Equation \eqref{eq: simplify} will be calculated in Lemma \ref{lem:top_arrow} below.  For this map, note that $CF_{\text{\footnotesize{left}}}^{\sk_2,\infty}$ is generated by the only one intersection point in $\ell_{\sk_2, b_2}\cap \ell_{\infty, b(x)}$, denoted by $p_{\sk_2,\infty}^l$.  We will be using the superscripts $l, m, r$  to mark the intersection point in the \verb|left|, \verb|right|, and \verb|mid| fibers, respectively.  The Floer complex $CF_{\text{\footnotesize{right}$_1$}}^{\sk_1+1, \sk_2}$ is generated by the  $\sk_2-\sk_1+1$ intersection points of of $\ell_{\sk_1+1, b_1}\cap \ell_{\sk_2, b_2}$, which can be denoted by $p_{\sk_1+1, \sk_2}^r(\lambda')$, for $\lambda'\in \{1,\ldots, |\sk_2-\sk_1+1|\}^g$, as in Section \ref{sec: fiber hms} (though here we left out the subscripts $b_1,b_2$ for short). The Floer complex $CF_{\text{\footnotesize{mid}}}^{\sk_1,\infty}$ is generated by the only intersection point of $\ell_{\infty,b(x)}\cap \ell_{{\sk_1},b_1}$, which we denote by $p_{\sk_1,\infty}^m$. Then the product map represented by the top arrow is defined by 
\begin{equation}
M^2(p^l_{\sk_2,\infty}, p^r_{\sk_1+1, \sk_2}(\lambda')) = \left(\sum \limits_{\beta: [U]=\beta,\, \ind([U])=0} \# \cM (p_{\sk_2,\infty}^l, p_{\sk_1+1,\sk_2}^r(\lambda'), p_{\sk_1,\infty}^m; \beta, J)\cdot e^{2\pi i \int_\beta \omega_\tau}\text{Hol}_\nabla (\dd \beta) \right) p^m_{\sk_1,\infty}.
\end{equation}

 The product in the bottom horizontal arrow of Equation \eqref{eq: simplify} is given by the triangle count entirely in the left fiber and is computed in \cite[Section 4.5]{ACLLc}.   The Floer complex $CF_{\text{\footnotesize{left}}}^{\sk_1, \sk_2}$ is generated by the  $\sk_2-\sk_1$ intersection points of of $\ell_{\sk_1, b_1}\cap \ell_{\sk_2, b_2}$, which can be denoted by $p_{\sk_1, \sk_2}^l(\lambda)$, for $\lambda\in \{1,\ldots, |\sk_2-\sk_1|\}^g$.  This product is computed in \cite[Section 4.5]{ACLLc}, and on generators, 
\begin{equation}\label{eq:bottom_arrow}
\begin{aligned}
& \mu^2_{\text{\footnotesize{left}}}(p^l_{\sk_2,\infty}, p^l_{\sk_1,\sk_2}(\lambda)) =e^{\pi i (\bk_2-\bk_1)b(x)^T\tau b(x)} e^{2\pi i \big((a_{2}-a_{1})+(\bk_2-\bk_1)a(x)\big)^T b(x)}\\
&\hspace{2in}
\cdot \vartheta\left[\frac{\lambda +b_2-b_1}{\bk_2-\bk_1}, a_{2}-a_{1} \right]\left((\bk_2-\bk_1)\tau, x^{\bk_2-\bk_1}\right)p^l_{\sk_1,\infty}.
\end{aligned}
\end{equation}

Finally, for the map given by the right vertical arrow of Equation \eqref{eq: simplify}, 
\begin{equation}\label{eq:intermed_diffl1}
M^1(p^m_{\sk_1,\infty}) = \left(\sum \limits_{\beta: [u]=\beta,\, \ind([u])=1} \# \cM (p^m_{\sk_1,\infty}, p^l_{\sk_1,\infty}; \beta, J)\cdot e^{2\pi i \int_\beta \omega_\tau}\text{Hol}_\nabla (\dd \beta) \right) p^l_{\sk_1,\infty}
\end{equation}
where $\cM(p^m_{\sk_1,\infty},p^l_{\sk_1,\infty};\beta,J)$ is defined in Equation \eqref{eq:general_diffl_M} with $p=p^m_{\sk_1,\infty}$, $q=p^l_{\sk_1,\infty}$, $L_1=\bL_{\sk_1,b_1}$ and $L_2=\bL_{\infty,b(x)}$. We calculate this below in Lemma \ref{lem:M1_Seidel_propto} in the next subsection. The computation uses another key tool, a homotopy due to Seidel, so we devote a separate subsection to describe the construction.

\begin{lemma}[Top horizontal arrow of Equation \eqref{eq: simplify}]\label{lem:top_arrow}
The map    $CF_{\text{\footnotesize{left}}}^{\sk_2,\infty} \otimes  CF_{\text{\footnotesize right$_1$}}^{\sk_1+1,\sk_2}[-1]\xrightarrow{M^2} CF_{\text{\footnotesize mid}}^{\sk_1,\infty}[-1]$ is proportional to a triangle count in a fiber.  In particular, on generators,
\begin{equation}
    M^2(p_{{\sk_2}, \infty}^l,  p_{\sk_1+1,\sk_2}^r(\lambda'))   
=K\vartheta\left[\frac{\lambda'_{}+b_2-b_1}{{\sk_2}-{\sk_1}-1}, a_2 -a_1 \right]\left(({\sk_2}-{\sk_1}-1)\tau,   x^{{\sk_2}-{\sk_1}-1}\right)p_{\sk_1,\infty}^m
\end{equation}
with
\begin{equation}
K=\rho_0   e^{\pi i({\sk_2}-{\sk_1}-1) b(x)^T\tau b(x)} e^{-2\pi i \big((a_{2}-a_{1})+(\bk_2-\bk_1-1)a(x)\big)^T b(x)},
\end{equation}
where $\rho_0$ is a constant.
\end{lemma}

\begin{figure}
    \centering
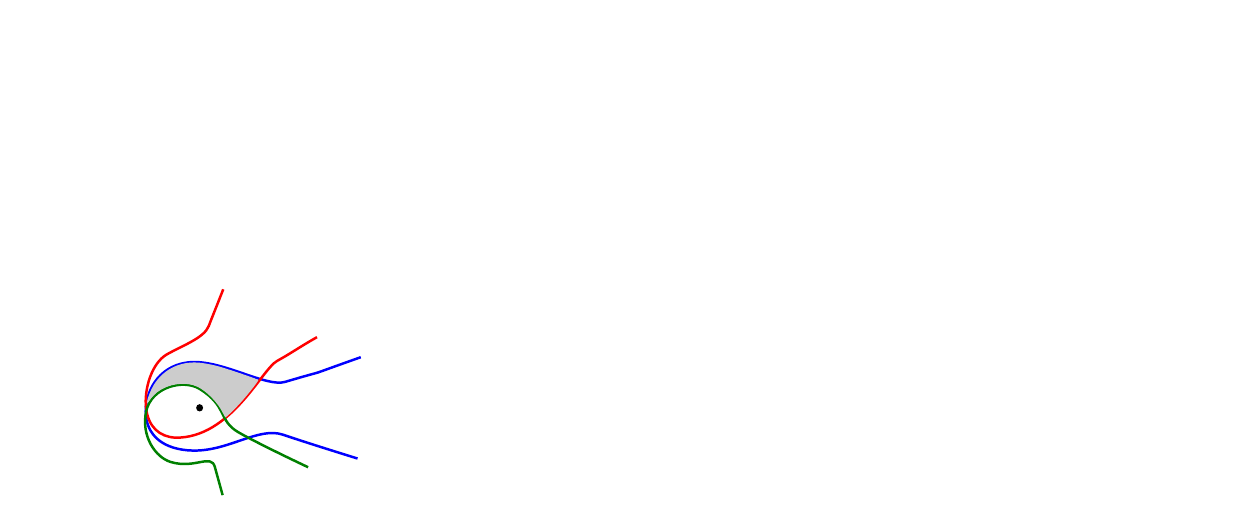
    \caption{Isotopy between $U$ and $U''$ in the proof of Lemma \ref{lem:top_arrow}.  This figure is \cite[Figure 2]{ACLLe} adapted to our setting. The 3 subfigures are drawn in the base of $v_0$, illustrating the isotopy of the Lagrangians $\bL^{(s)}_{\sk_1,b_1}:=\bigcup_{\gamma_s} \ell_{\sk_1,b_1}$. In the total space, the J-holomorphic triangle $U$ is shaded in gray.  The triangle $\widetilde U$, which is not J-holomorphic, is the union of $U$ and the region shaded in red.  In the upper right subfigure, The J-holomorophic triangle $U''$ in yellow is contained in the left fiber.
    }
    \label{fig: prism_complex}
\end{figure}

\begin{proof}

Let $J \in \mathcal{J}_{reg}$ and $U: \bD \to Y$ denote a $J$-holomorphic triangle appearing in this product $M^2$, so that $v_0\circ U: \bD \to \bC$ has image given by the grey region of Figure \ref{fig: prism_complex}. In the base, isotope the part of $v_0(\bL_{\sk_1,b_1})$ given by the red side of the grey triangle connecting the \verb|middle| to the \verb|right|$_1$ point, to the left, until it contracts to a point. Let $\widetilde U$ denote the disc obtained from $U$ after the Lagrangian isotopy, which can be thought of as stretching the boundary of $U$ until it lands in the fiber over \verb|left|; it is explained in \cite[Equation (6.10)]{ACLLb} and depicted here in Figure \ref{fig: prism_complex}. Visually, it appears $[\widetilde U]$ is relatively homologous to a fiber triangle $[U'']$ through a 3-cycle pyramid, which we show is true as follows. 

Call the pyramid $Q$, and construct it by a continuous map from a cube with coordinates $(s,t,z)$ to the pyramid in the upper right corner of Figure \ref{fig: prism_complex}, where $s,t$ parametrize the base homotopy $\delta(s,t)$ and $z$ parametrizes parallel transport $\Phi_{\delta(s,t) \to \delta(z,t)}(u(x(s,t))$ for $s \leq z \leq 1$  where $x(s,t) \in \bD$ is defined by $(v\circ u)(x(s,t)) = \delta(s,t)$. In other words, $z$ parametrizes the interior of the prism. This defines a singular 3-chain $Q$ whose boundary is a null-homologous relative 2-cycle and equals $[\widetilde U] - [U'']$. We can replace $U''$ by a relatively homologous $J$-holomorphic fiber triangle indexed by some $n \in \bZ^g$ by taking the Poincar\'e dual of the harmonic representative in cohomology of PD$([U''])$ (with respect to the metric induced from $\omega_\tau$ and $J$). 

Thus we can apply \cite[Corollary 2.6]{ACLLe} with $Y = Y_\tau$, $\omega = \omega_\tau$, $L_0=\bL_{\sk_1,b_1}$, $L_1 = \bL_{\sk_2,b_2}$, $L_2 = \bL_{\infty,b(x)}$, $v=v_0$ and $u=U$ and noting that the isotopy happens away from the singular fiber as assumed in \cite[Chapter 2]{ACLLe}, to find that the weight $\rho(U)$ of $U$ splits into a sum of a fiber contribution and a base contribution. 

The fiber contribution is the area of $U''$, which is homologous relative the Lagrangian boundary conditions to $\widetilde U$. It is a $J$-holomorphic triangle bounded by $\ell_{\bk_1+1, b_1} \cup \ell_{\bk_2, b_2} \cup \ell_{\infty, b(x)}$ because $\Phi(\ell_{\bk_1,b_1})$ is Hamiltonian isotopic to $\ell_{\bk_1+1,b_1}$. Therefore, as in \cite[Section 4.5]{ACLLc}, fiber areas are the areas of triangles $U''=u_n$ indexed by $n \in \bZ^g$, between linear Lagrangians in an abelian variety, and the original $U=U_n$ can be indexed by $n$ as well. The base contribution $\rho(u_n)^{-1}\rho(U_n)$ depends only on the area of the grey triangle in the base of Figure \ref{fig: prism_complex} so we can take $n=0$. Then expressing $\rho(U_n)$ as $(\rho(u_n)^{-1}\rho(U_n))\rho(u_n)=(\rho(u_0)^{-1}\rho(U_0))\rho(u_n)$,
\begin{equation}\label{eq:lag_isot_mu2}
        M^2(p_{\sk_2, \infty},   p_{\sk_1+1, \sk_2})  = \sum_{n \in \bZ^g} 1\cdot \rho(U_n) p_{\sk_1, \infty}=\rho(u_0)^{-1}\rho(U_0) \sum_{n \in \bZ^g} \rho(u_n) p_{\sk_1, \infty}
\end{equation}
since there is 1 curve representing each homology class in the fiber by the Riemann mapping theorem. Now we apply the product formula for $u_n$ (a triangle in a fiber with Lagrangian boundary $\ell_{\sk_1+1,b_1} \cup \ell_{\sk_2,b_2} \cup \ell_{\infty, b(\bx)}$) in Equation \eqref{eq:bottom_arrow} (where now $\sk_1$ is $\sk_1+1$) to expand the above as (indexing the intersection points $p_{\sk_1+1,\sk_2}$ by  $\lambda'$)
\begin{equation}\label{eq: Leib_top_arrow}
     M^2(p_{{\sk_2}, \infty},  p_{\sk_1+1,\sk_2}(\lambda')) =K\vartheta\left[\frac{\lambda'_{}+b_2-b_1}{{\sk_2}-{\sk_1}-1}, a_2 -a_1 \right]\left(({\sk_2}-{\sk_1}-1)\tau,   x^{{\sk_2}-{\sk_1}-1}\right)p_{\sk_1,\infty},
\end{equation}
where for ease of notation we defined $K$ as
\begin{equation}\label{eq:K_const_def}
K=\rho(u_0)^{-1}\rho(U_0)   e^{\pi i({\sk_2}-{\sk_1}-1) b(x)^T\tau b(x)} e^{-2\pi i \big((a_{2}-a_{1})+(\bk_2-\bk_1-1)a(x)\big)^T b(x)},
\end{equation}
with the $\rho_0$ in the statement of this lemma being 
\begin{equation}
\rho_0=\rho(u_0)^{-1}\rho(U_0).
\end{equation}
Note that this region does not contain the origin so there is no other bubbling, being of Type (i) from Subsection \ref{sec:pseudo_maps} above.
\end{proof}

\subsection{Tool 2: Seidel homotopy}\label{sec: Seidel homotopy}

Recall that the purpose of our main theorem is to show the A-side and B-side morphism groups are isomorphic. Showing that $\dd$ is proportional to $\otimes \vartheta[0,0](\tau,x)$ is sufficient by Equation \eqref{proof_diag}. With the Leibniz rule, it will suffice to show that the differential $M^1: CF_{Y_\tau}(\hat{\bL}_{{\sk_1},[z_1]}, \hat{\bL}_{\infty,[z]}) \to CF_{Y_\tau}(\hat{\bL}_{{\sk_1},[z_1]}, \hat{\bL}_{\infty,[z]})$ between $\bL_{\sk_1,b_1}$ and $\bL_{\infty,b(x)}$ is proportional to the theta function. This $M^1$ differs from the original $M^1=\dd$ we want because here one of the Lagrangians is $\bL_{\infty,b(x)}$.

\begin{figure}[ht]
\begin{center}
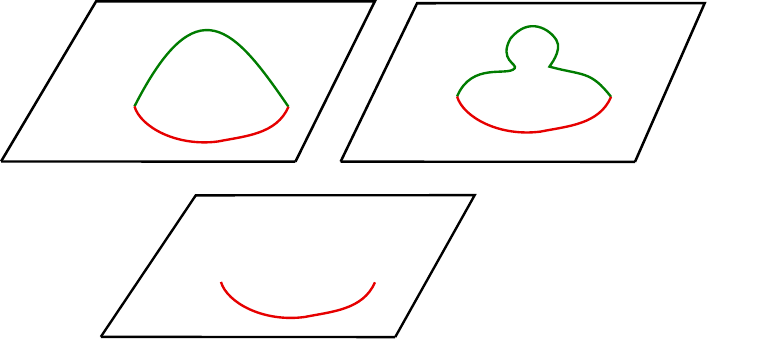
\caption{Seidel homotopy. In the base, the region $\odot$ breaks into regions $\odot'$ and $\Delta'$ glued at $v_0(p)$.}
\label{fig: seidel_htpy}
\end{center}
\end{figure}

Here is the key feature of this section. We have choices for which the $M^1$ above with $\bL_{\infty,b(x)}$ is \emph{defined} and choices for which we can \emph{compute it}. These choices are different! So using machinery from Seidel, we construct a homotopy between the two choices of Lagrangian and almost complex structure. With the new Lagrangian, we can calculate $M^1$ numerically; isotoping $\bL_{\infty,b(x)}$ so its projected curve bubbles off a disc as in Figure \ref{fig: seidel_htpy}, produces a 1-parameter family starting at $r=1$ and going to $0$ (following Seidel's convention) of moduli spaces such that the counts of configurations at the start and end are equal, as explained in Lemma \ref{lem: seidel_htpy}. 

\begin{remark}
Although the counts of configurations are equal, the $r=0$ end is not a moduli space, rather only certain configurations in the limit of other moduli spaces as $r \to 0$ as depicted in \cite[Figure 19]{Ca}. The parameter $r$ of this family is the cross product of four points on the curve in the base that approach each other until they collide, \cite[Theorem 5.2.2]{mcduff2012j}. The moduli space is not defined at $r=0$ because the isotopy $H_{\bL_{\sk_1,b_1} \bL_{\infty,b(\bx)}}$ is not injective when the points in the base collide, so it can't be an automorphism (as in Lemma \ref{lem: seidel_htpy}). Even though points collide, the fiber Lagrangians over them are the same and therefore can be identified over the colliding points, because parallel transport $\Phi$ only rotates angles so leaves $\ell_{\infty, b(x)}$ unchanged and $\Phi(\ell_{\infty, b(x)})=\ell_{\infty, b(x)}$. And also note that by denseness of regular $J$ (Lemma \ref{lem: dense_reg_J}) a path of regular $J_r$ exists for $r>0$. In summary, $r$ starts at 1 and as $r$ decreases to 0, we deform to the new set of choices of disc homology class $\beta$, almost complex structure $J$, and Lagrangian $\bL_{\infty,b(x)}|_{\gamma_r}$ over $\gamma_r$ depicted in Figure \ref{fig: seidel_htpy}.
\end{remark}
    
In particular, the almost complex structure we compute with is the \emph{standard} one, $J_0$, which is also \emph{not regular}. This is because the central fiber has $J_0$-complex submanifold spheres, so we have sphere bubbling. For discs with no spheres, $J_0$ is regular by \textcolor{magenta}{\cite[Claim 4.41]{Ca} and that when $J=J_0$,  $\coker(D_u)=0$ as follows. We know for $J=J_0$ independent of $u$, the d-bar operator is linear in $u$, so its linearization leaves the operator unchanged. We also know $\coker(D_u)=L^p(\bD, \Lambda^{0,1} \otimes E)/D_u(W^{1,p}(\bD, \dd \bD; E, u^* TL))$ for $E = u^* TY_\tau$. On the other hand, Dolbeault cohomology $H^{0,1}(E) = \text{ker}(\overline{\dd}|_{\Lambda^{0,1} \otimes E})/\text{image}(\overline{\dd}|_{E})$, where since there are no $(0,2)$-forms on a disc the kernel in the numerator is the whole domain $\Lambda^{0,1} \otimes E$. Since $E$ on the disc is trivializable it has no higher cohomology and $H^{0,1}(E)=0$, hence as smooth functions approximate Sobolev functions, the quotient in coker$(D_u)$ is 0 too and the linearized d-bar operator is surjective for the moduli space of discs with no spheres.} Since we cannot exclude sphere bubbling for $J_0$, the possible moduli spaces that can appear with the portion of the Lagrangian boundary $\widecheck{T}_F \times S^1_y$ appearing in $r=0$ configurations are
\begin{equation}\label{eq:the_alphas}
{\mathcal{M}}(\beta_n + \alpha, J_0):=\left\{(u,\underline{v}): (\bD, (S^2)^k) \to Y_\tau \middle \vert 
\begin{array}{l} k \in \mathbb{N}\cup \{0\}, u(\dd \bD) \subset \widecheck{T}_F \times S^1_y\\

[u \# \underline{v}] = 
\beta_n + \alpha, \ 
(u,\underline{v}) \in C^\infty, \\
ev_{0}(u) = ev_0(v_1), \ \mu(\beta_n)=2, \\ \overline{\dd}_{J_0}(u,\underline{v}) = 0
\end{array}\right\} \times \{p\}/\text{Aut}(Y_\tau, p)
\end{equation}
where $\alpha$ is a configuration of spheres in $v_0^{-1}(0)$ attached to the disc at the origin and $\beta_n$ denotes a disc class passing through the $n$th toric divisor over 0, the main players in \cite{cho_oh} and depicted in Figure \ref{fig:discs_index} for $g=1$. As it stands, we can't count this because the spheres appear in two dimensional families, making the moduli space too high a dimension. So to compute, we first count the discs when $\alpha=0$ (there is one for each $n$) and then we use the results of \cite{KL} to count the configurations with spheres (they abstractly perturb the $\overline{\dd}_{J_0}$-operator with a section of the bundle in Equation \eqref{eq:lin_dbar_def}).

We show that the 1-parameter family of moduli spaces does indeed compactify to a topological 1-manifold.

 \begin{lemma}\label{lem: seidel_htpy} Let
\begin{enumerate}
    \item $\gamma_1$ denote the upper part of the closed loop in the base enclosing the origin in $\gamma_{\bL_{\sk_1,b_1}} \cup \gamma_{\bL_{\infty,b(\bx)}}$
    \item $H_{\bL_{\sk_1,b_1} \bL_{\infty,b(\bx)}}:(0,1] \times Y_\tau \to Y_\tau$ denote a 1-parameter family of automorphisms of $Y_\tau$ deforming $\gamma_1$ to $\gamma_r$ for $0<r<1$ in the base as drawn in Figure \ref{fig: seidel_htpy}
    \item $\gamma_0$ be the limiting curve configuration which bubbles off a disc containing the critical value 0
    \item $\beta_1$ be a homology class from Equation \eqref{eq:intermed_diffl1} covering $\odot$ of Figure \ref{fig: seidel_htpy}
    \item $J_r$ a path from a regular $J_1$ to $J_0=i$
\end{enumerate}

Then the following admits the structure of a topological 1-manifold:
\begin{equation}\label{eq:top1mfld}
   \begin{aligned}
  &  \overline{\bigcup_{r \in (0,1]} {\mathcal{M}}\left(p^m_{\sk_1,\infty}, p^l_{\sk_1,\infty} ;{H_{\bL_{\sk_1, b_1} \bL_{\infty,b(\bx)}}}_*(\beta_1), J_r \right)}\\
    &= \overline{\bigcup_{r \in (0,1]}\left\{u: \bR \times [0,1] \to Y_\tau \middle\vert \begin{array}{l}[u] = {H_{\bL_{\sk_1, b_1} \bL_{\infty,b(\bx)}}}_*(\beta_1), \ \overline\partial_{J_r}(u)=0,\ 
 E(u)<\infty,\\ u(\bR,0) \subset \bL_{\sk_1,b_1}, \ u(\bR,1) \subset {\bL_{\infty,b(x)}}|_{\gamma_r}, \\u(-\infty) = p^l_{\sk_1,\infty},\  u(+\infty) = p^m_{\sk_1,\infty}
\end{array}\right\}/(u \sim u_a)}.
\end{aligned}
\end{equation}
In particular, the signed count of its boundary is 0 and the $r=0$ limit configuration and $r=1$ moduli space are cobordant.

 \end{lemma}

\begin{proof}
    The proof of Lemma \ref{lem: seidel_htpy} is the same as \cite[Lemma 5.1]{Ca}. Note that there the automorphism of $Y_\tau$ was called $\phi_r$, however here $\phi$ has already been used so we use $H$ instead.
\end{proof}

\begin{remark} The topological 1-manifold of Lemma \ref{lem: seidel_htpy} is motivated by the notion of ``parametrized moduli space" from \cite[p 241]{seidel}. His work translates the symplectic feature of monodromy around singular fibers in Lefschetz fibrations to Fukaya category structure maps through chain homotopies.  We applied the theory of \cite[\textsection 17]{seidel} to define a chain homotopy between what we want, 
$$
M^1: CF_{\text{\footnotesize mid}}^{\sk_1,\infty}[-1] \to CF_{\text{\footnotesize left}}^{\sk_1,\infty}
$$ 
and a structure map we can actually compute. Note that since our fibration is not Lefschetz, monodromy is not a single Dehn twist. There is still an interpretation of our result involving monodromy in the context of an exact triangle. Here is the dictionary between our notation and that of Seidel. \newline

    \begin{tabular}{|c|c|c|}
\hline
Notation& \cite[Equation (17.19)]{seidel} & this section \textsection 7  \\[4pt]
\hline
 Fiber & $M$ & $T^{2g}$ \\[4pt]
\hline
 Total space & $(E,\pi)$ & $(Y_\tau,-v_0) $ \\[4pt] 
\hline
 Lagrangians & $V=L_0$ & $\ell_{\infty,b(x)}$ \\[4pt]
 & $L_1$ & $\ell_{\infty,b(x)}$\\[4pt]
  & $\tau_V(L_1) \simeq L_2$ & $\Phi(\ell_{\infty,b(x)})=\ell_{\infty, b(x)}$ \\[4pt]
  & $Q$ & $\ell_{\sk_1,b_1}$\\[4pt] \hline
 Initial structure map & $d$ on pg 248 & $M^1:CF_{\text{\footnotesize mid}}^{\sk_1,\infty}[-1] \to CF_{\text{\footnotesize left}}^{\sk_1,\infty}$ \\[4pt]
 \hline
  Chain homotopy & $\xi$ depicted in Figure 17.7 & Equation \eqref{eq:top1mfld} depicted in Figure \ref{fig: seidel_htpy}  \\[4pt]
  \hline
  Final structure map & $\mu^2(c,\cdot)$  & $M^2(\mu^0(\widecheck{T}_F \times S^1_y)\cdot v_0(p),\cdot)$ \\[4pt]
\hline
\end{tabular}

\end{remark}

These techniques allow us to prove that:

\begin{lemma}[Right vertical arrow of Equation \eqref{eq: simplify}]\label{lem:M1_Seidel_propto}
 As a linear map of one-dimensional vector spaces, $M^1: \bC \cdot p^m_{\sk_1,\infty} \to \bC \cdot  p^l_{\sk_1,\infty}$ is proportional to multiplication by $\vartheta[0,0](\tau,x)$.
\end{lemma}

\begin{proof} By Lemma \ref{lem: seidel_htpy} to calculate $M^1$ we can instead count sections over $\Delta' \cup \odot'$.

\begin{remark}\label{rem:Delta'_to_fiber}
    The triangles covering $\Delta'$ don't pass through the singular fiber, so we again isotope a Lagrangian, particularly the portion of $\bL_{\infty,b(x)}$ between the two vertices that are not $-1$. But here the fiber triangle is degenerate because two sides are the same, so its weight contribution is zero. If $U'$ denotes a curve over $\Delta'$ in the final diagram in Figure \ref{fig: seidel_htpy}, since the fiber weight contribution is 0 the only weight contribution is from the base and they are all equal to $\rho(U')$. 
\end{remark}

The curves covering the bubbled-off disc $\odot'$ are those bounded by a moment map preimage $\widecheck{T}_F \times S^1_y=\mu^{-1}(\xi_1,\ldots,\xi_g,\eta)$ as in Equation \eqref{eq:SYZ_dual_def} attached to $J_0$-holomorphic spheres in the central fiber. There is only one $J_0=i$ holomorphic disc in each disc class by the Riemann mapping theorem (\cite[Claim 4.41]{Ca}). Let 
$$
N_{\beta_n+\alpha}:=\#{\mathcal{M}}(\beta_n + \alpha, J_0)
$$
for the moduli space defined in Equation \eqref{eq:the_alphas} so
$$
N_{\beta_n}=1, \quad \forall n \in \bZ^g.
$$ 
When $\alpha=0$, the count of the moduli space ${\mathcal{M}}(\beta_n, J_0)$ is proportional to the theta function $\vartheta[0,0](\tau,x)$ as explained in Appendix \ref{lem: global_disc_count}. From \cite{cho_oh} the weight of the $n$th disc is
\begin{equation}\label{eq:disccount_in_step2}
e^{2\pi i \int_{\beta_n} \omega_\tau}\text{Hol}_{d+2\pi i a d\theta}( \dd \beta_n) = e^{\square} x_1^{n_1} \ldots x_g^{n_g}  e^{\pi i n^T \tau n}
\end{equation}
where $\square = - 2\pi \mu_X(x_1,\ldots, x_g,y)-i \arg(y) $ for $\mu_X$ in Equation \eqref{eq:SYZ_dual_def}. 

\begin{figure}[h]
\centering
    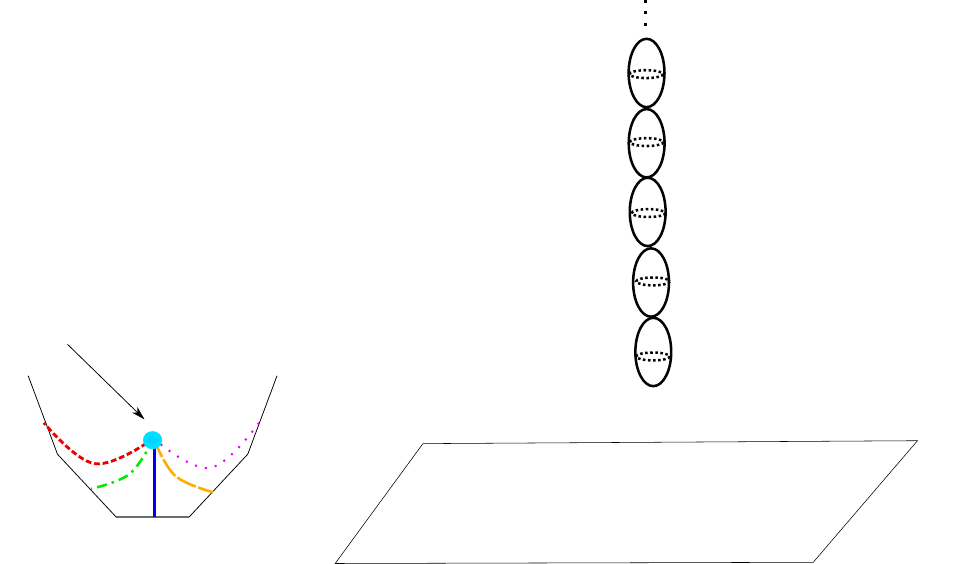
    \caption{$g=1$: discs indexed by $n \in \bZ$}
    \label{fig:discs_index}
\end{figure}

When $\alpha  \neq 0$, the weighted count of this moduli space is an open Gromov-Witten invariant (GWI) and can be counted after perturbing the linearized $\overline{\dd_{J_0}}$-operator to be transverse to the 0-section. We have $J_0$-holomorphic spheres in the central fiber which have been calculated by \cite{KL}, as follows. A result of Chan \cite{chan11} allows one to transform the open GWI into a closed GWI by adding a ray to compactify a polytope, from which one can compute $\#{\mathcal{M}}(\beta_n + \alpha, J_0)$ by solving the Picard-Fuchs differential equation. This was computed by \cite{KL}, with K\"ahler parameter $q$ and complex parameter $\check{q}$, where our complex coordinates are $(x_1,\ldots,x_g,y)$. Now we explain the K\"ahler parameters here, from the paragraph above \cite[Definition 2.15]{KL}.

\begin{definition}\label{def: Kahler_param}
Let $C_1,\ldots, C_m$ \textcolor{black}{denote the $\bP^1$'s in $\text{crit}(v_0)$, those dual to $g$-cones in the fan $\Sigma_\Omega(g)$ of Equation \eqref{eq:fans}}. For our Calabi-Yau $(g+1)$-fold $Y_\tau$, we define
\begin{eqnarray*}
A_j &:=& \int_{C_j} \omega_\Omega \in \bR\\
B_j &:=& \int_{C_j} \omega_B \in \bR \\
q_j &:=& \exp\left(2\pi i \int_{C_j} \omega_B + i\omega_\Omega \right) = e^{-2\pi A_j + 2\pi i B_j} \in \bC^* 
\end{eqnarray*}
where $q_j$ are the K\"ahler parameters.
\end{definition} 

\begin{theorem}[Open mirror theorem {\cite[Theorem 3.10]{KL}}]\label{open_mirror}
$N_{\beta_n+\alpha}$ are defined by
$$\sum_\alpha N_{\beta_n + \alpha} q^\alpha(\check{q}) = \exp(g_n(\check{q}))$$
where $q$ denotes the K\"ahler parameters, $\check{q}$ the complex parameters, $q(\check{q})$ the mirror map and
$$g_n(\check{q}) := \sum_d \frac{(-1)^{(D_n \cdot d)}(-(D_n \cdot d) - 1)!}{\prod_{n' \neq n} (D_{n'} \cdot d)!} \check{q}^d$$
where the summation over $d$ is taken over all $d \in H^{\mbox{\footnotesize eff}}_2(\widetilde{Y}_\tau, \bZ)$ such that $-K_{\widetilde{Y}_\tau} \cdot d = 0$, $D_{n} \cdot d < 0$, and $D_{n'} \cdot d \geq 0$ for all $n' \neq n$.
\end{theorem}

We now have all the pieces to compute the structure map of Lemma \ref{lem:M1_Seidel_propto}, that is, $M^1: \bC \cdot p^m_{\sk_1,\infty} \to \bC \cdot  p^l_{\sk_1,\infty}$. Although it seems like different $\beta_n$ could be attached to different configurations $\alpha$, potentially complicating the count, this turns out to not happen because of symmetry. The moduli spaces of attached sphere configurations counted in Theorem \ref{open_mirror} are the same for each disc $\beta_n$ by symmetry of the $\Gamma_\tau$-action (\cite[Lemma 5.12]{Ca}, replacing $\tau^\omega$ there with $q$ here and including holonomy in our case). That is, any $\beta_n+\alpha$ can be written as 
$$\beta_n+\alpha =: {n}_*(\beta_0+\alpha')
$$ 
for some sphere configuration $\alpha'$, where $n_*:Y_\tau \to Y_\tau$ is $\tau n$ defined in Equation \eqref{eq:cx_coords_gp_act}. We have an isomorphism of moduli spaces under the $\Gamma_\tau$-action
\begin{equation}\label{eq:symmetry_spheres}
\mathcal{M}(\beta_n +\alpha, J_0)=\mathcal{M}(n_*  (\beta_0+\alpha'),J_0)\cong \mathcal{M}(\beta_0+\alpha',(-n)^*J_0)= \mathcal{M}(\beta_0+\alpha',J_0)
\end{equation}
where the final equality holds because the $\Gamma_\tau$-action is holomorphic so preserves $J_0$, and the second isomorphism follows from post-composing all curves of the moduli space with the automorphism $-n_*$, thus curves become $(-n)^*J_0 :=d(-n_*) \circ J_0 \circ d(-n_*)^{-1}$-holomorphic by considering the $\overline{\dd_{J_0}}$ equation in local coordinates.  Therefore
\begin{equation}\label{eq:equiv_disc_count}
N_{\beta_n +\alpha}=N_{n_*  (\beta_0+\alpha')}=N_{\beta_0+\alpha'}.
\end{equation}
Thus, using Lemma \ref{lem: seidel_htpy} we can count configurations covering $\odot' \cup \Delta'$ and by Equation \eqref{eq:symmetry_spheres} those covering $\odot'$ can be summed over all $\alpha'$. So noting that by $\Gamma_\tau$-invariance of $\omega_\tau$ by Subsections \ref{sec: kahler tilde Y} and \ref{sec:Bfield}, we have 
\begin{equation}\label{eq:equiv_sphere_area}
e^{2\pi i \int_{n_*\alpha'} \omega_\tau }=e^{2\pi i \int_{\alpha'} n^*\omega_\tau }=e^{2\pi i \int_{\alpha'} \omega_\tau } \equiv q^{\alpha'},
\end{equation}
so we obtain that
\begin{equation}\label{eq:intermed_diffl2}
    \begin{aligned}
M^1(p^m_{\sk_1,\infty})& = \sum_{\substack{\alpha\in \pi_2(v_0^{-1}(0))\\ n \in \bZ^g}} \#   {\mathcal{M}}(\beta_n + \alpha, J_0)\exp\left(2\pi i \int_{\beta_n+\alpha+\Delta'_n } \omega_\tau \right)\text{Hol}_\nabla (\dd (\beta_n+\alpha+\Delta'_n)) \cdot p^l_{\sk_1,\infty}\\
&=  \sum_{n \in \bZ^g, \alpha} N_{\beta_n + \alpha}\exp\left(2\pi i \int_{\beta_n+\alpha+\Delta'_n } \omega_\tau \right)\text{Hol}_\nabla (\dd (\beta_n+\alpha+\Delta'_n))\cdot p^l_{\sk_1,\infty} \\
& \substack{\text{Eq.~\eqref{eq:symmetry_spheres}}\\=} \sum_{\alpha', n \in \bZ^g} N_{n_*(\beta_0 + \alpha')}\exp\left(2\pi i \int_{n_*(\beta_0 + \alpha') +\Delta'_n} \omega_\tau \right)\text{Hol}_\nabla (\dd \beta_n+\dd \Delta'_n) \cdot p^l_{\sk_1,\infty}\\
& \substack{\text{Eqs.~\eqref{eq:equiv_disc_count}, \eqref{eq:equiv_sphere_area}}\\=}  \sum_{n \in \bZ^g} \left(\sum_{\alpha'} N_{\beta_0+\alpha'} q^{\alpha'} \right) \exp\left(2\pi i \int_{n_*\beta_0  +\Delta'_n} \omega_\tau \right)\text{Hol}_\nabla (\dd \beta_n)\text{Hol}_\nabla (\dd \Delta'_n) \cdot p^l_{\sk_1,\infty} \\
& = \left(\sum_{\alpha'} N_{\beta_0+\alpha'} q^{\alpha'} \right) \cdot \left( \sum_{n \in \bZ^g}  \exp\left(2\pi i \int_{\beta_n  +\Delta'_n} \omega_\tau \right) \right)\text{Hol}_\nabla (\dd \beta_n)\text{Hol}_\nabla (\dd \Delta'_n) \cdot p^l_{\sk_1,\infty}   .
\end{aligned}
\end{equation}

Define
 \begin{equation} \label{defn_C_spheres}
 C_{KL}(x,y):=  \sum_{\alpha'} N_{\beta_0+\alpha'} q^{\alpha'}.
\end{equation}
Then 
\begin{equation}\label{eq:interm_diffl_simplify}
    \begin{aligned}
M^1(p^m_{\sk_1,\infty})  & =\left(\sum_{\alpha'} N_{\beta_0+\alpha'} q^{\alpha'} \right) \cdot \left( \sum_{n \in \bZ^g} e^{2\pi i \int_{ \beta_n +\Delta'_n} \omega_\tau }\right)\text{Hol}_\nabla (\dd \beta_n)\text{Hol}_\nabla (\dd \Delta'_n)\cdot p^l_{\sk_1,\infty}  \\
& \substack{\text{Lem \ref{lem: global_disc_count}}\\ \text{Rem \ref{rem:Delta'_to_fiber}} \\=}  \; C_{KL}(x,y)e^\square\rho(U')  \sum_{n \in \bZ^g} x_1^{n_1} x_2^{n_2}  e^{\pi i n^T \tau n} \cdot p^l_{\sk_1,\infty}  \\
&= C_{KL}(x,y)e^\square\rho(U')\cdot  \vartheta[0,0](\tau,x) \cdot p^l_{\sk_1,\infty}  
\end{aligned}
\end{equation}
where $\square = - 2\pi \mu_X(x_1,\ldots, x_g,y)-i \arg(y) $. This completes the proof of Lemma \ref{lem:M1_Seidel_propto}.

\end{proof}

\subsection{Solving for the differential \texorpdfstring{$\partial$}{partial}}\label{subsec:differential_calculation}

Since we have computed all three arrows of Equation \eqref{eq: simplify} except the left vertical arrow, we can now solve for the differential we seek $\partial = M^1: CF_{Y_\tau}(\hat{\bL}_{{\sk_1},[z_1]}, \hat{\bL}_{{\sk_2},[z_2]})\to CF_{Y_\tau}(\hat{\bL}_{{\sk_1},[z_1]}, \hat{\bL}_{{\sk_2},[z_2]})$. 

By definition from Lemma \ref{lemma: exact_seq_hom}, the $M^1$ we seek is

\begin{equation}\label{eq: formula_main_diffl}
\begin{aligned}
& M^1:  CF((\Phi_{\gamma_0}^s(\hat{\ell}_{\sk_1,[z_1]}),\Phi_{\gamma_0}^{-(1-s)}(\hat{\ell}_{\sk_2,[z_2]}))\to CF(\hat{\ell}_{{\sk_1},[z_1]},\hat{\ell}_{{\sk_2},[z_2]})\\
& M^1( p_{\sk_1+1,\sk_2}) =  \sum \limits_{\substack{p_{\sk_1,\sk_2}\in \ell_{\sk_1,b_1}\cap \ell_{\sk_2,b_2}\\ \beta: [u]=\beta, \ind([u])=1}} \# \cM (p_{\sk_1+1,\sk_2} , p_{\sk_1,\sk_2}; \beta, J)\cdot e^{2\pi i \int_\beta \omega_\tau}\text{Hol}_\nabla (\dd \beta) \cdot p_{\sk_1,\sk_2}
\end{aligned}
\end{equation}
where $\beta \in \pi_2(Y_\tau,\bL_{\sk_1,b_1} \cup \bL_{\sk_2,b_2})$, $J \in \mathcal{J}_{reg}$ defined in Lemma \ref{lem: dense_reg_J}, $\omega_\tau = \omega_B+i \omega_\Omega$, and $\cM(p,q; \beta,J)$ is defined in Equation \eqref{eq:general_diffl_M} taking $L_j=\bL_{\sk_j,b_j}$ for $j=1,2$.   Also $\nabla$ is the connection over $\bL_{\sk_1,b_1}$ and then over $\bL_{\sk_2,b_2}$ as in Lemma \ref{lem: connxn 1 form total}, contributing to the holonomy of the $U(1)$-connection going around the boundary of $u$.

Still assuming $\sk_1 +1 <\sk_2$, recall from Section \ref{sec: fiber hms} that the possible $p_{\sk_1,\sk_2}=p_{\sk_1,\sk_2}(\lambda)$ are indexed by $\lambda \in \{1,  \ldots, \sk_2-\sk_1\}^g\subset \bZ^g$ and similarly the possible $p_{\sk_1+1,\sk_2}=p_{\sk_1+1,\sk_2}(\lambda')$ are indexed by $\lambda' \in \{1, \ldots, \sk_2-\sk_1-1\}^g\subset \bZ^g$. Let $\{\alpha_{\lambda, \lambda'}\}$ be the matrix of  $M^1$  so that $M^1(p_{\sk_1+1,\sk_2}(\lambda')) = \sum_\lambda \alpha_{\lambda,\lambda'} p_{\sk_1,\sk_2}(\lambda)$. Therefore comparing coefficients with Equation \eqref{eq: formula_main_diffl},
\begin{equation}
\alpha_{\lambda, \lambda'} := \sum_{ \beta: [u]=\beta, \ind([u])=1} \# \cM (p_{\sk_1+1,\sk_2}(\lambda'), p_{\sk_1,\sk_2}(\lambda); \beta, J)\cdot e^{2\pi i \int_\beta \omega_\tau}\text{Hol}_\nabla (\dd \beta).
\end{equation}
Note that $\ell_{\infty,b(x)}$ intersects any $\ell_{{\sk_1},b_1}$ in one point, $p_{\sk_1,\infty}$.  The commutativity of Equation \eqref{eq: simplify} on a basis of intersection points then gives
\begin{equation}\label{eq: Leib_is_main_thm}
 \mu^2_{\text{left}}(p_{\sk_2,\infty},  M^1( p_{\sk_1+1,\sk_2}(\la')))= M^1(  M^2(p_{\sk_2,\infty},  p_{\sk_1+1,\sk_2}(\la'))). 
\end{equation}
By computing the remaining terms in Equation \eqref{eq: Leib_is_main_thm}, we will solve for $\alpha_{\lambda,\lambda'}$ and show that it is proportional to $\otimes s_{\tau,1,0,0}$ on the B-side as a linear map, thus proving that the first square in Equation \eqref{proof_diag} commutes.

The outer term on the left hand side of Equation \eqref{eq: Leib_is_main_thm} is a $\mu^2_{\text{left}}$ triangle count on the left fiber with Lagrangian boundary $\ell_{\sk_1,b_1} \cup \ell_{\sk_2,b_2} \cup \ell_{\infty, b(\bx)}$. The output is the  point $p_{\sk_1,\infty}$ counted with a coefficient given by a sum over weights of holomorphic discs in different homology classes. As in Equation \eqref{eq:bottom_arrow}

\begin{equation}
\begin{aligned}
& \mu^2_{\text{\footnotesize{left}}}(p^l_{\sk_2,\infty}, p^l_{\sk_1,\sk_2}) =e^{\pi i (\bk_2-\bk_1)b(x)^T\tau b(x)} e^{2\pi i \big((a_{2}-a_{1})+(\bk_2-\bk_1)a(x)\big)^T b(x)}\\
&\hspace{2in}
\cdot \vartheta\left[\frac{\lambda +b_2-b_1}{\bk_2-\bk_1}, a_{2}-a_{1} \right]\left((\bk_2-\bk_1)\tau, x^{\bk_2-\bk_1}\right)p^l_{\sk_1,\infty}
\end{aligned}
\end{equation}
where $a(x)=-\frac{1}{2\pi} \arg(x) - Bb(x)$ and $b(x) = \frac{1}{2\pi}\Omega^{-1} \log |x|$. In particular, this triangle count is a function of $x$, a theta function. Taking the collection of all the choices of $\lambda$, then $\vartheta\left[\frac{\lambda +b_2-b_1}{\bk_2-\bk_1}, a_{1}-a_{2} \right]\left((\bk_2-\bk_1)\tau, x^{\bk_2-\bk_1}\right)$ form the standard basis for $\Hom(\cL_{\sk_1,[a_1+\tau b_1]}, \cL_{\sk_2,[a_2+\tau b_2]})$ by Lemma \ref{lem:line_bdle_sections}. Thus now the left-hand side of Equation \eqref{eq: Leib_is_main_thm} is 
$$
e^{\pi i ({\sk_2}-{\sk_1})b(x)^T\tau b(x)} e^{-2\pi i \big((a_2-a_1)+({\sk_2}-{\sk_1})a(x)\big)^T b(x)}   \sum_{\lambda} \alpha_{\lambda,\la'}  \vartheta\left[\frac{\lambda+b_2-b_1}{{\sk_2}-{\sk_1}}, a_2-a_1 \right]\left(({\sk_2}-{\sk_1})\tau, x^{{\sk_2}-{\sk_1}}\right)p^l_{\sk_1,\infty}.
$$
On the other hand for the right-hand side of Equation \eqref{eq: Leib_is_main_thm}, by Equation \eqref{eq:bottom_arrow} again (with $\sk_1+1$), Equation \eqref{eq:interm_diffl_simplify}, and for $K$ as in Equation \eqref{eq:K_const_def}, we have
\begin{equation}
\begin{aligned}
&  M^1\left(K \vartheta\left[\frac{\lambda'+b_2-b_1}{{\sk_2}-{\sk_1}-1}, a_2 -a_1\right]\left(({\sk_2}-{\sk_1}-1)\tau,   x^{{\sk_2}-{\sk_1}-1}\right)p^m_{\sk_1,\infty}\right)\\
= & K \vartheta\left[\frac{\lambda'+b_2-b_1}{{\sk_2}-{\sk_1}-1}, a_2 -a_1\right]\left(({\sk_2}-{\sk_1}-1)\tau,  x^{{\sk_2}-{\sk_1}-1}\right) M^1(p^m_{\sk_1,\infty})\\
= &  K C_{KL}(x,y)e^{\square}\rho(U') \vartheta\left[\frac{\lambda'+b_2-b_1}{{\sk_2}-{\sk_1}-1}, a_2 -a_1 \right]\left(({\sk_2}-{\sk_1}-1)\tau, x^{{\sk_2}-{\sk_1}-1}\right) \vartheta[0,0](\tau, x) \cdot p^l_{\sk_1,\infty} .
    \end{aligned}
\end{equation}
So setting the coefficients on $p^l_{\sk_1,\infty}$ equal on both sides in Equation \eqref{eq: Leib_is_main_thm} we obtain some cancellations: 
\begin{equation}\label{eq:leib_implies_thm}
\begin{aligned}
& \cancel{e^{\pi i ({\sk_2}-{\sk_1})b(x)^T\tau b(x)}} \cancel{e^{-2\pi i \big((a_2-a_1)+({\sk_2}-{\sk_1})a(x)\big)^T b(x)}} 
\sum_{\lambda} \alpha_{\lambda,\la'} \vartheta\left[\frac{\lambda+b_2-b_1}{{\sk_2}-{\sk_1}}, a_2-a_1 \right]\left(({\sk_2}-{\sk_1})\tau, x^{{\sk_2}-{\sk_1}}\right)\\
&=   C_{KL}(x,y)e^\square\cdot  \vartheta[0,0](\tau,x)   \\
& \rho(u_0)^{-1}\rho(U_0)\rho(U') \exp\left(\pi i(\cancel{{\sk_2}-{\sk_1}}-1) b(x)^T\tau b(x)-2\pi i \big(\cancel{(a_{2}-a_{1})}+(\cancel{\bk_2-\bk_1}-1)a(x)
\big)^T b(x) \right)\\
&\cdot \vartheta\left[\frac{\lambda'+b_2-b_1}{{\sk_2}-{\sk_1}-1}, a_2 -a_1\right]\left(({\sk_2}-{\sk_1}-1)\tau,  x^{{\sk_2}-{\sk_1}-1}\right).
\end{aligned}
\end{equation}
For ease of notation, let
$$
C(x,y)= C_{KL}(x,y)e^{-2\pi \mu_X(x,y)-i \arg(y)}\rho(u_0)^{-1}\rho(U_0)\rho(U')e^{ -\pi i b(x)^T\tau b(x) +2\pi i a(x)^T b(x)}. 
$$

Putting it all together, we had the simplified Leibniz rule in Equation \eqref{eq: simplify}, which in terms of a basis produced the equation in Equation \eqref{eq: Leib_is_main_thm}, and expanding this out and simplifying means we have proven the following equation: 
\begin{multline}\label{eq: leib_to_main}
\sum_{\lambda \in \{1, \ldots, \sk_2-\sk_1\}^g}  \alpha_{\lambda,\la'} \vartheta\left[\frac{\lambda+b_2-b_1}{{\bk_2}-{\bk_1}},a_2-a_1\right]\left(({\bk_2}-{\bk_1})\tau, x^{{\bk_2}-{\bk_1}}\right)\\
  =C(x,y)\vartheta[0,0](\tau,x) \vartheta\left[\frac{\lambda'+b_2-b_1}{{\bk_2}-{\bk_1}-1}, a_2-a_1 \right]\left(({\bk_2}-{\bk_1}-1)\tau,   x^{{\bk_2}-{\bk_1}-1}\right)
\end{multline}
for each $\lambda' \in \{1, \ldots, \sk_2-\sk_1-1\}^g$. This equation we produced on the A-side, but because of using the Lagrangian $\ell_{\infty, b(x)}$ we have produced an equation that depends on $x$, the coordinates on the B-side.  Note that Equation \eqref{eq: leib_to_main} is precisely the commutativity of the left square in Equation \eqref{proof_diag}.

The right-hand side can be calculated using the multiplication of theta functions given in Equation \eqref{eqn:multiply-i}, then
\begin{multline}
\vartheta\left[0,0 \right](\tau, x) \vartheta\left[\frac{\lambda'+b_2-b_1}{{\bk_2}-{\bk_1}-1}, a_2-a_1\right](({\bk_2}-{\bk_1}-1)\tau, x^{{\bk_2}-{\bk_1}-1})  \\
=\sum_{w \in \{1, \ldots, \sk_2-\sk_1\}^g}\vartheta\left[\frac{ ({\bk_2}-{\bk_1}-1) w - \lambda'+b_2-b_1}{({\bk_2}-{\bk_1}-1)({\bk_2}-{\bk_1})}, -a_2-a_1\right] ( ({\bk_2}-{\bk_1}-1)({\bk_2}-{\bk_1})\tau, 1)\\
\cdot \vartheta\left[\frac{ w +\lambda'+b_2-b_1}{{\bk_2}-{\bk_1}}, a_2-a_1\right](({\bk_2}-{\bk_1})\tau, x^{{\bk_2}-{\bk_1}}).
\end{multline}
After reindexing the summation to be over $w+\la'$ and calling that index $\la$, the right hand side of the above equation becomes
\begin{multline}
C(x,y)\sum_{\la \in \{1, \ldots, \sk_2-\sk_1\}^g}\vartheta\left[\frac{ ({\bk_2}-{\bk_1}-1) (\la-\la') - \lambda'+b_2-b_1}{({\bk_2}-{\bk_1}-1)({\bk_2}-{\bk_1})}, -a_2-a_1\right] ( ({\bk_2}-{\bk_1}-1)({\bk_2}-{\bk_1})\tau, 1)\\
\cdot \vartheta\left[\frac{ \la+b_2-b_1}{{\bk_2}-{\bk_1}}, a_2-a_1\right](({\bk_2}-{\bk_1})\tau, x^{{\bk_2}-{\bk_1}}).
\end{multline}
Comparing this with Equation \eqref{eq: leib_to_main} we finally obtain the coefficients in the differential $\dd$,
\begin{equation}
    \alpha_{\lambda,\la'} =C(x,y) \cdot \vartheta\left[\frac{ ({\bk_2}-{\bk_1}-1) (\la-\la') - \lambda'+b_2-b_1}{({\bk_2}-{\bk_1}-1)({\bk_2}-{\bk_1})}, -a_2-a_1\right] ( ({\bk_2}-{\bk_1}-1)({\bk_2}-{\bk_1})\tau, 1).
\end{equation}
We tie this back in with Equation \eqref{proof_diag}. Recall that $\vartheta$ is a function on $(\bC^*)^g$ while $s$ denotes the passing of the function to the quotient, the abelian variety $V_\tau$, i.e.
$$
\vartheta\left[\frac{\lambda+b}{{\bk}},a \right]({\bk} \tau, x^{\bk}) \text{ on $(\bC^*)^g$ descends to } s_{\tau, {\bk}, a+\tau b, \lambda} \text{ on $V_\tau$. }
$$
Since we have just shown that the $\alpha_{\lambda,\la'}$ in the differential $\dd$ are proportional by $C(x,y)$ to the coefficients from $\otimes \vartheta[0,0](\tau,x)$ on the mirror theta functions, after a coordinate change in $x$ absorbing the $a_2-a_1$ contribution into $x$ then Equation \eqref{eq: leib_to_main} is the first square in Equation \eqref{proof_diag}. That is, the RHS is the top arrow of the square, on a basis indexed by $\lambda'$, while the LHS is the result of going the other way around the square, following the three arrows using the correspondence in Equation \eqref{eq: mirror_mors1}. The second square commutes by definition, and the third vertical arrow is hence an isomorphism. By Subsection \ref{sec:Bside_mors} we only have Ext groups in degree 0: 
$$
\Hom(\cL_{\bk_1, [z_1]}|_{\Theta_\tau},\cL_{\bk_2,[z_2]}|_{\Theta_\tau})=\Ext(\cL_{\bk_1, [z_1]}|_{\Theta_\tau},\cL_{\bk_2,[z_2]}|_{\Theta_\tau}) =H^0(\cL_{\sk_2-\sk_1,[z_2-z_1]}|_{\Theta_\tau}).
$$  
On the A-side when $\sk_1+1<\sk_2$, intersection points in the fiber are all in degree 0 as mentioned in the first paragraph of the proof of  Lemma \ref{lem:leib_simpl}. So Equation \eqref{proof_diag} and therefore Theorem \ref{thm: ACLL} is proved on the level of vector spaces for the case when $\sk_1+1 < \sk_2$. It remains to prove it for all $\sk_1,\sk_2 \in \bZ$ (Subsection \ref{sec:Serre}) and to show the isomorphism is compatible with composition (Subsection \ref{sec:HMS_comps}).

\subsection{Serre Duality}\label{sec:Serre}

Recall the homological mirror map on objects between line bundles and Lagrangians, where $[z]=[a+\tau b]$: 
$$\mathcal{L}_{\sk, [z]}|_{\Theta_\tau}\mapsto (\bL_{\bk, b}, \cE_{a})=\hat\bL_{\sk,[z]}.
$$
The morphisms on the B-side are computed by Ext groups as described in Subsection \ref{sec:Bside_mors}. The A-side morphisms $HF(\hat\bL_{\sk_1,[z_1]},\hat\bL_{\sk_2,[z_2]})$ are also computed by a resolution as described in Lemma \ref{lemma: exact_seq_hom}. We follow the cases of Subsection \ref{sec:Bside_mors}.

{\bf Case 1. $ {\bk_2}> {\bk_1} +1 $:} By comparing these two resolutions, we have shown that when ${\bk_1} +1 < {\bk_2}$, the A-side and B-side morphisms, between mirror objects, are isomorphic: 
\begin{equation}\label{eq:main_iso_mors}
\Ext\left(\mathcal{L}_{\bk_1, [z_1]}|_{\Theta_\tau},\mathcal{L}_{\sk_2,[z_2]}|_{\Theta_\tau}\right) \cong HF(\hat\bL_{\sk_1,[z_1]},\hat\bL_{\sk_2,[z_2]}).
\end{equation}

{\bf Case 2. $\sk_2=\sk_1+1$  and $[z_1] \neq [z_2]$.} Let $\sk=\sk_1$ so the goal is to show that in all degrees $w$,
\begin{equation}\label{eq:mor_iso}
\Ext^w(\mathcal{L}_{\bk,[z_1]}|_{\Theta_\tau},\mathcal{L}_{\sk+1, [z_2]}|_{\Theta_\tau}) \cong HF^w(\hat\bL_{\bk, [z_1]},\hat\bL_{\bk+1, [z_2]}).
\end{equation}
On the A-side by Equation \eqref{eq: CF_tot_space} we have $HF^w(\hat\bL_{\sk,[z_1]}, \hat\bL_{\sk+1,[z_2]})=\ker(\dd^w)/\text{im}(\dd^{w-1})$ where
$$
\dd^{w-1}: CF^{w-1}(\hat\bL_{\sk,[z_1]}, \hat\bL_{\sk+1,[z_2]}) = CF^w_{\text{right$_1$}}(\hat{\ell}_{\sk+1,[z_1]},\hat{\ell}_{\sk+1,[z_2]})[-1] \oplus CF^{w-1}_{\text{left}}(\hat{\ell}_{\sk,[z_1]},\hat{\ell}_{\sk+1,[z_2]})
$$
$$
\to CF^w(\hat\bL_{\sk,[z_1]}, \hat\bL_{\sk+1,[z_2]})= CF^{w+1}_{\text{right$_1$}}(\hat{\ell}_{\sk+1,[z_1]},\hat{\ell}_{\sk+1,[z_2]})[-1]\oplus CF^w_{\text{left}}(\hat\ell_{\sk,[z_1]}, \hat\ell_{\sk+1,[z_2]}).
$$

On the A-side, we distinguish between two subcases based on degree:

\noindent {\bf Degrees $\bm{w=1,\ldots,g-1}$.} On the A-side, since $CF^w(\hat\ell_{\sk,[z_1]}, \hat\ell_{\sk+1,[z_2]})$ is 0 in all degrees except $w=0$ because the input Lagrangian has smaller slope than the output Lagrangian again by \cite[Example 4.6]{ACLLb}, we have for $w=2,\ldots,g-1$
$$
\dd^{w-1}: CF^w_{\text{right$_1$}}(\hat{\ell}_{\sk+1,[z_1]},\hat{\ell}_{\sk+1,[z_2]})[-1] \to CF^{w+1}_{\text{right$_1$}}(\hat{\ell}_{\sk+1,[z_1]},\hat{\ell}_{\sk+1,[z_2]})[-1]
$$
which is a boundary map between the $(-1)$-shifted cochain complexes $(CF^{w}_{\text{right$_1$}}[-1],\dd^{w-1})$ for the fiber over \verb|right|$_1$. Therefore $HF^w(\hat\bL_{\sk,[z_1]}, \hat\bL_{\sk+1,[z_2]})=HF^{w+1}_{\text{right$_1$}}(\hat{\ell}_{\sk+1,[z_1]},\hat{\ell}_{\sk+1,[z_2]})$ for $w=2,\ldots,g-1$. 

To compute the Floer theory in the fiber abelian variety, recall from Equation \eqref{eq: mor in B'} that if $[z_1] \neq [z_2]$ then morphisms on the B-side are zero,  and we have an isomorphism of morphisms on abelian varieties 
\begin{equation}\label{eq:HMS_torus}
HF^w(\hat{\ell}_{\sk,[z_1]}, \hat{\ell}_{\sk,[z_2]}) \cong \text{Ext}^w(\cL_{ \sk, [z_1]} , \cL_{ \sk,[z_2]}) \cong 0
\end{equation}
Thus
\begin{equation}\label{eq:Aside_same_torus}
HF^w(\hat\bL_{\sk,[z_1]}, \hat\bL_{\sk+1,[z_2]})=HF^{w+1}(\hat{\ell}_{\sk,[z_1]}, \hat{\ell}_{\sk,[z_2]}) \cong \text{Ext}^{w+1}(\cL^{ \sk} \otimes \bbL_{[z_1]}, \cL^{ \sk} \otimes \bbL_{[z_2]}) ,\; w=2,\ldots,g-1.
\end{equation}

In degree 1 we have $\ker(\dd^1)/\text{im}(\dd^0)$ for
$$
\dd^0: CF^1_{\text{right$_1$}}(\hat{\ell}_{\sk+1,[z_1]},\hat{\ell}_{\sk+1,[z_2]})[-1] \oplus CF^{0}_{\text{left}}(\hat{\ell}_{\sk,[z_1]},\hat{\ell}_{\sk+1,[z_2]})\to CF^{2}_{\text{right$_1$}}(\hat{\ell}_{\sk+1,[z_1]},\hat{\ell}_{\sk+1,[z_2]})[-1].
$$
If $[z_1] \neq [z_2]$ then $HF^w(\hat{\ell}_{\sk,[z_1]}, \hat{\ell}_{\sk,[z_2]})=0$ by Equation \eqref{eq:HMS_torus}; in other words, the differential restricted to the \verb|right|$_1$ fiber $ CF^1_{\text{right$_1$}}(\hat{\ell}_{\sk+1,[z_1]},\hat{\ell}_{\sk+1,[z_2]})[-1] \to CF^{2}_{\text{right$_1$}}(\hat{\ell}_{\sk+1,[z_1]},\hat{\ell}_{\sk+1,[z_2]})[-1]$ is already surjective onto $\ker(\dd^1)$, noting that $\dd^1=\dd^1|_{\text{right$_1$}}$. Since $\dd^0$ surjects onto $\ker(\dd^1)$, then
$$
HF^1(\hat\bL_{\sk,[z_1]}, \hat\bL_{\sk+1,[z_2]})=\ker(\dd^1)/\text{im}(\dd^0) = 0, \qquad [z_1] \neq [z_2].
$$
Now on the B-side, by Case 2 of Subsection \ref{sec:Bside_mors},  
\begin{equation}\label{eq:Bside_case2_simplify}
\Ext^{w}(\mathcal{L}^{\bk}|_{\Theta_\tau}\otimes \mathbb{L}_{[z_1]},\mathcal{L}^{\sk+1}|_{\Theta_\tau}\otimes \mathbb{L}_{[z_2]}) = H^{w}(\cL|_{\Theta_\tau} \otimes \bbL_{[z_2-z_1]}) \cong H^{w+1}( \bbL_{[z_2-z_1]}), \qquad w=1, \ldots, {g-1}.
\end{equation}
Thus Equation \eqref{eq:mor_iso} holds for $w=1,\ldots,g-1$ because by Equation \eqref{eq:Bside_case2_simplify}, Equation \eqref{eq:HMS_torus}, and Equation \eqref{eq:Aside_same_torus}, 
$$
\Ext^w(\mathcal{L}^{\bk}|_{\Theta_\tau}\otimes \mathbb{L}_{[z_1]},\mathcal{L}^{\sk+1}|_{\Theta_\tau}\otimes \mathbb{L}_{[z_2]})\cong H^{w+1}(\bbL_{[z_2-z_1]}) \cong HF^{w+1}(\hat{\ell}_{\sk+1,[z_1]},\hat{\ell}_{\sk+1,[z_2]}) \cong HF^w(\hat\bL_{\bk, [z_1]},\hat\bL_{\bk+1, [z_2]}).
$$
{\bf Degree $\bm{w=0,g}$.} When $w=0$, both A- and B-sides differ from Equation \eqref{eq:HMS_torus} on the abelian variety. The Floer cohomology in degree 0 quotients $\ker(\dd^0)$ by the image of the map
$$
\dd^{-1}: CF^{-1}(\hat\bL_{\sk,[z_1]}, \hat\bL_{\sk+1,[z_2]}) = CF^0_{\text{right$_1$}}(\hat{\ell}_{\sk+1,[z_1]},\hat{\ell}_{\sk+1,[z_2]})[-1] 
$$
$$
\to CF^0(\hat\bL_{\sk,[z_1]}, \hat\bL_{\sk+1,[z_2]})= CF^1_{\text{right$_1$}}(\hat{\ell}_{\sk+1,[z_1]},\hat{\ell}_{\sk+1,[z_2]})[-1] \oplus CF^0_{\text{left}}(\hat\ell_{\sk,[z_1]}, \hat\ell_{\sk+1,[z_2]}) .
$$
Thus computing $\ker(\dd^0)/\text{im}(\dd^{-1})$ when $[z_1]\neq[z_2]$,
\[
HF^0(\hat\ell_{\sk+1,[z_1]}, \hat\ell_{\sk+1,[z_2]})[-1]  =0 \xrightarrow{\partial}  HF^0(\hat\ell_{\sk,[z_1]}, \hat\ell_{\sk+1,[z_2]}) \cong \bC \xrightarrow{q} HF^0(\hat\bL_{\sk,[z_1]}, \hat\bL_{\sk+1,[z_2]}) \to 0,
\]
so 
\begin{equation}\label{eq:deg0_zdiffer}
HF^0(\hat\bL_{\sk,[z_1]}, \hat\bL_{\sk+1,[z_2]})=HF^0(\hat\ell_{\sk,[z_1]}, \hat\ell_{\sk+1,[z_2]}) \cong \bC.    
\end{equation}

{\bf Case 3. $\sk_2=\sk_1+1$  and $[z_1] = [z_2]$.}  Here we distinguish between two subcases based on degree: {\bf Degrees $\bm{w=1,\ldots,g-1}$.} For $w=2,\ldots,g-1$ 
\begin{equation}
HF^w(\hat\bL_{\sk,[z_1]}, \hat\bL_{\sk+1,[z_2]})=HF^{w+1}(\hat{\ell}_{\sk,[z_1]}, \hat{\ell}_{\sk,[z_2]}) \cong \text{Ext}^{w+1}(\cL^{ \sk} \otimes \bbL_{[z_1]}, \cL^{ \sk} \otimes \bbL_{[z_2]})  \cong \bC^{g \choose w+1}.
\end{equation}

When $[z_1]=[z_2]$ the restricted fiber differential $\dd^0|_{\text{right$_1$}}$ is zero by the sentence above \cite[Equation 4.40]{ACLLc}. On the other component in $\dd^0$,  $\dd(CF^0_{\text{left}}(\hat{\ell}_{\sk,[z_1]},\hat{\ell}_{\sk+1,[z_2]}))$ is also zero because pseudo-holomorphic bigons must be orientation preserving and therefore must go from \verb|right| to \verb|left| in the base. So the cohomology is $\ker(\dd^1)$ which is equal to $\bC^{g \choose 1}=\bC^g$. \newline

\noindent {\bf Degree $\bm{w=0,g}$.} For $[z_1]=[z_2]$ there is an additional $\bC^g$ from $CF^1_{\text{right$_1$}}(\hat{\ell}_{\sk+1,[z]},\hat{\ell}_{\sk+1,[z]})[-1]$ and
\[
HF^0(\hat\ell_{\sk+1,[z_1]}, \hat\ell_{\sk+1,[z_2]})[-1]\cong  \bC \xrightarrow{\partial}  \bC^g \oplus HF^0(\hat\ell_{\sk,[z_1]}, \hat\ell_{\sk+1,[z_2]}) \cong  \bC^g \oplus \bC \xrightarrow{q} HF^0(\hat\bL_{\sk,[z_1]}, \hat\bL_{\sk+1,[z_2]}) \to 0.
\]
In particular, $\dd$ is surjective to the second component as a map $\bC \to \bC$ because of the existence of a bigon between them, so the quotient is just 
\begin{equation}\label{eq:deg0_samez}
HF^0(\hat\bL_{\sk,[z]}, \hat\bL_{\sk+1,[z]}) \cong \bC^g
\end{equation}
which, according to Cases 2 and 3 of Subsection \ref{sec:Bside_mors}, matches the A-side.

When $w=g$ by Case 3 of Equation \eqref{eq:les}
$$
\Ext^g(\mathcal{L}^{\bk}|_{\Theta_\tau}\otimes\mathbb{L}_{[z_1]},\mathcal{L}^{\sk+1}|_{\Theta_\tau}\otimes \mathbb{L}_{[z_2]}) =0.
$$
This matches the A-side because $\dd^g$ maps from $CF^{g+1}_{\text{right$_1$}}(\hat{\ell}_{\sk+1,[z_1]},\hat{\ell}_{\sk+1,[z_2]})[-1]\oplus CF^g_{\text{left}}(\hat\ell_{\sk,[z_1]}, \hat\ell_{\sk+1,[z_2]})$ where $CF^{g+1}_{\text{right$_1$}}(\hat{\ell}_{\sk+1,[z_1]},\hat{\ell}_{\sk+1,[z_2]})=0$ since there are no intersection points of degree greater than $g$ and $CF^g_{\text{left}}(\hat\ell_{\sk,[z_1]}, \hat\ell_{\sk+1,[z_2]})=0$ because intersection points only appear in degree 0. So $HF^g(\hat\bL_{\sk,[z_1]}, \hat\bL_{\sk,[z_2]})$ is a quotient of a subspace of the domain of $\dd^g$, which is already zero, so it is zero as well. Thus Equation \eqref{eq:mor_iso} is now proven for $w=0,\ldots,g$, both sides being 0 outside of these degrees.

{\bf Case 4. $\sk_1=\sk_2=:\sk$}. Here the goal is to show 
$$\Ext(\mathcal{L}^{\bk}|_{\Theta_\tau}\otimes \mathbb{L}_{[z_1]},\mathcal{L}^{\sk}|_{\Theta_\tau}\otimes \mathbb{L}_{[z_2]}) \cong HF(\hat\bL_{\bk, [z_1]},\hat\bL_{\bk, [z_2]}).
$$
On the A-side by Equation \eqref{eq: CF_tot_space} we have $HF^w(\hat\bL_{\sk,[z_1]}, \hat\bL_{\sk,[z_2]})=\ker(\dd^w)/\text{im}(\dd^{w-1})$ where
$$
\dd^{w-1}: CF^{w-1}(\hat\bL_{\sk,[z_1]}, \hat\bL_{\sk,[z_2]}) = CF^w_{\text{right$_1$}}(\hat{\ell}_{\sk+1,[z_1]},\hat{\ell}_{\sk,[z_2]})[-1] \oplus CF^{w-1}_{\text{left}}(\hat{\ell}_{\sk,[z_1]},\hat{\ell}_{\sk,[z_2]})
$$
$$
\to CF^w(\hat\bL_{\sk,[z_1]}, \hat\bL_{\sk,[z_2]})=CF^{w+1}_{\text{right$_1$}}(\hat{\ell}_{\sk+1,[z_1]},\hat{\ell}_{\sk,[z_2]})[-1]\oplus CF^w_{\text{left}}(\hat\ell_{\sk,[z_1]}, \hat\ell_{\sk,[z_2]}) .
$$

Considering two cases by degree again:

\noindent {\bf Degrees $\bm{0,\ldots,g-2}$.} On the A-side, in an abelian variety fiber $CF^{w}(\hat\ell_{\sk+1,[z_1]}, \hat\ell_{\sk,[z_2]})=HF^{w}(\hat\ell_{\sk+1,[z_1]}, \hat\ell_{\sk,[z_2]})$ only has intersection points in degree $w=g$ because the input Lagrangian has larger slope than the output Lagrangian. Thus for the other degrees $w=0,\ldots,g-2$, we have no contributions from the \verb|right|$_1$ Floer group and $\dd^w$ agrees with $\dd^w|_{\text{left}}: CF^{w}_{\text{left}}(\hat{\ell}_{\sk,[z_1]},\hat{\ell}_{\sk,[z_2]}) \to CF^{w+1}_{\text{left}}(\hat{\ell}_{\sk,[z_1]},\hat{\ell}_{\sk,[z_2]})$. Therefore 
\begin{equation}\label{eq:Aside_case3}
\begin{aligned}
HF^w(\hat\bL_{\sk,[z_1]}, \hat\bL_{\sk,[z_2]})&=HF^w_{\text{left}}(\hat\ell_{\sk,[z_1]}, \hat\ell_{\sk,[z_2]}), \quad w=0, \ldots, g-2.
\end{aligned}
\end{equation}

On the B-side note that from Equation \eqref{eq:les}, for $w=0,\ldots, g-2$ the cancellations automatically imply $H^w(\mathbb{L}_{[z_2-z_1]}) \cong H^w(\mathbb{L}_{[z_2-z_1]}|_{\Theta_\tau})$. Therefore by Equation \eqref{eq:HMS_torus} we see that for $w=0,\ldots,g-2$
\begin{equation}\label{eq:HMS_reduce_to_fiber}
\Ext^w(\mathcal{L}^{\bk}|_{\Theta_\tau}\otimes \mathbb{L}_{[z_1]},\mathcal{L}^{\sk}|_{\Theta_\tau}\otimes \mathbb{L}_{[z_2]})\cong H^{w}(\bbL_{[z_2-z_1]}) \cong HF^{w}(\hat{\ell}_{\sk,[z_1]},\hat{\ell}_{\sk,[z_2]}) \cong HF^w(\hat\bL_{\bk, [z_1]},\hat\bL_{\bk, [z_2]}).
\end{equation}

\noindent {\bf Degree $\bm{g-1, g}$.}
On the A-side, in degree $g-1$ we consider $\ker(\dd^{g-1})/\text{im}(\dd^{g-2})$ for
$$
CF^{g-2}_{\text{left}}(\hat\ell_{\sk,[z_1]}, \hat\ell_{\sk,[z_2]}) \xrightarrow[]{\dd^{g-2}} CF^{g}_{\text{right$_1$}}(\hat\ell_{\sk+1,[z_1]}, \hat\ell_{\sk,[z_2]})[-1] 
 \oplus CF^{g-1}_{\text{left}}(\hat\ell_{\sk,[z_1]}, \hat\ell_{\sk,[z_2]})\xrightarrow[]{\dd^{g-1}} CF^g_{\text{left}}(\hat\ell_{\sk,[z_1]}, \hat\ell_{\sk,[z_2]}).
$$
We have a pseudo-holomorphic bigon $CF^g_{\text{right$_1$}}(\hat{\ell}_{\sk+1,[z_1]},\hat{\ell}_{\sk,[z_2]})[-1] \cong \bC \to CF^g_{\text{left}}(\hat\ell_{\sk,[z_1]}, \hat\ell_{\sk,[z_2]})\cong \bC$, so the kernel of $\dd^{g-1}$ is the same as its kernel restricted to the \verb|left| fiber, that is to $CF^{g-1}_{\text{left}}(\hat\ell_{\sk,[z_1]}, \hat\ell_{\sk,[z_2]})$. Because there are again no pseudo-holomorphic bigons covering one from \verb|left| to \verb|right|$_1$ as they would be orientation-reversing, then the image of $\dd^{g-2}$ must only lie in the $\verb|left|$ Floer group. So $HF^{g-1}(\hat\bL_{\bk, [z_1]},\hat\bL_{\bk, [z_2]}) =\ker(\dd^{g-1})/\text{im}(\dd^{g-2})$ is the same as $HF^{g-1}_{\text{left}}(\hat\ell_{\sk,[z_1]}, \hat\ell_{\sk,[z_2]})$ in the \verb|left| fiber.

Therefore by Equation \eqref{eq:cohomology-on-V}, $H^{g-1}(\mathbb{L}_{[z_2-z_1]}|_{\Theta_\tau})\cong H^g(\cL^{-1}\otimes \mathbb{L}_{[z_2-z_1]})\cong \bC$ and $H^g(\mathbb{L}_{[z_2-z_1]}|_{\Theta_\tau})=0$.

{\bf Case 5. $\sk_1=\sk_2=:\sk$.} If $[z_1]=[z_2]$ then by Case 5 in Subsection \ref{sec:Bside_mors}
$$
H^g(\cO_{\Theta_\tau})=H^{0,g}(\Theta_\tau)=0
$$ 

and 
$$
H^{g-1}(\cO_{\Theta_\tau}) \cong H^{g-1}(\cO_{V_\tau}).
$$
Thus in degree $g-1$ both sides again agree with the fiber in the sense that Equation \eqref{eq:HMS_reduce_to_fiber} also holds true for $w=g-1$. 

In degree $g$ on the B-side, the morphisms are 0. On the A-side in degree $g$, we have 
$$
CF^{g}_{\text{right$_1$}}(\hat\ell_{\sk+1,[z_1]}, \hat\ell_{\sk,[z_2]})[-1] 
 \oplus CF^{g-1}_{\text{left}}(\hat\ell_{\sk,[z_1]}, \hat\ell_{\sk,[z_2]})\xrightarrow[]{\dd^{g-1}} CF^g_{\text{left}}(\hat\ell_{\sk,[z_1]}, \hat\ell_{\sk,[z_2]})\xrightarrow[]{\dd^{g}} 0
$$
so that $\ker(\dd^g) = CF^g_{\text{left}}(\hat\ell_{\sk,[z_1]}, \hat\ell_{\sk,[z_2]})$ and the differential $\dd^{g-1}$ restricted to the \verb|right|$_1$ Floer group $$
CF^g_{\text{right$_1$}}(\hat{\ell}_{\sk+1,[z_1]},\hat{\ell}_{\sk,[z_2]})[-1] \cong \bC \to CF^g_{\text{left}}(\hat\ell_{\sk,[z_1]}, \hat\ell_{\sk,[z_2]})\cong \bC
$$ 
is already surjective onto $CF^g_{\text{left}}(\hat\ell_{\sk,[z_1]}, \hat\ell_{\sk,[z_2]})$. So the kernel quotiented by the image is 0 and 
$$
HF^g(\hat\bL_{\bk, [z_1]},\hat\bL_{\bk, [z_2]})=0.
$$

{\bf Case 6. $\sk_1 > \sk_2$}: Note that in this case the intersection points in the fibers that are the generators of  $CF(\ell_{\sk_1+1},\ell_{\sk_2})$ and $CF(\ell_{\sk_1},\ell_{\sk_2})$ are in degree $g$ because the slope of the input Lagrangian $\ell_{\sk_1+1}$ or $\ell_{\sk_1}$ is greater than the slope of the output Lagrangian $\ell_{\sk_2}$, as discussed in \cite[Example 4.6]{ACLLb}. The base degrees are the same regardless of $\sk$: they are 0 on the left and $-1$ on the right. The fiber and base degrees add by \cite[Corollary 3.15]{ACLLe} so the intersection points in the total space are of degrees $g$ or $g-1$ when ${\bk_1} > {\bk_2}$. This phenomenon of changing from degree 0 to degree $g$ when changing the order of the slopes realizes an example of Serre duality as stated in \cite[Lemma 4.7]{ACLLb}.

    We can use the same calculation of the differential as before with $H^0(\cL_{-{\bk_2}+{\bk_1}, [-z_2+z_1]})$. First, dualize the short exact sequence of Subsection \ref{sec:Bside_mors} to 
    \[
0 \leftarrow H^{g-1}(\Theta_\tau, \cL_{\sk_2-\sk_1, [z_2-z_1]}\vert_{\Theta_\tau})^*
\leftarrow H^g(V_\tau,\cL_{\bk_2-\bk_1-1, [z_2-z_1]})^* 
\stackrel{\otimes s_\tau^*}{\leftarrow} H^g(V_\tau,\cL_{\bk_2-\bk_1, [z_2-z_1]})^*\leftarrow 0.
\]
We use that $K_{\Theta_\tau} = \cL\mid_{\Theta_\tau}$ by the adjunction formula, and then Serre duality $H^{g-1}(\Theta_\tau, \mathcal{L}_{\bk_2-\bk_1,[z_2-z_1]}|_{\Theta_\tau})\cong H^0(\Theta_\tau,\mathcal{L}_{\bk_1-\bk_2+1,[z_1-z_2]}|_{\Theta_\tau})$, to obtain that 
    \begin{equation}\label{eq:Serre_Aside}
    \begin{aligned}
    & \Ext^{g-1}(\mathcal{L}_{\bk_1,[z_1]}|_{\Theta_\tau},\mathcal{L}_{\bk_2,[z_2]}|_{\Theta_\tau})  \cong H^{g-1}(\Theta_\tau, \mathcal{L}_{\bk_2-\bk_1,[z_2-z_1]}|_{\Theta_\tau})\cong H^0(\Theta_\tau,\mathcal{L}_{\bk_1-\bk_2+1,[z_1-z_2]}|_{\Theta_\tau}).
    \end{aligned}
    \end{equation} 
    The third isomorphism follows from Case 1 above, as follows. \begin{equation}
\begin{tikzcd}[row sep=huge, column sep=2em]
 CF^0(\hat{\ell}_{\sk_2, [z_2]},\hat{\ell}_{\sk_1, [z_1]})[-1] \arrow[r,   "{\partial }"] \arrow[d, "\cong"',"{ \cdot C(x,y)}"] & [0.8em]
CF^0(\hat{\ell}_{\sk_2-1, [z_2]}, \hat{\ell}_{\sk_1,[z_1]}) \arrow[r] \arrow[d,"\cong" '] &
HF^0(\hat{\bL}_{\sk_2-1, [z_2]} ,\hat{\bL}_{\sk_1, [z_1]}) \arrow[r] \arrow[d]  &0 \\
H^0(V_\tau, \cL_{{\sk_1-\sk_2}, [z_1-z_2]})   \arrow[r, "  \otimes s_{\tau}  "]   & [0.7em]H^0(V_\tau, \cL_{\sk_1-(\sk_2-1),[z_1-z_2]},) \arrow[r] & H^0(\Theta_\tau, \cL_{\sk_1-(\sk_2-1),[z_1-z_2]}\mid_{\Theta_\tau})   \arrow[r]  & 0
\end{tikzcd}
\end{equation}
Finally, because $\sk_1-(\sk_2-1) = (\sk_1+1)-\sk_2$,
\begin{equation}
 HF^0(\hat{\bL}_{\sk_2-1, [z_2]} ,\hat{\bL}_{\sk_1, [z_1]}) \cong HF^0(\hat\bL_{\sk_2,[z_2]}, \hat\bL_{\sk_1+1,[z_1]}) \cong HF^g(\hat\bL_{\sk_1+1,[z_1]},\hat\bL_{\sk_2,[z_2]})= HF^g(\hat\bL_{\sk_1,[z_1]},\hat\bL_{\sk_2,[z_2]})[-1]
\end{equation}
from applying monodromy to the Lagrangian $\bL_{\sk_1+1,[z_1]}$, which changes the grading in the base by $-1$.
\color{black}
And so in the case when ${\bk_1} > {\bk_2}$
$$
\Ext(\mathcal{L}_{\bk_1,[z_1]}|_{\Theta_\tau},\mathcal{L}_{\sk_2,[z_2]}|_{\Theta_\tau}) \cong HF(\hat\bL_{\sk_1,[z_1]},\hat\bL_{\sk_2,[z_2]}),
$$ 
supported in degree $g-1$.

We have shown the isomorphism of Equation \eqref{eq:main_iso_mors} as vector spaces, so it remains to show it as algebras.

\subsection{Isomorphic as algebras}\label{sec:HMS_comps}
Composition is respected since it holds in HMS for abelian varieties, which then passes to the quotient groups in the rightmost vertical arrow of Equation \eqref{proof_diag}, as written in Equation \eqref{eq: mu2_quotient}. (If we compose with $\Ext^g$ elements, use Serre duality to express them as sections of the inverse line bundle, and then composition is multiplication of theta functions.) Specifically, by Equation \eqref{proof_diag} we can express a product of elements in Ext groups $\Ext(\cL^{\bk_1}\otimes \bbL_{[z_1]} ,\cL^{\bk_2}\otimes \bbL_{[z_2]}\otimes \iota_* \cO_{\Theta_\tau})$  as a product of equivalence class representatives. 

Recall the isomorphism on abelian varieties from \cite[\textsection 4.1.4]{ACLLc}
$$
\text{Mir}^{\bk}_\tau: \hat{\ell}_{\bk,[z]}\mapsto \cL_{\bk,[z]}=\cL^{\otimes \sk}\otimes \bbL_{[z]}
$$
inducing a corresponding map $\Phi_\tau$ on morphisms, and which respects composition as in Theorem \ref{thm: HMS V} where the diagram in Equation \eqref{eq: Mir' commutative diagram} commutes. 
All vertical arrows are isomorphisms so may be inverted. The analogous diagram in the total space is
\[\begin{tikzcd}
 HF^{j_2}(\hat \bL_{\sk_2,[z_2]},\hat \bL_{\sk_3,[z_3]}) \otimes HF^{j_1}(\hat \bL_{\sk_1,[z_1]},\hat \bL_{\sk_2,[z_2]}) \arrow[r, "M^2"]\arrow[d, "\Phi_\tau\otimes \Phi_\tau"'] & HF^{j_1+j_2}(\hat \bL_{\sk_1,[z_1]},\hat \bL_{\sk_3,[z_3]})\arrow[d,"\Phi_\tau"] \\
 \Ext^{j_2}(\cL_{\sk_2,[z_2]}|_{\Theta_\tau},\cL_{\sk_3,[z_3]}|_{\Theta_\tau}) \otimes \Ext^{j_1}(\cL_{\sk_1,[z_1]}|_{\Theta_\tau},\cL_{\sk_2,[z_2]}|_{\Theta_\tau}) \arrow[r, "\otimes"]& \Ext^{j_1+j_2}(\cL_{\sk_1,[z_1]}|_{\Theta_\tau},\cL_{\sk_3,[z_3]}|_{\Theta_\tau})
 \end{tikzcd}.
 \]
We have three Floer groups. If the $\sk$'s in all of them satisfy the assumption in the original case or Case 1, then we may prove the commutative diagram as follows. In the original case then $HF$ in the total space is a quotient of the \verb|left| fiber group $CF_{\text{left}}$ by the image of the differential on a Floer group of the form $CF_{\text{right}}$. So select representatives over \verb|left|, $p_1 \in HF^{j_1}(\hat \ell_{\sk_1,[z_1]},\hat \ell_{\sk_2,[z_2]})$ and $p_2 \in HF^{j_2}(\hat \ell_{\sk_2,[z_2]},\hat \ell_{\sk_3,[z_3]})$. By the first commutative diagram for the abelian variety in the \verb|left| fiber, 
$$
\Phi_\tau(\mu_2(p_2,p_1)) = \Phi_\tau(p_2) \otimes \Phi_\tau(p_1)
$$
which defines a representative element in the \verb|left| fiber again. The Floer groups in the total space are a quotient; if we pick an element in the part we quotient by (the image of the differential), then it multiplies to 0 under $M^2$ as follows.

Each Floer cochain complex is a direct sum of fiber cochain complexes over two base points \verb|left| which is the same for all and \verb|right|$_*$ for varying points in the right distinguished by the direction of the Lagrangian ends. For degree reasons, given that $M^2$ is of degree 0, there are only three  possibilities for the  triangle vertices projected in the base: all three are in \verb|left| or one input is \verb|left| while the other input and the output are degree one less covering a point on the \verb|right|. These show that $M^2$ passes to the quotient, as follows. Recall that $M^2$ satisfies a Leibniz rule, in that in $\bZ/2$,
\begin{equation}
    \partial \circ M^2(\cdot, \cdot) = M^2(\partial(\cdot), \cdot) + M^2(\cdot, \partial(\cdot)).
\end{equation}
Applying this to $p_1,p_2$
\begin{equation}
    \partial \circ M^2(p_2,p_1) = M^2(\partial(p_2),p_1) + {M^2(p_2, \partial(p_1))}.
\end{equation}
If one of $p_1$ or $p_2$ is covering \verb|left| then $\dd$ of it is zero. The result is that we are left with either $M^2(\dd(p_2),p_1)$ or $M^2(p_2,\dd(p_1))$ on the right-hand side, which equals something in the image of the differential on the left-hand side, and will therefore be 0 when we pass to the quotient. The other cases follow by Serre duality.

This completes the proof of Theorem \ref{thm: ACLL}. \qed

\appendix

\section{Count of discs bounded by a moment map preimage}

\begin{lemma}\label{lem: global_disc_count}
The weighted count of $J_0$-holomorphic discs with boundary on $\widecheck{T}_F \times S^1_y$ is proportional to the defining theta function, $\vartheta[0,0](\tau, x)$ and equals
$$
 \sum_{n \in \bZ^g}1 \cdot e^{2\pi i \int_{\beta_n} \omega_\tau}\Hol_\nabla (\dd \beta_n)=e^{- 2\pi \mu_X(x_1,\ldots, x_g,y)-i \arg(y)  }\vartheta[0,0](x,\tau)
$$
for $\mu_X$ as in Equation \eqref{eq:SYZ_dual_def}, $\beta_n$ the disc passing through the $n$-th toric divisor, and $\nabla$ the connection on the trivial line bundle on $\widecheck{T}_F \times S^1_y$.
\end{lemma}

\begin{proof} (1) There is a unique disc in each homology class $\beta_n$ as in \cite[Claim 4.41]{Ca}, which justifies the 1 in the sum on the left-hand side. Thus it remains to compute the weight and holonomy for each disc. 

As in \cite[Proposition 7.3]{cho_oh}, let $z \in \bD$ parametrize the disc denoted ${u^{\infty}_n}: (\bD, \dd \bD) \to (Y_\tau, \widecheck{T}_F \times S^1_y)$ representing $\beta_n$ with $u^{\infty}_n(0) \in \cF_n$ by
$$
y_1^\sigma=z_{n^1}(x,y)\cdot z, \qquad y_2^\sigma=z_{n^2}(x,y), \qquad \ldots, \qquad y_{g+1}^\sigma=z_{n^{g+1}}(x,y)
$$ 
in inhomogeneous coordinates given by the cone $\sigma$ generated by $n^1=(-n_1,\ldots, -n_g,1)$, $n^2=(-n_1+1,-n_2,\ldots, -n_g,1)$, \ldots, $n^{g+1}=(-n_1,-n_2,\ldots,-n_g+1,1)$ as described in Equation \eqref{eq: normal}, and where the $z_{n^j}(x,y)$ are boundary conditions determined by $\widecheck{T}_F \times S^1_y$. We can then parametrize the affine toric coordinates
\begin{equation}\label{eq:toric_to_affine}
\begin{aligned}
     t_{g+1}&=\prod_{j=1}^{g+1} y_j^\sigma=\prod_{j=1}^{g+1}z_{n^j} \cdot z\\
    t_1 &= y_2^\sigma\prod_{j=1}^{g+1} (y_j^\sigma)^{-n_1} = z_{n^2} \prod_{j=1}^{g+1} z_{n^j}^{-n_1} \cdot z^{-n_1}\\
    \ldots\\
    t_g &=y_{g+1}^\sigma \prod_{j=1}^{g+1} (y_j^\sigma)^{-n_{g+1}} = z_{n^{g+1}} \prod_{j=1}^{g+1} z_{n^j}^{-n_g} \cdot z^{-n_g}
\end{aligned}
\end{equation}
so that up to the products of the $z_{n^j}(x,y)$ in Equation \eqref{eq:toric_to_affine},
\begin{equation}\label{eq:param_beta_n}
{u^{\infty}_n}(z)= (t_1(z),\ldots,t_{g+1}(z)) = (z^{-n_1}, \ldots, z^{-n_g}, z).    
\end{equation}
So if we fix $x,y$ coordinates on the B-side from fixing the Lagrangian SYZ fiber $\widecheck{T}_F \times S^1_y$, then we have this equality up to constants. Let $|z|,\theta$ denote polar coordinates on $z=|z|e^{2\pi i \theta} \in \bD$ and recall $\frac{1}{2\pi}\arg(t_j) =\theta_j$ for $j=1,\ldots, g$ and $\theta_\eta=\arg(t_{g+1})$. Recall the paragraph containing Equation \eqref{eq:symp_form_total} where $t_j=e^{2\pi (\rho_j+i\theta_j)}$ and $\rho_j$ is related to $\xi_j, \eta$ through Legendre transform. Then on the disc $u_n^\infty(z)$, by Equation \eqref{eq:param_beta_n} which holds up to constants that disappear when we take the derivative, 
\begin{equation}\label{eq:area_form_beta_n}
\theta_j=\frac{1}{2\pi}\arg(z^{-n_j})=-n_j \theta \Rightarrow d\theta_j=-n_j d\theta, \; j=1,\ldots,g, \qquad  \theta_\eta=\arg(t_{g+1})= \theta \Rightarrow d\theta_\eta=d\theta.
\end{equation}
We adapt the area formula of \cite[Theorem 8.1]{cho_oh} to include the B-field to find the weight of the disc $u_n^\infty$. With B-field $\omega_B$, Lagrangians $L$ come equipped with U(1) connection 1-forms from a connection $\nabla$ that must satisfy $\frac{i}{2\pi}F_\nabla = \omega_B|_L$. The $U(1)$-connection 1-form on $\widecheck{T}_F \times S^1_y$ from Equation \eqref{eq:Txy_connxn} is $A_\theta=-\left(\frac{1}{2\pi}\arg(x)+\xi^\bB, \frac{1}{2\pi}\arg(y)+\eta^\bB\right)\cdot d (\theta_1,\ldots,\theta_g,\theta_\eta)$ so
$$
F_\nabla = d(d+2\pi i A_\theta) = -2\pi i \omega_B|_{\widecheck{T}_F \times S^1_y} \implies d(-A_\theta) = \omega_B|_{\widecheck{T}_F \times S^1_y}.
$$
The weight of the disc (\cite[Equation (5.6)]{ACLLb}) is a combination of area and holonomy terms; it is the exponential of pairing on relative cohomology (\cite[p 78, Relative de Rham Theory]{BT82}) so that for a 2-cycle $S$, if $\omega_\tau|_{\dd S}=dA$ then $\left<(\omega_\tau,A),S\right>=\int_S \omega_\tau- \int_{\dd S} A$. The weight of disc $[u_n^\infty]$ is the exponential of 
$$
2\pi i \left<(\omega_B + i \omega_\Omega, -A_\theta),\beta_n \right>=-2\pi \left(\int_{\beta_n} \omega_\Omega - i\omega_B\right) +2\pi i \int_{\dd \beta_n} A_\theta.
$$
We calculate each of the two terms on the right-hand side using the coordinates trivializing $\omega_\Omega$, $\omega_B$ and Equation \eqref{eq:area_form_beta_n}.
\begin{equation}\label{eq: complex area disc}
\begin{aligned}
    &\int_{\beta_n} \omega_\Omega - i\omega_B= \int_{\beta_n} \left(\sum_{j=1}^g d\xi_j \wedge d \theta_j  + d\eta \wedge d \theta_\eta\right) -i\left(\sum_{j=1}^g d\xi_j^\bB \wedge d \theta_j  + d\eta^\bB \wedge d \theta_\eta\right)   \\
     =&
    \int_{\beta_n} \sum_{j=1}^g d(\xi_j - i \xi_j^{\mathbf{B}}) \wedge d \theta_j + d(\eta-i\eta^{\mathbf{B}}) \wedge d \theta_\eta   \\
     =& \int_{\bD}   \sum_{j=1}^g d(\xi_j- i \xi_j^{\mathbf{B}})\circ {u^{\infty}_n} \wedge d( \theta_j \circ {u^{\infty}_n}) + d(\eta-i\eta^{\mathbf{B}})\circ {u^{\infty}_n} \wedge d (\theta_\eta \circ {u^{\infty}_n})\\
    =&\int_{\theta=0}^{1} \int_{|z|=0}^1 \sum_{j=1}^g d(\xi_j- i \xi_j^{\mathbf{B}})(|z|) \wedge d(-n_j \theta)  + d(\eta-i\eta^{\mathbf{B}})(|z|) \wedge d \theta\\
    =& \int_{\theta=0}^{1} \int_{|z|=0}^1 d((\xi,\eta)- i( \xi^{\mathbf{B}}, \eta^{\mathbf{B}}))(|z|)\cdot \nu_n \wedge d\theta\\
    =& [(\xi,\eta)- i(\xi^{\mathbf{B}}, \eta^{\mathbf{B}})]_{|z|=0}^1 \cdot \nu_n
    \end{aligned}
    \end{equation}
    for $\nu_n$ the inward normal to the $n$-th facet in Equation \eqref{eq: normal} and the last two lines written in vector notation as a dot product of two vectors, which follow because the moment map coordinates are functions of the norm $|z|$ only. We consider each term.
\begin{enumerate}
    \item The Lagrangian boundary condition at $|z|=1$ is $\widecheck{T}_F \times S^1_y$, where the first factor is $\ell_{\infty,b(x)}$ for $b(x)=\frac{1}{2\pi} \Omega^{-1} \log|x|$ and the last factor is a preimage of the moment map $\mu_X(x_1,\ldots, x_g,y)$ defined in \cite[Equation (4.1)]{AAK}. Hence because $\xi_j = \sum_k \Omega_{jk}r_k$ from Equation \eqref{eq: notation z, xi, phi, r} and  $r=b(x)$ on $\ell_{\infty,b(x)}$, we have
    $$
(\xi_1,\ldots,\xi_g,\eta)(1)=(\frac{1}{2\pi}\log |x_1|,\ldots, \frac{1}{2\pi}\log |x_g|, \mu_X(x_1,\ldots, x_g,y))
$$
\item The map $u_n^\infty(z)$ at $|z|=0$ lies in the $(n_1,\ldots,n_g)$ toric divisor $\cF(n)$. Points $(\xi,\eta)$ on this toric divisor satisfy the equation $ (\xi_1, \ldots, \xi_g, \eta) \cdot \nu_n -\kappa(n)=(\xi_1,\ldots, \xi_g, \eta) \cdot \nu_n +\frac{1}{2} n^T \Omega n=0$ where $\cdot$ denotes inner product. In Equation \eqref{eq: complex area disc} in the final line we compute $(\xi,\eta)(|z|=0) \cdot \nu_n$ where $(\xi,\eta)(0) \in \cF(n)$ because the disc passes through the $n$-th toric divisor when $z=0$. Hence 
$$
(\xi_1,\ldots,\xi_g,\eta)(0) \cdot \nu_n= -\frac{1}{2} n^T \Omega n.
$$
\item For the B-field component as in Subsection \ref{sec:Bfield}, the second term in Equation \eqref{eq: complex area disc} is similarly 
\begin{equation}
[(\xi_1^{\mathbf{B}},\ldots,\xi_g^\bB,\eta^{\mathbf{B}})]_{|z|=0}^1 \cdot \nu_n = (\xi_1^{\mathbf{B}},\ldots,\xi_g^\bB, \eta^{\mathbf{B}})(1) \cdot \nu_n - \left(-\frac{1}{2} n^T B n\right).
\end{equation} 
\end{enumerate}
Thus because  $-\frac{1}{2} n^T \Omega n-i\left(- \frac{1}{2}n^T B n\right) =-\frac{1}{2}n^T (\Omega-iB)n =\frac{i}{2}n^T (i\Omega+B)n  =\frac{i}{2}n^T \tau n$,
\begin{equation}
\begin{aligned}
    \int_{\beta_n} \omega_\Omega - i\omega_B
  &=\left[(\frac{1}{2\pi}\log |x_1|, \ldots,\frac{1}{2\pi}\log |x_g|, \mu_X(x_1,\ldots,x_g,y)) -i(\xi^{\mathbf{B}},\eta^{\mathbf{B}})(1)\right]\cdot \nu_n - \frac{i}{2} n^T \tau n.
        \end{aligned}
    \end{equation}

For the holonomy term
\begin{equation}\label{eq:boundary term 1form}
    \begin{aligned}
 \Hol_\nabla (\dd \beta_n)=  \int_{\dd \beta_n} A_\theta &= -\int_{\dd \beta_n}\left(\frac{1}{2\pi}\arg(x)+\xi^\bB, {\frac{1}{2\pi}\arg(y)+\eta^\bB}\right)\cdot d (\theta_1,\ldots,\theta_g,\theta_\eta)\\
   &= - \int_0^{1}\left(\frac{1}{2\pi}\arg(x)+\xi^\bB, {\frac{1}{2\pi}\arg(y)+\eta^\bB}\right)\cdot d (-n_1\theta,\ldots,-n_g \theta,\theta)\\
    & =-\left(\frac{1}{2\pi}\arg(x)+\xi^\bB, {\frac{1}{2\pi}\arg(y)+\eta^\bB}\right)\cdot \nu_n
    \end{aligned}
\end{equation}
Putting everything together,
\begin{equation}
\begin{aligned}
    &-2\pi \left(\int_{\beta_n} \omega_\Omega - i\omega_B\right) +2\pi i \int_{\dd \beta_n} A_\theta\\
    &=-2\pi \left(\left[(\frac{1}{2\pi}\log |x_1|, \ldots,\frac{1}{2\pi}\log |x_g|, \mu_X(x_1,\ldots, x_g,y)) -i(\xi^{\mathbf{B}},\eta^{\mathbf{B}})(1)\right]\cdot \nu_n - \frac{i}{2} n^T \tau n\right) \\
    & \hspace{3in} -2\pi i (\frac{1}{2\pi}\arg(x)+\xi^{\mathbf{B}}, {\frac{1}{2\pi}\arg(y)+\eta^\bB})\cdot \nu_n\\
    &=- \left[(\log |x_1|, \ldots,\log |x_g|, 2\pi \mu_X(x_1,\ldots, x_g,y)) -2\pi i(\xi^{\mathbf{B}},\eta^{\mathbf{B}})(1)\right]\cdot \nu_n + \pi i n^T \tau n \\
   & \hspace{3in} - i (\arg(x)+2\pi \xi^{\mathbf{B}}, {\arg(y)+2\pi\eta^\bB})\cdot \nu_n\\
    &=(\log x-2\pi i (\cancel{\xi^\bB-\xi^{\mathbf{B}}})) \cdot n + \pi i n^T \tau n + \square
    \end{aligned}
\end{equation}
where $\square=-2\pi \mu_X+\cancel{2\pi i \eta^\bB-2\pi i \eta^\bB}-i \arg(y)=-2\pi \mu_X-i \arg(y)$ consists of the terms that don't depend on $n$. The presence of the holonomy term will complexify the $x_1, \ldots,x_g$ coordinates because $\log |x_j| +  i \arg(x_j) = \log x_j$ for $j=1,\ldots,g$. So exponentiating gives 
$$
\rho(u_n^\infty) = x^ne^{\pi i n^T \tau n}e^\square
$$ 
hence the weighted count of $J_0$-holomorphic discs with boundary on $\widecheck{T}_F \times S^1_y$ is 
\begin{equation}\label{eq:beta_n_area_calc}
\sum_{n \in \bZ^g}  1 \cdot e^{2\pi i \left<(\omega_B + i \omega_\Omega, -A_\theta),\beta_n \right>}\\
      =e^\square \sum_{n \in \bZ^g}   x_1^{n_1}\ldots x_g^{n_g}e^{\pi i n^T \tau n} =e^\square \vartheta[0,0](\tau,x) \in H^0(\cL)
\end{equation}
which is proportional to the defining theta function, $\vartheta[0,0](\tau, x)$. This completes the proof of Lemma \ref{lem: global_disc_count}.
\end{proof}

\bibliographystyle{amsalpha}
\bibliography{glob_gen2_hms}

\end{document}

%% file: ushape.pdf_tex
\begingroup%
  \makeatletter%
  \providecommand\color[2][]{%
    \errmessage{(Inkscape) Color is used for the text in Inkscape, but the package 'color.sty' is not loaded}%
    \renewcommand\color[2][]{}%
  }%
  \providecommand\transparent[1]{%
    \errmessage{(Inkscape) Transparency is used (non-zero) for the text in Inkscape, but the package 'transparent.sty' is not loaded}%
    \renewcommand\transparent[1]{}%
  }%
  \providecommand\rotatebox[2]{#2}%
  \newcommand*\fsize{\dimexpr\f@size pt\relax}%
  \newcommand*\lineheight[1]{\fontsize{\fsize}{#1\fsize}\selectfont}%
  \ifx\svgwidth\undefined%
    \setlength{\unitlength}{461.18399949bp}%
    \ifx\svgscale\undefined%
      \relax%
    \else%
      \setlength{\unitlength}{\unitlength * \real{\svgscale}}%
    \fi%
  \else%
    \setlength{\unitlength}{\svgwidth}%
  \fi%
  \global\let\svgwidth\undefined%
  \global\let\svgscale\undefined%
  \makeatother%
  \begin{picture}(1,0.38261481)%
    \lineheight{1}%
    \setlength\tabcolsep{0pt}%
    \put(0,0){\includegraphics[width=\unitlength,page=1]{ushape.pdf}}%
    \put(0.30825848,0.34072032){\color[rgb]{0,0,0}\makebox(0,0)[lt]{\lineheight{1.25}\smash{\begin{tabular}[t]{l}\small \\$CF({\ell}_{\sk_1,b_1}, {\ell}_{\sk_2,b_2})$\end{tabular}}}}%
    \put(0.18441864,0.29625397){\color[rgb]{0,0,0}\makebox(0,0)[lt]{\lineheight{1.25}\smash{\begin{tabular}[t]{l}$Y_\tau$\end{tabular}}}}%
    \put(0,0){\includegraphics[width=\unitlength,page=2]{ushape.pdf}}%
    \put(0.18572115,0.08600319){\color[rgb]{0,0,0}\makebox(0,0)[lt]{\lineheight{1.25}\smash{\begin{tabular}[t]{l}$\mathbb C$\end{tabular}}}}%
    \put(0.15886328,0.19519427){\color[rgb]{0,0,0}\makebox(0,0)[lt]{\lineheight{1.25}\smash{\begin{tabular}[t]{l}$v_0$\end{tabular}}}}%
    \put(0,0){\includegraphics[width=\unitlength,page=3]{ushape.pdf}}%
    \put(-0.0049232,0.18706299){\color[rgb]{0,0,0}\makebox(0,0)[lt]{\lineheight{1.25}\smash{\begin{tabular}[t]{l}$\ $\end{tabular}}}}%
    \put(0,0){\includegraphics[width=\unitlength,page=4]{ushape.pdf}}%
    \put(0.47550497,0.36852224){\makebox(0,0)[lt]{\lineheight{1.25}\smash{\begin{tabular}[t]{l}\small \\$CF({\ell}_{\sk_1+1,b_1}, {\ell}_{\sk_2,b_2})[-1]$\end{tabular}}}}%
    \put(0,0){\includegraphics[width=\unitlength,page=5]{ushape.pdf}}%
    \put(0.63976835,0.12085141){\makebox(0,0)[lt]{\lineheight{1.25}\smash{\begin{tabular}[t]{l}\textcolor{blue}{$v_0(\bL_{\sk_2,b_2})$}\end{tabular}}}}%
    \put(0.5752992,0.22133043){\makebox(0,0)[lt]{\lineheight{1.25}\smash{\begin{tabular}[t]{l}\textcolor{red}{$v_0(\bL_{\sk_1,b_1})$}\end{tabular}}}}%
    \put(0,0){\includegraphics[width=\unitlength,page=6]{ushape.pdf}}%
    \put(0.5514862,0.10691207){\makebox(0,0)[lt]{\lineheight{1.25}\smash{\begin{tabular}[t]{l}$\delta_0$\end{tabular}}}}%
    \put(0.54095832,0.0533104){\makebox(0,0)[lt]{\lineheight{1.25}\smash{\begin{tabular}[t]{l}$\delta_1$\end{tabular}}}}%
  \end{picture}%
\endgroup%

%% file: product_gradings.pdf_tex
\begingroup%
  \makeatletter%
  \providecommand\color[2][]{%
    \errmessage{(Inkscape) Color is used for the text in Inkscape, but the package 'color.sty' is not loaded}%
    \renewcommand\color[2][]{}%
  }%
  \providecommand\transparent[1]{%
    \errmessage{(Inkscape) Transparency is used (non-zero) for the text in Inkscape, but the package 'transparent.sty' is not loaded}%
    \renewcommand\transparent[1]{}%
  }%
  \providecommand\rotatebox[2]{#2}%
  \newcommand*\fsize{\dimexpr\f@size pt\relax}%
  \newcommand*\lineheight[1]{\fontsize{\fsize}{#1\fsize}\selectfont}%
  \ifx\svgwidth\undefined%
    \setlength{\unitlength}{461.18399949bp}%
    \ifx\svgscale\undefined%
      \relax%
    \else%
      \setlength{\unitlength}{\unitlength * \real{\svgscale}}%
    \fi%
  \else%
    \setlength{\unitlength}{\svgwidth}%
  \fi%
  \global\let\svgwidth\undefined%
  \global\let\svgscale\undefined%
  \makeatother%
  \begin{picture}(1,0.46693409)%
    \lineheight{1}%
    \setlength\tabcolsep{0pt}%
    \put(0,0){\includegraphics[width=\unitlength,page=1]{product_gradings.pdf}}%
    \put(0.17127655,0.28804016){\color[rgb]{0,0,0}\makebox(0,0)[lt]{\lineheight{1.25}\smash{\begin{tabular}[t]{l}$Y_\tau$\end{tabular}}}}%
    \put(0,0){\includegraphics[width=\unitlength,page=2]{product_gradings.pdf}}%
    \put(0.18572115,0.08600319){\color[rgb]{0,0,0}\makebox(0,0)[lt]{\lineheight{1.25}\smash{\begin{tabular}[t]{l}$\mathbb C$\end{tabular}}}}%
    \put(0.15886328,0.19519427){\color[rgb]{0,0,0}\makebox(0,0)[lt]{\lineheight{1.25}\smash{\begin{tabular}[t]{l}$v_0$\end{tabular}}}}%
    \put(0,0){\includegraphics[width=\unitlength,page=3]{product_gradings.pdf}}%
    \put(-0.0049232,0.18706299){\color[rgb]{0,0,0}\makebox(0,0)[lt]{\lineheight{1.25}\smash{\begin{tabular}[t]{l}$\ $\end{tabular}}}}%
    \put(0,0){\includegraphics[width=\unitlength,page=4]{product_gradings.pdf}}%
    \put(0.50598509,0.09057983){\makebox(0,0)[lt]{\lineheight{1.25}\smash{\begin{tabular}[t]{l} \texttt{mid}\end{tabular}}}}%
    \put(0.49447601,0.15411097){\makebox(0,0)[lt]{\lineheight{1.25}\smash{\begin{tabular}[t]{l}\texttt{right}$_1$\end{tabular}}}}%
    \put(0.49353176,0.05234214){\makebox(0,0)[lt]{\lineheight{1.25}\smash{\begin{tabular}[t]{l}\texttt{right}$_2$\end{tabular}}}}%
    \put(0.33599036,0.09777173){\makebox(0,0)[lt]{\lineheight{1.25}\smash{\begin{tabular}[t]{l}\texttt{left}\end{tabular}}}}%
    \put(0,0){\includegraphics[width=\unitlength,page=5]{product_gradings.pdf}}%
    \put(0.38879637,0.35973239){\makebox(0,0)[lt]{\lineheight{1.25}\smash{\begin{tabular}[t]{l}\huge{$\times$}\end{tabular}}}}%
    \put(0.59944013,0.18758511){\makebox(0,0)[lt]{\lineheight{1.25}\smash{\begin{tabular}[t]{l}\textcolor{red}{$v_0(\mathbf{L}_{\mathsf{k}_1,b_1})$}\end{tabular}}}}%
    \put(0.65264667,0.13427586){\makebox(0,0)[lt]{\lineheight{1.25}\smash{\begin{tabular}[t]{l}\textcolor{blue}{$v_0(\mathbf{L}_{\mathsf{k}_2,b_2})$}\end{tabular}}}}%
    \put(0,0){\includegraphics[width=\unitlength,page=6]{product_gradings.pdf}}%
    \put(0.58749607,0.0302461){\makebox(0,0)[lt]{\lineheight{1.25}\smash{\begin{tabular}[t]{l}\textcolor{teal}{$v_0(\bL_{\infty,b(x)})$}\end{tabular}}}}%
    \put(0,0){\includegraphics[width=\unitlength,page=7]{product_gradings.pdf}}%
    \put(0.69397847,0.45692248){\makebox(0,0)[lt]{\lineheight{1.25}\smash{\begin{tabular}[t]{l}\textcolor{teal}{$\ell_{\infty,b(x)}$}\end{tabular}}}}%
    \put(0.64992238,0.32498955){\makebox(0,0)[lt]{\lineheight{1.25}\smash{\begin{tabular}[t]{l}\textcolor{blue}{$\ell_{\mathsf{k}_2,b_2}$}\end{tabular}}}}%
    \put(0.61502362,0.36484146){\makebox(0,0)[lt]{\lineheight{1.25}\smash{\begin{tabular}[t]{l}\textcolor{red}{$\ell_{\mathsf{k}_1,b_1}$}\end{tabular}}}}%
    \put(0.18467459,0.35081626){\makebox(0,0)[lt]{\lineheight{1.25}\smash{\begin{tabular}[t]{l}fiber=\end{tabular}}}}%
    \put(0.263678,0.02158389){\makebox(0,0)[lt]{\lineheight{1.25}\smash{\begin{tabular}[t]{l}base\end{tabular}}}}%
    \put(0,0){\includegraphics[width=\unitlength,page=8]{product_gradings.pdf}}%
  \end{picture}%
\endgroup%

%% file: pyramid_paper4.pdf_tex
\begingroup%
  \makeatletter%
  \providecommand\color[2][]{%
    \errmessage{(Inkscape) Color is used for the text in Inkscape, but the package 'color.sty' is not loaded}%
    \renewcommand\color[2][]{}%
  }%
  \providecommand\transparent[1]{%
    \errmessage{(Inkscape) Transparency is used (non-zero) for the text in Inkscape, but the package 'transparent.sty' is not loaded}%
    \renewcommand\transparent[1]{}%
  }%
  \providecommand\rotatebox[2]{#2}%
  \newcommand*\fsize{\dimexpr\f@size pt\relax}%
  \newcommand*\lineheight[1]{\fontsize{\fsize}{#1\fsize}\selectfont}%
  \ifx\svgwidth\undefined%
    \setlength{\unitlength}{593.50302961bp}%
    \ifx\svgscale\undefined%
      \relax%
    \else%
      \setlength{\unitlength}{\unitlength * \real{\svgscale}}%
    \fi%
  \else%
    \setlength{\unitlength}{\svgwidth}%
  \fi%
  \global\let\svgwidth\undefined%
  \global\let\svgscale\undefined%
  \makeatother%
  \begin{picture}(1,0.42520435)%
    \lineheight{1}%
    \setlength\tabcolsep{0pt}%
    \put(0,0){\includegraphics[width=\unitlength,page=1]{pyramid_paper4.pdf}}%
    \put(0.18653274,0.16967588){\makebox(0,0)[lt]{\lineheight{1.25}\smash{\begin{tabular}[t]{l}\textcolor{red}{$\gamma_0=v_0(\mathbf{L}_{\mathsf{k}_1,b_1}^{(0)})$}\end{tabular}}}}%
    \put(0.24502732,0.11083463){\makebox(0,0)[lt]{\lineheight{1.25}\smash{\begin{tabular}[t]{l}\textcolor{blue}{$v_0(\mathbf{L}_{\mathsf{k}_2,b_2})$}\end{tabular}}}}%
    \put(0.18135288,0.02603253){\makebox(0,0)[lt]{\lineheight{1.25}\smash{\begin{tabular}[t]{l}\textcolor{InkGreen}{$v_0(\mathbf{L}_{\infty, b(x)})$}\end{tabular}}}}%
    \put(0,0){\includegraphics[width=\unitlength,page=2]{pyramid_paper4.pdf}}%
    \put(0.42744204,0.17148982){\makebox(0,0)[lt]{\lineheight{1.25}\smash{\begin{tabular}[t]{l}\textcolor{red}{$\gamma_s=v_0(\mathbf{L}_{\mathsf{k}_1,b_1}^{(s)})$}\end{tabular}}}}%
    \put(0,0){\includegraphics[width=\unitlength,page=3]{pyramid_paper4.pdf}}%
    \put(0.0796336,0.08984757){\makebox(0,0)[lt]{\lineheight{1.25}\smash{\begin{tabular}[t]{l}left\end{tabular}}}}%
    \put(0.1936897,0.08262974){\makebox(0,0)[lt]{\lineheight{1.25}\smash{\begin{tabular}[t]{l}mid\end{tabular}}}}%
    \put(0.17906672,0.04956817){\makebox(0,0)[lt]{\lineheight{1.25}\smash{\begin{tabular}[t]{l}right$_2$\end{tabular}}}}%
    \put(0.17175523,0.1361601){\makebox(0,0)[lt]{\lineheight{1.25}\smash{\begin{tabular}[t]{l}right$_1$\end{tabular}}}}%
    \put(0.70164219,0.17095515){\makebox(0,0)[lt]{\lineheight{1.25}\smash{\begin{tabular}[t]{l}\textcolor{red}{$\gamma_1=v_0(\mathbf{L}_{\mathsf{k}_1,b_1}^{(1)})$}\end{tabular}}}}%
    \put(0,0){\includegraphics[width=\unitlength,page=4]{pyramid_paper4.pdf}}%
    \put(0.21029219,0.3059653){\makebox(0,0)[lt]{\lineheight{1.25}\smash{\begin{tabular}[t]{l}$U$\end{tabular}}}}%
    \put(0,0){\includegraphics[width=\unitlength,page=5]{pyramid_paper4.pdf}}%
    \put(0.72438269,0.28510787){\makebox(0,0)[lt]{\lineheight{1.25}\smash{\begin{tabular}[t]{l}$U$\end{tabular}}}}%
    \put(0,0){\includegraphics[width=\unitlength,page=6]{pyramid_paper4.pdf}}%
    \put(0.61380828,0.31891298){\makebox(0,0)[lt]{\lineheight{1.25}\smash{\begin{tabular}[t]{l}$U''$\end{tabular}}}}%
    \put(0,0){\includegraphics[width=\unitlength,page=7]{pyramid_paper4.pdf}}%
    \put(0.45559932,0.30011898){\makebox(0,0)[lt]{\lineheight{1.25}\smash{\begin{tabular}[t]{l}$U$\end{tabular}}}}%
    \put(0,0){\includegraphics[width=\unitlength,page=8]{pyramid_paper4.pdf}}%
  \end{picture}%
\endgroup%

%% file: Seidel_htpy.pdf_tex
\begingroup%
  \makeatletter%
  \providecommand\color[2][]{%
    \errmessage{(Inkscape) Color is used for the text in Inkscape, but the package 'color.sty' is not loaded}%
    \renewcommand\color[2][]{}%
  }%
  \providecommand\transparent[1]{%
    \errmessage{(Inkscape) Transparency is used (non-zero) for the text in Inkscape, but the package 'transparent.sty' is not loaded}%
    \renewcommand\transparent[1]{}%
  }%
  \providecommand\rotatebox[2]{#2}%
  \newcommand*\fsize{\dimexpr\f@size pt\relax}%
  \newcommand*\lineheight[1]{\fontsize{\fsize}{#1\fsize}\selectfont}%
  \ifx\svgwidth\undefined%
    \setlength{\unitlength}{374.38324043bp}%
    \ifx\svgscale\undefined%
      \relax%
    \else%
      \setlength{\unitlength}{\unitlength * \real{\svgscale}}%
    \fi%
  \else%
    \setlength{\unitlength}{\svgwidth}%
  \fi%
  \global\let\svgwidth\undefined%
  \global\let\svgscale\undefined%
  \makeatother%
  \begin{picture}(1,0.43371054)%
    \lineheight{1}%
    \setlength\tabcolsep{0pt}%
    \put(0,0){\includegraphics[width=\unitlength,page=1]{Seidel_htpy.pdf}}%
    \put(0.67218852,0.36695746){\color[rgb]{0,0,0}\makebox(0,0)[lt]{\lineheight{1.25}\smash{\begin{tabular}[t]{l}$\times$\end{tabular}}}}%
    \put(0.3690135,0.13729863){\color[rgb]{0,0,0}\makebox(0,0)[lt]{\lineheight{1.25}\smash{\begin{tabular}[t]{l}$\times$\end{tabular}}}}%
    \put(0.11785499,0.40554207){\makebox(0,0)[lt]{\lineheight{1.25}\smash{\begin{tabular}[t]{l}\textcolor{ForestGreen}{$v_0(\bL_{\infty,b(x)})=v_0(\bigcup_{\gamma_1} \ell_{\infty,b(x)})$ }\end{tabular}}}}%
    \put(0.07622768,0.24919675){\makebox(0,0)[lt]{\lineheight{1.25}\smash{\begin{tabular}[t]{l}\textcolor{red}{$v_0(\bL_{\sk_1,b_1})$}\end{tabular}}}}%
    \put(0,0){\includegraphics[width=\unitlength,page=2]{Seidel_htpy.pdf}}%
    \put(0.67014276,0.4086366){\color[rgb]{0,0,0}\makebox(0,0)[lt]{\lineheight{1.25}\smash{\begin{tabular}[t]{l}\textcolor{ForestGreen}{$v_0(\bigcup_{\gamma_r} \ell_{\infty,b(x)})$}\end{tabular}}}}%
    \put(0.40598931,0.15832597){\color[rgb]{0,0,0}\makebox(0,0)[lt]{\lineheight{1.25}\smash{\begin{tabular}[t]{l}\textcolor{ForestGreen}{$v_0(\bigcup_{\gamma_0} \ell_{\infty,b(x)})$}\end{tabular}}}}%
    \put(0,0){\includegraphics[width=\unitlength,page=3]{Seidel_htpy.pdf}}%
    \put(0.2490426,0.35763788){\color[rgb]{0,0,0}\makebox(0,0)[lt]{\lineheight{1.25}\smash{\begin{tabular}[t]{l}$\times$\end{tabular}}}}%
    \put(0.2032353,0.30949383){\makebox(0,0)[lt]{\lineheight{1.25}\smash{\begin{tabular}[t]{l}$\odot$\end{tabular}}}}%
    \put(0.36676628,0.11798514){\makebox(0,0)[lt]{\lineheight{1.25}\smash{\begin{tabular}[t]{l}$\odot'$\end{tabular}}}}%
    \put(0.32640112,0.07658485){\makebox(0,0)[lt]{\lineheight{1.25}\smash{\begin{tabular}[t]{l}$\Delta'$\end{tabular}}}}%
    \put(0.27258063,0.11384511){\makebox(0,0)[lt]{\lineheight{1.25}\smash{\begin{tabular}[t]{l}$v_0(p)$\end{tabular}}}}%
    \put(0,0){\includegraphics[width=\unitlength,page=4]{Seidel_htpy.pdf}}%
    \put(0.33157615,0.36328168){\makebox(0,0)[lt]{\lineheight{1.25}\smash{\begin{tabular}[t]{l}$v_0(p^m_{\sk_1,\infty})$\end{tabular}}}}%
    \put(0.05602587,0.30566603){\makebox(0,0)[lt]{\lineheight{1.25}\smash{\begin{tabular}[t]{l}$v_0(p^l_{\sk_1,\infty})$\end{tabular}}}}%
  \end{picture}%
\endgroup%

%% file: discs_of_varying_area.pdf_tex
\begingroup%
  \makeatletter%
  \providecommand\color[2][]{%
    \errmessage{(Inkscape) Color is used for the text in Inkscape, but the package 'color.sty' is not loaded}%
    \renewcommand\color[2][]{}%
  }%
  \providecommand\transparent[1]{%
    \errmessage{(Inkscape) Transparency is used (non-zero) for the text in Inkscape, but the package 'transparent.sty' is not loaded}%
    \renewcommand\transparent[1]{}%
  }%
  \providecommand\rotatebox[2]{#2}%
  \newcommand*\fsize{\dimexpr\f@size pt\relax}%
  \newcommand*\lineheight[1]{\fontsize{\fsize}{#1\fsize}\selectfont}%
  \ifx\svgwidth\undefined%
    \setlength{\unitlength}{460.99108443bp}%
    \ifx\svgscale\undefined%
      \relax%
    \else%
      \setlength{\unitlength}{\unitlength * \real{\svgscale}}%
    \fi%
  \else%
    \setlength{\unitlength}{\svgwidth}%
  \fi%
  \global\let\svgwidth\undefined%
  \global\let\svgscale\undefined%
  \makeatother%
  \begin{picture}(1,0.58701931)%
    \lineheight{1}%
    \setlength\tabcolsep{0pt}%
    \put(0,0){\includegraphics[width=\unitlength,page=1]{discs_of_varying_area.pdf}}%
    \put(-0.003617,0.34314965){\color[rgb]{0,0,0}\makebox(0,0)[lt]{\lineheight{1.25}\smash{\begin{tabular}[t]{l}Moment map preimage \\= Lagrangian boundary\\= $S^1 \times S^1= \bT^2$\end{tabular}}}}%
    \put(0.66631573,0.07365556){\color[rgb]{0,0,0}\makebox(0,0)[lt]{\lineheight{1.25}\smash{\begin{tabular}[t]{l}$\times$\end{tabular}}}}%
    \put(0,0){\includegraphics[width=\unitlength,page=2]{discs_of_varying_area.pdf}}%
    \put(0.52483767,0.44140041){\color[rgb]{0,0,0}\makebox(0,0)[lt]{\lineheight{1.25}\smash{\begin{tabular}[t]{l}$S^1$\end{tabular}}}}%
    \put(0.53692758,0.06462188){\color[rgb]{0,0,0}\makebox(0,0)[lt]{\lineheight{1.25}\smash{\begin{tabular}[t]{l}$S^1$\end{tabular}}}}%
    \put(0.46536155,0.30485428){\color[rgb]{0,0,0}\makebox(0,0)[lt]{\lineheight{1.25}\smash{\begin{tabular}[t]{l}$v_0$\end{tabular}}}}%
    \put(0,0){\includegraphics[width=\unitlength,page=3]{discs_of_varying_area.pdf}}%
    \put(0.86854088,0.45154348){\color[rgb]{0,0,0}\makebox(0,0)[lt]{\lineheight{1.25}\smash{\begin{tabular}[t]{l}Disks of\\varying \\area, \\passing\\through\\varying\\divisors\end{tabular}}}}%
    \put(0.14366024,0.17243128){\color[rgb]{0,0,0}\makebox(0,0)[lt]{\lineheight{1.25}\smash{\begin{tabular}[t]{l}$(\xi_1,\xi_2, \eta)|_{r=1}$\end{tabular}}}}%
    \put(0,0){\includegraphics[width=\unitlength,page=4]{discs_of_varying_area.pdf}}%
    \put(0.41294323,0.03570319){\color[rgb]{0,0,0}\makebox(0,0)[lt]{\lineheight{1.25}\smash{\begin{tabular}[t]{l}$\bC$\end{tabular}}}}%
    \put(0.43609267,0.40404912){\color[rgb]{0,0,0}\makebox(0,0)[lt]{\lineheight{1.25}\smash{\begin{tabular}[t]{l}$\tilde{Y}$\end{tabular}}}}%
    \put(0,0){\includegraphics[width=\unitlength,page=5]{discs_of_varying_area.pdf}}%
    \put(0.26902644,0.09480188){\color[rgb]{0,0,0}\makebox(0,0)[lt]{\lineheight{1.25}\smash{\begin{tabular}[t]{l}$=\Delta_{\tilde{Y}}$\end{tabular}}}}%
  \end{picture}%
\endgroup%